\documentclass[10pt,a4paper,reqno]{amsart}

\usepackage[T1]{fontenc}
\usepackage{lmodern}
\usepackage[a4paper,margin=1in]{geometry}
\usepackage{amssymb}
\usepackage{enumitem}
\usepackage{microtype}
\usepackage{color}
\usepackage{cite}
\usepackage{ latexsym }
\definecolor{citation}{rgb}{0.11,0.67,0.84}
\definecolor{formula}{rgb}{0.1,0.2,0.6}
\definecolor{url}{rgb}{0.11,0.67,0.84}
\usepackage{hyperref}
\def\eqn#1$$#2$${\begin{equation}\label#1#2\end{equation}}
\newtheorem{theorem}{Theorem}
\newtheorem{corollary}{Corollary}
\newtheorem{lemma}{Lemma}[section]
\newtheorem{proposition}{Proposition}[section]
\theoremstyle{definition}
\newtheorem{definition}{Definition}
\theoremstyle{remark}
\newtheorem{remark}{Remark}[section]
\numberwithin{equation}{section}
\newcommand{\LL}{\mathcal{L}}
\newcommand{\R}{\mathbb{R}}
\newcommand{\N}{\mathbb{N}}
\newcommand{\eps}{\varepsilon}
\newcommand{\one}{\mathbf{1}}
\newcommand{\wto}{\rightharpoonup}
\newcommand{\TV}[1]{\|#1\|_{\mathrm{TV}}}
\newcommand{\capp}{\operatorname{cap}_p}
\newcommand{\capM}{\operatorname{cap}_{\overline\Omega}}
\newcommand{\qc}[1]{\widetilde{#1}}
\newcommand{\Mo}{\Omega_V}
\newcommand{\sstar}{s_*}
\newcommand{\Lipc}{\operatorname{Lip}_c(\R)}
\newcommand{\mres}{\mathbin{\vrule height 1.6ex depth 0pt width 0.13ex\vrule height 0.13ex depth 0pt width 1.1ex}}
\newcommand{\cD}{\mathcal{D}}
\newcommand{\cG}{\mathcal{G}}
\newcommand{\cP}{\mathcal{P}}

\DeclareMathOperator{\dv}{div}
\DeclareMathOperator{\Tr}{Tr}
\DeclareMathOperator{\supp}{supp}
\DeclareMathOperator{\dist}{dist}
\DeclareMathOperator{\diam}{diam}
\DeclareMathOperator*{\osc}{osc}
\DeclareMathOperator*{\essinf}{ess\,inf}
\DeclareMathOperator*{\esssup}{ess\,sup}
\DeclareMathOperator*{\essliminf}{ess\,lim\,inf}
\newcommand{\mint}{\mathop{\int\hskip -1,05em -\, \!\!\!}\nolimits}
\def\rif#1{\eqref{#1}}
\newcommand{\data}{\textnormal{\texttt{data}}}
\newcommand{\di}{\,{\rm d}}
\newcommand{\dx}{\,{\rm d}x}
\newcommand{\dy}{\,{\rm d}y}
\newcommand{\bO}{\overline{\Omega}}
\newcommand{\Wp}{W^{1,p}(\Omega)}
\newcommand{\Wz}{W^{1,p}_0(\Omega)}
\newcommand{\Wd}{W^{-1,p'}(\Omega)}
\newcommand{\Wn}{(W^{1,p}(\Omega))'}
\newcommand{\Tg}{W^{1-1/p,p}(\partial\Omega)}
\newcommand{\loc}{{\rm loc}}
\newcommand{\cB}{\mathcal{B}}
\newcommand{\dn}{\mathfrak{d}}
\newcommand{\ia}{\mathsf{a}}
\newcommand{\ib}{\mathsf{b}}
\newcommand{\cQ}{\mathcal{Q}}
\newcommand{\cU}{\mathcal{U}}

\allowdisplaybreaks[2]
\setlist[enumerate]{leftmargin=2.2em}
\setlist[itemize]{leftmargin=2.2em}

\begin{document}

\title[SOLA are unique]{SOLA are unique}

\author[De Filippis]{Cristiana De Filippis}
\address{Cristiana De Filippis\\ Dipartimento di Scienze Matematiche, Fisiche e Informatiche,
Universit\`a di Parma, Parma, Italy}
\email{cristiana.defilippis@unipr.it}

\author[Kuusi]{Tuomo Kuusi}
\address{Tuomo Kuusi\\ Department of Mathematics and Statistics, University of Helsinki,
Helsinki, Finland}
\email{tuomo.kuusi@helsinki.fi}

\author[Mingione]{Giuseppe Mingione}
\address{Giuseppe Mingione\\ Dipartimento di Scienze Matematiche, Fisiche e Informatiche,
Universit\`a di Parma, Parma, Italy}
\email{giuseppe.mingione@unipr.it}

\thanks{{\it Acknowledgements.}\ This work is supported by the European Research Council, through the ERC StG project NEW, nr.~101220121, ERC AdG project ReGroStaFT, nr.~101200828,  and the Academy of Finland.
\vspace{1mm}}
\begin{abstract}
We prove uniqueness of renormalized solutions to nonlinear elliptic equations with $p$-growth,
$2<p<n$, and arbitrary signed measure data. This is achieved both in the Dirichlet problem, for
every trace in $\Tg$, and in the Neumann problem, where the measure is allowed to charge the
boundary. The operators considered are strongly monotone and asymptotically homogeneous at
infinity. Uniqueness comes along with stability: energy solutions whose data have bounded total
variations and converge weakly, converge to the renormalized solution, even when positive and
negative parts of the data cancel in the limit. In particular, Solutions Obtained as Limits of
Approximations \textup{(SOLA)} are unique.
\end{abstract}

\maketitle

\setcounter{tocdepth}{1}
\tableofcontents

\section{Introduction}\label{intro}
\noindent In this paper we prove uniqueness of solutions to boundary value
problems involving nonlinear elliptic equations with measure data. Specifically, we consider
equations of the type
\eqn{maineq}
$$
-\dv a(x,Du)=\mu \qquad\text{in }\Omega ,
$$
where $\Omega\subset\R^n$ is a bounded domain, $\mu$ is a signed Radon measure with finite total
variation, and $a\colon\Omega\times\R^n\to\R^n$ is a monotone vector field with $p$-growth,
$2<p<n$; the model case we have in mind is given by the $p$-Laplacean operator, i.e.,
$a(x,z)\equiv |z|^{p-2}z$. Whether such problems are uniquely solvable, in a suitable class of
solutions, is a longstanding open issue. It has been repeatedly raised over the last three
decades, starting with the work of Kilpel\"ainen \& Mal\'y \cite{KM92} and of Dal~Maso, Murat,
Orsina \& Prignet \cite{DMOP}, and it is regarded as one of the main open problems of the
theory; a detailed account is given in Section~\ref{unisec} below. Here we settle it, in the range $2<p<n$, for
strongly monotone vector fields which are asymptotically homogeneous at infinity. Specifically, we prove that renormalized solutions, in the sense introduced in \cite{DMOP} and suitably
extended here, are unique. This holds both in the Dirichlet problem, for every trace in $\Tg$,
and in the Neumann problem, where the measure is also allowed to charge the boundary; this is
the content of Theorems~\ref{thm1} and~\ref{thm2} below. Uniqueness comes along with stability,
in the sense that the solution turns out to be the limit of \emph{every} sequence of energy
solutions whose data have bounded total variations and converge weakly. This happens even when
positive and negative parts of the data cancel in the limit, or when mass reaches the boundary,
see Theorems~\ref{thm3}--\ref{thm3.n}. In particular, \emph{Solutions Obtained as Limits of
Approximations} (SOLA) are unique, and coincide with the renormalized solution. The proofs
combine the renormalization methods of \cite{DMOP} with Nonlinear Potential Theory, and in
particular with the results and the techniques of Kilpel\"ainen \& Mal\'y \cite{KM92,KM94}, of
Kilpel\"ainen, Kuusi \& Tuhola-Kujanp\"a\"a \cite{KKT}, and of Kuusi \& Mingione
\cite{KMuniv,KMlin,KMguide}, see Section~\ref{unisec}.

\subsection{The uniqueness problem}\label{unisec}
The study of equations as in \rif{maineq} goes back to Stampacchia \cite{St}, who treated the
linear case by duality, and, in the nonlinear case, to Boccardo \& Gallou\"et
\cite{BG89,BG92}; we refer to \cite{MinS,KMguide} for an overview. As it is well-known, when
$\mu$ does not belong to the dual of $\Wz$, solutions to \rif{maineq} do not in general have
finite energy, and the very notion of solution needs to be suitably specified. In
\cite{BG89,BG92} distributional solutions belonging to $W^{1,s}_0(\Omega)$, for every
$s<n(p-1)/(n-1)$, are obtained as limits of solutions to regularized problems; following
Dall'Aglio \cite{Dal}, these are nowadays called SOLA. When $\mu$ is nonnegative, a different,
potential theoretic approach is due to Kilpel\"ainen \& Mal\'y \cite{KM92}, who found solutions
that are superharmonic functions in the sense of Nonlinear Potential Theory \cite{HKM,Lq86}.
The distributional formulation alone is not sufficient to identify the solution. This is shown
by a classical counterexample of Serrin \cite{Ser64a}, that already works for linear equations
with measurable coefficients, see also \cite{Pr95}; as for the $p$-Laplacean equation itself,
non-energetic distributional solutions have been recently constructed by Colombo \& Tione
\cite{CT}. Uniqueness thereby becomes the central issue of the theory, and the problem is to
single out a class of solutions in which it holds.

When $\mu$ does not charge sets of zero $p$-capacity, and in particular when
$\mu\in L^1(\Omega)$, the matter is settled. In this case uniqueness holds in the class of
entropy solutions, introduced by B\'enilan, Boccardo, Gallou\"et, Gariepy, Pierre \& V\'azquez
\cite{BBGGPV} for $L^1$-data and extended to measures of this type by Boccardo, Gallou\"et \&
Orsina \cite{BGO}, and in the equivalent one of renormalized solutions, introduced by Lions \&
Murat, see \cite{Mu}, along the ideas of DiPerna \& Lions \cite{DL}. Moreover, when
$\mu\in L^1(\Omega)$, SOLA are unique \cite{Dal}; see also \cite{KX}. For general measures, the
notion of renormalized solution has been extended in the fundamental paper of Dal~Maso, Murat,
Orsina \& Prignet \cite{DMOP}, where existence \cite[Theorem~3.1]{DMOP} and stability
\cite[Theorem~3.4]{DMOP} are proved. As for uniqueness, in \cite{DMOP} this is established for
linear equations \cite[Theorem~10.1]{DMOP}, while in the nonlinear case only partial results are
available. Namely, when $p=2$ and the vector field is regular with respect to the gradient
variable, SOLA are unique by duality methods \cite{B97,DG}, and uniqueness holds, in suitable
classes of solutions, in the conformal case $p=n$ \cite{DHM,GIS,Zh}.

In all other cases, that is, when $p\not=2$ and $p<n$, the problem has remained open,
even for nonnegative measures, and it has been raised several times. It already
appears in the work of Kilpel\"ainen \& Mal\'y \cite{KM92}, where the uniqueness of
superharmonic solutions is left open; see also the survey of Kilpel\"ainen \cite{Kil02}. In
\cite{DMOP} uniqueness in the nonlinear case is proved only under additional assumptions linking
the two solutions considered, and the general case is explicitly indicated as an open problem.
The same is done in \cite{G}, and further partial results are in \cite{Mae,TW09}. The question
equally concerns SOLA, which are the solutions usually considered in regularity theory. Apart
from special situations, as for instance the one of a Dirac mass, see \cite{KMguide}, these are
not known to be unique, see also \cite{CM17} for more general operators. As a consequence, results for SOLA are in principle attached to the
approximation adopted, and conditions on the approximating data are often prescribed, as for
instance in \cite{KMS}. The vectorial case is not treated here; there uniqueness is unclear as
well when $p<n$ \cite{KMvec}, while it holds for $p=n$ \cite{DHM}.

The source of the difficulty can be easily described. With $u$ and $v$ being two solutions
sharing the same boundary values, the standard argument prescribes to test the difference of the
two equations with a truncation $T_k(u-v)$ of $u-v$ at the levels $\pm k$. When $\mu$ charges
sets of zero $p$-capacity this is not allowed, since both gradients have infinite energy on
$\{|u-v|<k\}$. One is then led to cut off the large values of the solutions as well, and this in
turn leaves an integral, extended over a band of high levels, that has to be controlled. The
renormalized formulation prescribes how much energy \emph{each} solution carries there, namely
$$
\frac1N\,\one_{\{N<\pm u<2N\}}\,a(x,Du)\cdot Du\dx\;\wto\;\mu_c^{\pm}\qquad\text{as } N\to\infty,
$$
where $\mu_c^+$ and $\mu_c^-$ are the positive and the negative part, respectively, of the part
of $\mu$ which is concentrated on sets of zero capacity. On the other hand, it gives no
information on how the two gradients compare \emph{on the same band}. As a matter of fact, the
uniqueness results available so far assume such a comparison in one form or another: decay of
the difference of the gradients on joint high-level bands \cite[Theorem~10.3]{DMOP}, boundedness
of $u-v$ \cite[Theorem~10.6]{DMOP}, or boundedness of $(u-v)^+$ or of $(u-v)^-$ in the vicinity
of the sets where $\mu_c^\pm$ live \cite[Theorem~7]{G}.

In this paper we prove that the above comparison always holds, and therefore that uniqueness
follows, when $2<p<n$ and the vector field is strongly monotone and asymptotically homogeneous at
infinity. The new viewpoint is to compare two solutions on the bands of their \emph{sum}, rather
than on the bands of each of them: we show that, at high levels, each of the two solutions
accounts for exactly one half of the sum. The information which is not encoded in the
renormalized formulation is here extracted from Nonlinear Potential Theory, and in this respect
we rely on three groups of results. The first one is the fundamental work of Kilpel\"ainen \&
Mal\'y \cite{KM92,KM94}, leading to the pointwise estimate
$$
\frac1c\,W^{\mu}(x_0,r)\le u(x_0)\le c\,\inf_{B_r(x_0)}u+c\,W^{\mu}(x_0,2r),\qquad
W^{\mu}(x_0,r):=\int_0^r\Big(\frac{\mu(B_\varrho(x_0))}{\varrho^{n-p}}\Big)^{1/(p-1)}
\,\frac{{\rm d}\varrho}{\varrho}\,,
$$
which holds whenever $u$ is a nonnegative superharmonic function in the ball $B_{3r}(x_0)$; here
$\mu$ is the Riesz measure of $u$, that is, the nonnegative measure appearing on the right-hand
side of \rif{maineq}, and $W^{\mu}$ is its Wolff potential \cite{MH,HW}. When $p=2$ this reduces
to the classical bounds via Riesz potentials. Alternative approaches have been later given by
Trudinger \& Wang \cite{TW02}, Korte \& Kuusi \cite{KK} and Duzaar \& Mingione \cite{DM11}, see
also \cite{KMuniv}; the version we shall use is the one in \cite{KK}, see
Proposition~\ref{thm:potential} below. We use the above estimate in both directions. The upper
bound forces the Wolff potential to be infinite almost everywhere with respect to the
concentrated part of the measure, and this allows to select scales at which the measure is
doubling. The lower bound then makes the solutions large, in a quantified way, on the
corresponding balls. The second one is the theorem of Kilpel\"ainen, Kuusi \&
Tuhola-Kujanp\"a\"a \cite{KKT}, asserting that superharmonic functions are locally renormalized
solutions. This is the bridge between Nonlinear Potential Theory and the framework of
\cite{DMOP}. It provides the local renormalized identities on which the comparison argument is
built, and it locates the concentrated part of the measure on the set where the solution is
infinite, no matter how the solution has been approximated. The third one is the approach to
potential estimates via comparison and excess decay developed by Kuusi \& Mingione
\cite{KMuniv,KMlin,KMguide,KMvec}, after \cite{Min07,Min11,DM10,DM11}. Implemented along the
scales selected above, this leads to a sharp integral bound for the fluxes of the solutions, in
terms of the density of the measure only. Notice that no regularity of the partial map
$x\mapsto a(x,\cdot)$ is involved here, and coefficients are allowed to be merely measurable. A
more detailed outline of the proofs is given in Section~\ref{techsec} below.

\subsection{Assumptions}\label{assec}
Throughout the paper $\Omega\subset\R^n$ denotes a bounded domain, i.e., a bounded and connected
open set, with Lipschitz boundary. We fix $2<p<n$ and let
$$
p':=\frac{p}{p-1},\qquad\quad  \sstar:=\frac{n(p-1)}{n-1},
$$
so that $p-1<\sstar<p$. The space $\Tg$ of the traces of functions in $\Wp$ is endowed with the
quotient norm
$\|g\|_{\Tg}:=\inf\{\|G\|_{\Wp}\, \colon \, \Tr G=g\}$, while $\Wd$ denotes the dual of $\Wz$. The
nonlinear vector field $a\colon \Omega\times \R^n\to \R^n$ in \eqref{maineq} is assumed to be
Carath\'eodory regular and to satisfy
\eqn{growth}
$$
\begin{cases}
    \displaystyle
    \ |a(x,z)|\le\Lambda\big(1+|z|^{p-1}\big)\vspace{1.5mm}\\
    \displaystyle
    \ \big(a(x,z_{1})-a(x,z_{2})\big)\cdot (z_{1}-z_{2})\ge \nu |z_{1}-z_{2}|^{p},
\end{cases}
$$
for a.e.\ $x\in \Omega$, for all $z,z_{1},z_{2}\in \R^{n}$ and for some fixed constants
$0<\nu<\Lambda<\infty$. We also consider a reference, ``principal'' vector field
$A\colon \Omega\times \R^{n}\to \R^{n}$, which is again Carath\'eodory regular and such that
\eqn{hom}
$$
\begin{cases}
\displaystyle
\ \big(A(x,z_{1})-A(x,z_{2})\big)\cdot (z_{1}-z_{2})\ge \nu |z_{1}-z_{2}|^{p}\vspace{1.5mm}\\
    \displaystyle
    \ A(x,tz)=t^{p-1}A(x,z)\vspace{1.5mm}\\
    \displaystyle
    \ |A(x,z_{1})-A(x,z_{2})|\le \Lambda(|z_{1}|+|z_{2}|)^{p-2}|z_{1}-z_{2}|,
\end{cases}
$$
hold for a.e.\ $x\in \Omega$, for every choice of $z,z_{1},z_{2}\in \R^{n}$ and $t\ge 0$, with
$\nu,\Lambda$ being the constants appearing in \eqref{growth}. We finally require that there
exists a bounded and nonincreasing function $\omega\colon[1,\infty)\to[0,\infty)$ such that
\eqn{rate}
$$
|a(x,z)-A(x,z)|\le\Lambda+|z|^{p-1}\,\omega(|z|)\quad\text{for } |z|\ge1,
\qquad\qquad \int_1^\infty\omega(r)^{p'}\,\frac{{\rm d}r}{r}<\infty
$$
holds for a.e.\ $x\in \Omega$. Summarizing, $a(\cdot)$ is a strongly monotone vector field
approaching the homogeneous field $A(\cdot)$ at infinity, at a rate which is quantified via the
Dini type condition in \eqref{rate}. Model cases are given by $a(x,z)\equiv \gamma(x)|z|^{p-2}z$,
with $\gamma(\cdot)$ being measurable and such that $\gamma\approx 1$ a.e., for which
$\omega\equiv0$, and by the nondegenerate field $a(x,z)\equiv (1+|z|^2)^{(p-2)/2}z$, for which
$A(x,z)\equiv |z|^{p-2}z$ and $\omega(r)\equiv c(p)\,r^{-2}$. Any rate of the type
$\omega(r)\equiv c\,(1+\log r)^{-\theta}$ with $\theta>1/p'$ is admissible.

\subsection{Data and solutions}\label{datasol}
We shall treat the Dirichlet and the Neumann problem at the same time. To this aim, we let
$$
\begin{aligned}
(\Mo,V)&:=\big(\Omega,\Wz\big)&&\text{in the Dirichlet problem},\\
(\Mo,V)&:=\big(\bO,\Wp\big)&&\text{in the Neumann problem}.
\end{aligned}
$$
Here $\Mo$ is the set where the measure lives and $V$ is the space of test functions; thus, in
the Neumann problem the measure is allowed to charge the boundary. As usual, a set
$E\subset\R^n$ is called \emph{polar} if its Sobolev $p$-capacity
$$
\capp(E):=\inf\Big\{\|w\|_{W^{1,p}(\R^n)}^p\, \colon \,  w\in W^{1,p}(\R^n),\ w\ge1 \text{ a.e.\ in an open
set containing } E\Big\}
$$
vanishes, and a property is said to hold \emph{quasi everywhere} (q.e.\ in short) if it holds
outside a polar set. Every $w\in \Wp$ has a quasi continuous representative $\qc w$, which is
defined q.e.\ on $\bO$ and is unique up to polar sets, see Subsection~\ref{capacity} below.

\begin{definition}[Signed data]\label{defdata}
The data of the problem consist of a finite signed Radon measure $\lambda$ on $\Mo$ and of a
functional $\LL\in V'$ (the \emph{load}); in the Dirichlet problem we also prescribe a trace
$g\in \Tg$. The \emph{capacitary decomposition} of $\lambda$ is
\eqn{decdec}
$$
\lambda=\lambda_d+\lambda_c^+-\lambda_c^- ,
$$
where the \emph{diffuse part} $\lambda_d$ satisfies $|\lambda_d|(E)=0$ for every polar Borel set
$E\subset\Mo$, and $\lambda_c^+,\lambda_c^-$ are mutually singular positive measures carried by
polar Borel sets.
\end{definition}
\noindent The decomposition in \rif{decdec} exists and is unique, see Lemma~\ref{cap-dec}
below. We next specify the notion of convergence of measures we are going to use; the
terminology comes from the theory of functions of bounded variation, see for instance
\cite{afp00}.
\begin{definition}[Strict convergence of measures]\label{defconv}
Let $\lambda_j$, $\lambda$ be finite signed Radon measures on $\Mo$. We say that
$\lambda_j\to\lambda$ \emph{strictly} if
$$
\int_{\Mo}\phi\di\lambda_j\to\int_{\Mo}\phi\di\lambda\qquad\text{for all }
\phi\in\begin{cases}C_c(\Omega)&\text{(Dirichlet)}\\ C(\bO)&\text{(Neumann)}\end{cases}
$$
and
$$
|\lambda_j|(\Mo)\to|\lambda|(\Mo).
$$
\end{definition}
\noindent Strict convergence forces the positive and the negative parts of the measures to
converge separately, cf.\ Lemma~\ref{lem:strict}, and, in the Dirichlet problem, it prevents mass
from escaping to the boundary.

\label{ssol}For $k>0$ we denote by $T_k(t):=\max\{-k,\min\{t,k\}\}$, $t \in \R$, the truncation
operator at levels $\pm k$. A finite signed measure $\lambda$ on $\Mo$ is called an \emph{energy
measure} if there exists a constant $c$ such that
$|\int_{\Mo}\phi\di\lambda|\le c\|\phi\|_{\Wp}$ holds for all $\phi\in C^\infty_c(\Omega)$ in the
Dirichlet problem, and for all restrictions to $\bO$ of functions $\phi\in C^\infty(\R^n)$ in the
Neumann problem. In this case $\lambda$ extends to an element of $V'$, and we shall write
$\langle\lambda,\phi\rangle$ for the pairing. Given an energy measure $\lambda$ and a functional
$\LL\in V'$, an \emph{energy solution} is a function $U\in \Wp$ such that
\eqn{energy-sol}
$$
\int_\Omega a(x,DU)\cdot D\phi\dx=\langle\lambda,\phi\rangle+\LL(\phi)\qquad\text{holds for all }\phi\in V,
$$
with $\Tr U=g$ in the Dirichlet problem. In the Neumann problem this requires the \emph{balance
condition} $\lambda(\bO)+\LL(1)=0$, and the energy solution is then unique up to additive
constants, while it is unique in the Dirichlet problem, see Lemma~\ref{energylem}. Solutions for
general measures are defined as follows.

\begin{definition}[Absolute renormalized solution]\label{defsol}
Let $\lambda$, $\LL$ (and $g$, in the Dirichlet problem) be as in Definition~\ref{defdata}. A
measurable function $u\colon\Omega\to\R$ is an \emph{absolute renormalized solution} for
$(a,\lambda,\LL)$ (with trace $g$) if the following conditions hold.
\begin{enumerate}[label=\textup{(R\arabic*)}]
\item\label{R1} $u\in W^{1,s}(\Omega)$ for every $1\le s<\sstar$, and $T_ku\in \Wp$ for every $k>0$.
In particular, $Du$ is the Sobolev gradient of $u$ and $DT_ku=\one_{\{|u|<k\}}Du$ holds almost everywhere.
\item\label{R2} There exists a function $\qc u$, defined and finite quasi everywhere on $\Mo$, such
that $\qc{T_ku}=T_k(\qc u)$ holds quasi everywhere on $\Mo$ for every $k>0$.
\item\label{R3} In the Dirichlet problem, $\Tr T_ku=T_kg$ for every $k>0$.
\item\label{R4} \emph{(Compact-value identity).} For every Lipschitz function $f\in\Lipc$ with compact support, and every $\eta\in \Wp\cap L^\infty(\Omega)$ such that $f(u)\eta\in V$, it holds that
\eqn{cvcv}
$$
\int_\Omega a(x,Du)\cdot D\big[f(u)\eta\big]\dx
=\int_{\Mo}f(\qc u)\,\qc\eta\di\lambda_d+\LL\big(f(u)\eta\big).
$$
Here $f(u)\eta:=f(T_ku)\eta\in \Wp\cap L^\infty(\Omega)$ for any $k$ such that $\supp f\subset[-k,k]$.
\item\label{R5} \emph{(Band limits).} For each sign $\sigma\in\{-1,1\}$, as $N\to\infty$, it holds that
\eqn{bands}
$$
\frac1N\,\one_{\{N<\sigma u<2N\}}\,a(x,Du)\cdot Du\dx\;\wto\;\lambda_c^{\sigma}
\qquad\text{on } C_b(\Mo),
$$
that is, against all bounded continuous functions on $\Omega$ in the Dirichlet problem and against
all continuous functions on $\bO$ in the Neumann problem. Here $\lambda_c^{1}:=\lambda_c^+$ and
$\lambda_c^{-1}:=\lambda_c^-$.
\end{enumerate}
A Neumann solution is called \emph{normalized} if $\int_\Omega u\dx=0$.
\end{definition}

\noindent Definition~\ref{defsol} is modeled on \cite{DMOP}, where renormalized solutions of the
homogeneous Dirichlet problem are defined in four equivalent ways
\cite[Theorem~2.33]{DMOP}; here we follow the second one, that is \cite[Definition~2.21]{DMOP}.
Conditions \ref{R1} and \ref{R3} correspond to conditions (a) and (b) there. Condition \ref{R4}
corresponds to the renormalized equation (e) there, here written via the product rule; note that
the integrand $a(x,Du)\cdot D[f(u)\eta]$ in \eqref{cvcv} is integrable, since $D[f(u)\eta]$
vanishes outside $\{|u|<k\}$, where $a(\cdot,Du)\in L^{p'}$. Condition \ref{R5} corresponds to
condition (d) of \cite{DMOP} on the energy of the sets $\{N<\pm u<2N\}$, with one difference. In
\cite{DMOP} the vector field satisfies $a(x,z)\cdot z\ge\alpha|z|^p$, so that $a(x,0)=0$ and
these energies are nonnegative. Here \eqref{growth} only gives
$a(x,z)\cdot z\ge c_0|z|^p-C_0$, with $c_{0},C_{0}\equiv c_{0},C_{0}(\nu,\Lambda,p)$, see
Lemma~\ref{lem:coercive} below, and the measures appearing on the left-hand side of
\eqref{bands} may be signed at finite height, with negative parts of total mass not exceeding
$C_0|\Omega|/N$. Notice that in Definition~\ref{defsol} truncations and bands refer to the
levels of $u$ itself, also when the trace $g$ does not vanish, which accounts for the term
absolute; compare with Definition~\ref{liftdef} below.

Two consequences of the definition are proved in Lemma~\ref{lem:tail}. First, by
\ref{R1} and \ref{R5} the integrals $\int_\Omega|DT_ku|^p\dx$ grow at most linearly with respect
to $k$, so that Lemma~\ref{lem:finite} applies and \ref{R2} follows from the other conditions,
exactly as in \cite[Remarks~2.11 and~2.18]{DMOP}; we include it only for convenience. Second,
\ref{R4} and \ref{R5} imply the distributional equation
\eqn{distr}
$$
\int_\Omega a(x,Du)\cdot D\phi\dx=\int_{\Mo}\phi\di\lambda+\LL(\phi)
$$
for all $\phi\in C^\infty_c(\Omega)$ in the Dirichlet problem, and for all
$\phi\in C^1(\bO)$ in the Neumann problem, where $C^1(\bO)$ denotes the set of the restrictions
to $\bO$ of $C^1$-functions defined in a neighborhood of $\bO$. As for the setting, \cite{DMOP}
deals with a bounded measure, zero boundary values and $1<p\le n$; the two notions of solution
are compared after Theorem~\ref{thm2}. For the Dirichlet problem the theory of \cite{DMOP}
suggests another notion, in which the boundary datum and the load are absorbed into an energy
solution; for different approaches to nonhomogeneous boundary data we refer to
\cite{Pr97,Mae}.

\begin{definition}[Lifted Dirichlet solution]\label{liftdef}
Fix $g\in \Tg$, $\LL\in \Wd$ and a finite signed measure $\mu$ on $\Omega$. Let $u_0\in \Wp$ be the
unique energy solution with trace $g$ of
\eqn{lift}
$$
\int_\Omega a(x,Du_0)\cdot D\phi\dx=\LL(\phi)\qquad\text{for all }\phi\in \Wz .
$$
A \emph{lifted solution} for these data is a function $u=u_0+v$, where $v$ is a renormalized
solution in the sense of \cite[Definition~2.13]{DMOP} of the homogeneous Dirichlet problem for
$$
\begin{cases}
\displaystyle
\ -\dv a_0(x,Dv)=\mu\quad\text{in }\Omega\vspace{1.5mm}\\
\ a_0(x,z):=a(x,Du_0(x)+z)-a(x,Du_0(x)).
\end{cases}
$$
\end{definition}

\noindent The definition of renormalized solution from \cite{DMOP} is recalled in
Subsection~\ref{ssec:DMOP} below. Finally, these are the approximations we are going to consider.
\begin{definition}[Strict energy approximation and selection]\label{strictdef}
Let $(\lambda,\LL)$ (and $g$) be data as in Definition~\ref{defdata}. A \emph{strict energy
approximation} consists of energy measures $\lambda_j$ on $\Mo$, loads $\LL_j\in V'$ and energy
solutions $U_j\in \Wp$,
$$
\int_\Omega a(x,DU_j)\cdot D\phi\dx=\langle\lambda_j,\phi\rangle+\LL_j(\phi)\qquad\text{for all }
\phi\in V,
$$
such that $\lambda_j\to\lambda$ strictly and $\LL_j\to \LL$ in the norm of $V'$. In the Dirichlet
problem we prescribe $\Tr U_j=g_j$ with $g_j\to g$ strongly in $\Tg$. In the Neumann problem we
require $\lambda_j(\bO)+\LL_j(1)=0$ and $\int_\Omega U_j\dx=0$ for every $j$. The approximation
\emph{selects} $u$ if, along the whole sequence,
\eqn{select}
$$
U_j\longrightarrow u\ \ \text{strongly in } W^{1,s}(\Omega),\qquad
a(\cdot,DU_j)\longrightarrow a(\cdot,Du)\ \ \text{strongly in } L^q(\Omega;\R^n)
$$
hold for every $1\le s<\sstar$ and every $1\le q<n/(n-1)$.
\end{definition}

\subsection{Uniqueness} We first address uniqueness for finite signed measure data. In the
Dirichlet problem, the absolute and the lifted formulations determine the same, unique solution
for every prescribed trace $g\in \Tg$. In the Neumann problem, where the measure is allowed to
charge the boundary, the balance condition characterizes existence and the solution is unique up
to additive constants. In both cases every strict energy approximation selects the solution, the
one with zero mean in the Neumann case.

\begin{theorem}[Signed Dirichlet problem]\label{thm1}
Let $a(\cdot)$ satisfy \eqref{growth}-\eqref{rate}. For every finite signed measure $\mu$ on
$\Omega$, every $g\in \Tg$ and every $\LL\in \Wd$ there exists a unique absolute renormalized
solution for $(a,\mu,\LL)$ with trace $g$. For these data the classes of absolute renormalized
solutions and of lifted solutions coincide. Every strict energy approximation in the sense of
Definition~\ref{strictdef} selects this solution. Such approximations exist: one can take smooth
compactly supported densities converging strictly to $\mu$, while keeping $g$ and $\LL$ fixed.
\end{theorem}

\begin{theorem}[Signed Neumann problem]\label{thm2}
Let $a(\cdot)$ satisfy \eqref{growth}-\eqref{rate}. For a finite signed measure $\lambda$ on
$\bO$ and $\LL\in \Wn$, an absolute renormalized solution for $(a,\lambda,\LL)$ exists if and only
if $\lambda(\bO)+\LL(1)=0$. In this case there exists exactly one normalized solution, and all
solutions are its translates by constants. Every strict energy approximation in the sense of
Definition~\ref{strictdef} selects the normalized solution. Such approximations exist: one can
take smooth densities with compact support in $\Omega$ converging strictly to $\lambda$ on
$\bO$, while keeping $\LL$ fixed.
\end{theorem}
\noindent When $a(x,0)=0$, $g=0$ and $\LL=0$, the function $u_0$ in \eqref{lift} vanishes,
$a_0\equiv a$, and the lifted solutions are exactly the renormalized solutions of \cite{DMOP}.
Theorem~\ref{thm1} therefore gives the uniqueness of the renormalized solution of the homogeneous
Dirichlet problem for every finite signed measure, for the vector fields satisfying
\eqref{growth}-\eqref{rate}; this settles, for such vector fields, the problem left open in
\cite{DMOP}. As for Theorem~\ref{thm2}, Neumann and mixed boundary value problems involving
$L^1$ or measure data have been considered, for instance, in
\cite{AMST,DLR,Pr97,Dr,DG}.

\begin{remark}[Conormal data]
Theorem~\ref{thm2} includes the Neumann problem with a measure on the boundary. Indeed, let
$\lambda=\mu+\vartheta$, with $\mu$ being a finite signed measure on $\Omega$ and $\vartheta$ a
finite signed measure on $\partial\Omega$, and let $\LL(\phi)=\langle\ell,\Tr\phi\rangle$ for some
$\ell\in (\Tg)'$. Then \eqref{distr} is the weak formulation of $-\dv a(x,Du)=\mu$ in $\Omega$
with conormal datum $a(x,Du)\cdot\mathbf n=\vartheta+\ell$ on $\partial\Omega$, and the balance
condition reads as $\mu(\Omega)+\vartheta(\partial\Omega)+\ell(1)=0$. The limit in
\eqref{bands}, restricted to $\partial\Omega$, is the concentrated part of $\vartheta$: although
the band measures are absolutely continuous in $\Omega$ at every finite height, in the limit they
reconstruct the concentrated charge on the boundary.
\end{remark}

\subsection{Arbitrary approximations}

In Theorems~\ref{thm1} and~\ref{thm2} the measure data of the approximating problems converge
strictly. In the theory of SOLA they are only known to be bounded in $L^1(\Omega)$ and to converge
in the sense of distributions, so that positive and negative parts might cancel in the limit;
additional conditions are often imposed in order to exclude this, see Section~\ref{solasec} for
references. For the homogeneous Dirichlet problem none is needed, and the next theorem settles
the problem of the uniqueness of SOLA discussed in Section~\ref{unisec}.

\begin{theorem}[Solutions obtained as limits of approximations]\label{thm3}
Let $a(\cdot)$ satisfy \eqref{growth}-\eqref{rate} and assume that $a(x,0)=0$ holds for almost every
$x\in\Omega$. Let $\mu$ be a finite signed measure on $\Omega$ and let
$\mu_j\in L^\infty(\Omega)$ be such that
$$
\sup_j\|\mu_j\|_{L^1(\Omega)}<\infty\qquad\text{and}\qquad
\int_\Omega\phi\,\mu_j\dx\longrightarrow\int_\Omega\phi\di\mu\quad\text{for all }\phi\in
C_c^\infty(\Omega) .
$$
Let $U_j\in \Wz$ be the energy solutions of $-\dv a(x,DU_j)=\mu_j$ in $\Omega$.
Then $U_j$ converges, in the sense of \eqref{select}, to the unique renormalized solution $u$
of the homogeneous Dirichlet problem with datum $\mu$ given by Theorem~\ref{thm1}. In
particular, the solution obtained as limit of approximations is unique and coincides with the
renormalized solution, whatever approximation is used.
\end{theorem}
\noindent Theorem~\ref{thm3} has a direct consequence in regularity theory. Results for SOLA
are typically obtained by passing to the limit along a specific approximation, and are
therefore, in principle, tied to it. When the vector field satisfies
\eqref{growth}-\eqref{rate} and vanishes at the origin, there is only one SOLA, namely the
renormalized solution, and such results hold whatever approximation is used. The main step in
the proof of Theorem~\ref{thm3} holds for every vector field satisfying \eqref{growth} and
$a(x,0)=0$, and is of independent interest. Let all the truncations $T_k\bar u$ of a function
$\bar u$ belong to $\Wz$ and solve equations $-\dv a(x,DT_k\bar u)=m_k$, with measures $m_k$ of
uniformly bounded total variation. This happens for limits of approximate solutions, and in
this case Boccardo \& Murat \cite{BM94} proved that the measures $m_k$ converge weakly to the
datum as $k\to\infty$. We show that the convergence is actually \emph{strict}, and that
$\bar u$ is a renormalized solution, cf.\ Proposition~\ref{no-excessp}. In the terminology of
Dal~Maso \& Malusa \cite{DMM}, reachable solutions are renormalized solutions; see
Remark~\ref{rem:cancel}. The result extends to equations with a load, to vector fields which
do not vanish at the origin, to arbitrary traces, and to the Neumann problem.

\begin{theorem}[Arbitrary approximations: traces and loads]\label{thm3.d}
Let $a(\cdot)$ satisfy \eqref{growth}-\eqref{rate}. Let $\mu$ be a finite signed measure on
$\Omega$, let $\LL\in \Wd$ and $g\in \Tg$. Let $\lambda_j$ be energy measures on $\Omega$,
$\LL_j\in \Wd$ and $g_j\in \Tg$ be such that
$$
\begin{gathered}
\sup_j|\lambda_j|(\Omega)<\infty,\qquad\lambda_j\longrightarrow\mu\ \text{ vaguely on }\Omega,\\
\LL_j\longrightarrow \LL\ \text{ in } \Wd,\qquad g_j\longrightarrow g\ \text{ in }
\Tg ,
\end{gathered}
$$
and let $U_j\in \Wp$ be the energy solutions for $(a,\lambda_j,\LL_j)$ with $\Tr U_j=g_j$. Then
$U_j$ converges, in the sense of \eqref{select}, to the unique absolute renormalized solution for
$(a,\mu,\LL)$ with trace $g$ given by Theorem~\ref{thm1}.
\end{theorem}

\begin{theorem}[Arbitrary approximations: the Neumann problem]\label{thm3.n}
Let $a(\cdot)$ satisfy \eqref{growth}-\eqref{rate}. Let $\lambda$ be a finite signed measure on
$\bO$ and $\LL\in \Wn$. Let $\lambda_j$ be energy measures on $\bO$ and $\LL_j\in \Wn$ be such that
$$
\begin{gathered}
\sup_j|\lambda_j|(\bO)<\infty,\qquad\lambda_j\longrightarrow\lambda\ \text{ weakly on }
\bO,\\
\LL_j\longrightarrow \LL\ \text{ in } \Wn,\qquad\lambda_j(\bO)+\LL_j(1)=0 ,
\end{gathered}
$$
and let $U_j\in \Wp$ be the energy solutions for $(a,\lambda_j,\LL_j)$ with $\int_\Omega U_j\dx=0$.
Then $\lambda(\bO)+\LL(1)=0$, and $U_j$ converges, in the sense of \eqref{select}, to the
normalized absolute renormalized solution for $(a,\lambda,\LL)$ given by Theorem~\ref{thm2}.
\end{theorem}
\noindent Here vague convergence on $\Omega$ means convergence against functions in
$C_c(\Omega)$, while weak convergence on $\bO$ means convergence against functions in $C(\bO)$.
The trace $g$ in Theorem~\ref{thm3.d} is an arbitrary element of $\Tg$, and it is not required to
be bounded near any point of $\partial\Omega$. In the Dirichlet problem the mass which reaches
the boundary is lost; in the Neumann problem it is recorded by the limit measure. As a
consequence, the renormalized solution depends continuously on the measure with respect to weak
convergence, on sets of measures with bounded total variation, cf.\ Corollary~\ref{genstab.c}.
Stability and weak continuity properties are classical in Nonlinear Potential Theory when
measures are nonnegative, see \cite{KM92,TW02}, and \cite{TW09} for signed measures. The point
in Theorems~\ref{thm3}--\ref{thm3.n} is that the limit is identified, and that nothing prevents
cancellations.

\subsection{Techniques}\label{techsec}
We now outline the main ideas of the proofs, and the way the results from Nonlinear Potential
Theory mentioned in Section~\ref{unisec} enter.

\subsubsection*{Centering} We start with a reduction. Subtracting a bounded vector field, i.e.,
writing $a=b+P$, we pass to a \emph{centered} field $b(\cdot)$, which satisfies
$|b(x,z)|\le\Lambda|z|^{p-1}$ and keeps the monotonicity of $a(\cdot)$ and its behaviour at
infinity, see Lemma~\ref{centerlem}. The term $P(x,Du)$ is then moved to the right-hand side,
where it acts as a load depending on the solution. Centered fields satisfy the structure
conditions under which the results of \cite{KK,KKT} are available. The core of the paper, that
is, Sections~\ref{fluxsec} and~\ref{ratiosec}, is local and concerns limits of energy solutions
for the centered field.

\subsubsection*{Potentials and record radii} Let $v$ be the limit, in an open set, of energy
solutions $v_j$ to $-\dv b(x,Dv_j)=m_j$, where $m_j$ are nonnegative measures converging to a
measure $m$. Then $v$ has a superharmonic representative $u$, whose Riesz measure is $m$, see
Lemma~\ref{lem:super}. This is in the spirit of \cite{KM92}, and it makes both the results of
\cite{KKT} and the estimate of Kilpel\"ainen \& Mal\'y available, whatever the approximating
sequence is. Assume now that $m$ is carried by a polar set. By \cite{KKT} it is $u=+\infty$ at
$m$-almost every point, and the upper bound in the Wolff potential estimate then gives that
$W^{m}(x_0,r)=\infty$ holds for $m$-almost every $x_0$. In turn, this forces the density ratio
$\varrho\mapsto\varrho^{-\varkappa}m(\overline{B_\varrho(x_0)})$, with $\varkappa>n-p$ being
suitably close to $n-p$, to attain infinitely many new maxima along a geometric sequence of
radii shrinking to zero; we call the corresponding radii \emph{record radii}. They depend on
the measure $m$, and not on the solution considered. At this stage we use the comparison
estimate between $v_j$ and solutions to homogeneous equations on balls, and the resulting
excess decay inequality
$$
\mint_{B_{\sigma R}}|v-(v)_{B_{\sigma R}}|\dx\le c\,\sigma^\beta\mint_{B_R}|v-(v)_{B_R}|\dx
+c(\sigma)\Big(\frac{m(\overline{B_R})}{R^{n-p}}\Big)^{1/(p-1)} ,
$$
which holds for every $\sigma\in(0,1/4]$, with $\beta\in(0,1)$ depending only on the data, and
which is at the basis of the approach to potential estimates in \cite{KMuniv,KMguide}; see
Lemmas~\ref{lem:comp} and~\ref{lem:decay}. Iterating this inequality down to a record radius
$r$, the potential terms accumulated along the iteration are dominated by the last one, and we
arrive at
$$
\Big(\mint_{B_{2r}}|b(x,Dv)|^q\dx\Big)^{1/q}\le c\,\frac{m(\overline{B_r})}{r^{n-1}},\qquad\quad
m(\overline{B_{2r}})\le c\,m(\overline{B_r})
$$
for every $q<n/(n-1)$, see Lemma~\ref{radilem}. In other words, at the record radii the flux of
$v$ is not larger than the one of a fundamental solution carrying the same mass. This is an
integral substitute of the pointwise gradient potential estimates of \cite{Min11,DM11,KMlin},
which are not available here, as coefficients are just measurable.

\subsubsection*{The ratio at a concentrated measure} Let $U,V\ge1$ be two limits as above, for
nonnegative data converging to the same measure $m$ carried by a polar set; the two
approximating sequences are allowed to be different. With $S:=U+V$ and $t:=U/S$ we prove that
\eqn{introk}
$$
\lim_{N\to\infty}\frac1N\int_{K\cap\{N<S<2N\}}|DU-DV|^p\dx=0
$$
holds for every compact set $K$, that is, on the high bands of the sum, each of the two
solutions accounts for exactly one half of it, see Proposition~\ref{ratiop}. This is the
comparison which is missing in the renormalized formulation. The proof of \rif{introk} goes in
three stages. First, we test the two equations with functions of the form
$\eta\,\chi_N(S)\,\ell(t)$, where $\eta$ is a spatial cut-off, $\chi_N$ cuts off the large
values of the sum, and $\ell$ is a primitive of $t\mapsto (1-t)^{p-1}$ or of
$t\mapsto -t^{p-1}$; such test functions are admissible thanks to the local renormalized
identities coming from \cite{KKT}. The homogeneity of $A(\cdot)$ then produces the monotonicity
pairing
$$
\big[A(x,(1-t)DU)-A(x,tDV)\big]\cdot\big[(1-t)DU-tDV\big]\ \ge\ \nu\,|S\,Dt|^p ,
$$
which gives $S^{p-1}|Dt|^p\in L^1_{\loc}$; the rate condition in \rif{rate} is what makes $b-A$
negligible here. Exploiting homogeneity via the ratio of two positive solutions is a classical
device in uniqueness problems for $p$-Laplacean type equations, see for instance
\cite{An,DS,Lq90}; here it is implemented on the bands of the sum. Second, we record the energy
of $S$ on the band $\{N<S<2N\}$, normalized by $N$, together with the values taken there by the
ratio $t$, in a measure $\Pi_N$ defined on the product of the domain with $[0,1]$. The above
test functions provide two moment identities relating every limit $\Pi$ of the measures $\Pi_N$
to $m$. These alone do not identify $\Pi$: for instance, they are compatible with
$\Pi=m\otimes(\delta_0+\delta_1)$, which corresponds to $U$ and $V$ attaining their large
values on essentially disjoint sets, and this is exactly the situation to be ruled out. Third,
we localize at the record radii. On the corresponding balls the lower bound of Kilpel\"ainen \&
Mal\'y gives
$$
S^{p-1}\ge\frac1c\,\frac{m(\overline{B_r})}{r^{n-p}}\qquad\text{almost everywhere in }B_{2r} ,
$$
so that, by the weighted bound on $Dt$, Poincar\'e's inequality and the doubling property, the
ratio $t$ has vanishing mean oscillation along the record radii, while the flux bounds allow to
control the terms generated by the cut-off $\eta$. A differentiation argument with respect to
$m$, combined with a convexity inequality, then forces $t$ to concentrate at the value $1/2$,
that is, $\Pi=2^{p-1}m\otimes\delta_{1/2}$, and \rif{introk} follows.

\subsubsection*{Comparison and selection} With \rif{introk} at hand, the classical uniqueness
argument goes through, provided the cut-off acts on the sum. Namely, on every patch where the
limiting measure has a sign, and is either concentrated or diffuse, two limits $U$ and $V$
satisfy the usual inequality for $T_k(U-V)$; this is the content of
Proposition~\ref{localprop}. A general signed measure $\lambda$ is then reduced to this
situation: we keep compact, mutually disjoint pieces of $\lambda_d^\pm$ and of
$\lambda_c^\pm$, and discard a small mass $\eps$. For such data the local comparison holds on
the patches of a partition of unity, and yields uniqueness of the limit; here a reflection
across the boundary handles the Neumann problem, see Lemma~\ref{foldlem}, while in the
Dirichlet problem we use an energy estimate in a collar which is free of sources. On the other
hand, the discarded mass changes the solutions in $W^{1,s}$ by at most $c\eps^{1/(p-1)}$, see
Lemma~\ref{stablem}. We conclude that all strict approximations of a given measure have the
same limit, and this is Proposition~\ref{pureprop}. Strictness is essential at this stage, as
it makes the positive and the negative parts of the data converge separately. Loads are
included in Section~\ref{loadsec}, by approximating them with energy measures which are
singular with respect to $\lambda$. Finally, two limits of strict approximations for the
original field $a(\cdot)$ are limits for the centered field as well, for the same measure and
with their own loads. Their difference then belongs to $\Wp$, and the strong monotonicity of
$a(\cdot)$ implies that they coincide, see Proposition~\ref{mainprop}.

\subsubsection*{No excess mass} Let $\bar u$ be a limit of energy solutions of the homogeneous
Dirichlet problem, for a field vanishing at the origin, whose data are bounded in $L^1$. Its
truncations solve $-\dv a(x,DT_k\bar u)=m_k$ with
$m_k=m_*\mres\{|\bar u|<k\}+\beta_k^+-\beta_k^-$, where $m_*$ does not charge polar sets and the
measures $\beta_k^\pm\ge0$ are carried by the level sets $\{\bar u=\pm k\}$; compare with
\cite{BM94,DMM,DMOP}. In Section~\ref{excesssec} we prove that the limits $\beta^\pm$ of
$\beta_k^\pm$ do not charge $\partial\Omega$, are carried by a polar set and are mutually
singular: neither a cancelled mass nor a mass lost at the boundary survives at high levels. The
tool is a quantitative form of the strong minimum principle, again based on the lower bound of
Kilpel\"ainen \& Mal\'y: if a nonnegative function, whose equation has a source and a sink,
vanishes on a fixed fraction of a ball, then the source in a smaller ball is controlled by the
sink, see Lemma~\ref{sosilem}. We apply it to the functions $(\min\{\bar u,k\}-\ell)_+$, whose
source contains $\beta_k^+$ and whose sink lives on $\{\bar u\ge\ell\}$. A differentiation
argument, see Lemma~\ref{locexlem}, then shows that no part of $\beta^\pm$ sits at the boundary
or at points where $\bar u$ has a finite approximate limit, which are quasi all points of
$\Omega$, and that $\beta^+$ and $\beta^-$ cannot both be present at any of the remaining
points. As a consequence, the measures $m_k$ converge strictly, and $\bar u$ is an absolute
renormalized solution, see Proposition~\ref{no-excessp}. The same holds in the Neumann problem,
where the truncations have measure data on $\bO$ and the argument is carried up to the boundary
by the reflection in the boundary charts. The role of the assumption $p>2$ in this step is
commented in Remark~\ref{rem:cancel}.

\subsubsection*{Renormalized solutions} It remains to show that the limit selected above is an
absolute renormalized solution, and that there are no other ones. In the Neumann problem
without load, the first assertion follows from the previous step. Loads are then approximated
by measures in the dual norm, and recovered by means of a stability argument for truncations
that works up to the boundary, in the spirit of \cite{DMOP,Mal}; see
Section~\ref{neumannsec}. In the Dirichlet problem we start instead from the lifted solutions
of Definition~\ref{liftdef}, whose existence follows from \cite{DMOP}, see
Section~\ref{dirichletsec}; the delicate point here is the passage from the level sets of
$u-u_0$ to those of $u$, when the trace is unbounded. Conversely, suitable truncations of an
absolute renormalized solution $u$ are energy solutions, and form a strict energy
approximation; therefore $u$ is the selected limit, and uniqueness follows, see
Section~\ref{finalsec}.

\subsubsection*{Arbitrary approximations} When the data converge only weakly, we go back to
the truncations of the limit. The point is that the strict convergence of the measures $m_k$
persists when a fixed integrable density is subtracted from them. This is how loads are
treated in Section~\ref{solasec}: they are approximated by smooth densities, which are added
to the measure data and subtracted again after truncation. In the Dirichlet problem with a
trace $g\in \Tg$ we do not truncate $\bar u$ but $\bar u-G$, where $G$ is a lift of $g$; the
shifted field $z\mapsto a(x,DG+z)$ is again the sum of a centered field and of a remainder
which acts as a convergent load, see Lemma~\ref{centerlem}. In this way the truncations
provide a strict energy approximation for the original data, and Theorems~\ref{thm1}
and~\ref{thm2} identify the limit.
\subsection*{AI Declaration} A first version of this paper was completed in November 2026. We had planned to polish it further, but then found that Astra 6.3 could obtain a special case of our results from a single, generic prompt, so we are releasing the paper sooner than planned. In the course of developing this paper, we used various versions of GPT Astra (6–6.2) and GPT Sol to help streamline the proofs and improve the exposition.
\section{Notation and preliminaries}\label{sec:prelim}
\subsection{Notation}\label{ssec:notation}
In the following we denote by $c$ a general constant, which is always larger than or equal to
one; different occurrences from line to line will be still denoted by $c$. Special occurrences
will be denoted by $c_0, c_1, C_0, C_K$ or the like. Relevant dependencies on parameters will be
as usual emphasised by putting them in parentheses; for instance, $c\equiv c(n,p)$ means that $c$
depends on $n,p$. In this respect, in order to shorten the notation, we shall write
\[
\data:=(n,p,\nu,\Lambda)\,,
\]
so that $c\equiv c(\data)$ denotes a constant depending only on $n,p,\nu,\Lambda$. We denote by
$B_r(x_0):=\{x \in \R^n \, \colon \, |x-x_0|<r\}$ the open ball with center $x_0$ and radius
$r>0$, and by $\overline{B_r(x_0)}$ the corresponding closed ball; we shall omit denoting the
center when it is clear from the context, i.e., $B_r\equiv B_r(x_0)$, and this especially happens
when various balls in the same context share the same center. With $E\subset \R^{n}$ being a
measurable set, $|E|$ denotes its $n$-dimensional Lebesgue measure; when $0<|E|<\infty$ and
$g\colon E\to \R^{k}$, $k\ge 1$, is an integrable map, we denote by
\[
(g)_E\equiv \mint_E g\dx:=\frac1{|E|}\int_E g\dx
\]
its integral average. As usual, we set $g_+:=\max\{g,0\}$ and $g_-:=\max\{-g,0\}$. With
$\lambda$ being a signed Radon measure, $\lambda^+$ and $\lambda^-$ denote its positive and
negative parts, respectively, $|\lambda|=\lambda^++\lambda^-$ denotes its total variation
measure and $\TV\lambda$ its total variation. With $E$ being a Borel set,
$\lambda\mres E$ denotes the restriction of $\lambda$ to $E$, and we say that $\lambda$ is
\emph{carried} by $E$ if $|\lambda|$ vanishes on the complement of $E$. If $F$ is a Borel map,
$F_\#\lambda$ is the push-forward of $\lambda$ under $F$. A sequence of finite measures on a
locally compact space $\mathcal X$ converges \emph{vaguely} if it converges against every
function in $C_c(\mathcal X)$, and \emph{narrowly} if it converges against every function in
$C_b(\mathcal X)$. Convergence of measures on $\bO$ against $C(\bO)$ is simply called weak
convergence. Besides the truncations $T_k$ introduced in Subsection \ref{datasol}, with
$\kappa\in\R$ and $\ell>0$, and with $k,h>0$, we shall use the \emph{ramps} and the \emph{even
cut-offs} defined by
\begin{equation}\label{eq:ramps}
\cB_{\kappa,\ell}(s):=\min\left\{1,\frac{(s-\kappa)_+}{\ell}\right\},\qquad
\chi_{k,h}(s):=1-\cB_{k,h}(s)-\cB_{k,h}(-s),\qquad \chi_N:=\chi_{N,N}
\end{equation}
for $s\in\R$ and $N>0$. Thus, $\cB_{\kappa,\ell}$ vanishes on $(-\infty,\kappa]$, equals one on
$[\kappa+\ell,\infty)$ and has slope $1/\ell$ in between, while $\chi_{k,h}$ is even, equals one
on $[-k,k]$, vanishes outside $(-k-h,k+h)$ and has slope $\mp1/h$ on $\{k<\pm s<k+h\}$. In
particular, $\chi_N$ equals one on $[-N,N]$, vanishes outside $(-2N,2N)$ and has slope $\mp1/N$ on
$\{N<\pm s<2N\}$. Finally, the space of Lipschitz functions $f\colon\R\to\R$ with compact support
is denoted by $\Lipc$.
\subsubsection*{Boundary charts} We set $\cQ:=(-1,1)^n$, $\cQ^\pm:=\cQ\cap\{\pm y_n>0\}$,
$\cQ^0:=\cQ\cap\{y_n=0\}$, and denote by $R(y',y_n):=(y',-y_n)$ the reflection in the hyperplane
$\{y_n=0\}$. Since $\Omega$ is a bounded Lipschitz domain, there exist finitely many open sets
$\cU_1,\dots,\cU_{\mathsf{A}_0}\subset\R^n$ covering $\partial\Omega$ and bi-Lipschitz
homeomorphisms $\Psi_\ia\colon\cQ\to\cU_\ia$, $\ia \in \{1,\ldots, \mathsf{A}_0\}$, such
that\footnote{In coordinates in which $\Omega$ is locally the epigraph of a Lipschitz function
$\gamma(\cdot)$ one can take $\Psi(y',y_n)=(y',y_n+\gamma(y'))$, suitably rescaled.}
\begin{equation}\label{eq:charts}
\Psi_\ia(\cQ^+)=\cU_\ia\cap\Omega,\qquad \Psi_\ia(\cQ^0)=\cU_\ia\cap\partial\Omega,
\qquad \Psi_\ia(\cQ^-)=\cU_\ia\setminus \bO .
\end{equation}
We call $(\cU_\ia,\Psi_\ia)$ a \emph{boundary chart}. A consequence of \eqref{eq:charts} is the
measure density property: there exist positive constants $c_\Omega,r_\Omega$ such that
\begin{equation}\label{eq:density}
|B_r(x)\cap\Omega|\ge c_\Omega\,r^n\qquad\text{holds for all } x\in \bO,\ 0<r\le r_\Omega .
\end{equation}

\subsubsection*{Sobolev and Poincar\'e inequalities}
With $p^*:=np/(n-p)$, there exists a constant $c\equiv c(\Omega,p)$ such that
\begin{equation}\label{eq:sobolev}
\|w\|_{L^{p^*}(\Omega)}\le c\|Dw\|_{L^p(\Omega)}
\end{equation}
holds for every $w\in \Wz$ and for every $w\in \Wp$ having \emph{zero median}, that is,
$|\{w>0\}|\le|\Omega|/2$ and $|\{w<0\}|\le|\Omega|/2$. The second case follows from
Sobolev-Poincar\'e inequality $\|w-(w)_\Omega\|_{L^{p^*}(\Omega)}\le c\|Dw\|_{L^p(\Omega)}$ on
the connected Lipschitz domain $\Omega$, since for a function with zero median it is
$|(w)_\Omega|\,(|\Omega|/2)^{1/p^*}\le\|w-(w)_\Omega\|_{L^{p^*}(\Omega)}$. Similarly, whenever
$1\le s\le p$, we have
\begin{equation}\label{eq:poincare}
\|w\|_{L^{s}(\Omega)}\le c(\Omega,s)\|Dw\|_{L^s(\Omega)}
\qquad\text{if } w\in W^{1,s}_0(\Omega)\ \text{ or }\ w\in W^{1,s}(\Omega),\ (w)_{\Omega}=0 .
\end{equation}

\subsection{Structure conditions and their elementary consequences}\label{assecs}
We start with a few consequences of \eqref{growth} that do not involve the principal field
$A(\cdot)$. In the following $Q\subset\R^n$ denotes an open set.
\begin{lemma}\label{lem:coercive}
Let $a\colon Q\times \R^n\to \R^n$ be a Carath\'eodory vector field satisfying \eqref{growth} for
a.e.\ $x\in Q$ and all $z,z_1,z_2\in \R^n$.
\begin{enumerate}[label=\textup{(\roman*)}]
\item\label{coe1} There exist constants $c_0:=\nu/2$ and $C_0\equiv C_0(p,\nu,\Lambda)\geq 1$ such that
\begin{equation}\label{eq:coercive}
a(x,z)\cdot z\ge c_0|z|^p-C_0
\end{equation}
holds for a.e.\ $x\in Q$ and every $z\in \R^n$.
\item\label{coe2} If $r\ge p-1$, $D\subset Q$ is a measurable set with finite measure and $\xi_j\to\xi$ in $L^r(D;\R^n)$, then
$a(\cdot,\xi_j)\to a(\cdot,\xi)$ in $L^{r/(p-1)}(D;\R^n)$.
\end{enumerate}
\end{lemma}
\begin{proof} As for \ref{coe1}, using \eqref{growth} and Young's inequality we have
\[
a(x,z)\cdot z = \big(a(x,z)-a(x,0)\big)\cdot z+a(x,0)\cdot z\geq \nu|z|^p-\Lambda|z|\geq \frac{\nu}{2}|z|^p - c(p)\Lambda^{p'}\nu^{-1/(p-1)}\,,
\]
that is, \eqref{eq:coercive}. As for \ref{coe2}, it is sufficient to prove that every subsequence
admits a further subsequence along which the asserted convergence takes place. Given a
subsequence, we extract a further (not relabelled) one such that $\xi_j\to\xi$ almost everywhere
and $|\xi_j|\le G$ holds for some $G\in L^r(D)$ and every $j$. The continuity of
$z\mapsto a(x,z)$ implies that $a(\cdot,\xi_j)\to a(\cdot,\xi)$ almost everywhere, while
$\eqref{growth}_1$ gives $|a(\cdot,\xi_j)-a(\cdot,\xi)|^{r/(p-1)}\le c(1+G^r+|\xi|^r)\in L^1(D)$.
The assertion follows by dominated convergence.
\end{proof}
\noindent Besides the vector field $a(\cdot)$ from Subsection \ref{assec}, we shall work with two auxiliary classes of fields.

\begin{definition}[Centered fields]\label{def:centered}
A Carath\'eodory vector field $b\colon Q\times\R^n\to\R^n$ is \emph{centered} if
\begin{equation}\label{bstruc}
|b(x,z)|\le\Lambda|z|^{p-1},\qquad
\big(b(x,z_{1})-b(x,z_{2})\big)\cdot(z_{1}-z_{2})\ge\nu|z_{1}-z_{2}|^p
\end{equation}
hold for almost every $x\in Q$ and all $z,z_{1},z_{2}\in\R^n$, with constants $0<\nu\le1\le\Lambda$.
We say that $b(\cdot)$ is a \emph{centered field with recession rate} if, in addition,
$b=A+E$, where $A,E\colon Q\times\R^n\to\R^n$ are Carath\'eodory vector fields such that
$A(\cdot)$ satisfies \eqref{hom} for a.e.\ $x\in Q$, and
\begin{equation}\label{eq:bAE}
|E(x,z)|\le\Lambda+|z|^{p-1}\omega(|z|)\quad \mbox{for $|z|\ge1$},\qquad\quad
\int_1^\infty\omega(r)^{p'}\,\frac{{\rm d}r}{r}<\infty
\end{equation}
hold for a.e.\ $x\in Q$, with $\omega\colon[1,\infty)\to[0,\infty)$ being a bounded and
nonincreasing function. The \emph{conjugate} of a vector field $b(\cdot)$ is defined by
$b^-(x,z):=-b(x,-z)$.
\end{definition}
\noindent A centered field obviously satisfies \eqref{growth}; let us list a few further elementary properties of this type of fields.
\begin{lemma}\label{fieldlem}
Let $b(\cdot)$ be a centered field in $Q$. The following hold.
\begin{enumerate}[label=\textup{(\roman*)}]
\item\label{f1} $b(x,0)=0$ and $b(x,z)\cdot z\ge\nu|z|^p$ for a.e.\ $x\in Q$ and all $z\in \R^{n}$.
\item\label{f2} The conjugate field $b^-(\cdot)$ is centered with the same constants, and
$b^-(x,-z)\cdot(-z)=b(x,z)\cdot z$. A function $w\in W^{1,p}_{\loc}(Q)$ satisfies
$\int_Q b(x,Dw)\cdot D\phi\dx=\int_Q\phi\di m$ for all $\phi\in C_c^\infty(Q)$ if and only if
$\int_Q b^-(x,D(-w))\cdot D\phi\dx=\int_Q\phi\di (-m)$ holds for all such $\phi$.
\item\label{f3} If $r\ge p-1$, $D\subset Q$ is measurable and $\xi_j\to\xi$ in $L^r(D;\R^n)$, then
$b(\cdot,\xi_j)\to b(\cdot,\xi)$ in $L^{r/(p-1)}(D;\R^n)$.
\item\label{f4} If $b=A+E$ is a centered field with recession rate, then $A(x,0)=E(x,0)=0$,
\[
|A(x,z)|\le\Lambda|z|^{p-1},\qquad |E(x,z)|\le2\Lambda|z|^{p-1}\qquad\text{hold for all } z\in\R^n ,
\]
the conjugate $b^-=A^-+E^-$ is a centered field with recession rate with the same constants and
the same $\omega(\cdot)$, and
\begin{equation}\label{eq:omega-sum}
\sum_{i=1}^\infty\omega\big(2^{i/(2p)}\big)^{p'}\le\frac{2p}{\log2}\int_1^\infty\omega(r)^{p'}
\,\frac{{\rm d}r}{r}<\infty .
\end{equation}
\end{enumerate}
\end{lemma}

\begin{proof}
As for \ref{f1}, the first inequality in \eqref{bstruc} gives $b(x,0)=0$, and then the second
one, used with $z_2=0$, yields $b(x,z)\cdot z\ge\nu|z|^p$. The first two assertions in \ref{f2}
follow by a direct verification, as replacing $(z_1,z_2)$ by $(-z_1,-z_2)$ leaves both
conditions in \eqref{bstruc} invariant; the last one follows from the identity
$b^-(x,D(-w))=-b(x,Dw)$. The proof of \ref{f3} is the same as that of Lemma
\ref{lem:coercive}\ref{coe2}; this time the dominating function is $c(G^r+|\xi|^r)$, and the
finiteness of $|D|$ is not needed. We finally come to \ref{f4}. Using $\eqref{hom}_2$ with $t=0$
gives $A(x,0)=0$, and then $\eqref{hom}_3$ with $z_2=0$ yields $|A(x,z)|\le\Lambda|z|^{p-1}$;
therefore $|E(x,z)|\le|b(x,z)|+|A(x,z)|\le2\Lambda|z|^{p-1}$. All the conditions in \eqref{hom}
and \eqref{eq:bAE} are invariant under conjugation, as they involve the points only through
$|z|$, $|z_1-z_2|$ and $|z_1|+|z_2|$, and
$(A^-(x,z_1)-A^-(x,z_2))\cdot(z_1-z_2)=(A(x,-z_1)-A(x,-z_2))\cdot(-z_1+z_2)$. Finally, whenever
$i\ge1$ and $r\in[2^{(i-1)/(2p)},2^{i/(2p)}]$ we have $\omega(2^{i/(2p)})\le\omega(r)$, as
$\omega(\cdot)$ is nonincreasing, and therefore
\[
\omega\big(2^{i/(2p)}\big)^{p'}\, \frac{\log 2}{2p} = \omega\big(2^{i/(2p)}\big)^{p'}\int_{2^{(i-1)/(2p)}}^{2^{i/(2p)}}\frac{{\rm d}r}{r}
\leq \int_{2^{(i-1)/(2p)}}^{2^{i/(2p)}}\omega(r)^{p'}\, \frac{{\rm d}r}{r}\,.
\]
Summing up over $i\geq 1$ gives \eqref{eq:omega-sum}.
\end{proof}
\noindent The next lemma reduces a field satisfying \eqref{growth} to a centered one, at the
price of a bounded perturbation. We state it directly for the shifted fields
$z\mapsto a(x,\xi(x)+z)$, which are needed in Section~\ref{solasec}; in this case the
perturbation is bounded uniformly with respect to $z$ only.
\begin{lemma}[Centering]\label{centerlem}
Let $a\colon \Omega\times \R^n\to \R^n$ be a Carath\'eodory vector field satisfying \eqref{growth},
let $H\colon\Omega\to[1,\infty)$ be a measurable function, and let $\xi\colon\Omega\to\R^n$ be a
measurable vector field such that $|\xi|\le H$. There exist Carath\'eodory vector fields
$b_\xi,P_\xi\colon\Omega\times\R^n\to\R^n$ and constants $\nu_1\in(0,1]$, $\Lambda_1\ge1$,
$C_P\ge1$, depending only on $p,\nu,\Lambda$, such that the following hold for almost every
$x\in\Omega$ and all $z,z_1,z_2\in\R^n$.
\begin{enumerate}[label=\textup{(\roman*)}]
\item\label{sc1} $a\big(x,\xi(x)+z\big)=b_\xi(x,z)+P_\xi(x,z)$.
\item\label{sc2} The field $b_\xi(\cdot)$ is centered with the constants $\nu_1,\Lambda_1$, that is
\[
|b_\xi(x,z)|\le\Lambda_1|z|^{p-1},\qquad\big(b_\xi(x,z_1)-b_\xi(x,z_2)\big)\cdot(z_1-z_2)\ge\nu_1|z_1-z_2|^p ,
\]
and
\begin{equation}\label{eq:sc-P}
|P_\xi(x,z)|\le C_P\,H(x)^{p-1} .
\end{equation}
\item\label{sc3} If $\xi_j\colon\Omega\to\R^n$, $j\in\N$, are measurable vector fields such that
$|\xi_j|\le H$ and $\xi_j\to\xi$ almost everywhere in $\Omega$, then
$b_{\xi_j}(x,z_j)\to b_\xi(x,z)$ and $P_{\xi_j}(x,z_j)\to P_\xi(x,z)$ whenever $z_j\to z$ in $\R^n$.
\end{enumerate}
When $\xi\equiv0$ and $H\equiv1$ we simply write $a=b+P$; in this case $P(\cdot)$ is bounded.
If moreover $a(\cdot)$ and $A(\cdot)$ satisfy \eqref{growth}-\eqref{rate}, then $b=A+E$, with
$E:=b-A$, is a centered field with recession rate in $\Omega$ in the sense of
Definition~\ref{def:centered}, with the same function $\omega(\cdot)$ and with constants depending only
on $p,\nu,\Lambda$.
\end{lemma}

\begin{proof}
For almost every $x\in \Omega$ and all $z\in\R^n$ we define the rescaled field
\[
\mathfrak a(x,z):=H(x)^{1-p}\,a\big(x,\xi(x)+H(x)z\big) ,
\]
which is again a Carath\'eodory vector field. Since $H\ge1$, $|\xi|\le H$ and
$(1+t)^{p-1}\le2^{p-2}(1+t^{p-1})$ for $t\ge0$, \eqref{growth} gives
\[
|\mathfrak a(x,z)|\le\Lambda\,H^{1-p}\Big(1+H^{p-1}\big(1+|z|\big)^{p-1}\Big)\le2^{p-1}\Lambda\big(1+
|z|^{p-1}\big)
\]
and
\[
\big(\mathfrak a(x,z_1)-\mathfrak a(x,z_2)\big)\cdot(z_1-z_2)=H^{-p}\Big(a\big(x,\xi+Hz_1\big)-a\big(x,
\xi+Hz_2\big)\Big)\cdot(Hz_1-Hz_2)\ge\nu|z_1-z_2|^p .
\]
Thus $\mathfrak a(\cdot)$ satisfies \eqref{growth} with the constants $\nu$ and
$\Lambda':=2^{p-1}\Lambda$. With $t\geq 0$ and $z\in \R^n$, we define $\theta(t):=\min\{1,(t-1)_+\}$ and
\[T(z):=\min\{|z|^{p-2},3^{p-1}|z|^{-1}\}z \ \ \mbox{for $z\ne0$,}\qquad T(0):=0\,.\]
Thus, it is $T(z)=|z|^{p-2}z$ in $\overline{B_3}$ and $|T(z)|\le3^{p-1}$ for every $z\in \R^n$. With a
constant $M_1\ge1$ to be chosen in a few lines, we set
\[
\mathfrak b(x,z):=\theta(|z|)\big(\mathfrak a(x,z)-\mathfrak a(x,0)\big)+M_1T(z),\qquad
\mathfrak p(x,z):=\mathfrak a(x,z)-\mathfrak b(x,z) ,
\]
and finally
\[
b_\xi(x,z):=H(x)^{p-1}\,\mathfrak b\Big(x,\frac z{H(x)}\Big),\qquad
P_\xi(x,z):=H(x)^{p-1}\,\mathfrak p\Big(x,\frac z{H(x)}\Big) .
\]
All these are Carath\'eodory vector fields, and \ref{sc1} holds since
$b_\xi(x,z)+P_\xi(x,z)=H^{p-1}\mathfrak a(x,z/H)=a(x,\xi(x)+z)$. We shall abbreviate
$\mathfrak a_*(x,z):=\mathfrak a(x,z)-\mathfrak a(x,0)$ and observe that
$|\mathfrak a_*(x,z)|\le c_{*}:=2\Lambda'(1+3^{p-1})$ holds whenever $|z|\le3$. In the following, when
no ambiguity arises, we shall omit denoting the dependence on $x$ of the fields, which is always
understood to hold for a.e.\ $x\in \Omega$. The rest of the proof goes in four steps.

\emph{Step 1: Monotonicity of $T(\cdot)$.} Writing
\[
T(z)=\frac{\tau(|z|)z}{|z|},\qquad \quad \tau(t):=\min\{t^{p-1},3^{p-1}\},\]
and using that $\tau(\cdot)$ is nondecreasing, by Cauchy-Schwarz inequality we have
\eqn{monoT}
$$\big(T(z_{1})-T(z_{2})\big)\cdot(z_{1}-z_{2})\ge\big(\tau(|z_{1}|)-\tau(|z_{2}|)\big)\big(|z_{1}|-|z_{2}|\big)\ge0$$
for all $z_1,z_2\in \R^n$. Moreover, the identity
\[
\big(|z_1|^{p-2}z_1-|z_2|^{p-2}z_2\big)\cdot (z_1-z_2)= \frac{|z_1|^{p-2}+|z_2|^{p-2}}{2}|z_1-z_2|^2+\frac{\big(|z_1|^{p-2}-|z_2|^{p-2}\big)\big(|z_1|^{2}-|z_2|^{2}\big)}{2}
\]
and the inequality $(|z_1|+|z_2|)^{p-2}\leq 2^{p-2}(|z_1|^{p-2}+|z_2|^{p-2})$, which is valid as $p\geq 2$, yield
\eqn{monoT2}
$$\big(T(z_{1})-T(z_{2})\big)\cdot(z_{1}-z_{2})\ge 2^{1-p}(|z_{1}|+|z_{2}|)^{p-2}|z_{1}-z_{2}|^2\qquad \mbox{for all} \ \ z_{1},z_{2}\in \overline{B_3}\,.$$

\emph{Step 2: Monotonicity of $\mathfrak b(\cdot)$.} We distinguish three cases. The first one is when
$z_{1},z_{2}\in \overline{B_{3}}$. We write
\[
\theta(|z_{1}|)\mathfrak a_*(z_{1})-\theta(|z_{2}|)\mathfrak a_*(z_{2})=\theta(|z_{1}|)\big(\mathfrak a_*(z_{1})-\mathfrak a_*(z_{2})\big)+\big(\theta(|z_{1}|)-
\theta(|z_{2}|)\big)\mathfrak a_*(z_{2}) .
\]
The scalar product of the first term on the right-hand side with $z_{1}-z_{2}$ is nonnegative by
the monotonicity of $\mathfrak a(\cdot)$. As for the second one, since $\theta(\cdot)$ is $1$-Lipschitz, its scalar
product with $z_1-z_2$ is not smaller than $-c_{*}|z_{1}-z_{2}|^2$; moreover, if this term does not
vanish, then $\max\{|z_{1}|,|z_{2}|\}>1$ and therefore $(|z_{1}|+|z_{2}|)^{p-2}\ge1$. We now
choose $M_1:=\max\{2^{p}c_{*},1\}$ and use \rif{monoT2} to conclude with
\eqn{monob1}
$$
\big(\mathfrak b(z_{1})-\mathfrak b(z_{2})\big)\cdot(z_{1}-z_{2})\ge c_{*}\big(|z_{1}|+|z_{2}|\big)^{p-2}|z_{1}-z_{2}|^2\ge c_{*}|z_{1}-z_{2}|^p .
$$
The second case is when $z_{1},z_{2}\in \R^{n}\setminus B_{3}$. Then $\theta(|z_1|)=\theta(|z_2|)=1$, and the monotonicity of $\mathfrak a(\cdot)$ and \rif{monoT} give
\eqn{monob2}
$$
\big(\mathfrak b(z_{1})-\mathfrak b(z_{2})\big)\cdot(z_{1}-z_{2})\ge\big(\mathfrak a(z_{1})-\mathfrak a(z_{2})\big)\cdot(z_{1}-z_{2})\ge\nu|z_{1}-z_{2}|^p.
$$
In the remaining case we can assume, by symmetry, that $z_{1}\in B_{3}$ and
$z_{2}\in \R^{n}\setminus \overline{B_{3}}$. The segment $[z_{1},z_{2}]$ meets $\partial B_3$ in
exactly one point $z_{*}$. We set $e:=(z_{2}-z_{1})/|z_{2}-z_{1}|$, $\ell_1:=|z_{*}-z_{1}|$ and
$\ell_2:=|z_{2}-z_{*}|$, so that $z_*-z_1=\ell_1e$, $z_2-z_*=\ell_2e$ and
$\ell_1+\ell_2=|z_2-z_1|$. Applying \rif{monob1} to the couple $(z_*,z_1)$ and \rif{monob2} to
the couple $(z_2,z_*)$, we find
\[
\begin{cases}
    \displaystyle
    \ \big(\mathfrak b(z_*)-\mathfrak b(z_{1})\big)\cdot e\ge c_{*}\ell_1^{p-1}\vspace{1.5mm}\\
    \displaystyle
    \ \big(\mathfrak b(z_2)-\mathfrak b(z_{*})\big)\cdot e\ge\nu\ell_2^{p-1}.
\end{cases}
\]
Summing up the inequalities in the above display, and using that $\ell_1^{p-1}+\ell_2^{p-1}\geq 2^{2-p}(\ell_1+\ell_2)^{p-1}$, we arrive at
\[
\big(\mathfrak b(z_{1})-\mathfrak b(z_{2})\big)\cdot(z_{1}-z_{2})\ge\nu_1|z_{1}-z_{2}|^p ,\qquad \nu_{1}:=2^{2-p}\min\{\nu,c_{*},1\}\,.
\]
All in all, the last inequality holds for every choice of $z_1,z_2\in \R^n$.

\emph{Step 3: Growth and boundedness.} When $|z|\le1$ we have $\mathfrak b(x,z)=M_1|z|^{p-2}z$, while for $|z|\ge1$ we find, using the growth of $\mathfrak a(\cdot)$,
\[|\mathfrak b(x,z)|\le |\mathfrak a_*(x,z)|+ 3^{p-1}M_1\leq \Lambda'\big(2+|z|^{p-1}\big)+3^{p-1}M_1\le\Lambda_1|z|^{p-1},\qquad \Lambda_1:=3\Lambda'+3^{p-1}M_1\,.\]
Moreover, when $|z|\ge2$ it is $\mathfrak p(x,z)=\mathfrak a(x,0)-M_1T(z)$, which is bounded by
$\Lambda'+3^{p-1}M_1$, while, when $|z|\le2$, both $\mathfrak a(\cdot)$ and $\mathfrak b(\cdot)$ are bounded by a
constant depending only on $p,\nu,\Lambda$. Thus $|\mathfrak p|\le C_P$, with $C_P\equiv C_P(p,\nu,\Lambda)$.

\emph{Step 4: Conclusion.} By Steps 2 and 3 we have
$|b_\xi(x,z)|\le H^{p-1}\Lambda_1|z/H|^{p-1}=\Lambda_1|z|^{p-1}$, $|P_\xi(x,z)|\le C_PH^{p-1}$, and
\[
\big(b_\xi(x,z_1)-b_\xi(x,z_2)\big)\cdot(z_1-z_2)=H^p\Big(\mathfrak b\big(x,\tfrac {z_1}H\big)-\mathfrak b\big(x,\tfrac {z_2}H\big)
\Big)\cdot\Big(\frac {z_1}H-\frac {z_2}H\Big)\ge\nu_1|z_1-z_2|^p ,
\]
that is, \ref{sc2}. As for \ref{sc3}, let $\mathfrak a_j(\cdot)$, $\mathfrak b_j(\cdot)$, $\mathfrak p_j(\cdot)$ be the fields
constructed above starting from $\xi_j$, let $x$ be a point at which $a(x,\cdot)$ is continuous and
$\xi_j(x)\to\xi(x)$, and let $z_j\to z$. Then
\[
\mathfrak a_j\big(x,z_j/H\big)=H^{1-p}a\big(x,\xi_j(x)+z_j\big)\longrightarrow H^{1-p}a\big(x,\xi(x)+z
\big)=\mathfrak a\big(x,z/H\big) ,
\]
and in the same way $\mathfrak a_j(x,0)\to \mathfrak a(x,0)$. Since $\theta(\cdot)$ and $T(\cdot)$ are continuous, it follows that
$\mathfrak b_j(x,z_j/H)\to \mathfrak b(x,z/H)$ and $\mathfrak p_j(x,z_j/H)\to \mathfrak p(x,z/H)$, which is the claim.
Finally, let $\xi\equiv0$ and $H\equiv1$, so that $\mathfrak a\equiv a$, $b\equiv\mathfrak b$ and
$P\equiv\mathfrak p$. If $a(\cdot)$ and $A(\cdot)$ satisfy \eqref{growth}-\eqref{rate}, then
$E=b-A=(a-A)-P$ and \rif{rate} yield
\[|E(x,z)|\le\Lambda+C_P+|z|^{p-1}\omega(|z|)\qquad \mbox{for $|z|\ge1$}\,,\]
that is \eqref{eq:bAE} with a larger constant, still depending on $p,\nu,\Lambda$, while the
conditions on $A(\cdot)$ in \eqref{hom} are those assumed in Subsection \ref{assec}. The proof is complete.
\end{proof}

\noindent We finally recall some classical facts on Sobolev functions; see for instance \cite[Section~4.2]{EG} and \cite[Chapter~2]{Zie}.
\begin{lemma}\label{lem:chain}
Let $Q\subset\R^n$ be an open set and $v\in W^{1,1}_{\loc}(Q)$.
\begin{enumerate}[label=\textup{(\roman*)}]
\item\label{c1} $Dv=0$ holds almost everywhere on $v^{-1}(Z)$, for every Lebesgue null set $Z\subset\R$.
\item\label{c2} If $F\colon\R\to\R$ is Lipschitz, then $F(v)\in W^{1,1}_{\loc}(Q)$ and
$D[F(v)]=F'(v)Dv$ holds almost everywhere, where the right-hand side is understood to be zero on the set
where $Dv=0$ $($in particular on the preimage of the null set where $F$ is not differentiable$)$. Specifically, $DT_k(v)=\one_{\{|v|<k\}}Dv$.
\item\label{c3} Let $r\ge1$, let $v_1,\dots,v_m\in W^{1,r}_{\loc}(Q)$ and let $F$ be a $C^1$-function with bounded gradient on an open convex set containing the essential range of
$(v_1,\dots,v_m)$. Then $F(v_1,\dots,v_m)\in W^{1,r}_{\loc}(Q)$ and
$D[F(v_1,\dots,v_m)]=\sum_i\partial_iF(v_1,\dots,v_m)Dv_i$. The same holds for Lipschitz
functions $F$ of one variable, by \ref{c2}, and for compositions of such maps.
\item\label{c4} $W^{1,p}_{\loc}(Q)\cap L^\infty_{\loc}(Q)$ is an algebra and the product rule
holds.
\end{enumerate}
\end{lemma}

\subsection{Capacity, quasi continuity and measures}\label{capacity}

The proofs of the statements in this subsection are either classical or routine; for
completeness, they are collected in Appendix~\ref{app:cap}. For subsets of $\bO$ we shall also use the \emph{relative $p$-capacity}
\[
\capM(E):=\inf\Big\{\|w\|_{\Wp}^p\, \colon \, w\ge1 \text{ a.e.\ in } O\cap\Omega \text{ for
some relatively open } O\supset E\Big\} ,
\]
where ``relatively open'' refers to the topology of $\bO$. By the next lemma it has the same null
sets as $\capp$, so that there is no difference between polar and relatively polar subsets of
$\bO$.

\begin{lemma}[Capacities]\label{lem:cap-equiv} The following hold.
\begin{enumerate}[label=\textup{(\roman*)}]
\item\label{cap1} $\capp$ is monotone and countably subadditive, and $|E|\le\capp(E)$ holds for every
$E\subset\R^n$. Bi-Lipschitz homeomorphisms between open subsets of $\R^n$ map polar sets to polar
sets.
\item\label{cap2} There exists $c\equiv c(\Omega,p)$ such that
$\capM(E)\le\capp(E)\le c\,\capM(E)$ holds for every $E\subset \bO$.
\item\label{cap3} Let $K\subset\R^n$ be a compact polar set, $O\supset K$ be an open set and
$\eps>0$. Then there exists $\psi\in C_c^\infty(O)$ such that $0\le\psi\le1$, $\psi=1$ in a neighborhood of
$K$ and $\|\psi\|_{W^{1,p}(\R^n)}\le\eps$.
\end{enumerate}
\end{lemma}

\noindent A function $w$ defined q.e.\ on an open set $G\subset\R^n$ (or on $\bO$) is called \emph{quasi continuous}
if for every $\eps>0$ there exists an open set $G_\eps$ with $\capp(G_\eps)<\eps$ such that the
restriction of $w$ to the complement of $G_\eps$ is finite and continuous.

\begin{lemma}[Quasi continuous representatives]\label{lem:qc} The following hold.
\begin{enumerate}[label=\textup{(\roman*)}]
\item\label{q1} Every $w\in W^{1,p}(\R^n)$ has a quasi continuous representative $\qc w$, which is unique up
to polar sets. For quasi every $x\in \R^n$ it holds that
\begin{equation}\label{eq:lebesgue}
\lim_{r\to0}\mint_{B_r(x)}|w(y)-\qc w(x)|\dy=0 .
\end{equation}
\item\label{q2} Every $w\in \Wp$ has a representative $\qc w$ defined quasi everywhere on $\bO$,
unique up to polar sets, such that $\qc w=\qc{\hat w}$ holds q.e.\ on $\bO$ for every
$\hat w\in W^{1,p}(\R^n)$ with $\hat w=w$ almost everywhere in $\Omega$. It is quasi continuous on
$\bO$, and $\qc w=w$ q.e.\ on $\bO$ if $w\in \Wp\cap C(\bO)$. The same holds locally: every
$w\in W^{1,p}_{\loc}(Q)$, with $Q\subset \R^n$ being an open set, has a quasi continuous
representative $\qc w$ defined q.e.\ in $Q$.
\item\label{q3} If $w_k\to w$ in $\Wp$ $($resp.\ in $W^{1,p}_{\loc}(Q))$, then there exists a subsequence such
that $\qc w_{k_i}\to\qc w$ quasi everywhere on $\bO$ $($resp.\ in $Q)$.
\item\label{q4} Let $w,v\in \Wp$ and let $F\colon\R\to\R$ be a Lipschitz function. Then
$\qc{w+v}=\qc w+\qc v$ and $\qc{F(w)}=F(\qc w)$ hold quasi everywhere on $\bO$. If moreover
$w,v\in L^\infty(\Omega)$, then
\[
\qc{wv}=\qc w\,\qc v,\qquad |\qc w|\le\|w\|_{L^\infty(\Omega)}
\]
hold quasi everywhere on $\bO$, and if $w=0$ almost everywhere on $\{v>0\}$, then $\qc w=0$ quasi everywhere on $\{\qc v>0\}$. The
analogous statements hold in $W^{1,p}_{\loc}(Q)$.
\end{enumerate}
\end{lemma}

\noindent We next recall the truncation argument of \cite[Remark 2.11]{DMOP}, in the form needed here for quasi continuous representatives on $\bO$; we report the proof for completeness.
\begin{lemma}[Consistency and finiteness]\label{lem:finite}
Let $u\in L^1(\Omega)$ be such that $T_ku\in \Wp$ for every $k>0$. Then there exists a function
$\qc u\colon \bO\to[-\infty,\infty]$, defined quasi everywhere, such that $\qc{T_ku}=T_k(\qc u)$ holds
quasi everywhere on $\bO$ for every $k>0$. If moreover
\begin{equation}\label{eq:linear-growth}
\int_\Omega|DT_ku|^p\dx\le C_1(1+k)\qquad\text{holds for all } k\ge1 ,
\end{equation}
then $T_ku/k\to0$ strongly in $\Wp$ as $k\to\infty$, and $\qc u$ is finite quasi everywhere on $\bO$.
The same statements hold locally: if $Q\subset\R^n$ is an open set, $u\in L^1_{\loc}(Q)$,
$T_ku\in W^{1,p}_{\loc}(Q)$ and $\int_K|DT_ku|^p\dx\le C_K(1+k)$ holds for all compact sets $K\subset Q$
and $k\ge1$, then $\qc u$ is defined and finite quasi everywhere in $Q$.
\end{lemma}

\begin{proof}
Since $T_k(T_j u)=T_k u$ whenever $0<k<j$, Lemma~\ref{lem:qc}\ref{q4} gives
\eqn{consistency}
$$
T_k(\qc{T_j u})=\qc{T_k u}\qquad\text{quasi everywhere on }\bO.
$$
When $k<j$ are integers, the identities in \rif{consistency} hold outside a single polar set. Let
$x$ be a point not belonging to this set. If $|\qc{T_k u}(x)|<k$ holds for some integer $k$, then
\rif{consistency} implies that all the subsequent truncations $\qc{T_j u}(x)$, $j>k$, take the
same value. Otherwise, it is $|\qc{T_k u}(x)|=k$ for every integer $k$ and, again by
\rif{consistency}, the sign of $\qc{T_k u}(x)$ does not depend on $k$, so that the sequence
$\{\qc{T_k u}(x)\}_k$ tends to $+\infty$ or to $-\infty$. In any case we denote by $\qc u(x)$ the
limit of this sequence. With $k>0$ being now an arbitrary real number, letting $j\to\infty$ in
\rif{consistency} through the integers yields $\qc{T_k u}=T_k(\qc u)$ quasi everywhere. We now
assume \eqref{eq:linear-growth}. Since $|T_k u|^p\le k^{p-1}|u|$, we have
\[
\left\|\frac{T_k u}{k}\right\|_{\Wp}^p
\le \frac{\|u\|_{L^1(\Omega)}}{k}
   +\frac{C_1(1+k)}{k^p}\longrightarrow 0\,.
\]
By Lemma~\ref{lem:qc}\ref{q3}, along a subsequence of integers, $|T_k(\qc u)|/k$ tends to zero
quasi everywhere on $\bO$. On the other hand, this quotient equals one wherever
$|\qc u|=\infty$, so that the set $\{|\qc u|=\infty\}$ is polar. The local statement follows by
the same argument, applied to the functions $\zeta T_ku$, with $\zeta\in C^\infty_c(Q)$ being a
cut-off function.
\end{proof}

\noindent We next turn to measures, starting with a capacitary decomposition, for which we refer to \cite[Lemma 2.1]{fst91}.
\begin{lemma}\label{cap-dec}
Every finite signed Radon measure $\lambda$ on $\Mo$ has a unique decomposition
$\lambda=\lambda_d+\lambda_c$ such that $|\lambda_d|(E)=0$ for every polar Borel set $E\subset\Mo$
and $\lambda_c=\lambda\mres E_0$ for some polar Borel set $E_0\subset\Mo$. Consequently,
$\lambda^\pm=\lambda_d^\pm+\lambda_c^\pm$, and there exist pairwise disjoint Borel sets
$\mathsf C^1,\mathsf C^2,\mathsf C^3,\mathsf C^4\subset\Mo$, with $\mathsf C^3,\mathsf C^4$ being polar,
such that
\begin{equation}\label{eq:carriers}
\lambda_d^+=\lambda\mres\mathsf C^1,\qquad \lambda_d^-=-\lambda\mres\mathsf C^2,\qquad
\lambda_c^+=\lambda\mres\mathsf C^3,\qquad \lambda_c^-=-\lambda\mres\mathsf C^4 .
\end{equation}
If $\dn\colon\Mo\to[0,1]$ is a Borel function, then $(\dn\lambda)_d=\dn\lambda_d$ and
$(\dn\lambda)_c^\pm=\dn\lambda_c^\pm$.
\end{lemma}
\noindent The next lemma collects a few standard consequences of \cite[Corollary~1.60, Propositions~1.62 and~1.80]{afp00}.
\begin{lemma}[Convergence of measures]\label{lem:strict}
Let $\lambda_j$, $\lambda$ be finite signed Radon measures on $\Mo$.
\begin{enumerate}[label=\textup{(\roman*)}]
\item\label{s1} If $\lambda_j\to\lambda$ vaguely on $\Omega$ $($weakly on $\bO)$, then
$|\lambda|(\Mo)\le\liminf_j|\lambda_j|(\Mo)$.
\item\label{s2} If $\lambda_j\ge0$, $\lambda_j\to\lambda$ vaguely on $\Omega$ and
$\lambda_j(\Omega)\to\lambda(\Omega)$, then $\lambda_j\to\lambda$ narrowly on $\Omega$, and the
sequence is tight: for every $\eps>0$ there exists a compact set $K\subset\Omega$ such that
$\sup_j\lambda_j(\Omega\setminus K)\le\eps$.
\item\label{s3} If $\lambda_j\to\lambda$ strictly in the sense of Definition~\ref{defconv}, then
$\lambda_j^+\to\lambda^+$ and $\lambda_j^-\to\lambda^-$ narrowly on $\Mo$.
\item\label{s4} If $\lambda_j\ge0$ converge vaguely to $\lambda$ on an open set $Q$, then
$\limsup_j\lambda_j(K)\le\lambda(K)$ holds for every compact set $K\subset Q$.
\end{enumerate}
\end{lemma}
\noindent Energy measures, as defined in Subsection \ref{ssol}, do not charge polar sets; in the Dirichlet case this is a classical fact, see for instance \cite[Propositions~2.5 and~2.7]{DMOP}.
\begin{lemma}[Energy measures]\label{energylem-measure}
Let $\lambda$ be an energy measure on $\Mo$ in the sense of Subsection~\ref{ssol}. Then
$|\lambda|$ does not charge polar sets, that is, $\lambda=\lambda_d$, and
\begin{equation}\label{eq:em-action}
\langle\lambda,w\rangle=\int_{\Mo}\qc w\di\lambda\qquad\text{holds for every } w\in V\cap L^\infty(\Omega).
\end{equation}
The same holds locally: if $m$ is a signed Radon measure on an open set $Q$ whose restriction to
every ball $B\Subset Q$ belongs to $(W^{1,p}_0(B))'$, then $|m|$ does not charge polar sets and
$\langle m,w\rangle=\int_Q\qc w\di m$ holds for every $w\in W^{1,p}(Q)\cap L^\infty(Q)$ with compact support
in $Q$.
\end{lemma}
\noindent Finally, we recall a few basic facts from the differentiation theory of Radon measures; see \cite[Section~1.6]{EG} or
\cite[Chapter~2]{Mat}.

\begin{lemma}[Differentiation]\label{lem:diff}
Let $m$ and $\varpi$ be nonnegative Radon measures on an open set $Q\subset\R^n$.
\begin{enumerate}[label=\textup{(\roman*)}]
\item\label{d1} If $\varpi$ and $m$ are mutually singular, then
\[
\lim_{\varrho\to0}\frac{\varpi(\overline{B_\varrho(x)})}{m(\overline{B_\varrho(x)})}=0 \qquad \mbox{holds for $m$-almost every $x\in Q$}\,.
\]
\item\label{d2} If $\varpi\le cm$, then $\varpi=f\,m$ for some Borel function $0\le f\le c$, and
\[
\lim_{\varrho\to0}\frac{\varpi(\overline{B_\varrho(x)})}{m(\overline{B_\varrho(x)})}=f(x) \qquad \mbox{holds for $m$-almost every $x\in Q$}\,.
\]
\end{enumerate}
\end{lemma}

\subsection{Energy solutions}\label{ssec:energy}
We start by recalling some well-known features of energy solutions to the Dirichlet and to the Neumann problem for equations of the type in \eqref{maineq} with data in the dual space; these are consequences of the classical theory of monotone operators \cite{LL}.
\begin{lemma}[Existence, uniqueness and stability]\label{energylem}
Let $a\colon \Omega\times \R^n\to \R^n$ be a Carath\'eodory vector field satisfying \eqref{growth}.
\begin{enumerate}[label=\textup{(\roman*)}]
\item\label{e1} \textup{(Dirichlet).} For every $F\in \Wd$ and $g\in \Tg$ there exists a unique $U\in \Wp$
such that $\Tr U=g$ and
\[
\int_\Omega a(x,DU)\cdot D\phi\dx=F(\phi)\qquad\text{holds for all }\phi\in \Wz .
\]
\item\label{e2} \textup{(Neumann).} For every $F\in \Wn$ such that $F(1)=0$ there exists a unique $U\in \Wp$
such that $\int_\Omega U\dx=0$ and
\[
\int_\Omega a(x,DU)\cdot D\phi\dx=F(\phi)\qquad\text{holds for all }\phi\in \Wp ,
\]
and every other solution to this equation differs from $U$ by a constant. If $F(1)\ne0$ there is
no solution.
\item\label{e3} \textup{(Stability).} Let $U_1,U_2$ be the solutions corresponding to $F_1,F_2$,
with the same trace in the Dirichlet problem and with zero mean in the Neumann problem. Then
\begin{equation}\label{eq:dual-stab}
\|U_1-U_2\|_{\Wp}^{p-1}\le c\,\|F_1-F_2\|_{V'}
\end{equation}
holds with $c\equiv c(\Omega,p,\nu)$. Moreover, the solution in \ref{e1} satisfies $$\|DU\|_{L^p(\Omega)}\le c\Big(1+\|F\|_{V'}^{1/(p-1)}+\|g\|_{\Tg}\Big)$$ with $c\equiv c(\Omega,p,\nu,\Lambda)$, and the same holds, with $g=0$, for the solution in \ref{e2}.
\end{enumerate}
\end{lemma}
\begin{proof}
In the Dirichlet case we fix $G\in \Wp$ such that $\Tr G=g$ and consider the operator
$\mathcal A\colon \Wz\to \Wd$ defined by
$\langle\mathcal A(w),\phi\rangle:=\int_\Omega a(x,DG+Dw)\cdot D\phi\dx$. By \eqref{growth},
Lemma \ref{lem:coercive} and \rif{eq:poincare}, this is a bounded, continuous, strictly monotone
and coercive operator, and therefore there exists a unique $w\in \Wz$ such that
$\mathcal A(w)=F$; then $U:=G+w$ is the solution in \ref{e1}. In the Neumann case the same
argument works on the closed subspace of $\Wp$ made of functions with zero mean, upon noticing
that, when $F(1)=0$, the equation tested with functions having zero mean is equivalent to the
equation tested with all $\phi\in \Wp$. Testing with $\phi\equiv 1$ shows that no solution exists
when $F(1)\not=0$. Moreover, if $U,U'$ are two solutions to the same equation, then testing the
difference of the equations with $U-U'$ and using $\eqref{growth}_2$ gives $D(U-U')=0$, so that
$U-U'$ is constant on the connected set $\Omega$. As for \ref{e3}, we similarly test the
difference of the equations with $U_1-U_2\in V$ to get
\[
\nu \|D(U_1-U_2)\|_{L^p(\Omega)}^p \leq (F_1-F_2)(U_1-U_2)\leq  \|F_1-F_2\|_{V'}\|U_1-U_2\|_{\Wp}
\]
and \rif{eq:dual-stab} follows by \rif{eq:poincare}. Finally, testing the equation in \ref{e1}
with $U-G$, and using \rif{eq:coercive}, $\eqref{growth}_1$, \rif{eq:poincare} and Young's
inequality, we find $\|DU\|_{L^p(\Omega)}^p\le c(1+\|F\|_{V'}^{p'}+\|G\|_{\Wp}^p)$, and the last
assertion follows by taking the infimum with respect to $G$; the Neumann case is analogous.
\end{proof}
\noindent The following elementary lemma converts the truncation estimates typical of measure data problems into a weak-type bound for the gradient; compare with \cite{BBGGPV,BG89}.
\begin{lemma}[Weak-type gradient estimate]\label{lem:weak}
Let $D\subset\R^n$ be a bounded open set, $w\in W^{1,1}(D)$, $c_w\in\R$ and $e\ge0$. Assume that
for every $t>0$ the function $T_t(w-c_w)$ belongs to $W^{1,p}(D)$ and that
\begin{equation}\label{eq:weak-hyp}
\int_D|DT_t(w-c_w)|^p\dx\le t\,e,\qquad
\|T_t(w-c_w)\|_{L^{p^*}(D)}\le C_S\|DT_t(w-c_w)\|_{L^p(D)}
\end{equation}
hold for some constant $C_S\geq 1$. Then $|\{|Dw|>\alpha\}|\le c\,e^{n/(n-1)}\alpha^{-\sstar}$ holds for all $\alpha>0$, with
$c\equiv c(n,p,C_S)$, and for every $1\le s<\sstar$ it holds that
\begin{equation}\label{eq:weak-concl}
\Big(\mint_D|Dw|^s\dx\Big)^{1/s}\le c\,|D|^{-1/\sstar}\,e^{1/(p-1)} ,\qquad c\equiv c(n,p,s,C_S)\,.
\end{equation}
\end{lemma}
\begin{proof} We can assume $e>0$, otherwise $Dw\equiv 0$. With $t,\alpha>0$, by Chebyshev's inequality and \rif{eq:weak-hyp} we have
\begin{align*}
|\{|Dw|>\alpha\}|& \leq |\{|w-c_w|\geq t\}|+ |\{|DT_t(w-c_w)|>\alpha\}| \\
& \leq t^{-p^*}\|T_t(w-c_w)\|_{L^{p^*}(D)}^{p^*}+\alpha^{-p}\|DT_t(w-c_w)\|_{L^{p}(D)}^{p}\\
&\leq C_S^{p^*}e^{n/(n-p)}t^{-n(p-1)/(n-p)}+ \alpha^{-p}te\,.
\end{align*}
Choosing $t=e^{1/(n-1)}\alpha^{(n-p)/(n-1)}$ in the above display gives the first assertion, since
$p-(n-p)/(n-1)=\sstar$. As for \rif{eq:weak-concl}, with $\alpha_0>0$ to be chosen, the layer
cake formula yields
\[
\int_D|Dw|^s\dx = s\int_0^\infty \alpha^{s-1}|\{|Dw|>\alpha\}| \di \alpha \leq |D|\alpha_0^{s}+ \frac{cs}{\sstar-s}\, e^{n/(n-1)}\alpha_0^{s-\sstar}
\]
and the choice $\alpha_0^{\sstar}=e^{n/(n-1)}/|D|$ leads to \rif{eq:weak-concl}, upon recalling that $n/[(n-1)\sstar]=1/(p-1)$.
\end{proof}

\subsection{Local estimates for centered fields}\label{ssec:local-reg}
Let $b(\cdot)$ be a centered field in an open set $Q\subset \R^n$, in the sense of Definition \ref{def:centered}. A function $v\in W^{1,p}_{\loc}(Q)$ is a
\emph{weak subsolution} $($\emph{supersolution}$)$ if $\int_Q b(x,Dv)\cdot D\phi\dx\le0$ $(\ge0)$ holds for all
nonnegative $\phi\in C^\infty_c(Q)$, and a \emph{weak solution} to $-\dv b(x,Dv)=0$ if equality
holds for all $\phi\in C_c^\infty(Q)$. The following estimates belong to the De~Giorgi-Nash-Moser
theory for quasilinear equations with measurable coefficients \cite{Ser64b,Tru}, \cite[Chapter~3]{MZ};
see also \cite[Section~2]{KK}.

\begin{lemma}\label{lem:local-reg}
There exist constants $c\ge1$ and $\beta\in(0,1)$, both depending only on $\data$, such that the
following properties hold.
\begin{enumerate}[label=\textup{(\roman*)}]
\item\label{l1} If $v$ is a weak subsolution in $Q$ and $\overline{B_{2r}(x_0)}\subset Q$, then
$$\esssup_{B_r(x_0)}v_+\le c\mint_{B_{2r}(x_0)}v_+\dx.$$
\item\label{l2} If $h\in W^{1,p}(B_r)$ is a weak solution to $-\dv b(x,Dh)=0$ in $B_r\equiv B_r(x_0) \subset Q$, then
\begin{equation}\label{eq:hom-est}
\osc_{B_{\sigma r}}h\le c\sigma^\beta\mint_{B_r}|h-h_{0}|\dx,\qquad
r\Big(\mint_{B_{r/2}}|Dh|^p\dx\Big)^{1/p}\le c\mint_{B_r}|h-h_{0}|\dx
\end{equation}
hold for every $h_{0}\in\R$ and $0<\sigma\le1/4$.
\end{enumerate}
\end{lemma}

\subsection{Superharmonic functions and Wolff potentials}\label{ssec:superharmonic}

Let $b(\cdot)$ be a centered field in an open set $Q\subset\R^n$. By Lemma~\ref{fieldlem}\ref{f1}, $b(\cdot)$
satisfies the structure conditions considered in \cite{KKT,KK}. A function $u\colon Q\to(-\infty,\infty]$ is called \emph{$b$-superharmonic} in $Q$ if it is lower semicontinuous, not identically $+\infty$ in any connected component of $Q$, and satisfies the comparison principle: whenever $D\Subset Q$ is an open set and
$h\in C(\overline D)$ is a weak solution to $-\dv b(x,Dh)=0$ in $D$ such that $h\le u$ on $\partial D$, then $h\le u$ in $D$. With $\mu$ being a nonnegative Radon measure on $Q$, the \emph{Wolff potential} of $\mu$ is defined by
\[
W^\mu(x,r):=\int_{0}^{r}\Big(\frac{\mu(B_\varrho(x))}{\varrho^{n-p}}\Big)^{1/(p-1)}\frac{{\rm d}\varrho}{\varrho} \,.
\]
We collect in the next statement the results from Nonlinear Potential Theory that we shall need; see \cite{HKM,KM92,KM94,Mik} for background.
Wolff potentials go back to \cite{MH,HW}.

\begin{proposition}\label{thm:potential}
Let $b(\cdot)$ be a centered field in the open set $Q$.
\begin{enumerate}[label=\textup{(\alph*)}]
\item\label{p-a} \textup{\cite[Proposition~2.3]{KKT}.} Let $v\colon Q\to\R$ be a measurable function which is finite
almost everywhere. Assume that for every $k>0$ the function $\min\{v,k\}$ belongs to
$W^{1,p}_{\loc}(Q)$ and is a weak supersolution in $Q$. Then there exists a $b$-superharmonic
function $u$ in $Q$ such that $u=v$ almost everywhere.
\item\label{p-b} \textup{\cite[Section~2]{KKT}.} Let $u$ be $b$-superharmonic in $Q$. Then
$u(x)=\essliminf_{y\to x}u(y)$ holds for every $x\in Q$; for every $k\in\R$ the function $\min\{u,k\}$
belongs to $W^{1,p}_{\loc}(Q)$ and is a weak supersolution in $Q$; $u\in W^{1,s}_{\loc}(Q)$
for every $1\le s<\sstar$; and there exists a unique nonnegative Radon measure $\mu=\mu[u]$ on $Q$, the
\emph{Riesz measure} of $u$, such that
\[
\int_Q b(x,Du)\cdot D\phi\dx=\int_Q\phi\di\mu\qquad\text{holds for all }\phi\in C_c^\infty(Q) .
\]
Moreover, for every $k\in\R$ the function $\min\{u,k\}$ coincides quasi everywhere in $Q$ with its
quasi continuous representative.
\item\label{p-c} \textup{\cite[Lemma~2.9]{KKT}.} If $\mu=\mu_d+\mu_c$ is the capacitary
decomposition of the Riesz measure of $u$, then $\mu_c(\{u<\infty\})=0$.
\item\label{p-d} \textup{\cite[Theorem~3.1]{KK}.} There exists a constant
$c_W\equiv c_W(\data)\ge1$ such that, if $u$ is $b$-superharmonic and nonnegative in
$B_{3r}(x_0)\subset Q$, then
\begin{equation}\label{eq:wolff}
\frac1{c_W}\,W^\mu(x_0,r)\le u(x_0)\le c_W\Big(\inf_{B_r(x_0)}u+W^\mu(x_0,2r)\Big) .
\end{equation}
\item\label{p-e} \textup{\cite[Theorem~3.15]{KKT}.} Let $u$ be $b$-superharmonic in $Q$ with Riesz
measure $\mu=\mu_d+\mu_c$. Then, for every $\phi\in C_c^\infty(Q)$ and every Lipschitz function
$h\colon\R\to\R$ whose derivative has compact support, it holds that
\begin{equation}\label{eq:KKT}
\int_Q b(x,Du)\cdot D\big(h(u)\phi\big)\dx=\int_Q h(u)\phi\di\mu_d+h(+\infty)\int_Q\phi\di\mu_c ,
\end{equation}
where $h(+\infty):=\lim_{s\to\infty}h(s)$.
\end{enumerate}
\end{proposition}
\noindent A few comments on the above statement are in order. Here it is
\[\essliminf_{y\to x}u(y):=\lim_{r\to0}\,\essinf_{B_r(x)}u\,.\]
The assertions in \ref{p-b} preceding its last sentence are collected in \cite[Section~2]{KKT};
see in particular \cite[Proposition~2.3 and Theorem~2.4]{KKT}, and \cite[Chapter~7]{HKM},
\cite{KM92} for the pointwise identity and the integrability. The gradient is defined by
$Du:=\lim_{k\to\infty}D\min\{u,k\}$, and it turns out to be the distributional gradient of $u$ since
$p>2-1/n$. The last assertion in \ref{p-b} is the quasi continuity of superharmonic functions, which is proved in \cite[Chapter~10]{HKM} for homogeneous operators; see also \cite{Mik}. Under the present structure conditions it follows from the weak Harnack inequality, and, for the reader's convenience, we report the short argument. Let $v:=\min\{u,k\}$, $x\in Q$ and $\eps\in(0,1)$. Since $v$
is lower semicontinuous and $v\le k$, there exists $r_0>0$ such that $B_{3r_0}(x)\subset Q$ and the
function $w:=v-v(x)+\eps$ satisfies $0<w\le M:=k-v(x)+1$ in $B_{3r_0}(x)$. This function is a weak
supersolution, and the weak Harnack inequality \cite{Tru} (see also \cite[Section~2]{KK}) provides
constants $\gamma\in(0,1]$ and $c$, depending only on $\data$, such that
\[
\Big(\mint_{B_r(x)}w^\gamma\dy\Big)^{1/\gamma}\le c\essinf_{B_r(x)}w\le c\eps \qquad \mbox{holds whenever $0<r\le r_0$}\,.
\]
The last inequality in the above display holds since $\essinf_{B_r(x)}v\le\essliminf_{y\to x}v(y)=v(x)$. Using that
$|v-v(x)|\le w+\eps$ and $w\le M^{1-\gamma}w^\gamma$, we get
$\mint_{B_r(x)}|v-v(x)|\dy\le\eps+M^{1-\gamma}(c\eps)^\gamma$ whenever $0<r\le r_0$, and therefore
\[
\lim_{r\to0}\mint_{B_r(x)}|v(y)-v(x)|\dy=0\qquad\text{holds for every } x\in Q .
\]
By \eqref{eq:lebesgue}, applied to $\zeta v$ with $\zeta\in C_c^\infty(Q)$ being a cut-off function, the
quasi continuous representative $\qc v$ has the same property at quasi every point of $Q$, and therefore $v=\qc v$ holds quasi everywhere.
It follows that $u$ coincides quasi everywhere with the function $\qc u$ of
Lemma~\ref{lem:finite}; since $\mu_d$ does not charge polar sets, the first integral on the right-hand side
of \eqref{eq:KKT} is $\int_Q h(\qc u)\phi\di\mu_d$. In \eqref{eq:KKT} the left-hand side is
understood as
\[\int_Q h'(u)\phi\,b(x,Du)\cdot Du\dx+\int_Q h(u)\,b(x,Du)\cdot D\phi\dx\,,\] where the first integrand is supported in a set of the type $\{|u|\le k\}$, on which $Du\in L^p_{\loc}$. The two-sided
estimate in \eqref{eq:wolff} is originally due to Kilpel\"ainen \& Mal\'y \cite{KM92,KM94};
see \cite{TW02,DM11,KMuniv,KMguide} for different approaches. In
\cite[Theorem~3.1]{KK} it is proved under the present structure conditions, for nonnegative superharmonic functions in $B_{2r}(x_0)$. Here we have stated it in the slightly weaker form \eqref{eq:wolff}, which is all we need. Finally, \ref{p-c} and
\ref{p-e} are stated in \cite{KKT} in the form $\int_Q h(u)\phi\di\mu$ on the right-hand side, with the convention $h(u)=h(+\infty)$ on $\{u=\infty\}$; by \ref{p-c} this is \eqref{eq:KKT}.

\subsection{Renormalized solutions of the homogeneous Dirichlet problem}\label{ssec:DMOP} We recall the definition and the results from \cite{DMOP} that we shall need in the following. These are going to be applied to shifted vector fields of the type appearing in Definition \ref{liftdef}, whose growth is not uniform with respect to $x$. Accordingly, in this subsection $a_0\colon \Omega\times \R^n\to \R^n$ denotes a Carath\'eodory vector field such that
\begin{equation}\label{eq:DMOP-structure}
\begin{cases}
\ a_0(x,z)\cdot z\ge\nu_0|z|^p \vspace{1.5mm}\\
\ |a_0(x,z)|\le\Lambda_0\big(\kappa_0(x)+|z|^{p-1}\big) \vspace{1.5mm}\\
\ \big(a_0(x,z_{1})-a_0(x,z_{2})\big)\cdot(z_{1}-z_{2})>0 \quad \mbox{for $z_1\not=z_2$}
\end{cases}
\end{equation}
hold for a.e.\ $x\in \Omega$ and all $z,z_1,z_2\in \R^n$, where $0<\nu_0\leq \Lambda_0$ are fixed constants and $\kappa_0\in L^{p'}(\Omega)$ is a nonnegative function. These are the assumptions considered in \cite{DMOP}. They are satisfied, with $\kappa_0\equiv 1$, by every vector field satisfying \rif{growth} and vanishing at the origin, as it follows from $\eqref{growth}_2$ with $z_2=0$.

\begin{definition}[{\cite[Definition~2.13]{DMOP}}]\label{def:DMOP} Let $\mu$ be a
finite signed measure on $\Omega$ with capacitary decomposition $\mu=\mu_d+\mu_c^+-\mu_c^-$, and assume \eqref{eq:DMOP-structure}. A measurable function $v\colon\Omega\to\R$, which is finite almost everywhere, is a \emph{renormalized
solution} of
\begin{equation}\label{eq:DMOP-pb}
\begin{cases}
\displaystyle
\ -\dv a_0(x,Dv)=\mu\quad &\text{in} \ \ \Omega\vspace{1.5mm}\\
\displaystyle
\ v=0\quad &\text{on} \ \ \partial\Omega,
\end{cases}
\end{equation}
if $T_kv\in \Wz$ for every $k>0$, $|Dv|^{p-1}\in L^q(\Omega)$ for every $1\le q<n/(n-1)$, and
\begin{equation}\label{eq:DMOP-id}
\int_\Omega a_0(x,Dv)\cdot Dw\dx=\int_\Omega\qc w\di\mu_d+\int_\Omega w^{+\infty}\di\mu_c^+
-\int_\Omega w^{-\infty}\di\mu_c^-
\end{equation}
holds for every $w\in \Wz\cap L^\infty(\Omega)$ with the following property: there exist $k>0$ and
$w^{+\infty},w^{-\infty}\in W^{1,r}(\Omega)\cap L^\infty(\Omega)$, with $r>n$, such that
$w=w^{+\infty}$ almost everywhere on $\{v>k\}$ and $w=w^{-\infty}$ almost everywhere on $\{v<-k\}$. Here $Dv$ is the measurable vector field defined by $DT_kv=\one_{\{|v|<k\}}Dv$ for all $k>0$.
\end{definition}
\noindent In \eqref{eq:DMOP-id} the functions $w^{\pm\infty}$ are continuous on $\bO$, by Morrey's embedding theorem. Since $p>2-1/n$, the function $v$ belongs to $W^{1,s}_0(\Omega)$ for every $1\le s<\sstar$ and $Dv$ is its distributional gradient. Indeed, $DT_kv\to Dv$ in $L^s(\Omega)$ by dominated convergence, so that $\{T_kv\}_k$ is a Cauchy sequence in $W^{1,s}_0(\Omega)$ by \eqref{eq:poincare}, and $T_kv\to v$ almost everywhere.

\begin{proposition}[\cite{DMOP}]\label{thm:DMOP}
Assume \eqref{eq:DMOP-structure}. The following hold.
\begin{enumerate}[label=\textup{(\alph*)}]
\item\label{D-a} \textup{\cite[Theorem~3.1]{DMOP}.} Problem \eqref{eq:DMOP-pb} has a renormalized
solution.
\item\label{D-b} \textup{\cite[Remark~2.18]{DMOP}.} Every renormalized solution $v$ satisfies
$$\nu_0\int_\Omega|DT_kv|^p\dx\le k\,|\mu|(\Omega)\qquad \mbox{for all $k>0$}\,.$$ In particular, the function
$\qc v$ of Lemma~\ref{lem:finite} is finite quasi everywhere in $\Omega$.
\item\label{D-c} \textup{\cite[Definition~2.29, Remark~2.32 and Theorem~2.33]{DMOP}.} Let $v$ be a
renormalized
solution. For every $k>0$ there exist nonnegative measures $\beta_k^+,\beta_k^-$ on $\Omega$, which do
not charge polar sets and are concentrated on $\{\qc v=k\}$ and $\{\qc v=-k\}$, respectively, such
that $\beta_k^\pm\to\mu_c^\pm$ narrowly on $\Omega$ as $k\to\infty$ and
\begin{equation}\label{eq:DMOP-levels}
\int_{\{|v|<k\}}a_0(x,Dv)\cdot Dw\dx=\int_{\{|\qc v|<k\}}\qc w\di\mu_d+\int_\Omega\qc w\di\beta_k^+
-\int_\Omega\qc w\di\beta_k^-
\end{equation}
holds for every $w\in \Wz\cap L^\infty(\Omega)$.
\end{enumerate}
\end{proposition}
\noindent The estimate in \ref{D-b} follows from \eqref{eq:DMOP-id} with the choice $w=T_kv$, $w^{\pm\infty}=\pm k$, and $\eqref{eq:DMOP-structure}_1$. Recall also \cite[Definition~2.2 and Remark~2.3]{DMOP}: for nonnegative
measures, narrow convergence on $\Omega$ is equivalent to vague convergence together with
convergence of the total masses, cf.\ Lemma~\ref{lem:strict}\ref{s2}.

\section{Flux estimates at a concentrated measure}\label{fluxsec}
In this section and in the next one we shall work in the following local setting.

\paragraph{Standing assumptions (L).}
$Q\subset\R^n$ is an open set, $2<p<n$, and $b(\cdot)$ is a centered field in $Q$ in the sense of
Definition~\ref{def:centered}. We are given an integer $I\ge1$ and, for $i\in\{1,\dots,I\}$ and
$j\in\N$, signed Radon measures $m_{i,j}$ on $Q$ and functions $v_{i,j}\in W^{1,p}_{\loc}(Q)$
such that:
\begin{enumerate}[label=\textup{(L\arabic*)}]
\item\label{L1} for every ball $B\Subset Q$ the restriction of $m_{i,j}$ to $B$ belongs to
$(W^{1,p}_0(B))'$, and
\begin{equation}\label{eq:L-eq}
\int_Q b(x,Dv_{i,j})\cdot D\phi\dx=\int_Q\phi\di m_{i,j}\qquad\text{holds for all }\phi\in C_c^\infty(Q);
\end{equation}
\item\label{L2} there exists a signed Radon measure $m$ on $Q$, the same for all $i$, such that
$m_{i,j}\wto m$ vaguely in $Q$ as $j\to\infty$;
\item\label{L3} there exist functions $v_i$ such that, for every $i$, every $k>0$ and every ball
$B\Subset Q$, it holds that
\begin{equation}\label{eq:L-conv}
v_{i,j}\longrightarrow v_i\ \ \text{strongly in } W^{1,s}_{\loc}(Q)\ \ \mbox{for every $s\in [1,\sstar)$},\qquad
\sup_j\int_B|DT_k(v_{i,j})|^p\dx<\infty .
\end{equation}
\end{enumerate}
We remark that the approximating sequences are allowed to depend on $i$; only the limit measure
$m$ is common. By density and Lemma~\ref{energylem-measure}, \eqref{eq:L-eq} extends to all
bounded $\phi\in W^{1,p}(Q)$ with compact support in $Q$, and to all bounded
$\phi\in W^{1,p}_0(B)$, $B\Subset Q$, in the form
\begin{equation}\label{eq:L-eq2}
\int_Q b(x,Dv_{i,j})\cdot D\phi\dx=\int_Q\qc\phi\di m_{i,j} .
\end{equation}

\subsection{Limits for nonnegative data} We start by describing the limits $v_i$ when the approximating measures are nonnegative.
Compare with \cite[Section~2]{KM92}, where superharmonic solutions to equations with nonnegative measure data are obtained by approximation; see also \cite[Chapter~7]{HKM} and \cite{KKT}.

\begin{lemma}\label{lem:super}
Assume \textup{(L)} and that $m_{i,j}\ge0$ holds for all $i,j$. Fix $i$ and denote $v_j:=v_{i,j}$, $m_j:=m_{i,j}$,
$v:=v_i$.
\begin{enumerate}[label=\textup{(\roman*)}]
\item\label{su1} For every compact set $K\subset Q$ there exists a constant $C_K$ such that $v_j\ge-C_K$ holds almost
everywhere on $K$ for all $j$; as a consequence, $v\ge-C_K$ holds almost everywhere on $K$.
\item\label{su2} For every compact set $K\subset Q$ there exists a constant $C_K$ such that
\begin{equation}\label{eq:lin-trunc}
\int_K|DT_H(v_j)|^p\dx\le C_KH\quad\text{for all } j\in \N\text{ and } H>0,\quad\text{and therefore}\quad
\int_K|DT_H(v)|^p\dx\le C_KH .
\end{equation}
\item\label{su3} The function $v$ has a $b$-superharmonic representative $u$ in $Q$, whose Riesz
measure is $m$, that is
\begin{equation}\label{eq:riesz}
\int_Q b(x,Dv)\cdot D\phi\dx=\int_Q\phi\di m\qquad\text{holds for all }\phi\in C_c^\infty(Q) .
\end{equation}
The function $\qc v$ of Lemma~\ref{lem:finite} coincides quasi everywhere with $u$ and is finite
quasi everywhere in $Q$.
\item\label{su4} If $m=m_d+m_c$ is the capacitary decomposition of $m$, then $u=+\infty$ holds
$m_c$-almost everywhere.
\end{enumerate}
\end{lemma}

\begin{proof}
As for \ref{su1}, by Lemma~\ref{fieldlem}\ref{f2} and $m_j\ge0$, the function $-v_j$ is a weak
subsolution for the centered field $b^-(\cdot)$. Therefore, if
$\overline{B_{2R}(x_0)}\subset Q$, then Lemma~\ref{lem:local-reg}\ref{l1} gives
\[
\esssup_{B_R(x_0)}(-v_j)_+\le c\mint_{B_{2R}(x_0)}|v_j|\dx ,
\]
and the right-hand side is bounded with respect to $j$ since $v_j\to v$ in $L^1_{\loc}(Q)$ by
\rif{eq:L-conv}. Covering $K$ by finitely many such balls yields the assertion.

For \ref{su2}, let $\psi\in C_c^\infty(Q)$ be such that $0\le\psi\le1$ and $\psi=1$ on $K$.
Testing \eqref{eq:L-eq2} with $\phi=\psi T_H(v_j)$ and using Lemma~\ref{fieldlem}\ref{f1} and
$\eqref{bstruc}_1$, we obtain
\begin{align*}
\nu\int_Q\psi|DT_H(v_j)|^p\dx&\le\int_Q\psi\,T_H(\qc v_j)\di m_j-\int_Q T_H(v_j)\,b(x,Dv_j)\cdot D\psi\dx
\\
&\le H\Big[m_j(\supp\psi)+\Lambda\|D\psi\|_{L^\infty}\int_{\supp\psi}|Dv_j|^{p-1}\dx\Big] .
\end{align*}
The masses $m_j(\supp\psi)$ are bounded by \ref{L2}, while the last integral is bounded by
\eqref{eq:L-conv}, since $p-1<\sstar$. This proves the first bound in \eqref{eq:lin-trunc}. As
$T_H(v_j)\to T_H(v)$ in $L^1_{\loc}(Q)$, the second one follows by weak lower semicontinuity.

We now come to the proof of \ref{su3}, that goes in three steps.

\emph{Step 1: Upper truncations of $v_j$ are supersolutions.} Fix $k>0$,
$\eps\in(0,1)$ and a nonnegative function $\phi\in C_c^\infty(Q)$. The function
$H_\eps(s):=1-\cB_{k-\eps,\eps}(s)$ is Lipschitz, nonincreasing, equal to one on $(-\infty,k-\eps]$
and to zero on $[k,\infty)$. Testing \eqref{eq:L-eq2} with $\phi H_\eps(v_j)$ we get
\[
\int_Q H_\eps(v_j)\,b(x,Dv_j)\cdot D\phi\dx-\frac1\eps\int_{\{k-\eps<v_j<k\}}\phi\,b(x,Dv_j)\cdot
Dv_j\dx=\int_Q\phi\,H_\eps(\qc v_j)\di m_j\ge0 .
\]
The second integral on the left-hand side is nonnegative by Lemma~\ref{fieldlem}\ref{f1}, so that
$\int_Q H_\eps(v_j)\,b(x,Dv_j)\cdot D\phi\dx\ge0$. Letting $\eps\to0$, by dominated convergence we conclude with
\[
\int_Q b\big(x,D\min\{v_j,k\}\big)\cdot D\phi\dx=\int_{\{v_j<k\}}b(x,Dv_j)\cdot D\phi\dx\ge0 ,
\]
where we have used that $b(x,0)=0$ and $D\min\{v_j,k\}=\one_{\{v_j<k\}}Dv_j$.

\emph{Step 2: Passage to the limit.} Let $D\Subset Q$ be an open set. By \ref{su1}, on $D$ we have
$|\min\{v_j,k\}|\le k':=\max\{k,C_{\overline D}\}$ and
$|D\min\{v_j,k\}|\le|DT_{k'+1}(v_j)|$, so that $\{\min\{v_j,k\}\}_j$ is bounded in $W^{1,p}(D)$ by
\eqref{eq:L-conv}. Passing to a (not relabelled) subsequence we may assume that $v_j\to v$ and $Dv_j\to Dv$ almost
everywhere in $Q$. Then
\[
D\min\{v_j,k\}=\one_{\{v_j<k\}}Dv_j\longrightarrow\one_{\{v<k\}}Dv=D\min\{v,k\}\qquad\text{a.e.\ in }Q.
\]
Indeed, this is clear at points where $v\ne k$, while on $\{v=k\}$ we have $Dv=0$ almost
everywhere and $|\one_{\{v_j<k\}}Dv_j|\le|Dv_j|\to0$. Consequently
$\min\{v,k\}\in W^{1,p}_{\loc}(Q)$, and the vector fields $b(\cdot,D\min\{v_j,k\})$, which are
bounded in $L^{p'}(D;\R^n)$ and converge almost everywhere, converge weakly in $L^{p'}(D;\R^n)$ to
$b(\cdot,D\min\{v,k\})$. By Step 1 we conclude that $\min\{v,k\}$ is a weak supersolution in $Q$,
for every $k>0$. As $v$ is finite almost everywhere, Proposition~\ref{thm:potential}\ref{p-a}
provides a $b$-superharmonic function $u$ such that $u=v$ almost everywhere.

\emph{Step 3: The Riesz measure.} Since $Dv_j\to Dv$ in $L^{p-1}_{\loc}(Q;\R^n)$,
Lemma~\ref{fieldlem}\ref{f3} gives $b(\cdot,Dv_j)\to b(\cdot,Dv)$ in $L^1_{\loc}(Q;\R^n)$. Passing
to the limit in \eqref{eq:L-eq} and using \ref{L2} we obtain \eqref{eq:riesz}; as $Du=Dv$, the
measure $m$ is the Riesz measure of $u$. Finally, for every $k$ the function $\min\{u,k\}$
coincides almost everywhere with $\min\{v,k\}$ and, by Proposition~\ref{thm:potential}\ref{p-b},
quasi everywhere with the quasi continuous representative of this function. Since $v$ is locally
bounded from below by \ref{su1}, this means that $u=\qc v$ holds quasi everywhere in $Q$, where
$\qc v$ is the function of Lemma~\ref{lem:finite}; it is finite quasi everywhere by
\eqref{eq:lin-trunc} and Lemma~\ref{lem:finite}.

Finally, \ref{su4} is nothing but Proposition~\ref{thm:potential}\ref{p-c}.
\end{proof}

\subsection{Comparison with the homogeneous equation} The next two lemmas provide a comparison estimate between the functions $v_{i,j}$ and solutions to homogeneous equations, and its consequences in terms of decay of the excess.
The comparison estimate rests on the truncation method of \cite{BG89}, and in this form it is used in \cite{Min07,DM11,KMuniv,KMlin}; excess decay estimates of this type are at the core of the approach to potential estimates of \cite{KMuniv,KMguide}.

\begin{lemma}\label{lem:comp}
Assume \textup{(L)} and $m_{i,j}\ge0$. Fix $i$ and denote $v_j:=v_{i,j}$, $m_j:=m_{i,j}$. Let
$B_R\equiv B_R(x_0)\Subset Q$ be a ball and let $h_j\in v_j+W^{1,p}_0(B_R)$ be the weak solution to
$-\dv b(x,Dh_j)=0$ in $B_R$. Then
\begin{equation}\label{eq:comp}
\mint_{B_R}|v_j-h_j|\dx+R\Big(\mint_{B_R}|Dv_j-Dh_j|^s\dx\Big)^{1/s}
\le c\Big(\frac{m_j(B_R)}{R^{n-p}}\Big)^{1/(p-1)}
\end{equation}
holds for every $1\le s<\sstar$, with $c\equiv c(n,p,\nu,s)$.
\end{lemma}

\begin{proof}
The function $h_j$ exists and is unique by Lemma~\ref{energylem}\ref{e1}, applied in the ball
$B_R$. We set $w:=v_j-h_j\in W^{1,p}_0(B_R)$. With $t>0$, the function
$T_t(w)\in W^{1,p}_0(B_R)\cap L^\infty(B_R)$ is an admissible test function in
\eqref{eq:L-eq2} and in the equation of $h_j$. Subtracting the resulting identities and using
$\eqref{bstruc}_2$, we find
\[
\nu\int_{B_R}|DT_t(w)|^p\dx\le\int_{B_R}\big(b(x,Dv_j)-b(x,Dh_j)\big)\cdot DT_t(w)\dx
=\int_{B_R}T_t(\qc w)\di m_j\le t\,m_j(B_R) .
\]
Sobolev's inequality $\|T_t(w)\|_{L^{p^*}(B_R)}\le c(n,p)\|DT_t(w)\|_{L^p(B_R)}$ holds with a constant
which is independent of $R$. We can therefore apply Lemma~\ref{lem:weak}, with $D\equiv B_R$, $c_w\equiv 0$ and $e\equiv m_j(B_R)/\nu$; this yields
\[
\Big(\mint_{B_R}|Dw|^s\dx\Big)^{1/s}\le c\,R^{-n/\sstar}\,m_j(B_R)^{1/(p-1)}
=c\Big(\frac{m_j(B_R)}{R^{n-1}}\Big)^{1/(p-1)} ,
\]
since $n/\sstar=(n-1)/(p-1)$. Multiplying by $R$ gives the bound for the second term in
\eqref{eq:comp}, and then Poincar\'e's inequality
$\mint_{B_R}|w|\dx\le cR\mint_{B_R}|Dw|\dx$ gives the bound for the first.
\end{proof}

With $\overline{B_R}\equiv\overline{B_R(x_0)}\subset Q$ and with $v\equiv v_i$ being a fixed member of the family of limits in \ref{L3}, we set
\begin{equation}\label{eq:PhiD}
\Phi(R):=\mint_{B_R}\big|v-(v)_{B_R}\big|\dx,\qquad
\mathcal M(R):=\Big(\frac{m(\overline{B_R})}{R^{n-p}}\Big)^{1/(p-1)} .
\end{equation}
The use of the closed ball in the definition of $\mathcal M(R)$ allows $m$ to charge the sphere $\partial B_R$.

\begin{lemma}[Excess decay]\label{lem:decay}
Assume \textup{(L)} and $m_{i,j}\ge0$, and let $\overline{B_R(x_0)}\subset Q$. Then
\begin{equation}\label{eq:decay}
\Phi(\sigma R)\le c_1\sigma^\beta\,\Phi(R)+c(\sigma)\,\mathcal M(R),\qquad
R\Big(\mint_{B_{R/2}}|Dv|^s\dx\Big)^{1/s}\le c_2\big[\Phi(R)+\mathcal M(R)\big]
\end{equation}
hold for every $0<\sigma\le1/4$ and every $1\le s<\sstar$, where $\beta\in(0,1)$ is the exponent appearing in Lemma~\ref{lem:local-reg}, $c_1\equiv c_1(\data)$,
$c(\sigma)\equiv c(\data,\sigma)$ and $c_2\equiv c_2(\data,s)$.
\end{lemma}

\begin{proof}
Let $v_j,m_j,h_j$ be as in Lemma~\ref{lem:comp}, and denote by $\Phi_j$ and $\mathcal M_j$ the
quantities defined as in \eqref{eq:PhiD} with $v_j$ in place of $v$ and $m_j(B_R)$ in place of
$m(\overline{B_R})$. Using the elementary inequality
$\Phi_j(\sigma R)\le2\mint_{B_{\sigma R}}|v_j-(h_j)_{B_{\sigma R}}|\dx$, then
\eqref{eq:comp} with $s=1$ and the first inequality in \eqref{eq:hom-est} with
$h_0\equiv (v_j)_{B_R}$, we have
\begin{align*}
\Phi_j(\sigma R)&\le2\mint_{B_{\sigma R}}|v_j-h_j|\dx+2\osc_{B_{\sigma R}}h_j\\
&
\le2\sigma^{-n}\mint_{B_R}|v_j-h_j|\dx+c\sigma^\beta\mint_{B_R}\big|h_j-(v_j)_{B_R}\big|\dx\\
&\le c\sigma^{-n}\mathcal M_j(R)+c\sigma^\beta\Big[\mint_{B_R}|h_j-v_j|\dx+\Phi_j(R)\Big]\\
&
\le c\sigma^\beta\Phi_j(R)+c(\sigma)\mathcal M_j(R) .
\end{align*}
Similarly, by H\"older's inequality, \eqref{eq:comp} and the second inequality in
\eqref{eq:hom-est}, we have
\begin{align*}
R\Big(\mint_{B_{R/2}}|Dv_j|^s\dx\Big)^{1/s}
&\le2^{n/s}R\Big(\mint_{B_R}|Dv_j-Dh_j|^s\dx\Big)^{1/s}+R\Big(\mint_{B_{R/2}}|Dh_j|^p\dx\Big)^{1/p}\\
&\le c\mathcal M_j(R)+c\mint_{B_R}\big|h_j-(v_j)_{B_R}\big|\dx\\ & \le c\big[\mathcal M_j(R)+\Phi_j(R)\big] .
\end{align*}
We finally let $j\to\infty$ in the above displays. By \eqref{eq:L-conv}, $\Phi_j(r)\to\Phi(r)$ for
$r\in\{R,\sigma R\}$ and $Dv_j\to Dv$ in $L^s(B_{R/2};\R^n)$, while
$\limsup_jm_j(B_R)\le\limsup_jm_j(\overline{B_R})\le m(\overline{B_R})$ by
Lemma~\ref{lem:strict}\ref{s4}, so that $\limsup_j\mathcal M_j(R)\le \mathcal M(R)$. This proves
\eqref{eq:decay}.
\end{proof}

\subsection{Record radii}

Fix $x_0\in Q$. A radius $R_0>0$ is called \emph{admissible} (for $x_0$) if
$\overline{B_{3R_0}(x_0)}\subset Q$. Given an admissible radius $R_0$ and numbers $\varkappa>n-p$,
$0<\theta<1/4$, we set
\[
R_k:=\theta^kR_0,\qquad k \in \N\cup\{0\} .
\]
A \emph{record radius} is a radius $r=R_k$, with $k\ge1$, at which the density ratio
$\varrho\mapsto\varrho^{-\varkappa}m(\overline{B_\varrho(x_0)})$ strictly exceeds its values at all the
preceding radii, i.e.,
\begin{equation}\label{eq:record}
R_k^{-\varkappa}\,m\big(\overline{B_{R_k}(x_0)}\big)>R_l^{-\varkappa}\,m\big(\overline{B_{R_l}(x_0)}
\big)\qquad\text{holds for all } 0\le l<k .
\end{equation}
The record radii depend only on $m$, on the center $x_0$ and on the grid $\{R_k\}$, and not on the
functions $v_i$.

\begin{lemma}[Common radii]\label{radilem}
Assume \textup{(L)}, $m_{i,j}\ge0$ for all $i,j$, and that $m$ is carried by a polar set. There exist numbers
$\varkappa>n-p$ and $\theta\in(0,1/4)$, both depending only on $\data$, such that for
$m$-almost every $x_0\in Q$ and for every admissible radius $R_0$ the following hold.
\begin{enumerate}[label=\textup{(\roman*)}]
\item\label{r1} There exist infinitely many record radii, and
$r^{-\varkappa}m(\overline{B_r(x_0)})\to\infty$ as $r\to0$ along the record radii.
\item\label{r2} For every $1<q<n/(n-1)$ there exists a constant $c\equiv c(\data,q)$ such that all
sufficiently small record radii $r$ satisfy
\begin{equation}\label{eq:record-est}
\max_{1\le i\le I}\Big(\mint_{B_{2r}(x_0)}|b(x,Dv_i)|^q\dx\Big)^{1/q}\le
c\,\frac{m(\overline{B_r(x_0)})}{r^{n-1}},\qquad
m\big(\overline{B_{2r}(x_0)}\big)\le\theta^{-\varkappa}\,m\big(\overline{B_r(x_0)}\big) .
\end{equation}
\end{enumerate}
\end{lemma}

\begin{proof}
With $\beta$ and $c_1$ being the constants appearing in \eqref{eq:decay}, we set
\begin{equation}\label{eq:gamma-kappa}
\gamma:=\frac\beta2,\qquad\varkappa:=n-p+(p-1)\gamma ,
\end{equation}
and fix $\theta\in(0,1/4)$ so small that $c_1\theta^{\beta-\gamma}=c_1\theta^\gamma\le1/2$. This fixes $\varkappa$ and $\theta$ as quantities depending only on $\data$. The rest of the proof goes in four steps.

\emph{Step 1: Divergence of the Wolff potential.} Let $u_1$ be the $b$-superharmonic
representative of $v_1$ given by Lemma~\ref{lem:super}. Since $m=m_c$, Lemma~\ref{lem:super}\ref{su4} gives that $u_1=+\infty$ holds $m$-almost everywhere. We fix a point $x_0\in Q$ such that $u_1(x_0)=+\infty$ and an
admissible radius $R_0$, and write $B_\varrho\equiv B_\varrho(x_0)$ for $\varrho>0$. By lower semicontinuity, $u_1$ is bounded from below on
the compact set $\overline{B_{3R_0}}\subset Q$, so that $u_1+\tilde c$ is nonnegative and
$b$-superharmonic in $B_{3R_0}$ for a suitable constant $\tilde c$; its Riesz measure is $m$. The upper bound in
\eqref{eq:wolff} gives
\[
+\infty=u_1(x_0)+\tilde c\le c_W\Big(\inf_{B_{R_0}}(u_1+\tilde c)+W^m(x_0,2R_0)\Big) .
\]
The infimum in the above display is finite as $u_1$ is finite almost everywhere, and therefore $W^m(x_0,2R_0)=\infty$. As the
contribution of the radii $\varrho\in(R_0,2R_0)$ to the Wolff potential is finite, we conclude with
\begin{equation}\label{eq:wolff-div}
\int_0^{R_0}\Big(\frac{m(B_\varrho)}{\varrho^{n-p}}\Big)^{1/(p-1)}\frac{{\rm d}\varrho}{\varrho}=\infty .
\end{equation}

\emph{Step 2: Existence of records.} We claim that
\eqn{supinf}
$$\sup_{k\ge0}R_k^{-\varkappa}m(\overline{B_{R_k}})=\infty\,.$$ Indeed, assume by contradiction that
$R_k^{-\varkappa}m(\overline{B_{R_k}})\le\Theta<\infty$ holds for all $k\geq 0$. Then, for $\varrho\in(R_{k+1},R_k]$ we have
\[
\frac{m(B_\varrho)}{\varrho^{n-p}}\le\frac{m(\overline{B_{R_k}})}{R_{k+1}^{n-p}}
\le\Theta\,\theta^{p-n}R_k^{\varkappa-(n-p)}\stackrel{\eqref{eq:gamma-kappa}}{=}\Theta\,\theta^{p-n}R_k^{(p-1)\gamma} ,
\]
and since $\int_{R_{k+1}}^{R_k}{\rm d}\varrho/\varrho=\log(1/\theta)$, the integral in \eqref{eq:wolff-div} would be
bounded by
\[
\big(\Theta\,\theta^{p-n}\big)^{1/(p-1)}\log(1/\theta)\sum_{k\ge0}R_k^\gamma<\infty ,
\]
which is a contradiction. Since the supremum in \rif{supinf} is infinite and it is not attained, the set of indices $k\ge1$
satisfying \eqref{eq:record} is infinite, and the values $R_k^{-\varkappa}m(\overline{B_{R_k}})$
along these indices are increasing and unbounded. This proves \ref{r1}.

\emph{Step 3: The oscillation at a record radius.} Fix $i \in \{1,\ldots,I\}$, write $v\equiv v_i$, and let $\Phi(\cdot)$, $\mathcal M(\cdot)$ be
as in \eqref{eq:PhiD}, with center $x_0$. Let $r=R_k$ be a record radius. By \eqref{eq:record} and
\eqref{eq:gamma-kappa}, for every $0\le l\le k$ we have
\begin{equation}\label{eq:D-record}
\mathcal M(R_{l})=\Big(R_{l}^{\,\varkappa-(n-p)}\,R_{l}^{-\varkappa}m(\overline{B_{R_{l}}})\Big)^{1/(p-1)}
\le R_{l}^{\gamma}\big(r^{-\varkappa}m(\overline{B_r})\big)^{1/(p-1)}
=\Big(\frac{R_{l}}{r}\Big)^{\gamma}\mathcal M(r) .
\end{equation}
We iterate the first inequality in \eqref{eq:decay}, with $\sigma\equiv\theta$, on the balls
$B_{R_0}\supset B_{R_1}\supset\dots\supset B_{R_{k-1}}$; this yields
\[
\Phi(R_{k-1})\le(c_1\theta^\beta)^{k-1}\Phi(R_0)+c(\theta)\sum_{l=0}^{k-2}(c_1\theta^\beta)^l
\mathcal M(R_{k-2-l}) .
\]
By \eqref{eq:D-record} we have $\mathcal M(R_{k-2-l})\le\theta^{-(l+2)\gamma}\mathcal M(r)$, and the choice of $\theta$
gives
\[
\sum_{l=0}^{k-2}(c_1\theta^\beta)^l\mathcal M(R_{k-2-l})\le\theta^{-2\gamma}\mathcal M(r)\sum_{l\ge0}
(c_1\theta^{\beta-\gamma})^l\le2\theta^{-2\gamma}\mathcal M(r) ,
\]
as well as $(c_1\theta^\beta)^{k-1}\le\theta^{\gamma(k-1)}=(R_{k-1}/R_0)^\gamma=(r/(\theta R_0))^
\gamma$. Merging the content of the last two displays, we obtain
\begin{equation}\label{eq:Phi-record}
\Phi(R_{k-1})\le\Big(\frac{r}{\theta R_0}\Big)^{\gamma}\Phi(R_0)+c_3\,\mathcal M(r),\qquad
c_3\equiv c_3(\data) .
\end{equation}
Now, observe that $r^{-\gamma}\mathcal M(r)=(r^{-\varkappa}m(\overline{B_r}))^{1/(p-1)}\to\infty$ along the record radii
by \ref{r1}, whereas $(\theta R_0)^{-\gamma}\Phi(R_0)$ is a fixed number. Therefore the first term on
the right-hand side of \eqref{eq:Phi-record} does not exceed $\mathcal M(r)$ for all sufficiently small record radii
$($depending on $v)$, and for those we have
\begin{equation}\label{eq:Phi-record2}
\Phi(R_{k-1})\le(1+c_3)\,\mathcal M(r) .
\end{equation}
Note that this holds even when $\mathcal M(r)\to0$.

\emph{Step 4: Conclusion.} Let $1<q<n/(n-1)$ and $s:=(p-1)q\in(p-1,\sstar)$. With $r=R_k$ being a record radius
satisfying \eqref{eq:Phi-record2}, we apply the second inequality in \eqref{eq:decay} at
the radius $R_{k-1}=r/\theta$. Since $\mathcal M(R_{k-1})\le\theta^{-\gamma}\mathcal M(r)$ by \eqref{eq:D-record}, we obtain
\[
\frac r\theta\Big(\mint_{B_{r/(2\theta)}}|Dv|^s\dx\Big)^{1/s}\le c_2\big(1+c_3+\theta^{-\gamma}
\big)\mathcal M(r) .
\]
As $\theta<1/4$ we have $B_{2r}\subset B_{r/(2\theta)}$, and therefore
\[
\Big(\mint_{B_{2r}}|Dv|^s\dx\Big)^{1/s}\le c\,\frac{\mathcal M(r)}{r}
\]
holds with $c\equiv c(\data,q)$. Raising to the power $p-1$ and using
$\eqref{bstruc}_1$, we find
\[
\Big(\mint_{B_{2r}}|b(x,Dv)|^q\dx\Big)^{1/q}\le\Lambda\Big(\mint_{B_{2r}}|Dv|^s\dx\Big)^{(p-1)/s}
\le c\Big(\frac{\mathcal M(r)}{r}\Big)^{p-1}=c\,\frac{m(\overline{B_r})}{r^{n-1}} .
\]
This holds for all sufficiently small record radii; taking the smallest of the finitely many
thresholds corresponding to $v_1,\dots,v_I$ we obtain the first bound in \eqref{eq:record-est} for
the whole family. Finally, at every record radius $r=R_k$, the record property \eqref{eq:record} used with respect to the preceding
radius $R_{k-1}$, and the inequality $2r\le r/\theta$, give
\[
m(\overline{B_{2r}})\le m(\overline{B_{R_{k-1}}})\le\Big(\frac{R_{k-1}}{r}\Big)^{\varkappa}
m(\overline{B_r})=\theta^{-\varkappa}m(\overline{B_r}) .
\]
As the set of points $x_0$ excluded in Step~1 is $m$-negligible, the proof is complete.
\end{proof}

\section{Comparison at the concentrated measure}\label{ratiosec}
We keep the standing assumptions \textup{(L)} from Section~\ref{fluxsec}. In addition, from now
on $b=A+E$ is a \emph{centered field with recession rate} in $Q$ in the sense of Definition
\ref{def:centered}, that is, \eqref{bstruc}, \eqref{hom} $($for $A(\cdot))$ and
\eqref{eq:bAE} $($for $E(\cdot))$ hold for a.e.\ $x\in Q$. In order to shorten the formulas, in
this section we shall suppress the dependence on the space variable of the vector fields in the
integrands and write, for instance, $b(\xi)$ in place of $b(x,\xi(x))$.

\subsection{The renormalized identities for the limits} The limits $v_i$ in \ref{L3} satisfy local renormalized identities, that we derive from Proposition \ref{thm:potential}.

\begin{lemma}\label{lem:cv-local}
Assume \textup{(L)} and $m_{i,j}\ge0$ for all $i,j$. Fix $i$, denote $v\equiv v_i$ and let
$m=m_d+m_c$ be the capacitary decomposition of $m$.
\begin{enumerate}[label=\textup{(\roman*)}]
\item\label{cv1} For every Lipschitz function $\phi$ with compact support in $Q$ and every
Lipschitz function $h\colon\R\to\R$ whose derivative has compact support, it holds that
\begin{equation}\label{cvcv-local-1}
\int_Q h'(v)\phi\,b(Dv)\cdot Dv\dx+\int_Q h(v)\,b(Dv)\cdot D\phi\dx
=\int_Q h(\qc v)\phi\di m_d+h(+\infty)\int_Q\phi\di m_c .
\end{equation}
In particular, taking $h\equiv1$ yields $\int_Q b(Dv)\cdot D\phi\dx=\int_Q\phi\di m$.
\item\label{cv2} For every $f\in\Lipc$ and every $\psi\in W^{1,p}(Q)\cap L^\infty(Q)$ with compact
support in $Q$, it holds that
\begin{equation}\label{cvcv-local-2}
\int_Q b(Dv)\cdot D\big(f(v)\psi\big)\dx=\int_Q f(\qc v)\,\qc\psi\di m_d .
\end{equation}
\end{enumerate}
\end{lemma}

\begin{proof}
By Lemma~\ref{lem:super}, $v$ has a $b$-superharmonic representative $u$ with Riesz measure $m$,
and $u=\qc v$ holds quasi everywhere. When $\phi\in C_c^\infty(Q)$, \eqref{cvcv-local-1} is
therefore nothing but \eqref{eq:KKT}. Recall from \eqref{eq:lin-trunc} that
$Dv\in L^p(K\cap\{|v|\le k\})$ for every compact set $K\subset Q$ and every $k>0$, so that
$h'(v)\,b(Dv)\cdot Dv\in L^1_{\loc}(Q)$ and $f(v)\,b(Dv)\in L^{p'}_{\loc}(Q;\R^n)$, while
$b(Dv)\in L^1_{\loc}(Q;\R^n)$ by \rif{eq:L-conv}. In the following $\{\rho_\delta\}_{\delta>0}$
denotes a family of standard mollifiers.

As for \ref{cv1}, let $\phi$ be a Lipschitz function with compact support in $Q$ and let
$\phi_k:=\phi*\rho_{1/k}$ be its mollifications. For $k$ large they are supported in a fixed
compact subset of $Q$, they converge to $\phi$ uniformly, and $D\phi_k\to D\phi$ almost
everywhere with $|D\phi_k|\le\|D\phi\|_{L^\infty}$. By dominated convergence both integrals on
the left-hand side of \eqref{cvcv-local-1}, written for $\phi_k$, converge to the corresponding
integrals for $\phi$, and the same holds for the integrals on the right-hand side by uniform
convergence.

As for \ref{cv2}, let $\psi_k:=\psi*\rho_{1/k}$. For $k$ large, $\psi_k\in C_c^\infty(Q)$ is
supported in a fixed compact set $K\subset Q$, $|\psi_k|\le\|\psi\|_{L^\infty}$, and
$\psi_k\to\psi$ in $W^{1,p}(Q)$; passing to a subsequence, $\psi_k\to\psi$ almost everywhere and
$\psi_k\to\qc\psi$ quasi everywhere by Lemma~\ref{lem:qc}\ref{q3}. We apply
\eqref{cvcv-local-1} with $h\equiv f$ and $\phi\equiv\psi_k$; since $f(+\infty)=0$ this gives
\[
\int_Q f'(v)\psi_k\,b(Dv)\cdot Dv\dx+\int_Q f(v)\,b(Dv)\cdot D\psi_k\dx
=\int_Q f(\qc v)\psi_k\di m_d .
\]
As $k\to\infty$, the first integral converges by dominated convergence, the second one since
$f(v)b(Dv)\in L^{p'}(K;\R^n)$ and $D\psi_k\to D\psi$ in $L^p(Q;\R^n)$, and the right-hand side
converges again by dominated convergence, as $m_d$ does not charge polar sets and
$m_d(K)<\infty$. Since $D(f(v)\psi)=f'(v)\psi Dv+f(v)D\psi$, the limit identity is exactly
\eqref{cvcv-local-2}.
\end{proof}

\subsection{The sum and the ratio of two solutions}\label{sratiosec-setup}

Assume \textup{(L)} with $I\ge2$ and $m_{i,j}\ge0$, and consider the two limits $v_1,v_2$. Let
$u_1,u_2$ be their $b$-superharmonic representatives provided by Lemma~\ref{lem:super}. We fix an
open set $Q'\Subset Q$. By lower semicontinuity $u_1$ and $u_2$ are bounded from below on
$\overline{Q'}$, and we can choose a constant $c_*$ such that $u_i+c_*\ge1$ holds on $\overline{Q'}$
for $i\in \{1,2\}$. We then set
\begin{equation}\label{eq:UVS}
U:=v_1+c_*,\qquad V:=v_2+c_*,\qquad S:=U+V,\qquad t:=\frac US ,
\end{equation}
so that $U,V\ge1$, $S\ge2$ and $0<t<1$ hold almost everywhere in $Q'$, and
\begin{equation}\label{eq:xi-zeta}
\xi:=DU=Dv_1,\qquad\zeta:=DV=Dv_2,\qquad\cG:=|\xi|+|\zeta|,\qquad Z:=(1-t)\xi-t\zeta .
\end{equation}
With $N\ge1$ we define the \emph{band of the sum}
\[
D_N:=\{x\in Q' \, \colon \,  N<S(x)<2N\} .
\]
Note that a common shift does not change the gradients, and that $U-V=v_1-v_2$.

\begin{lemma}\label{lem:setup}
In the above setting the following hold.
\begin{enumerate}[label=\textup{(\roman*)}]
\item\label{st1} For every compact set $K\subset Q'$ there exists a constant $C_K$ such that
\begin{equation}\label{eq:G-bound}
\int_{K\cap\{S<2H\}}\cG^p\dx\le C_K\,H\qquad\text{holds for all } H\ge1 .
\end{equation}
\item\label{st2} $t\in W^{1,s}_{\loc}(Q')$ for every $1\le s<\sstar$, and $S\,Dt=Z$ holds almost
everywhere in $Q'$.
\item\label{st3} Let $N\ge1$, let $\eta$ be a Lipschitz function with compact support in $Q'$, and
let $\ell\colon[0,1]\to\R$ and $\Theta\colon\R\to\R$ be Lipschitz functions. Then
\[
\psi:=\eta\,\chi_N(S)\,\ell(t)\,\Theta(U-V)
\]
belongs to $W^{1,p}(Q')\cap L^\infty(Q')$, has compact support in $Q'$, and
\begin{equation}\label{eq:Dpsi}
\begin{aligned}
D\psi&=\chi_N(S)\ell(t)\Theta(U-V)\,D\eta-\frac1N\one_{D_N}\eta \ell(t)\Theta(U-V)\,DS\\
&\quad+\eta\chi_N(S)\Big[\ell'(t)\Theta(U-V)\frac ZS+\ell(t)\Theta'(U-V)(\xi-\zeta)\Big] .
\end{aligned}
\end{equation}
Moreover, if $m$ is carried by a polar set, then
\begin{equation}\label{eq:test-UV}
\int_{Q'}b(\xi)\cdot D\psi\dx=0\qquad\text{and}\qquad\int_{Q'}b(\zeta)\cdot D\psi\dx=0 .
\end{equation}
\end{enumerate}
\end{lemma}

\begin{proof}
As for \ref{st1}, on $\{S<2H\}$ we have $1\le U<2H$, and therefore $|v_1|\le2H+|c_*|$. Using
\eqref{eq:lin-trunc}, we then find
\[
\int_{K\cap\{S<2H\}}|\xi|^p\dx\le\int_K|DT_{2H+|c_*|}(v_1)|^p\dx\le C_K(2H+|c_*|)\le \tilde C_KH
\]
for $H\ge1$; the same holds for $\zeta$, and \rif{eq:G-bound} follows.

As for \ref{st2}, the function $F(\alpha,\beta):=\alpha/(\alpha+\beta)$ is of class $C^1$ on the
convex open set $(1/2,\infty)^2$, with $|DF|\le(\alpha+\beta)^{-1}\le1$. By
Lemma~\ref{lem:chain}\ref{c3}, $t=F(U,V)\in W^{1,s}_{\loc}(Q')$ and
\[
Dt=\frac{V\xi-U\zeta}{S^2}=\frac{(1-t)\xi-t\zeta}{S}=\frac ZS .
\]

We finally come to \ref{st3}. We set $U_N:=\min\{U,2N\}$, $V_N:=\min\{V,2N\}$, $S_N:=U_N+V_N$ and
$t_N:=U_N/S_N$. By Lemma~\ref{lem:super}, $U_N,V_N\in W^{1,p}_{\loc}(Q')$, and they take values in
$[1,2N]$; therefore $S_N$, $t_N$ and
\[
\psi_N:=\eta\,\chi_N(S_N)\,\ell(t_N)\,\Theta(U_N-V_N)
\]
belong to $W^{1,p}(Q')\cap L^\infty(Q')$ by Lemma~\ref{lem:chain}\ref{c3}-\ref{c4}, and $\psi_N$
has compact support in $Q'$. We claim that $\psi_N=\psi$ holds almost everywhere. Indeed, on the
set $\{U<2N\}\cap\{V<2N\}$ we have $S_N=S$, $t_N=t$ and $U_N-V_N=U-V$. On its complement one of
the two functions is at least $2N$ and the other one is at least $1$, so that both $S_N\ge2N+1$
and $S\ge2N+1$ hold, and $\chi_N(S_N)=0=\chi_N(S)$. This proves the claim. Formula
\eqref{eq:Dpsi} now follows from the chain rule on $\{U<2N\}\cap\{V<2N\}$, where
$\chi_N'(S)=-\frac1N\one_{\{N<S<2N\}}$, and from the fact that $D\psi=0$ almost everywhere on
the complement, where $\psi=0$ and the right-hand side of \eqref{eq:Dpsi} vanishes as well.

Finally, let $m$ be carried by a polar set, so that $m_d=0$. Choose $f\in\Lipc$ such that $f=1$
on $[1-c_*,2N-c_*]$. Where $\psi\ne0$ we have $S<2N$, and therefore $1\le U<2N$ and $f(v_1)=1$. Thus
$f(v_1)\psi=\psi$ holds almost everywhere, and therefore as Sobolev functions. Applying
\eqref{cvcv-local-2} with $v\equiv v_1$ gives the first identity in \eqref{eq:test-UV}. The
second one is proved in the same way.
\end{proof}

\subsection{The ratio identity}

The idea of exploiting the homogeneity of the operator via the ratio of two positive solutions is reminiscent of classical uniqueness arguments for $p$-Laplacean type equations, see for instance \cite{An,DS,Lq90}.

With $t_0\in[0,1]$ we define the functions of $\tau\in[0,1]$
\begin{equation}\label{eq:gh}
g_{t_0}(\tau):=\int_{t_0}^\tau(1-s)^{p-1}\di s,\qquad h_{t_0}(\tau):=-\int_{t_0}^\tau s^{p-1}\di s,\qquad
j_{t_0}(\tau):=\tau^{p-1}g_{t_0}(\tau)+(1-\tau)^{p-1}h_{t_0}(\tau) ,
\end{equation}
and, almost everywhere in $Q'$,
\begin{equation}\label{eq:Je}
J_{t_0}:=g_{t_0}(t)\,b(\xi)+h_{t_0}(t)\,b(\zeta),\qquad
e_b:=\frac1S\Big[(1-t)^{p-1}b(\xi)-t^{p-1}b(\zeta)\Big]\cdot Z .
\end{equation}

\begin{lemma}[Properties of $j_{t_0}$]\label{lem:jc}
For all $t_0,\tau\in[0,1]$ the following hold:
\begin{enumerate}[label=\textup{(\roman*)}]
\item\label{j1} $|g_{t_0}(\tau)|\le|\tau-t_0|$, $|h_{t_0}(\tau)|\le|\tau-t_0|$;
\item\label{j2} $j_{t_0}(\tau)\ge0$, and $j_{t_0}(\tau)=0$ if and only if $\tau=t_0$;
\item\label{j3} $p\,j_{t_0}(\tau)=\tau^{p-1}(1-t_0)^p+(1-\tau)^{p-1}t_0^p-\tau^{p-1}(1-\tau)^{p-1}$, and
consequently
\begin{equation}\label{eq:j-diff}
p\,\big[j_{t_0}(\tau)-j_{1/2}(\tau)\big]=\tau^{p-1}\big[(1-t_0)^p-2^{-p}\big]+(1-\tau)^{p-1}\big[t_0^p-
2^{-p}\big] .
\end{equation}
\end{enumerate}
\end{lemma}

\begin{proof}
The inequalities in \ref{j1} are obvious. As for \ref{j2}, by definition we have
\[
j_{t_0}(\tau)=\int_{t_0}^\tau\Big[\tau^{p-1}(1-s)^{p-1}-(1-\tau)^{p-1}s^{p-1}\Big]\di s ,
\]
and the integrand has the same sign of $\tau(1-s)-(1-\tau)s=\tau-s$. If $\tau>t_0$, the integrand
is positive on $(t_0,\tau)$; if $\tau<t_0$, it is negative on $(\tau,t_0)$ and the orientation of the
integral is reversed. In both cases it is $j_{t_0}(\tau)>0$. As for \ref{j3}, we have
$p\,g_{t_0}(\tau)=(1-t_0)^p-(1-\tau)^p$ and $p\,h_{t_0}(\tau)=t_0^p-\tau^p$, so that
\[
p\,j_{t_0}(\tau)=\tau^{p-1}(1-t_0)^p+(1-\tau)^{p-1}t_0^p-\tau^{p-1}(1-\tau)^{p-1}\big[(1-\tau)+\tau\big] ,
\]
and \eqref{eq:j-diff} follows by subtracting the same formula with $t_0=1/2$.
\end{proof}

\begin{lemma}[Ratio identity]\label{lem:ratio-id}
Assume \textup{(L)} with $I\ge2$, $m_{i,j}\ge0$, and that $m$ is carried by a polar set. Then
\begin{equation}\label{eq:ratio-id}
\int_{Q'}\eta\,\chi_N(S)\,e_b\dx+\int_{Q'}\chi_N(S)\,J_{t_0}\cdot D\eta\dx
=\frac1N\int_{D_N}\eta\,J_{t_0}\cdot DS\dx
\end{equation}
holds for every $N\ge1$, every $t_0\in[0,1]$ and every Lipschitz function $\eta$ with compact support in $Q'$. Moreover, almost everywhere in $Q'$, it holds that
\begin{equation}\label{eq:eb-lower}
e_b\ge\frac{\nu\,|Z|^p}{2S}-\frac{c}{S}\Big(|E(\xi)|^{p'}+|E(\zeta)|^{p'}\Big),\qquad
|J_{t_0}|\le|t-t_0|\big(|b(\xi)|+|b(\zeta)|\big)\le\Lambda\,\cG^{p-1} ,
\end{equation}
with $c\equiv c(p,\nu)$.
\end{lemma}

\begin{proof}
We apply \eqref{eq:test-UV} with $\Theta\equiv1$: the first identity with the choice
$\ell\equiv g_{t_0}$, and the second one with the choice $\ell\equiv h_{t_0}$. Since
$g_{t_0}'(t)=(1-t)^{p-1}$ and $h_{t_0}'(t)=-t^{p-1}$, formula \eqref{eq:Dpsi} gives
\begin{align*}
0&=\int_{Q'}\chi_N(S)g_{t_0}(t)\,b(\xi)\cdot D\eta\dx-\frac1N\int_{D_N}\eta\,g_{t_0}(t)\,b(\xi)\cdot DS\dx
+\int_{Q'}\eta\chi_N(S)(1-t)^{p-1}\,b(\xi)\cdot\frac ZS\dx ,\\
0&=\int_{Q'}\chi_N(S)h_{t_0}(t)\,b(\zeta)\cdot D\eta\dx-\frac1N\int_{D_N}\eta\,h_{t_0}(t)\,b(\zeta)\cdot DS\dx
-\int_{Q'}\eta\chi_N(S)\,t^{p-1}\,b(\zeta)\cdot\frac ZS\dx .
\end{align*}
All the integrands appearing in the above display are integrable: indeed, on the support of
$\chi_N(S)$ we have $S<2N$, and $\cG\in L^p(K\cap\{S<2N\})$ for every compact set $K\subset Q'$ by
\eqref{eq:G-bound}, while $|b(\xi)|+|b(\zeta)|\le\Lambda\cG^{p-1}$ and $|Z|\le\cG$. Adding the two
identities gives \eqref{eq:ratio-id}.

The bound for $J_{t_0}$ in \rif{eq:eb-lower} follows from Lemma~\ref{lem:jc}\ref{j1} and
$\eqref{bstruc}_1$. To prove the lower bound for $e_b$ we write $b=A+E$ and use the homogeneity
of $A(\cdot)$ in $\eqref{hom}_2$, that gives
\[
(1-t)^{p-1}A(\xi)-t^{p-1}A(\zeta)=A\big((1-t)\xi\big)-A\big(t\zeta\big),\qquad
(1-t)\xi-t\zeta=Z .
\]
The strong monotonicity of $A(\cdot)$ in $\eqref{hom}_1$ then implies
\begin{equation}\label{eq:key-mono}
\Big[(1-t)^{p-1}A(\xi)-t^{p-1}A(\zeta)\Big]\cdot Z\ge\nu\,|Z|^p .
\end{equation}
As for the remainder, Young's inequality gives
\[
\Big|\big[(1-t)^{p-1}E(\xi)-t^{p-1}E(\zeta)\big]\cdot Z\Big|\le\big(|E(\xi)|+|E(\zeta)|\big)|Z|
\le\frac\nu2|Z|^p+c\big(|E(\xi)|^{p'}+|E(\zeta)|^{p'}\big) .
\]
Connecting the content of the last two displays and dividing by $S$, we obtain the first inequality in \eqref{eq:eb-lower}.
\end{proof}

\begin{lemma}[Weighted energy of the ratio]\label{lem:integr}
Under the assumptions of Lemma~\ref{lem:ratio-id}, the functions
\[
\frac{|E(\xi)|^{p'}+|E(\zeta)|^{p'}}{S},\qquad e_b,\qquad\frac{|Z|^p}{S}=S^{p-1}|Dt|^p
\]
belong to $L^1_{\loc}(Q')$. In particular, $t\in W^{1,p}_{\loc}(Q')$, and
\begin{equation}\label{eq:band-small}
\lim_{N\to\infty}\frac1N\int_{K\cap D_N}\Big(|Z|^p+|E(\xi)|^{p'}+|E(\zeta)|^{p'}\Big)\dx=0
\end{equation}
holds for every compact set $K\subset Q'$.
\end{lemma}

\begin{proof}
\emph{Step 1: The remainder.} Let $K\subset Q'$ be a compact set, $H\ge1$ and
$z\in\{\xi,\zeta\}$. We split according to the size of $|z|$. Where $|z|\le H^{1/(2p)}$,
Lemma~\ref{fieldlem}\ref{f4} gives $|E(z)|^{p'}\le(2\Lambda)^{p'}|z|^p\le cH^{1/2}$. Where
$|z|>H^{1/(2p)}\ge1$, the recession bound in \eqref{eq:bAE} and the monotonicity of
$\omega(\cdot)$ give
\[
|E(z)|\le\Lambda+|z|^{p-1}\omega\big(H^{1/(2p)}\big),\qquad\text{and therefore}\qquad
|E(z)|^{p'}\le c+c\,\omega\big(H^{1/(2p)}\big)^{p'}|z|^p .
\]
On the dyadic band $\{H\le S<2H\}$ we have $1/S\le1/H$, and \eqref{eq:G-bound} yields
\begin{equation}\label{eq:dyadic}
\int_{K\cap\{H\le S<2H\}}\frac{|E(\xi)|^{p'}+|E(\zeta)|^{p'}}{S}\dx\le
C_K\Big[H^{-1/2}+H^{-1}+\omega\big(H^{1/(2p)}\big)^{p'}\Big] .
\end{equation}
Since $S\ge2$, the bands corresponding to the choices $H=2^i$, $i\ge1$, cover $K$, and the
right-hand side of \eqref{eq:dyadic} is summable over these values by \eqref{eq:omega-sum}.
Therefore $(|E(\xi)|^{p'}+|E(\zeta)|^{p'})/S\in L^1(K)$.

\emph{Step 2: The energy.} We fix $t_0=1/2$ and choose $\eta\in C_c^\infty(Q')$ such that
$0\le\eta\le1$ and $\eta=1$ on $K$; let $K':=\supp\eta$. By \eqref{eq:eb-lower} and
\eqref{eq:G-bound}, the two terms of \eqref{eq:ratio-id} not containing $e_b$ are bounded
independently of $N$, that is
\begin{align*}
\Big|\int_{Q'}\chi_N(S)J_{t_0}\cdot D\eta\dx\Big|&\le\Lambda\|D\eta\|_{L^\infty}\int_{K'}\cG^{p-1}\dx,\\
\Big|\frac1N\int_{D_N}\eta J_{t_0}\cdot DS\dx\Big|&\le\frac\Lambda N\int_{K'\cap\{S<2N\}}\cG^p\dx\le
\Lambda C_{K'} ,
\end{align*}
where $\cG^{p-1}\in L^1(K')$ since $p-1<\sstar$. With $c$ being the constant appearing in
\eqref{eq:eb-lower}, we set
\[\bar e_b:=e_b+\frac{c}{S}\Big(|E(\xi)|^{p'}+|E(\zeta)|^{p'}\Big)\ge\frac{\nu|Z|^p}{2S}\ge0\,.\] By
\eqref{eq:ratio-id}, the content of the last display and Step~1, applied to $K'$, we have
\[
\int_{Q'}\eta\,\chi_N(S)\,\bar e_b\dx\le \tilde c\qquad\text{for all } N\ge1 ,
\]
with $\tilde c$ being independent of $N$. Since $\chi_N(S)\uparrow1$ almost everywhere as
$N\to\infty$, monotone convergence gives $\int_K\bar e_b\dx\le \tilde c$. Therefore
$|Z|^p/S\in L^1(K)$ and, by Step~1 again, $e_b\in L^1(K)$. As $S\ge2$ and $SDt=Z$, we get
$|Dt|^p\le2^{1-p}|Z|^p/S\in L^1(K)$, so that $t\in W^{1,p}_{\loc}(Q')$.

\emph{Step 3: Proof of \eqref{eq:band-small}.} On $D_N$ we have $1/N<2/S$. Therefore the quantity in \eqref{eq:band-small} does not exceed
\[
2\int_{K\cap\{S>N\}}\frac{|Z|^p+|E(\xi)|^{p'}+|E(\zeta)|^{p'}}{S}\dx ,
\]
which tends to zero as $N\to\infty$ by dominated convergence, since the integrand belongs to
$L^1(K)$ by Steps 1 and 2, and $S$ is finite almost everywhere.
\end{proof}

\subsection{Concentration of the ratio}

With $N\ge1$ we define the positive Radon measure $\Pi_N$ on $Q'\times[0,1]$ by
\begin{equation}\label{eq:PiN}
\int_{Q'\times[0,1]}\varphi\di\Pi_N:=\frac1N\int_{D_N}\varphi\big(x,t(x)\big)\,A(x,DS)\cdot DS\dx,\qquad
\varphi\in C_c(Q'\times[0,1]) .
\end{equation}
This measure records the normalized energy of the sum on the band $D_N$, together with the value
of the ratio $t=U/S$. We denote by $\tau$ the variable in $[0,1]$ and by $\pi(x,\tau):=x$ the
projection onto $Q'$. The main result of this section is the following:

\begin{proposition}[Concentration of the ratio]\label{ratiop}
Assume \textup{(L)} with $I\ge2$, where $b=A+E$ is a centered field with recession rate. Assume
that $m_{i,j}\ge0$ holds for all $i,j$ and that $m$ is carried by a polar set. Let $Q'\Subset Q$ be an open set
and let $U,V,S,t,D_N$ be as in Subsection~\ref{sratiosec-setup}. Then
\begin{equation}\label{eq:Pi-limit}
\Pi_N\;\wto\;2^{p-1}\,(m\mres Q')\otimes\delta_{1/2}\qquad\text{vaguely on } Q'\times[0,1]
\ \text{ as } N\to\infty ,
\end{equation}
and
\begin{equation}\label{eq:grad-diff}
\lim_{N\to\infty}\frac1N\int_{K\cap D_N}|DU-DV|^p\dx=0
\end{equation}
holds for every compact set $K\subset Q'$.
\end{proposition}

\begin{proof}
In the following we shall denote by $m$ also the restriction $m\mres Q'$. The proof goes in six steps.

\emph{Step 1: Compactness.} By $\eqref{hom}_1$ and Lemma~\ref{fieldlem}\ref{f4}, we have
$0\le A(DS)\cdot DS\le\Lambda|DS|^p\le\Lambda\cG^p$. Therefore, by \eqref{eq:G-bound}, for every
compact set $K\subset Q'$ we find
\[
\Pi_N(K\times[0,1])\le\frac\Lambda N\int_{K\cap\{S<2N\}}\cG^p\dx\le\Lambda C_K .
\]
Thus every sequence $N_k\to\infty$ has a subsequence along which $\Pi_{N_k}$ converges vaguely on
$Q'\times[0,1]$ to a positive Radon measure $\Pi$. It is then sufficient to prove that every such limit is
$2^{p-1}m\otimes\delta_{1/2}$. We fix such a subsequence, not relabelled, and its limit $\Pi$.

\emph{Step 2: Replacement of the fluxes on the bands.} We claim that
\begin{equation}\label{eq:replace}
\begin{aligned}
&\lim_{N\to\infty}\frac1N\int_{D_N}\vartheta_N\Big[b(\xi)-t^{p-1}A(DS)\Big]\cdot DS\dx=0,\\
&\lim_{N\to\infty}\frac1N\int_{D_N}\vartheta_N\Big[b(\zeta)-(1-t)^{p-1}A(DS)\Big]\cdot DS\dx=0
\end{aligned}
\end{equation}
hold for every compact set
$K\subset Q'$ and all measurable functions $\vartheta_N$ such that $|\vartheta_N|\le\one_K$. Indeed, by $\eqref{hom}_2$ it is $t^{p-1}A(DS)=A(tDS)$, and $\xi-tDS=(1-t)\xi-t\zeta=Z$. Since
$|\xi|+|tDS|\le2\cG$, using $\eqref{hom}_3$ we have
\[
\big|b(\xi)-t^{p-1}A(DS)\big|\le|A(\xi)-A(tDS)|+|E(\xi)|\le2^{p-2}\Lambda\,\cG^{p-2}|Z|+|E(\xi)| .
\]
Recalling that $|DS|\le\cG$, H\"older's inequality then gives
\begin{align*}
\frac1N\int_{K\cap D_N}\big|b(\xi)-t^{p-1}A(DS)\big||DS|\dx
&\le2^{p-2}\Lambda\Big(\frac1N\int_{K\cap D_N}|Z|^p\dx\Big)^{1/p}\Big(\frac1N\int_{K\cap D_N}\cG^p\dx
\Big)^{1/p'}\\
&\quad+\Big(\frac1N\int_{K\cap D_N}|E(\xi)|^{p'}\dx\Big)^{1/p'}\Big(\frac1N\int_{K\cap D_N}\cG^p\dx\Big)^
{1/p} .
\end{align*}
The factors containing $\cG$ are bounded by \eqref{eq:G-bound}, and the others tend to zero by
\eqref{eq:band-small}. The second limit in \eqref{eq:replace} is proved in the same way, using
$(1-t)^{p-1}A(DS)=A((1-t)DS)$ and $\zeta-(1-t)DS=-Z$.

\emph{Step 3: Two moments and the limit identity.} We claim that
\begin{equation}\label{eq:moments}
\pi_\#\big(\tau^{p-1}\,\Pi\big)=m=\pi_\#\big((1-\tau)^{p-1}\,\Pi\big) ,
\end{equation}
and that
\begin{equation}\label{eq:limit-id}
\int_{Q'\times[0,1]}\eta(x)\,j_{t_0}(\tau)\di\Pi(x,\tau)=\int_{Q'}\eta\,e_b\dx+\int_{Q'}J_{t_0}\cdot
D\eta\dx
\end{equation}
holds for every $t_0\in[0,1]$ and every Lipschitz function $\eta$ with compact support in $Q'$. In order to prove the first identity in \eqref{eq:moments}, let $\eta$ be a Lipschitz function with compact support
in $Q'$. By Lemma~\ref{lem:cv-local}\ref{cv1} with $h\equiv1$, applied to $v_1$, we have
$\int_{Q'} b(\xi)\cdot D\eta\dx=\int_{Q'}\eta\di m$. On the other hand, \eqref{eq:test-UV} with
$\ell\equiv1$, $\Theta\equiv1$ and \eqref{eq:Dpsi} give
$\int_{Q'}\chi_N(S)\,b(\xi)\cdot D\eta\dx=\frac1N\int_{D_N}\eta\,b(\xi)\cdot DS\dx$. Subtracting, we find
\[
\int_{Q'}\eta\di m=\int_{Q'}\big[1-\chi_N(S)\big]\,b(\xi)\cdot D\eta\dx+\frac1N\int_{D_N}\eta\,b(\xi)\cdot
DS\dx .
\]
The first term on the right-hand side tends to zero by dominated convergence, since $b(\xi)\in
L^1_{\loc}(Q';\R^n)$ and $\chi_N(S)\to1$ almost everywhere. By \eqref{eq:replace} and
\eqref{eq:PiN}, the second term equals
\[
\frac1N\int_{D_N}\eta\,t^{p-1}A(DS)\cdot DS\dx+\texttt{o}(1)=\int_{Q'\times[0,1]}\eta(x)\,\tau^{p-1}\di\Pi_N+\texttt{o}(1) ,
\]
where, here and in the following, $\texttt{o}(1)$ denotes a quantity which tends to zero as
$N\to\infty$. The function $(x,\tau)\mapsto\eta(x)\tau^{p-1}$ is continuous with compact support
in $Q'\times[0,1]$, so that along our subsequence the last integral converges to
$\int\eta\,\tau^{p-1}\di\Pi$. Thus $\int\eta\di m=\int\eta\,\tau^{p-1}\di\Pi$ holds for all
Lipschitz functions $\eta$ with compact support, which is the first identity in
\eqref{eq:moments}. The second one follows in the same way from the equation of $V$ and the
second limit in \eqref{eq:replace}.

In order to prove \eqref{eq:limit-id}, we pass to the limit in the ratio identity
\eqref{eq:ratio-id}. As for its left-hand side, $e_b\in L^1_{\loc}(Q')$ by
Lemma~\ref{lem:integr} and $J_{t_0}\in L^1_{\loc}(Q';\R^n)$ by \eqref{eq:eb-lower}; by dominated
convergence the left-hand side of \eqref{eq:ratio-id} converges to the right-hand side of
\eqref{eq:limit-id}. As for the right-hand side of \eqref{eq:ratio-id}, we use
\eqref{eq:replace} with the bounded weights $\eta g_{t_0}(t)$ and $\eta h_{t_0}(t)$, to get
\begin{align*}
\frac1N\int_{D_N}\eta\,J_{t_0}\cdot DS\dx&=\frac1N\int_{D_N}\eta\Big[g_{t_0}(t)t^{p-1}+h_{t_0}(t)(1-t)^{p-1}
\Big]A(DS)\cdot DS\dx+\texttt{o}(1)\\
&=\int_{Q'\times[0,1]}\eta(x)\,j_{t_0}(\tau)\di\Pi_N+\texttt{o}(1) ,
\end{align*}
which converges to $\int\eta\,j_{t_0}\di\Pi$ along the subsequence. This proves
\eqref{eq:limit-id}, for all $t_0\in[0,1]$ and with the same measure $\Pi$.

Adding the two identities in \eqref{eq:moments} and using the convexity inequality
$\tau^{p-1}+(1-\tau)^{p-1}\ge2^{2-p}$ we get
\begin{equation}\label{eq:Pi-upper}
\pi_\#\Pi\le2^{p-1}m .
\end{equation}
Moreover, integrating \eqref{eq:j-diff} against $\Pi$ and using \eqref{eq:moments}, for every
constant $t_0\in[0,1]$ we obtain
\begin{equation}\label{eq:jc-vs-jhalf}
\pi_\#\big(j_{t_0}\,\Pi\big)-\pi_\#\big(j_{1/2}\,\Pi\big)=\frac{t_0^p+(1-t_0)^p-2^{1-p}}{p}\;m\ \ge\ 0 ,
\end{equation}
again by convexity. We remark that the two moments in \eqref{eq:moments} alone do not identify
$\Pi$: for instance, the measure $m\otimes(\delta_0+\delta_1)$ satisfies \eqref{eq:moments}.

\emph{Step 4: Differentiation at the record radii.} We consider the nonnegative Radon measures on
$Q'$ defined by
\[
\varpi_1:=\Big(\frac{|Z|^p}{S}+|e_b|\Big)\dx,\qquad\varpi_2:=\pi_\#\big(j_{1/2}\,\Pi\big) .
\]
By Lemma~\ref{lem:integr}, $\varpi_1$ is a Radon measure which is absolutely continuous with
respect to the Lebesgue measure. Since $m$ is carried by a polar set, which has zero Lebesgue
measure by Lemma \ref{lem:cap-equiv}\ref{cap1}, $\varpi_1$ and $m$ are mutually singular. By
\eqref{eq:Pi-upper} and $0\le j_{1/2}\le1$, we have $\varpi_2\le2^{p-1}m$, so that
$\varpi_2=\mathfrak{f}\,m$ for a Borel function $0\le \mathfrak{f}\le2^{p-1}$. We shall prove
that $\mathfrak{f}=0$ holds $m$-almost everywhere.

Fix $1<q<n/(n-1)$; then $q':=q/(q-1)>n>p$. By Lemmas~\ref{lem:diff} and~\ref{radilem} (applied
to the couple $v_1,v_2$), $m$-almost every point $x_0\in Q'$ has the following properties: it is
$m(\overline{B_\varrho(x_0)})>0$ for all $\varrho>0$,
\begin{equation}\label{eq:diff-x}
\lim_{\varrho\to0}\frac{\varpi_1(\overline{B_\varrho(x_0)})}{m(\overline{B_\varrho(x_0)})}=0,\qquad
\lim_{\varrho\to0}\frac{\varpi_2(\overline{B_\varrho(x_0)})}{m(\overline{B_\varrho(x_0)})}=\mathfrak{f}(x_0) ,
\end{equation}
and, for an admissible radius $R_0$ such that $B_{26R_0}(x_0)\subset Q'$, there exist infinitely many
record radii, all sufficiently small of which satisfy \eqref{eq:record-est} for $i\in \{1,2\}$. We fix such
a point $x_0$ and let $r$ denote a sufficiently small record radius; we shall abbreviate $B_\varrho\equiv B_\varrho(x_0)$.

\emph{(a) Lower bound for the sum.} Let $y\in B_{2r}$. Then $B_{24r}(y)\subset B_{26r}\subset Q'$,
and the function $u_1+c_*$ is $b$-superharmonic and positive in $B_{24r}(y)$, with Riesz measure
$m$. By the lower bound in \eqref{eq:wolff}, applied at the point $y$ with the radius $8r$, we have
\[
u_1(y)+c_*\ge\frac1{c_W}\int_{4r}^{8r}\Big(\frac{m(B_\varrho(y))}{\varrho^{n-p}}\Big)^{1/(p-1)}
\frac{{\rm d}\varrho}{\varrho}\ge\frac{\log2}{c_W}\Big(\frac{m(\overline{B_r})}{(8r)^{n-p}}\Big)^{1/(p-1)} ,
\]
where we have used that $\overline{B_r}\subset B_\varrho(y)$ for $\varrho\ge4r$. Since $S\ge U=u_1+c_*$ holds almost
everywhere, we obtain
\begin{equation}\label{eq:S-lower}
S(y)^{p-1}\ge \frac{1}{c}\,r^{p-n}\,m(\overline{B_r})\qquad\text{for a.e.\ } y\in B_{2r},
\qquad c\equiv c(\data) .
\end{equation}

\emph{(b) Mean oscillation of the ratio.} We set $t_r:=\mint_{B_{2r}}t\dx\in[0,1]$. Since
$t\in W^{1,p}(B_{2r})$ and $|Dt|^p=S^{1-p}\,|Z|^p/S$, Poincar\'e's inequality,
\eqref{eq:S-lower} and the doubling property in \eqref{eq:record-est} give
\begin{equation}\label{eq:osc-t}
\mint_{B_{2r}}|t-t_r|^p\dx\le cr^{p-n}\int_{B_{2r}}S^{1-p}\frac{|Z|^p}{S}\dx
\le\frac{c}{m(\overline{B_r})}\int_{B_{2r}}\frac{|Z|^p}{S}\dx
\le c\theta^{-\varkappa}\,\frac{\varpi_1(\overline{B_{2r}})}{m(\overline{B_{2r}})} .
\end{equation}
By \eqref{eq:diff-x} the right-hand side tends to zero as $r\to0$ along the record radii.

\emph{(c) The limit identity on $B_{2r}$.} We consider the function
$\eta_r(x):=\min\{1,(2-|x-x_0|/r)_+\}$, which is Lipschitz with $|D\eta_r|\le1/r$, equals one on
$\overline{B_r}$ and is supported in $\overline{B_{2r}}\subset Q'$. We use \eqref{eq:limit-id}
with the choices $\eta\equiv \eta_r$ and $t_0\equiv t_r$. Since $j_{t_r}\ge0$, by \eqref{eq:eb-lower},
H\"older's inequality and the flux bounds in \eqref{eq:record-est} we find
\begin{align*}
\int_{\overline{B_r}\times[0,1]}j_{t_r}(\tau)\di\Pi
&\le\int_{Q'\times [0,1]}\eta_r\,j_{t_r}\di\Pi=\int_{Q'}\eta_r\,e_b\dx+\int_{Q'} J_{t_r}\cdot D\eta_r\dx\\
&\le\int_{B_{2r}}|e_b|\dx+\frac1r\int_{B_{2r}}|t-t_r|\big(|b(\xi)|+|b(\zeta)|\big)\dx\\
&\le\varpi_1(\overline{B_{2r}})+\frac{|B_{2r}|}{r}\Big(\mint_{B_{2r}}|t-t_r|^{q'}\dx\Big)^{1/q'}\\
&\hspace{25mm}\cdot
\Big[\Big(\mint_{B_{2r}}|b(\xi)|^q\dx\Big)^{1/q}+\Big(\mint_{B_{2r}}|b(\zeta)|^q\dx\Big)^{1/q}\Big]\\
&\le\varpi_1(\overline{B_{2r}})+c\,m(\overline{B_r})\Big(\mint_{B_{2r}}|t-t_r|^{p}\dx\Big)^{1/q'} ,
\end{align*}
where in the last step we have also used that $|t-t_r|^{q'}\le|t-t_r|^p$, which holds since
$|t-t_r|\le1$ and $q'>p$. Dividing by $m(\overline{B_r})$ and using the doubling property in \eqref{eq:record-est} once
more, we arrive at
\begin{equation}\label{eq:key-density}
0\le\frac{\pi_\#(j_{t_r}\Pi)(\overline{B_r})}{m(\overline{B_r})}\le\theta^{-\varkappa}\,
\frac{\varpi_1(\overline{B_{2r}})}{m(\overline{B_{2r}})}+c\Big(\mint_{B_{2r}}|t-t_r|^p\dx
\Big)^{1/q'} .
\end{equation}
By \eqref{eq:diff-x} and \eqref{eq:osc-t}, the right-hand side of \eqref{eq:key-density} tends to
zero as $r\to0$ along the record radii.

\emph{(d) Conclusion.} By \eqref{eq:jc-vs-jhalf} with $t_0\equiv t_r$, we have
\[\varpi_2(\overline{B_r})\le\pi_\#(j_{t_r}\Pi)(\overline{B_r})\,.\] Therefore
$\varpi_2(\overline{B_r})/m(\overline{B_r})\to0$ along the record radii, and the second limit in
\eqref{eq:diff-x}, which exists along all radii, must vanish, that is $\mathfrak{f}(x_0)=0$. As this holds for
$m$-almost every $x_0\in Q'$, we conclude that $\varpi_2=\pi_\#(j_{1/2}\Pi)=0$.

\emph{Step 5: Identification of $\Pi$.} Since $j_{1/2}\ge0$ vanishes only at $\tau=1/2$
by Lemma~\ref{lem:jc}\ref{j2}, the measure $\Pi$ is carried by $Q'\times\{1/2\}$. Then
$\tau^{p-1}=2^{1-p}$ holds $\Pi$-almost everywhere and the first identity in \eqref{eq:moments} reads as
$2^{1-p}\pi_\#\Pi=m$. Therefore $\Pi=2^{p-1}m\otimes\delta_{1/2}$. Since the limit does not depend
on the subsequence, \eqref{eq:Pi-limit} is proved.

\emph{Step 6: Proof of \eqref{eq:grad-diff}.} Let $K\subset Q'$ be a compact set and choose
$\eta\in C_c(Q')$ such that $0\le\eta\le1$ and $\eta=1$ on $K$. Testing \eqref{eq:Pi-limit} with
$\varphi(x,\tau):=\eta(x)|2\tau-1|^p$, which vanishes on $Q'\times\{1/2\}$, and using
$A(DS)\cdot DS\ge\nu|DS|^p$, we get
\[
\frac\nu N\int_{K\cap D_N}|2t-1|^p|DS|^p\dx\le\int_{Q'\times [0,1]}\eta(x)\,|2\tau-1|^p\di\Pi_N\longrightarrow0 .
\]
Finally, it is $\xi-\zeta=2Z+(2t-1)DS$, so that
\[
\frac1N\int_{K\cap D_N}|DU-DV|^p\dx\le\frac{2^{p-1}}N\int_{K\cap D_N}\Big(2^p|Z|^p+|2t-1|^p|DS|^p
\Big)\dx\longrightarrow0
\]
follows by \eqref{eq:band-small} and the content of the last display. The proof is complete.
\end{proof}

\subsection{The local comparison inequality} We are now ready for the main output of the local analysis developed in this and in the previous section.

\begin{proposition}[Local comparison]\label{localprop}
Assume \textup{(L)} with $I\ge2$, where $b=A+E$ is a centered field with recession rate. Suppose
that there exists a sign $\sigma\in\{-1,1\}$ with the following two properties:
\begin{enumerate}[label=\textup{(\alph*)}]
\item for every open set $D\Subset Q$ there exists $j_D\in \N$ such that $\sigma m_{i,j}\ge0$ holds on $D$ for
$i\in\{1,2\}$ and all $j\ge j_D$;
\item the $($nonnegative$)$ measure $\sigma m$ is either carried by a polar set or does not charge
polar sets.
\end{enumerate}
Let $w:=v_1-v_2$ and $F_{12}:=b(x,Dv_1)-b(x,Dv_2)$. Then
\begin{equation}\label{eq:local-comp}
\int_Q\eta\,\one_{\{|w|<k\}}\,F_{12}\cdot Dw\dx+\int_Q T_k(w)\,F_{12}\cdot D\eta\dx\le0
\end{equation}
holds for every $k>0$ and every nonnegative
Lipschitz function $\eta$ with compact support in $Q$.
\end{proposition}

\noindent Note that the first integrand in \eqref{eq:local-comp} is nonnegative, since
$F_{12}\cdot Dw\ge\nu|Dw|^p$, and that the second one is integrable since $|T_k(w)|\le k$ and
$F_{12}\in L^1_{\loc}(Q;\R^n)$. In particular, the proposition asserts that
$\eta\one_{\{|w|<k\}}|Dw|^p$ is integrable. The case $m=0$ is included in \textup{(b)}.

\begin{proof} We start with a few preliminary reductions. Let $K:=\supp\eta$ and choose open sets
$K\subset Q'\Subset Q''\Subset Q$. Discarding finitely many indices we may assume that
$\sigma m_{i,j}\ge0$ holds on $Q''$ for all $j$, and replacing $Q$ by $Q''$ we may assume that
$\sigma m_{i,j}\ge0$ in $Q$. If $\sigma=-1$ we replace $v_{i,j}$, $m_{i,j}$, $b(\cdot)$ by
$-v_{i,j}$, $-m_{i,j}$, $b^-(\cdot)$: by Lemma~\ref{fieldlem}\ref{f2} and \ref{f4}, assumptions
\textup{(L)} are preserved, $b^-=A^-+E^-$ is a centered field with recession rate, and the couple
$(w,F_{12})$ becomes $(-w,-F_{12})$, which leaves both integrands in \eqref{eq:local-comp}
unchanged. Therefore we may assume that $\sigma=1$ and $m_{i,j}\ge0$ in $Q$. We now distinguish two
cases, according to the alternative in \textup{(b)}.

\emph{Case A: $m$ is carried by a polar set.} We use the notation of
Subsection~\ref{sratiosec-setup} on $Q'$. By Lemma~\ref{lem:setup}\ref{st3} with $\ell\equiv1$ and
$\Theta\equiv T_k$, the function $\psi:=\eta\chi_N(S)T_k(U-V)=\eta\chi_N(S)T_k(w)$ is admissible in both
identities of \eqref{eq:test-UV}. Subtracting them and using \eqref{eq:Dpsi}, we find
\begin{equation}\label{eq:caseA}
\int_{Q'}\eta\,\chi_N(S)\,\one_{\{|w|<k\}}\,F_{12}\cdot Dw\dx+\int_{Q'}\chi_N(S)\,T_k(w)\,F_{12}\cdot
D\eta\dx=\frac1N\int_{D_N}\eta\,T_k(w)\,F_{12}\cdot DS\dx .
\end{equation}
We estimate the right-hand side. By $\eqref{hom}_3$ and
$|DS|\le\cG$, we have
\[
|F_{12}\cdot DS|\le\big(|A(\xi)-A(\zeta)|+|E(\xi)|+|E(\zeta)|\big)\cG
\le\Lambda\,\cG^{p-1}|\xi-\zeta|+\big(|E(\xi)|+|E(\zeta)|\big)\cG .
\]
Therefore, by H\"older's inequality we obtain
\begin{align*}
\Big|\frac1N\int_{D_N}\eta T_k(w)F_{12}\cdot DS\dx\Big|
&\le k\|\eta\|_{L^\infty}\Lambda\Big(\frac1N\int_{K\cap D_N}|\xi-\zeta|^p\dx\Big)^{1/p}
\Big(\frac1N\int_{K\cap D_N}\cG^p\dx\Big)^{1/p'}\\
&\ \ +k\|\eta\|_{L^\infty}\Big(\frac1N\int_{K\cap D_N}\!\!\big(|E(\xi)|+|E(\zeta)|\big)^{p'}\dx\Big)^{1/p'}
\Big(\frac1N\int_{K\cap D_N}\!\!\cG^p\dx\Big)^{1/p} .
\end{align*}
The factors containing $\cG$ are bounded by \eqref{eq:G-bound}; the factor containing
$\xi-\zeta$ tends to zero by \eqref{eq:grad-diff}, and the one containing $E(\cdot)$ by
\eqref{eq:band-small}. Thus the right-hand side of \eqref{eq:caseA} tends to zero as $N\to\infty$,
for fixed $k$. As for the left-hand side, the second integral converges to
$\int_Q T_k(w)F_{12}\cdot D\eta\dx$ by dominated convergence, and Fatou's lemma applies to the first
one, whose integrand is nonnegative. This gives \eqref{eq:local-comp}.

\emph{Case B: $m$ does not charge polar sets.} Here it is $m=m_d$. By Lemma~\ref{lem:super} the
functions $\qc v_1,\qc v_2$ are finite quasi everywhere, and therefore $m$-almost everywhere.
The argument is the local counterpart of the classical one for the uniqueness of entropy and renormalized solutions with diffuse measure data, see \cite{BGO,Mu} and \cite[Section~10]{DMOP}.
We proceed in four steps.

\emph{Step B1: The band energy is $\texttt{o}(N)$.} Fix $i\in\{1,2\}$, write $v\equiv v_i$, and let
$\phi\in C_c^\infty(Q)$ be such that $0\le\phi\le1$ and $\phi=1$ on $K$. With $\sigma'\in\{-1,1\}$ we apply
\eqref{cvcv-local-1} with the choice $h(s):=\sigma'\cB_{N,N}(\sigma's)$, whose derivative equals $1/N$ on
$\{N<\sigma's<2N\}$ and vanishes elsewhere. Since $m_c=0$, this yields
\[
\frac1N\int_{\{N<\sigma'v<2N\}}\phi\,b(Dv)\cdot Dv\dx=\int_Q h(\qc v)\,\phi\di m-\int_Q h(v)\,b(Dv)\cdot
D\phi\dx .
\]
As $N\to\infty$, we have $h(\qc v)\to0$ $m$-almost everywhere and $h(v)\to0$ almost everywhere,
with $|h|\le1$; therefore both integrals on the right-hand side tend to zero by dominated convergence. Using that
$b(Dv)\cdot Dv\ge\nu|Dv|^p$ and summing over the two signs, we conclude with
\begin{equation}\label{eq:band-diffuse}
\lim_{N\to\infty}\frac1N\int_{K\cap\{N<|v_i|<2N\}}|Dv_i|^p\dx=0,\qquad i\in \{1,2\} .
\end{equation}

\emph{Step B2: The test function.} We consider
\[
\psi:=\eta\,\chi_N(v_1)\,\chi_N(v_2)\,T_k(w) .
\]
Writing it as $\eta\,\chi_N(T_{2N}v_1)\,\chi_N(T_{2N}v_2)\,T_k(T_{2N}v_1-T_{2N}v_2)$, which is the
same function since the cut-offs vanish where $|v_1|\ge2N$ or $|v_2|\ge2N$, we see that
$\psi\in W^{1,p}(Q)\cap L^\infty(Q)$ has compact support in $Q$, and that
\begin{align*}
D\psi&=\chi_N(v_1)\chi_N(v_2)T_k(w)\,D\eta+\eta\,\chi_N(v_1)\chi_N(v_2)\one_{\{|w|<k\}}\,Dw\\
&\quad+\eta\,T_k(w)\big[\chi_N'(v_1)\chi_N(v_2)\,Dv_1+\chi_N(v_1)\chi_N'(v_2)\,Dv_2\big] .
\end{align*}
Let $f\in\Lipc$ be such that $f=1$ on $[-2N,2N]$. Then $f(v_i)\psi=\psi$ holds almost everywhere, since
$\psi$ vanishes where $|v_i|\ge2N$; therefore $f(\qc v_i)\qc\psi=\qc\psi$ holds quasi everywhere, for
$i\in \{1,2\}$, by Lemma~\ref{lem:qc}\ref{q4}. Applying \eqref{cvcv-local-2}
to $v_1$ and to $v_2$ we obtain
\[
\int_Q b(Dv_1)\cdot D\psi\dx=\int_Q\qc\psi\di m=\int_Q b(Dv_2)\cdot D\psi\dx ,
\]
that is, $\int_Q F_{12}\cdot D\psi\dx=0$.

\emph{Step B3: The differentiated cut-offs.} Since $|\chi_N'|\le\frac1N\one_{\{N<|\cdot|<2N\}}$,
H\"older's inequality gives
\begin{multline*}
\Big|\int_Q\eta\,T_k(w)\,\chi_N'(v_1)\chi_N(v_2)\,F_{12}\cdot Dv_1\dx\Big|\\
\le\frac{k\|\eta\|_{L^\infty}}{N}\Big(\int_{K\cap\{|v_1|<2N,\,|v_2|<2N\}}|F_{12}|^{p'}\dx\Big)^{1/p'}
\Big(\int_{K\cap\{N<|v_1|<2N\}}|Dv_1|^p\dx\Big)^{1/p} .
\end{multline*}
By $\eqref{bstruc}_1$ and \eqref{eq:lin-trunc}, we have
\[\int_{K\cap\{|v_1|<2N,|v_2|<2N\}}|F_{12}|^{p'}\dx\le c\int_K\big(|DT_{2N}v_1|^p+|DT_{2N}v_2|^p\big)\dx\le C_KN\,,\]
while the last factor in the previous display is $\texttt{o}(N^{1/p})$ by \eqref{eq:band-diffuse}. Therefore the term we are estimating is bounded by
$c_{\eta,k}\,N^{-1}N^{1/p'}\texttt{o}(N^{1/p})=\texttt{o}(1)$. The term containing $\chi_N'(v_2)$ is treated in the
same way.

\emph{Step B4: Conclusion.} From $\int_Q F_{12}\cdot D\psi\dx=0$ and Step~B3 we deduce that
\[
\int_Q\eta\,\chi_N(v_1)\chi_N(v_2)\one_{\{|w|<k\}}\,F_{12}\cdot Dw\dx+\int_Q\chi_N(v_1)\chi_N(v_2)\,
T_k(w)\,F_{12}\cdot D\eta\dx=\texttt{o}(1)
\]
as $N\to\infty$. Since $\chi_N(v_i)\to1$ almost everywhere, dominated convergence in the second
integral and Fatou's lemma in the first one give \eqref{eq:local-comp}, and the proof is complete.
\end{proof}

\section{Selection by strict approximation: pure measure data}\label{sec:pure}
We return to the domain $\Omega$ and to the notation of Subsection~\ref{assec}. In this section
we consider energy solutions to
\begin{equation}\label{eq:pure-eq}
\int_\Omega b(x,DU)\cdot D\phi\dx=\langle\lambda,\phi\rangle\qquad\text{for all }\phi\in V,
\end{equation}
without load, and prove that all strict approximations of a given measure have the same limit;
this is the content of Proposition~\ref{pureprop} below. In the Dirichlet problem $\lambda$ is an
energy measure on $\Omega$ and $\Tr U=g\in \Tg$; in the Neumann problem $\lambda$ is an energy
measure on $\bO$ with $\lambda(\bO)=0$, and $\int_\Omega U\dx=0$. We recall that, by
Lemma~\ref{energylem-measure}, the pairing in \eqref{eq:pure-eq} is
$\int_{\Mo}\qc\phi\di\lambda$ when $\phi$ is bounded. In the following, with $B(\cdot)$ being a
Carath\'eodory vector field satisfying \eqref{growth}, $\lambda$ an energy measure on $\Mo$ and
$\LL\in V'$, by an \emph{energy solution for $(B,\lambda,\LL)$} we mean a function $U\in \Wp$
satisfying \rif{energy-sol} with $B(\cdot)$ in place of $a(\cdot)$; Lemma \ref{energylem}
applies to such solutions. Finally, throughout the rest of the paper
$\eta_0\in C_c^\infty(\Omega)$ denotes a fixed nonnegative function such that
$\int_\Omega\eta_0\dx=1$.

\subsection{Truncation stability and compactness}

The first two lemmas of this section do not use the recession rate, and we state them for a
general field and with a load, in the form which is also needed in Section~\ref{finalsec}.
They are versions, in the present setting, of the classical estimates of Boccardo \& Gallou\"et for measure data problems \cite{BG89,BG92}; see also \cite{BBGGPV,BM92}.

\begin{lemma}[Truncation stability]\label{stablem}
Let $B\colon \Omega\times \R^n\to \R^n$ be a Carath\'eodory vector field satisfying
\eqref{growth}, let $\LL\in V'$, and let $U_1,U_2\in \Wp$ be energy solutions for
$(B,\lambda,\LL)$ and $(B,\mu,\LL)$, respectively, where $\lambda,\mu$ are energy measures on
$\Mo$. Assume that $U_1$ and $U_2$ have the same trace in the Dirichlet problem and zero mean in
the Neumann problem. Set $w:=U_1-U_2$, and let $c_w:=0$ in the Dirichlet problem and $c_w$ be a
median of $w$ in the Neumann problem. Then, for every $t>0$ and $1\le s<\sstar$, it holds that
\begin{equation}\label{eq:stab}
\begin{gathered}
\nu\int_\Omega|DT_t(w-c_w)|^p\dx\le t\,\TV{\lambda-\mu},\\
\sup_{\alpha>0}\alpha\,\big|\{|Dw|>\alpha\}\big|^{1/\sstar}+\|w\|_{W^{1,s}(\Omega)}\le c\,
\TV{\lambda-\mu}^{1/(p-1)} ,
\end{gathered}
\end{equation}
where $c\equiv c(\Omega,p,\nu,s)$. The first term in the second inequality is the
quasi-norm of $Dw$ in the Marcinkiewicz space $L^{\sstar,\infty}(\Omega)$.
\end{lemma}

\begin{proof}
The function $T_t(w-c_w)$ belongs to $V\cap L^\infty(\Omega)$; in the Dirichlet problem this
follows as $w\in \Wz$. Testing the difference of the two equations with it, the loads cancel and,
by $\eqref{growth}_2$ and Lemma~\ref{energylem-measure}, we have
\[
\nu\int_\Omega|DT_t(w-c_w)|^p\dx\le\int_{\Mo}T_t(\qc w-c_w)\di (\lambda-\mu)\le t\,\TV{\lambda-\mu} .
\]
The function $T_t(w-c_w)$ has zero trace in the Dirichlet problem and zero median in the Neumann
problem, so that Sobolev's inequality \eqref{eq:sobolev} applies. By Lemma~\ref{lem:weak}, with
$D\equiv\Omega$ and $e\equiv\TV{\lambda-\mu}/\nu$, we get
$|\{|Dw|>\alpha\}|\le ce^{n/(n-1)}\alpha^{-\sstar}$ for all $\alpha>0$, which is the weak-type
bound in \rif{eq:stab} since $n/[(n-1)\sstar]=1/(p-1)$, and
$\|Dw\|_{L^s(\Omega)}\le c\TV{\lambda-\mu}^{1/(p-1)}$. Finally, Poincar\'e's inequality
\eqref{eq:poincare}, applied to $w$ itself, which has zero trace or zero mean, completes the
proof.
\end{proof}

\begin{lemma}[Compactness]\label{lem:compact}
Let $B\colon \Omega\times \R^n\to \R^n$ be a Carath\'eodory vector field satisfying
\eqref{growth}. Let $U_j\in \Wp$ be energy solutions for $(B,\lambda_j,\LL_j)$, where the energy
measures $\lambda_j$ on $\Mo$ have bounded total variations and $\LL_j\to \LL$ in the norm of
$V'$. In the Dirichlet problem assume that the traces $g_j=\Tr U_j$ are bounded in $\Tg$; in the
Neumann problem assume that $\lambda_j(\bO)+\LL_j(1)=0$ and $\int_\Omega U_j\dx=0$. Then:
\begin{enumerate}[label=\textup{(\roman*)}]
\item\label{cp1} $\{U_j\}$ is bounded in $W^{1,s}(\Omega)$ for every $1\le s<\sstar$, and
$\{B(\cdot,DU_j)\}$ is bounded in $L^q(\Omega;\R^n)$ for every $1\le q<n/(n-1)$.
\item\label{cp2} From every subsequence one can extract a further subsequence and a function $u$
such that $U_j\to u$ and $DU_j\to Du$ almost everywhere, and
\begin{equation}\label{eq:compact}
U_j\longrightarrow u\ \ \text{in } W^{1,s}(\Omega),\qquad
B(\cdot,DU_j)\longrightarrow B(\cdot,Du)\ \ \text{in } L^q(\Omega;\R^n)
\end{equation}
hold for every $1\le s<\sstar$ and $1\le q<n/(n-1)$.
\item\label{cp3} For every compact set $K\subset\Omega$ there exists a constant $C_K$ such that
$\int_K|DT_kU_j|^p\dx\le C_K(1+k)$ holds for all $j$ and $k>0$; in the Neumann problem this
holds with $K\equiv\bO$. The same bounds hold for every limit $u$ as in \ref{cp2}. If
$B(\cdot)$ is centered and $\LL_j=0$, then $C_K(1+k)$ can be replaced by $C_Kk$, and in the
Neumann problem $\nu\int_\Omega|DT_kU_j|^p\dx\le k\,\TV{\lambda_j}$.
\end{enumerate}
\end{lemma}

\begin{proof}
As for \ref{cp1}, we compare $U_j$ with reference solutions having no measure datum. In the
Dirichlet problem let $H_j$ be the energy solution for $(B,0,\LL_j)$ with trace $g_j$. In the
Neumann problem we let $H_j$ be the zero-mean energy solution for the load
$F_j:=\LL_j-\LL_j(1)\eta_0\dx$, which satisfies $F_j(1)=0$; then $U_j$ is the energy solution for
the measure $\lambda_j+\LL_j(1)\eta_0\dx$ and the same load $F_j$. By
Lemma~\ref{energylem}\ref{e3} the functions $H_j$ are bounded in $\Wp$, and by
Lemma~\ref{stablem} we have
\[
\|U_j-H_j\|_{W^{1,s}(\Omega)}\le c\big(\TV{\lambda_j}+|\LL_j(1)|\big)^{1/(p-1)}\le c .
\]
Since $\sstar<p$, $\{U_j\}$ is bounded in $W^{1,s}(\Omega)$, and by $\eqref{growth}_1$ the
vector fields $\{B(\cdot,DU_j)\}$ are bounded in $L^q(\Omega;\R^n)$, as $(p-1)q<\sstar$.

For \ref{cp2}, by Rellich's theorem we may assume, after extraction, that $U_j\to u$ in
$L^1(\Omega)$ and almost everywhere. Fix a compact set $K\subset\Omega$ and
$\eta\in C_c^\infty(\Omega)$ such that $0\le\eta\le1$ and $\eta=1$ on $K$; in the Neumann problem we may
also take $K\equiv\bO$ and $\eta\equiv1$. With $j,l\in \N$ being indices and $t>0$, we set
$w:=U_j-U_l$ and test the two equations with $\eta T_t(w)\in V\cap L^\infty(\Omega)$.
Subtracting, and using $\eqref{growth}_2$, we find
\begin{align*}
\nu\int_{\Omega}\eta|DT_t(w)|^p\dx&\le\int_{\Mo}\eta\,T_t(\qc w)\di (\lambda_j-\lambda_l)+(\LL_j-\LL_l)\big(\eta T_t(w)
\big)\\
&\quad-\int_{\Omega} T_t(w)\big(B(x,DU_j)-B(x,DU_l)\big)\cdot D\eta\dx\\
&\le t\big(\TV{\lambda_j}+\TV{\lambda_l}\big)+\|\LL_j-\LL_l\|_{V'}\|\eta T_t(w)\|_{\Wp}\\
&\quad+t\|D\eta\|_{L^\infty}\big(\|B(\cdot,DU_j)\|_{L^1(\Omega)}+\|B(\cdot,DU_l)\|_{L^1(\Omega)}\big) .
\end{align*}
Since $\|\eta T_t(w)\|_{\Wp}\le t|\Omega|^{1/p}(1+\|D\eta\|_{L^\infty})+(\int_{\Omega}\eta|DT_t(w)|^p\dx)^{1/p}$,
Young's inequality and \ref{cp1} give
\begin{equation}\label{eq:grad-cauchy}
\int_K|DT_t(U_j-U_l)|^p\dx\le C_\eta\,t+c\|\LL_j-\LL_l\|_{V'}^{p'} ,
\end{equation}
with $C_\eta$ being independent of $j,l,t$. By Chebyshev's inequality, for every $\alpha>0$ we have
\[
\big|K\cap\{|DU_j-DU_l|>\alpha\}\big|\le\big|\{|U_j-U_l|\ge t\}\big|+\alpha^{-p}\big(C_\eta t+
c\|\LL_j-\LL_l\|_{V'}^{p'}\big) .
\]
Letting first $j,l\to\infty$ and then $t\to0$ we see that $\{DU_j\}$ is a Cauchy sequence in
measure on $K$. Exhausting $\Omega$ by compact sets and passing to a further subsequence, $DU_j$
converges almost everywhere in $\Omega$. By \ref{cp1}, whenever $s<s'<\sstar$ the sequence
$\{DU_j\}$ is bounded in $L^{s'}(\Omega;\R^n)$, so that $\{|DU_j|^s\}$ is uniformly integrable,
and Vitali's theorem gives the strong convergence of $DU_j$ in $L^s(\Omega;\R^n)$; the limit is
$Du$. This proves the first convergence in \eqref{eq:compact}, and the second one follows from
Lemma~\ref{lem:coercive}\ref{coe2} with $r\equiv(p-1)q$.

Finally, for \ref{cp3}, testing the equation of $U_j$ with $\eta T_k(U_j)$ and using
\eqref{eq:coercive} we get, in the same way,
\[
c_0\int_{\Omega}\eta|DT_kU_j|^p\dx\le C_0|\Omega|+k\TV{\lambda_j}+\|\LL_j\|_{V'}\|\eta T_k(U_j)\|_{\Wp}+
k\|D\eta\|_{L^\infty}\|B(\cdot,DU_j)\|_{L^1(\Omega)} ,
\]
and Young's inequality gives the bound $C_K(1+k)$. If $B(\cdot)$ is centered and $\LL_j=0$, we
can use Lemma \ref{fieldlem}\ref{f1} instead of \eqref{eq:coercive}, and the first and the third
term on the right-hand side are absent. The bounds pass to the limit by weak lower
semicontinuity, since $T_k(U_j)\to T_k(u)$ in $L^1(\Omega)$.
\end{proof}

\subsection{Approximation by smooth densities}

Measures on $\Mo$ will be approximated by smooth densities with compact support in $\Omega$ in
two ways: weakly, by a discretization which preserves the mass, and in the energy dual, by a
separation argument. A measure on $\Omega$ is identified with its extension by zero to $\bO$.
With $h>0$, we fix a partition of $\bO$ into finitely many nonempty Borel sets
$E_1^h,\dots,E_{I_h}^h$ of diameter not exceeding $h$ (for instance, the nonempty intersections
of $\bO$ with the half-open cubes of a lattice of mesh $h/\sqrt n$), points $y_i^h\in\Omega$ such
that $\dist(y_i^h,E_i^h)<h$, which exist since $E_i^h\subset\bO$, and nonnegative functions
$\rho_i^h\in C_c^\infty(\Omega\cap B_h(y_i^h))$ such that $\int_\Omega\rho_i^h\dx=1$. With
$\alpha$ being a finite signed measure on $\bO$, we define
\begin{equation}\label{eq:Jh}
J_h\alpha:=\sum_{i=1}^{I_h}\alpha(E_i^h)\,\rho_i^h .
\end{equation}

\begin{lemma}[Discretization]\label{lem:Jh}
Let $\alpha$ be a finite signed measure on $\bO$ and $h>0$. The following hold:
\begin{enumerate}[label=\textup{(\roman*)}]
\item\label{J1} $J_h\alpha\in C_c^\infty(\Omega)$ depends linearly on $\alpha$,
$\int_\Omega J_h\alpha\dx=\alpha(\bO)$, $\|J_h\alpha\|_{L^1(\Omega)}\le|\alpha|(\bO)$, and
$J_h\alpha\ge0$ if $\alpha\ge0$.
\item\label{J2} For every $\phi\in C(\bO)$, with modulus of continuity $\omega_\phi(\cdot)$, it holds that
\begin{equation}\label{eq:Jh-weak}
\Big|\int_\Omega\phi\,J_h\alpha\dx-\int_{\bO}\phi\di\alpha\Big|\le\omega_\phi(3h)\,|\alpha|(\bO) .
\end{equation}
Consequently, as $h\to0$, $J_h\alpha\dx\to\alpha$ weakly on $\bO$ and
$\|J_h\alpha\|_{L^1(\Omega)}\to|\alpha|(\bO)$; in particular $J_h\alpha\dx\to\alpha$ strictly, both in the
Neumann sense and, if $\alpha$ is carried by $\Omega$, in the Dirichlet sense.
\end{enumerate}
\end{lemma}

\begin{proof}
The assertions in \ref{J1} follow from \eqref{eq:Jh}, since the sets $E_i^h$ are a partition of
$\bO$; in particular, $\|J_h\alpha\|_{L^1(\Omega)}\le\sum_i|\alpha(E_i^h)|\le|\alpha|(\bO)$. As for
\ref{J2}, if $x\in E_i^h$ and $y\in\supp\rho_i^h$, then $|x-y|<3h$, and therefore
\[
\Big|\int_\Omega\phi\,J_h\alpha\dx-\int_{\bO}\phi\di\alpha\Big|=\Big|\sum_{i}\int_{E_i^h}\int_\Omega
\big(\phi(y)-\phi(x)\big)\rho_i^h(y)\dy\di\alpha(x)\Big|\le\omega_\phi(3h)\,|\alpha|(\bO) .
\]
The convergence of the total variations follows from \ref{J1} and Lemma~\ref{lem:strict}\ref{s1}.
\end{proof}

\begin{lemma}[Approximation in the energy dual]\label{lem:dual-approx}
Let $\alpha$ be an energy measure on $\Mo$ and let $\eps>0$. There exists
$f\in C_c^\infty(\Omega)$ such that
\[
\|f\|_{L^1(\Omega)}\le|\alpha|(\Mo)+\eps,\qquad\|f\dx-\alpha\|_{V'}\le\eps ,
\]
and, in the Neumann problem, $\int_\Omega f\dx=\alpha(\bO)$.
\end{lemma}

\begin{proof}
We may assume that $\alpha\ne0$. The set
$\mathcal C:=\{f\in C_c^\infty(\Omega)\, \colon \, \|f\|_{L^1(\Omega)}\le|\alpha|(\Mo)\}$ is a convex subset of $V'$.
Assume by contradiction that $\alpha$ does not belong to its closure in $V'$. By the Hahn-Banach theorem and the
reflexivity of $V$ there exists $\phi\in V$ such that
\[
\langle\alpha,\phi\rangle>\sup_{f\in\mathcal C}\int_\Omega f\phi\dx=|\alpha|(\Mo)\,
\|\phi\|_{L^\infty(\Omega)} ,
\]
where the last equality follows by the duality between $L^1$ and $L^\infty$ and the density of
$C_c^\infty(\Omega)$ in $L^1(\Omega)$ (the supremum is $+\infty$ if $\phi$ is unbounded). Therefore
$\phi$ is bounded, and by Lemmas~\ref{energylem-measure} and~\ref{lem:qc}\ref{q4} we have
\[
\langle\alpha,\phi\rangle=\int_{\Mo}\qc\phi\di\alpha\le\|\phi\|_{L^\infty(\Omega)}\,|\alpha|(\Mo) ,
\]
which is a contradiction. Thus, for every $\eps'>0$ there exists $f_0\in\mathcal C$ such that
$\|f_0\dx-\alpha\|_{V'}\le\eps'$. In the Dirichlet problem we take $f:=f_0$, with $\eps'=\eps$.
In the Neumann problem we set $f:=f_0+(\alpha(\bO)-\int_\Omega f_0\dx)\,\eta_0$. Since
$|\alpha(\bO)-\int_\Omega f_0\dx|=|\langle\alpha-f_0\dx,1\rangle|\le\eps'|\Omega|^{1/p}$, the
function $f$ has the required properties provided $\eps'$ is small enough, depending on $\eps$,
$|\Omega|$ and $\eta_0$.
\end{proof}

\begin{lemma}[Reduction to smooth densities]\label{lem:reduction}
Let $b(\cdot)$ be a centered field in $\Omega$ and let $(\lambda_j,U_j)$ be a strict energy approximation
of $\lambda$ for the field $b(\cdot)$, with $\LL_j=\LL=0$. Then there exist $f_j\in C_c^\infty(\Omega)$ such
that $f_j\dx\to\lambda$ strictly on $\Mo$, $\int_\Omega f_j\dx=0$ in the Neumann problem, and the
energy solutions $\bar U_j$ for the data $f_j\dx$, with $\Tr\bar U_j=\Tr U_j$ in the
Dirichlet problem and zero mean in the Neumann problem, satisfy $\|U_j-\bar U_j\|_{\Wp}\to0$.
\end{lemma}

\begin{proof}
By Lemma~\ref{lem:dual-approx} there exist $f_j\in C_c^\infty(\Omega)$ such that
$\|f_j\|_{L^1(\Omega)}\le|\lambda_j|(\Mo)+1/j$, $\|f_j\dx-\lambda_j\|_{V'}\le1/j$ and, in the Neumann
problem, $\int_\Omega f_j\dx=\lambda_j(\bO)=0$. Then
$\int_{\Omega}\phi f_j\dx-\int_{\Mo}\phi\di\lambda_j\to0$ holds for all $\phi\in C_c^\infty(\Omega)$ in
the Dirichlet problem, and for all $\phi\in C^\infty(\R^n)$ in the Neumann problem; by the bound on
the total variations and density the same holds for all $\phi\in C_c(\Omega)$, respectively
$\phi\in C(\bO)$. Therefore $f_j\dx\to\lambda$ vaguely on $\Omega$, respectively weakly on $\bO$. Since
$\limsup_j\|f_j\|_{L^1(\Omega)}\le\lim_j|\lambda_j|(\Mo)=|\lambda|(\Mo)$, Lemma~\ref{lem:strict}\ref{s1}
gives the strict convergence. Finally, by \eqref{eq:dual-stab}, we conclude with
$\|U_j-\bar U_j\|_{\Wp}^{p-1}\le c\|\lambda_j-f_j\dx\|_{V'}\to0$.
\end{proof}

\subsection{Separation of the data}

The next lemma replaces a strict approximation by one whose data are supported near four disjoint
compact sets and have there a definite sign, at the price of a small error in total variation. We
set
\[
\sigma_1=\sigma_3:=1,\qquad\sigma_2=\sigma_4:=-1 ,
\]
and use the convention $\dist(x,\emptyset)=+\infty$. Moreover, with $\lambda$ being a signed
measure, or a function, and $\sigma\in \{-1,1\}$ being a sign, $\lambda^{\sigma}$ denotes
$\lambda^+$ or $\lambda^-$ according to the sign $\sigma$.

\begin{lemma}[Separation]\label{lem:separation}
Let $\lambda$ be a finite signed measure on $\Mo$, with $\lambda(\bO)=0$ in the Neumann problem, and
let $\eps>0$. There exist pairwise disjoint compact sets $K^1,K^2,K^3,K^4\subset\Mo$ and a Borel
function $\dn\colon\Mo\to[0,1]$, depending only on $\lambda$ and $\eps$, with the following
properties. Let $\delta_0\in(0,\infty]$ be the minimum of the mutual distances of the nonempty
sets among $K^1,\dots,K^4$, and set
\begin{equation}\label{eq:Ni}
\mathcal N^i:=\{x\in\Mo \, \colon \,  \dist(x,K^i)<\delta_0/3\},\qquad i\in \{1,\dots,4\} ;
\end{equation}
these sets are relatively open in $\Mo$ and pairwise disjoint.
\begin{enumerate}[label=\textup{(\roman*)}]
\item\label{sp1} The measure $\hat\lambda:=\dn\lambda$ satisfies $\TV{\lambda-\hat\lambda}\le
2\eps$ and, in the Neumann problem, $\hat\lambda(\bO)=0$. Moreover
\[
\hat\lambda=\hat\lambda^1-\hat\lambda^2+\hat\lambda^3-\hat\lambda^4 ,
\]
where $\hat\lambda^i$ is a nonnegative measure carried by $K^i$, the measures $\hat\lambda^1,
\hat\lambda^2$ do not charge polar sets and $\hat\lambda^3,\hat\lambda^4$ are carried by polar
sets. Thus $\hat\lambda_d=\hat\lambda^1-\hat\lambda^2$, $\hat\lambda_c^+=\hat\lambda^3$ and
$\hat\lambda_c^-=\hat\lambda^4$.
\item\label{sp2} Let $f_j\in L^\infty(\Omega)$ have compact support in $\Omega$, with
$\int_\Omega f_j\dx=0$ in the Neumann problem, and assume that $f_j\dx\to\lambda$ strictly on
$\Mo$. Then there exist $\hat f_j\in L^\infty(\Omega)$ with compact support in $\Omega$ such that
\begin{enumerate}[label=\textup{(\alph*)}]
\item\label{sp-a} $0\le\hat f_j^\pm\le f_j^\pm$, $\limsup_j\|f_j-\hat f_j\|_{L^1(\Omega)}\le2\eps$,
and $\int_\Omega\hat f_j\dx=0$ in the Neumann problem;
\item\label{sp-b} $\sigma_i\hat f_j\ge0$ holds on $\mathcal N^i$ for all $i$ and $j$, and for every
$\delta>0$ there exists $j_\delta$ such that, for $j\ge j_\delta$, $\hat f_j$ vanishes outside
$\bigcup_i\{\dist(\cdot,K^i)<\delta\}$;
\item\label{sp-c} for every $\phi\in C(\bO)$ and every $i$,
$\int_{\mathcal N^i}\phi\,\sigma_i\hat f_j\dx\to\int_{\Mo}\phi\di\hat\lambda^i$ as $j\to\infty$. In
particular, $\hat f_j\dx\to\hat\lambda$ strictly on $\Mo$.
\end{enumerate}
\end{enumerate}
\end{lemma}

\begin{proof}
\emph{Step 1: The pieces.} Let $\mathsf C^1,\dots,\mathsf C^4$ be the carriers of
Lemma~\ref{cap-dec}, so that $\lambda^1:=\lambda_d^+$, $\lambda^2:=\lambda_d^-$,
$\lambda^3:=\lambda_c^+$, $\lambda^4:=\lambda_c^-$ satisfy
$\lambda^i=\sigma_i\lambda\mres\mathsf C^i$, and $\lambda^+=\lambda^1+\lambda^3$,
$\lambda^-=\lambda^2+\lambda^4$. By inner regularity we choose compact sets
$K^i\subset\mathsf C^i$ such that $\lambda^i(\mathsf C^i\setminus K^i)\le\eps/4$. They are pairwise
disjoint, and
\begin{equation}\label{eq:pieces}
\lambda^{\sigma_i}\mres K^i=\lambda^i\mres K^i ,\qquad
\lambda^{-\sigma_i}(K^i)=0 .
\end{equation}
In particular, $\lambda^{\sigma_i}\mres K^i$ does not charge polar sets for $i\in \{1,2\}$ and is
carried by the polar set $\mathsf C^i$ for $i\in \{3,4\}$.

\emph{Step 2: The target.} In the Dirichlet problem we set $\dn:=\sum_i\one_{K^i}$. In the
Neumann problem we let $\mathsf p_\infty:=\lambda^+(K^1\cup K^3)$ and $\mathsf n_\infty:=\lambda^-(K^2\cup K^4)$,
define the balancing factors
\[
(\kappa^+,\kappa^-):=\begin{cases}(\mathsf n_\infty/\mathsf p_\infty,\,1)&\text{if } \mathsf p_\infty\ge \mathsf n_\infty>0,\\
(1,\,\mathsf p_\infty/\mathsf n_\infty)&\text{if } \mathsf n_\infty>\mathsf p_\infty>0,\\
(0,0)&\text{if }\min\{\mathsf p_\infty,\mathsf n_\infty\}=0,\end{cases}
\]
and set $\dn:=\kappa^+\one_{K^1\cup K^3}+\kappa^-\one_{K^2\cup K^4}$.
Then $\hat\lambda:=\dn\lambda=\sum_i\sigma_i\hat\lambda^i$ with
$\hat\lambda^i:=\dn\,\lambda^i\mres K^i$, and the properties of the measures $\hat\lambda^i$ stated in
\ref{sp1} follow from \eqref{eq:pieces}. In the Dirichlet problem we have
$\TV{\lambda-\hat\lambda}=\sum_i\lambda^i(\mathsf C^i\setminus K^i)\le\eps$. In the Neumann problem,
$\lambda(\bO)=0$ means that $\lambda^+(\bO)=\lambda^-(\bO)=:\mathsf m$, and
$\hat\lambda^+(\bO)=\hat\lambda^-(\bO)=\min\{\mathsf p_\infty,\mathsf n_\infty\}$, so that $\hat\lambda(\bO)=0$ and
\[
\TV{\lambda-\hat\lambda}=2\big(\mathsf m-\min\{\mathsf p_\infty,\mathsf n_\infty\}\big)\le2\max\{\mathsf m-\mathsf p_\infty,
\mathsf m-\mathsf n_\infty\}\le\eps .
\]

\emph{Step 3: Retained densities.} Let $f_j$ be as in \ref{sp2}. By Lemma~\ref{lem:strict}\ref{s3}, $f_j^\pm \dx\to\lambda^\pm$ narrowly on $\Mo$, and therefore weakly on $C(\bO)$. For integers
$l>3/\delta_0$ we choose $\vartheta_{i,l}\in C_c^\infty(\R^n)$ such that $0\le\vartheta_{i,l}\le1$,
$\vartheta_{i,l}=1$ on $\{\dist(\cdot,K^i)\le1/(2l)\}$ and $\vartheta_{i,l}=0$ outside
$\{\dist(\cdot,K^i)<1/l\}$; if $K^i=\emptyset$ we set $\vartheta_{i,l}:=0$. For fixed $l$ and $i$ we have
\begin{equation}\label{eq:retained-1}
\vartheta_{i,l}f_j^{\sigma_i}\dx\longrightarrow\vartheta_{i,l}\lambda^{\sigma_i}\quad\text{weakly on }
C(\bO)\text{ as } j\to\infty,\qquad
\TV{\vartheta_{i,l}\lambda^{\sigma_i}-\lambda^{\sigma_i}\mres K^i}\longrightarrow0\quad\text{as }
l\to\infty ,
\end{equation}
the second statement following by dominated convergence, since $\vartheta_{i,l}\to\one_{K^i}$ pointwise. Let
$\operatorname{dist}_w(\cdot, \cdot)$ be a metric inducing the weak convergence on bounded subsets of the dual of $C(\bO)$,
such that $\operatorname{dist}_w(\alpha,\beta)\ge|\alpha(\bO)-\beta(\bO)|$. By \eqref{eq:retained-1} there exist indices
$j_l\uparrow\infty$ such that
$\operatorname{dist}_w(\vartheta_{i,l}f_j^{\sigma_i}\dx,\vartheta_{i,l}\lambda^{\sigma_i})\le1/l$ holds for all $j\ge j_l$
and all $i$. With $l_0$ being the smallest admissible integer $l$, for $j\ge j_{l_0}$ we let $l(j):=\max\{l\, \colon \, j_l\le j\}$; then $l(j)\to\infty$ and, by
\eqref{eq:retained-1} and \eqref{eq:pieces}, we have that
\begin{equation}\label{eq:retained-2}
r_j^i:=\vartheta_{i,l(j)}f_j^{\sigma_i}\ \ \text{satisfies}\ \ r_j^i\dx\longrightarrow\lambda^i\mres
K^i\quad\text{weakly on } C(\bO),\qquad i\in \{1,\dots,4\} .
\end{equation}
The functions $r_j^i\ge0$ are bounded, $r_j^i\le f_j^{\sigma_i}$, and $r_j^i$ is supported in
$\{\dist(\cdot,K^i)<1/l(j)\}$; for different $i$ these supports are disjoint.

In the Dirichlet problem we set $\hat f_j:=\sum_i\sigma_ir_j^i$. In the Neumann problem we let
$\mathsf p_j:=\int_{\Omega}(r_j^1+r_j^3)\dx$ and $\mathsf n_j:=\int_{\Omega}(r_j^2+r_j^4)\dx$, define $(\kappa_j^+,\kappa_j^-)$ from
$(\mathsf p_j,\mathsf n_j)$ by the same rule that defines $(\kappa^+,\kappa^-)$ from $(\mathsf p_\infty,\mathsf n_\infty)$, and set
\[
\hat f_j:=\kappa_j^+(r_j^1+r_j^3)-\kappa_j^-(r_j^2+r_j^4) .
\]
Then $\int_{\Omega}\hat f_j\dx=0$. In both problems $0\le\hat f_j^\pm\le f_j^\pm$ holds pointwise, so that
$\|f_j-\hat f_j\|_{L^1(\Omega)}=\|f_j\|_{L^1(\Omega)}-\|\hat f_j\|_{L^1(\Omega)}$. Since $1/l(j)<\delta_0/3$, on
$\mathcal N^i$ the function $\hat f_j$ is a nonnegative multiple of $\sigma_ir_j^i$, and
\ref{sp-b} holds since $l(j)\to\infty$; the finitely many indices $j<j_{l_0}$ are discarded.

\emph{Step 4: Convergence.} By \eqref{eq:retained-2}, $\mathsf p_j\to \mathsf p_\infty$ and $\mathsf n_j\to \mathsf n_\infty$. If
$\min\{\mathsf p_\infty,\mathsf n_\infty\}>0$, then $\kappa_j^\pm\to \kappa^\pm$ (also when $\mathsf p_\infty=\mathsf n_\infty$, in which
case both factors tend to one), and \eqref{eq:retained-2} gives that
$\sigma_i\hat f_j\one_{\mathcal N^i}\dx\to\hat\lambda^i$ weakly on $C(\bO)$. If
$\min\{\mathsf p_\infty,\mathsf n_\infty\}=0$, then $\|\hat f_j\|_{L^1(\Omega)}=2\min\{\mathsf p_j,\mathsf n_j\}\to0$ and
$\hat\lambda=0$. This proves the first part of \ref{sp-c}. Since the measures $\hat\lambda^i$ are
carried by disjoint compact sets, it follows that
\[\|\hat f_j\|_{L^1(\Omega)}=\sum_i\int_{\mathcal N^i}\sigma_i\hat f_j\dx
\to\sum_i\hat\lambda^i(\Mo)=\TV{\hat\lambda}\,,\] and
$\hat f_j\dx\to\hat\lambda$ weakly on $C(\bO)$; this is the strict convergence. Finally, by the
strict convergence of $f_j\dx$ and of $\hat f_j\dx$, we conclude with
\[
\lim_{j\to\infty}\|f_j-\hat f_j\|_{L^1(\Omega)}=\TV\lambda-\TV{\hat\lambda}=\TV{\lambda-\hat\lambda}\le
2\eps ,
\]
where we have used that $\hat\lambda=\dn\lambda$ with $0\le\dn\le1$. This completes the proof
of \ref{sp-a}.
\end{proof}

\subsection{Boundary charts and folding}\label{ssec:fold}

In the Neumann problem the local results of Sections~\ref{fluxsec}-\ref{ratiosec} are applied
near $\partial\Omega$ after flattening the boundary and reflecting. Let $(\cU,\Psi)$ be a
boundary chart as in \eqref{eq:charts}, and let $J:=D\Psi$; thus $J$ and $J^{-1}$ are bounded
measurable matrix fields on $\cQ$. Let $O\subset\cU\cap \bO$ be relatively open in $\bO$. The
\emph{folded patch} is the open set
\[
O_\Psi:=\Psi^{-1}(O)\cup R\big(\Psi^{-1}(O)\big)\subset\cQ ,
\]
which is symmetric with respect to the reflection $R$. We define the following \emph{folds},
that will be always denoted by the subscript $\Psi$.
\begin{itemize}
\item With $w$ being a function defined on $O$ (or almost everywhere on $O\cap\Omega$), we set
$w_\Psi(y):=w(\Psi(y))$ if $y\in O_\Psi$, $y_n\ge0$, and $w_\Psi(y):=w(\Psi(Ry))$ if $y\in O_\Psi$,
$y_n<0$.
\item With $\alpha$ being a finite signed measure on $\bO$, we set
$\alpha_\Psi:=(\Psi^{-1})_\#(\alpha\mres O)+R_\#(\Psi^{-1})_\#(\alpha\mres O)$, which is a measure on $O_\Psi$.
Note that a mass sitting on the face $\Psi^{-1}(O\cap\partial\Omega)$ is counted twice.
\item With $B\colon\Omega\times\R^n\to\R^n$ being a vector field, we set
\begin{equation}\label{eq:BPsi}
B_\Psi(y,z):=\begin{cases}
|\det J(y)|\,J(y)^{-1}B\big(\Psi(y),J(y)^{-T}z\big)&\text{if } y\in\cQ^+,\\[2pt]
R\,B_\Psi(Ry,Rz)&\text{if } y\in\cQ^- .
\end{cases}
\end{equation}
\end{itemize}
By definition, for bounded Borel functions $\phi$ on $O$ and $\Phi$ on $O_\Psi$, it holds that
\begin{equation}\label{eq:fold-meas}
\int_{O_\Psi}\phi_\Psi\di \alpha_\Psi=2\int_O\phi\di\alpha,\qquad
\int_{O_\Psi}\Phi\di \alpha_\Psi=\int_O\big(\Phi+\Phi\circ R\big)\circ\Psi^{-1}\di\alpha .
\end{equation}

\begin{lemma}[Folding]\label{foldlem}
With the notation above, the following hold:
\begin{enumerate}[label=\textup{(\roman*)}]
\item\label{fo1} If $w\in W^{1,r}(O\cap\Omega)$, $r\ge1$, then $w_\Psi\in W^{1,r}(O_\Psi)$,
$\|w_\Psi\|_{W^{1,r}(O_\Psi)}\le c\|w\|_{W^{1,r}(O\cap\Omega)}$, and
\[
Dw_\Psi(y)=J(y)^TDw(\Psi(y))\quad\text{for a.e.\ } y\in O_\Psi\cap\cQ^+,\qquad
Dw_\Psi(Ry)=R\,Dw_\Psi(y) .
\]
Folding commutes with compositions with Lipschitz functions and with products.
\item\label{fo2} If $B(\cdot)$ is a centered field in $\Omega$, then $B_\Psi(\cdot)$ is a centered field in
$\cQ$; if $b=A+E$ is a centered field with recession rate in $\Omega$, then
$b_\Psi=A_\Psi+E_\Psi$ is a centered field with recession rate in $\cQ$. The new constants
and the new function $\omega_\Psi(\cdot)$ depend only on $p,\nu,\Lambda,\omega(\cdot)$ and on the bi-Lipschitz
constant of $\Psi$.
\item\label{fo3} For $w,\phi\in W^{1,1}(O\cap\Omega)$ and almost every $y\in O_\Psi\cap\cQ^+$, it holds that
\begin{equation}\label{eq:fold-pair}
B_\Psi\big(y,Dw_\Psi(y)\big)\cdot D\phi_\Psi(y)=|\det J(y)|\,\Big[B(x,Dw(x))\cdot D\phi(x)\Big]_{x=
\Psi(y)} ,
\end{equation}
and the function on the left-hand side is invariant under $R$. Consequently, whenever one side is defined,
\begin{equation}\label{eq:fold-int}
\int_{O_\Psi}f_\Psi\,B_\Psi(y,Dw_\Psi)\cdot D\phi_\Psi\dy=2\int_{O\cap\Omega}f\,B(x,Dw)\cdot
D\phi\dx
\end{equation}
holds for all measurable functions $f$ on $O\cap\Omega$.
\item\label{fo4} Let $B(\cdot)$ be a Carath\'eodory vector field satisfying $\eqref{growth}_1$, let $\alpha$ be an energy measure on $\bO$
and let $U\in \Wp$ satisfy $\int_\Omega B(x,DU)\cdot D\phi\dx=\langle\alpha,\phi\rangle$ for all
$\phi\in \Wp$. Then the restriction of $\alpha_\Psi$ to every ball $B'\Subset O_\Psi$ belongs to
$(W^{1,p}_0(B'))'$, and
\[
\int_{O_\Psi}B_\Psi(y,DU_\Psi)\cdot D\Phi\dy=\int_{O_\Psi}\Phi\di \alpha_\Psi\qquad\text{holds for all }
\Phi\in C_c^\infty(O_\Psi) .
\]
\item\label{fo5} A set $E\subset O$ is polar if and only if $\Psi^{-1}(E)\cup R(\Psi^{-1}(E))$ is
polar. Therefore $\alpha_\Psi$ does not charge polar sets if $\alpha\mres O$ does not, and $\alpha_\Psi$
is carried by a polar set if $\alpha\mres O$ is. If $w\in \Wp\cap L^\infty(\Omega)$, then
$\qc{w_\Psi}=(\qc w)_\Psi$ holds quasi everywhere in $O_\Psi$.
\item\label{fo6} If $\alpha_j\to\alpha$ weakly on $C(\bO)$, then $(\alpha_j)_\Psi\to\alpha_\Psi$ vaguely
on $O_\Psi$.
\end{enumerate}
\end{lemma}

\begin{proof}
As for \ref{fo1}, the composition $w\circ\Psi$ belongs to $W^{1,r}(O_\Psi\cap\cQ^+)$, with the
stated formula for the gradient, by the change of variables formula for bi-Lipschitz maps. Its
even extension across the flat part $O_\Psi\cap\cQ^0$ of the boundary belongs to
$W^{1,r}_{\loc}(O_\Psi)$, by the classical reflection principle applied in small balls centered
on $\{y_n=0\}$ and contained in $O_\Psi$, and its gradient is given almost everywhere by
$Dw_\Psi(Ry)=RDw_\Psi(y)$; in particular $Dw_\Psi\in L^r(O_\Psi;\R^n)$. The last assertion is obvious.

For \ref{fo2}, let $\ell_\Psi\ge1$ be a number bounding $|J|$, $|J^{-1}|$ and $|\det J|^{\pm1}$. For $y\in\cQ^+$
the growth bound for $B_\Psi(\cdot)$ is immediate, and, omitting to denote the dependence on $y$, we have
\begin{align*}
\big(B_\Psi(y,z_1)-B_\Psi(y,z_2)\big)\cdot(z_1-z_2)&=|\det J|\,\big(B(\Psi,J^{-T}z_1)-B(\Psi,
J^{-T}z_2)\big)\cdot J^{-T}(z_1-z_2)\\
&\ge\nu\,|\det J|\,|J^{-T}(z_1-z_2)|^p\ge c^{-1}\,|z_1-z_2|^p .
\end{align*}
The homogeneity of $A_\Psi(\cdot)$ and the bound $\eqref{hom}_3$ for it follow in the same way from those of $A(\cdot)$.
As for the remainder $E_\Psi=|\det J|J^{-1}E(\Psi,J^{-T}\cdot)$, let $|z|\ge1$ and $z':=J^{-T}z$, so
that $\ell_\Psi^{-1}|z|\le|z'|\le\ell_\Psi|z|$. Extending $\omega(\cdot)$ to $(0,\infty)$ by letting
$\omega(r):=\omega(1)$ for $r<1$, the bound $|E(x,z')|\le2\Lambda+|z'|^{p-1}\omega(|z'|)$ holds for
all $z'\in \R^n$ by Lemma~\ref{fieldlem}\ref{f4} and \rif{eq:bAE}, and since $\omega(\cdot)$ is nonincreasing we find
\[
|E_\Psi(y,z)|\le\ell_\Psi^2\Big(2\Lambda+\ell_\Psi^{p-1}|z|^{p-1}\omega\big(\ell_\Psi^{-1}|z|\big)
\Big)=:\Lambda_\Psi+|z|^{p-1}\omega_\Psi(|z|) ,
\]
where $\omega_\Psi(r):=\ell_\Psi^{p+1}\omega(\ell_\Psi^{-1}r)$ is bounded, nonincreasing and satisfies
$\int_1^\infty\omega_\Psi(r)^{p'}\, {\rm d}r/r<\infty$. For $y\in\cQ^-$ all the conditions are
preserved since $R$ is orthogonal. Measurability with respect to $y$ and continuity with respect to $z$ are clear.

For \ref{fo3}, when $y\in O_\Psi\cap\cQ^+$, by \ref{fo1} we have
$B_\Psi(y,Dw_\Psi)=|\det J|J^{-1}B(\Psi,Dw\circ\Psi)$ and $D\phi_\Psi=J^T(D\phi\circ\Psi)$, and
$(J^{-1}\xi_1)\cdot(J^T\xi_2)=\xi_1\cdot\xi_2$ holds for all $\xi_1,\xi_2\in \R^n$. For $y\in\cQ^-$, by \eqref{eq:BPsi} and
\ref{fo1}, it is $B_\Psi(y,Dw_\Psi(y))\cdot D\phi_\Psi(y)=RB_\Psi(Ry,Dw_\Psi(Ry))\cdot RD\phi_\Psi(Ry)$,
which is the value of the same function at $Ry$. Formula \eqref{eq:fold-int} follows by the change
of variables $x=\Psi(y)$ on $O_\Psi\cap\cQ^+$.

For \ref{fo4}, let $\Phi\in C_c^\infty(O_\Psi)$ and define $\phi:=(\Phi+\Phi\circ R)\circ\Psi^{-1}$ on
$O$, extended by zero to $\bO\setminus O$. Then $\phi$ is Lipschitz on $\bO$, its fold is
$\phi_\Psi=\Phi+\Phi\circ R$, and $\|\phi\|_{\Wp}\le c\|\Phi\|_{W^{1,p}(O_\Psi)}$. By \eqref{eq:fold-int} with
$f\equiv1/2$, the symmetry of $y\mapsto B_\Psi(y,DU_\Psi)$ in the sense of \ref{fo3}, the equation
for $U$, Lemma~\ref{energylem-measure} and \eqref{eq:fold-meas}, we have
\begin{align*}
\int_{O_\Psi}B_\Psi(y,DU_\Psi)\cdot D\Phi\dy&=\frac12\int_{O_\Psi}B_\Psi(y,DU_\Psi)\cdot D\phi_\Psi
\dy\\ &=\int_\Omega B(x,DU)\cdot D\phi\dx=\int_{\bO}\phi\di\alpha=\int_{O_\Psi}\Phi\di \alpha_\Psi .
\end{align*}
Moreover $|\int_{O_\Psi}\Phi\di \alpha_\Psi|=|\langle\alpha,\phi\rangle|\le c\|\alpha\|_{\Wn}\|\Phi\|_{W^{1,p}(O_\Psi)}$,
which gives the statement on the dual spaces.

For \ref{fo5}, the first assertion follows from Lemma~\ref{lem:cap-equiv}\ref{cap1}, and the statements
on $\alpha_\Psi$ are immediate consequences. Let $w\in \Wp\cap L^\infty(\Omega)$ and choose
$\phi_k\in C^\infty(\R^n)$ such that $\phi_k\to w$ in $\Wp$ and $\phi_k\to\qc w$ quasi everywhere on
$\bO$, see Lemma~\ref{lem:qc}. The folds $(\phi_k)_\Psi$ are continuous on $O_\Psi$ and converge to
$w_\Psi$ in $W^{1,p}(O_\Psi)$ by \ref{fo1}; therefore a subsequence converges quasi everywhere in
$O_\Psi$ to $\qc{w_\Psi}$. On the other hand, $(\phi_k)_\Psi\to (\qc w)_\Psi$ outside the fold of a
polar set, which is polar.

Finally, for \ref{fo6}, whenever $\Phi\in C_c(O_\Psi)$ the function $(\Phi+\Phi\circ R)\circ\Psi^{-1}$, extended by
zero, is continuous on $\bO$, and the claim follows from \eqref{eq:fold-meas}.
\end{proof}

\subsection{The source-free collar in the Dirichlet problem} In the Dirichlet problem, near the boundary we shall use the following energy estimate, which holds in a region that is not charged by the data.

\begin{lemma}[Collar estimate]\label{lem:collar}
Let $b(\cdot)$ be a centered field in $\Omega$. Let $K_0\subset\Omega$ be a compact set and let
$\chi\in C^\infty(\R^n)$ satisfy $0\le\chi\le1$, $\chi=0$ in a neighborhood of $K_0$ and
$\chi=1$ in a neighborhood of $\partial\Omega$. Let $\hat U_j\in \Wp$ be energy solutions to
\[
\int_\Omega b(x,D\hat U_j)\cdot D\phi\dx=\langle\hat\alpha_j,\phi\rangle\quad\text{for all }\phi\in \Wz,
\qquad\Tr \hat U_j=g_j ,
\]
where $\hat\alpha_j$ are energy measures on $\Omega$ such that $|\hat\alpha_j|(\Omega\setminus K_0)=0$
and $\sup_j\TV{\hat\alpha_j}<\infty$, and $\{g_j\}$ is bounded in $\Tg$. Then:
\begin{enumerate}[label=\textup{(\roman*)}]
\item\label{co1} $\sup_j\int_\Omega\chi^p|D\hat U_j|^p\dx<\infty$.
\end{enumerate}
Assume in addition that $g_j\to g$ in $\Tg$ and that $\hat U_j\to \hat u$ and $D\hat U_j\to D\hat u$ almost everywhere
in $\Omega$. Then:
\begin{enumerate}[label=\textup{(\roman*)},resume]
\item\label{co2} $\chi(\hat u-G)\in \Wz$ for every $G\in \Wp$ such that $\Tr G=g$; in particular,
$\hat u\in W^{1,p}$ on the interior of the set $\{x\in\Omega\, \colon \, \chi(x)=1\}$;
\item\label{co3} $\int_\Omega b(x,D\hat u)\cdot D\phi\dx=0$ holds for every $\phi\in \Wz$ vanishing almost
everywhere outside $\{\chi=1\}$.
\end{enumerate}
\end{lemma}

\begin{proof}
As for \ref{co1}, we choose $G_j\in \Wp$ such that $\Tr G_j=g_j$ and $\|G_j\|_{\Wp}\le2\|g_j\|_{\Tg}$. The functions $\hat U_j$
are bounded in $L^1(\Omega)$, by Lemma~\ref{lem:compact}\ref{cp1}. The set
$D_\chi:=\bO\cap\supp D\chi$ is a compact subset of $\Omega\setminus K_0$. In a neighborhood of
$D_\chi$ the functions $\hat U_j$ are weak solutions to the homogeneous equation; therefore $\hat U_j$ and
$-\hat U_j$ are subsolutions there for $b(\cdot)$ and $b^-(\cdot)$, respectively, and Lemma~\ref{lem:local-reg}\ref{l1}, applied on finitely many balls covering $D_\chi$, gives
\[
\sup_j\,\sup_{D_\chi}|\hat U_j|\le c\sup_j\|\hat U_j\|_{L^1(\Omega)}<\infty .
\]
The function $w_j:=\chi^p(\hat U_j-G_j)$ belongs to $\Wz$ and vanishes in a neighborhood of $K_0$;
therefore $\langle\hat\alpha_j,w_j\rangle=0$; for bounded $w_j$ this follows from
\eqref{eq:em-action}, and in general by applying it to the truncations $T_k(w_j)\to w_j$ in
$\Wz$. Testing the equation with $w_j$ and using \eqref{bstruc} and Young's inequality, we find
\begin{align*}
\nu\int_{\Omega}\chi^p|D\hat U_j|^p\dx&\le\int_{\Omega}\chi^pb(x,D\hat U_j)\cdot DG_j\dx-p\int_{\Omega}\chi^{p-1}(\hat U_j-G_j)\,b(x,D\hat U_j)\cdot
D\chi\dx\\
&\le\frac\nu2\int_{\Omega}\chi^p|D\hat U_j|^p\dx+c\int_{\Omega}\chi^p|DG_j|^p\dx+c\int_{\Omega}|D\chi|^p|\hat U_j-G_j|^p\dx .
\end{align*}
The last two integrals are bounded, by the bound for $\hat U_j$ on $D_\chi$ and the boundedness of
$\{G_j\}$ in $\Wp$.

As for \ref{co2}, we may now choose $G_j$ such that $\|G_j-G\|_{\Wp}\le2\|g_j-g\|_{\Tg}$, so that $G_j\to G$ in $\Wp$. By
\ref{co1}, the bound on $D_\chi$ and Poincar\'e's inequality, the functions
$\chi(\hat U_j-G_j)\in \Wz$ are bounded in $\Wp$. They converge almost everywhere to $\chi(\hat u-G)$, which
is therefore their weak limit in $\Wz$.

Finally, for \ref{co3}, on $\{\chi=1\}$ the vector fields $b(\cdot,D\hat U_j)$ are bounded in $L^{p'}$ by \ref{co1} and
converge almost everywhere to $b(\cdot,D\hat u)$; therefore they converge weakly in $L^{p'}(\{\chi=1\};\R^n)$.
If $\phi\in \Wz$ vanishes outside $\{\chi=1\}$, then $D\phi=0$ holds almost everywhere outside
$\{\chi=1\}$ and $\langle\hat\alpha_j,\phi\rangle=0$, as above, so that we can pass to the limit in
the equation.
\end{proof}

\subsection{Uniqueness of the limit for separated data}\label{ssec:separated}

Throughout this subsection $b=A+E$ is a centered field with recession rate in $\Omega$, and
$\hat\lambda=\hat\lambda^1-\hat\lambda^2+\hat\lambda^3-\hat\lambda^4$ is a \emph{separated
measure}, i.e., $\hat\lambda^i$ are nonnegative measures carried by pairwise disjoint compact sets
$K^i\subset\Mo$, the measures $\hat\lambda^1,\hat\lambda^2$ do not charge polar sets, and
$\hat\lambda^3,\hat\lambda^4$ are carried by polar sets; in the Neumann problem it is
$\hat\lambda(\bO)=0$. Let $\delta_0$ and $\mathcal N^i$ be as in Lemma~\ref{lem:separation}. A
sequence $\{\hat f_j\}\subset L^\infty(\Omega)$ of functions with compact support in $\Omega$ is
\emph{adapted to $\hat\lambda$} if
\begin{enumerate}[label=\textup{(S\arabic*)}]
\item\label{S1} $\sup_j\|\hat f_j\|_{L^1(\Omega)}<\infty$, and $\int_\Omega\hat f_j\dx=0$ in the Neumann
problem;
\item\label{S2} $\sigma_i\hat f_j\ge0$ holds on $\mathcal N^i$ for all $i,j$, and for every $\delta>0$
there exists $j_\delta$ such that $\hat f_j=0$ outside $\bigcup_i\{\dist(\cdot,K^i)<\delta\}$ for
$j\ge j_\delta$;
\item\label{S3} $\int_{\mathcal N^i}\phi\,\sigma_i\hat f_j\dx\to\int_{\Mo}\phi\di\hat\lambda^i$ for every
$\phi\in C(\bO)$ and every $i$.
\end{enumerate}
The retained densities of Lemma~\ref{lem:separation}\ref{sp2} are adapted to the measure
$\hat\lambda$ constructed there.

\begin{lemma}[Adapted cover]\label{lem:cover}
Set $\delta_1:=\min\{\delta_0,1\}$ in the Neumann problem and
\[\delta_1:=\min\Big\{\delta_0,1,\dist\Big(\bigcup_iK^i,\partial\Omega\Big)\Big\}\] in the Dirichlet problem. There exist
finitely many sets $O_1,\dots,O_{\mathsf{B}_0}\subset\Mo$ and functions $\eta_1,\dots,\eta_{\mathsf{B}_0}\in
C_c^\infty(\R^n)$, $\eta_\ib\ge0$, with the following properties.
\begin{enumerate}[label=\textup{(\alph*)}]
\item Each $O_\ib$ is either an \emph{interior patch}, that is, an open ball such that
$\overline{O_\ib}\subset\Omega$, or, in the Neumann problem only, a \emph{boundary patch}
$O_\ib=B\cap \bO$, where $B$ is an open ball centered on $\partial\Omega$ such that $\overline B\subset\cU_\ia$
for some boundary chart $(\cU_\ia,\Psi_\ia)$. In both cases $\supp\eta_\ib$ is contained in the corresponding ball.
\item Each $O_\ib$ is either contained in $\mathcal N^i$ for exactly one $i$ $($a patch \emph{of type
$i$}$)$, or it is disjoint from $\{x\, \colon \, \dist(x,\bigcup_iK^i)\le\delta_1/6\}$ $($a \emph{source-free}
patch$)$.
\item In the Neumann problem $\sum_\ib\eta_\ib=1$ on $\bO$. In the Dirichlet problem $\sum_\ib\eta_\ib\le1$
on $\R^n$ and $\sum_\ib\eta_\ib=1$ on $\Omega_2:=\{x\in\Omega\, \colon \, \dist(x,\partial\Omega)\ge\delta_1/2\}$.
\end{enumerate}
\end{lemma}

\begin{proof}
In the Neumann problem, every point of $\bO$ is the center of an open ball of radius smaller than
$\delta_1/12$ which either has closure in $\Omega$, or is centered on $\partial\Omega$ and has closure in a
chart domain. By compactness finitely many of them cover $\bO$; we let $O_\ib$ be their intersections
with $\bO$ and $\{\eta_\ib\}$ be a smooth partition of unity on $\bO$ subordinate to the balls. In the
Dirichlet problem we cover the compact set $\Omega_2$ by finitely many open balls of radius
$\delta_1/24$ centered in $\Omega_2$, whose closures are contained in $\Omega$, and take
$\eta_\ib\ge0$ supported in these balls such that $\sum_\ib\eta_\ib\le1$ and $\sum_\ib\eta_\ib=1$ on $\Omega_2$.
In both cases it is $\diam O_\ib<\delta_1/6$. If $O_\ib$ meets $\{\dist(\cdot,K^i)\le\delta_1/6\}$ for some
$i$, then $O_\ib\subset\{\dist(\cdot,K^i)<\delta_1/3\}\subset\mathcal N^i$, and $i$ is unique since
the sets $\mathcal N^i$ are disjoint. Otherwise $O_\ib$ is source-free.
\end{proof}

\begin{lemma}[Local structure]\label{lem:patch}
With $\iota\in\{1,\dots,I\}$, let $\{\hat f_j^\iota\}_j$ be sequences adapted to $\hat\lambda$, and let
$\hat U_j^\iota$ be the energy solutions to \eqref{eq:pure-eq} with data $\hat f_j^\iota\dx$, with
traces bounded in $\Tg$ in the Dirichlet problem and with zero mean in the Neumann problem. Assume
that $\hat U_j^\iota\to \hat u^\iota$ in $W^{1,s}(\Omega)$ for all $1\le s<\sstar$. Let $O_\ib$ be a patch of
the adapted cover.
\begin{enumerate}[label=\textup{(\roman*)}]
\item If $O_\ib$ is an interior patch, assumptions \textup{(L)} of Section~\ref{fluxsec} hold with
\[
Q:=O_\ib,\quad\text{the field } b(\cdot),\quad v_{\iota, j}:=\hat U_j^\iota,\quad m_{\iota, j}:=\hat f_j^\iota\dx
\mres O_\ib,\quad v_\iota:=\hat u^\iota,\quad m:=\hat\lambda\mres O_\ib .
\]
\item If $O_\ib\subset\cU_\ia$ is a boundary patch, assumptions \textup{(L)} hold with
\[
Q:=(O_\ib)_{\Psi_\ia},\quad\text{the field } b_{\Psi_\ia}(\cdot),\quad v_{\iota, j}:=(\hat U_j^\iota)_{\Psi_\ia},\quad
m_{\iota, j}:=(\hat f_j^\iota\dx)_{\Psi_\ia},\quad v_\iota:=(\hat u^\iota)_{\Psi_\ia},\quad
m:=\hat\lambda_{\Psi_\ia} ,
\]
where the subscript $\Psi_\ia$ denotes the folds of Subsection~\ref{ssec:fold} with $O\equiv O_\ib$.
\end{enumerate}
In both cases: if $O_\ib$ is of type $i$, then $\sigma_im_{\iota, j}\ge0$ in $Q$ for all $j$, and
$\sigma_im\ge0$ does not charge polar sets if $i\in\{1,2\}$ and is carried by a polar set if
$i\in\{3,4\}$; if $O_\ib$ is source-free, then $m=0$ and $m_{\iota, j}=0$ in $Q$ for all large $j$.
\end{lemma}

\begin{proof}
Consider an interior patch. \ref{L1} holds since $\hat f_j^\iota$ is bounded and
\eqref{eq:pure-eq} holds in particular for $\phi\in C_c^\infty(O_\ib)$. If $O_\ib$ is of type $i$, then
$\hat\lambda\mres O_\ib=\sigma_i\hat\lambda^i\mres O_\ib$, since the measures $\hat\lambda^k$,
$k\ne i$, are carried by sets which are disjoint from $\mathcal N^i$; therefore \ref{S2} and \ref{S3} give the sign
condition and \ref{L2}. If $O_\ib$ is source-free, \ref{S2} with $\delta\equiv\delta_1/6$ shows that
$m_{\iota, j}=0$ for large $j$, and $m=0$. \ref{L3} follows from the assumed convergence and from
Lemma~\ref{lem:compact}\ref{cp3}. For a boundary patch the same properties follow from
Lemma~\ref{foldlem}: the equation and \ref{L1} from Lemma~\ref{foldlem}\ref{fo4}, the convergence of the measures
from Lemma~\ref{foldlem}\ref{fo6}, the convergence of the functions and the truncation bounds from Lemma~\ref{foldlem}\ref{fo1} and
Lemma~\ref{lem:compact}\ref{cp3} (which in the Neumann problem holds up to the boundary), the
structure of the field from Lemma~\ref{foldlem}\ref{fo2}, and the type of the folded measure from Lemma~\ref{foldlem}\ref{fo5}.
\end{proof}

\begin{proposition}[Uniqueness for separated data]\label{prop:separated}
Let $\{\hat f_j^1\}_j$, $\{\hat f_j^2\}_j$ be two sequences adapted to the separated measure
$\hat\lambda$, and let $\hat U_j^1,\hat U_j^2$ be the corresponding energy solutions to \eqref{eq:pure-eq},
with traces $g_j^1,g_j^2$ converging in $\Tg$ to the same $g$ in the Dirichlet problem, and with
zero mean in the Neumann problem. If $\hat U_j^\iota\to \hat u^\iota$ in $W^{1,s}(\Omega)$ for all
$1\le s<\sstar$, $\iota\in \{1,2\}$, then $\hat u^1=\hat u^2$.
\end{proposition}

\begin{proof}
Let $w:=\hat u^1-\hat u^2$ and $F_{12}:=b(x,D\hat u^1)-b(x,D\hat u^2)$, and fix $k>0$. We use the adapted cover
$\{(O_\ib,\eta_\ib)\}$ from Lemma~\ref{lem:cover}. Passing to subsequences we may assume that $\hat U_j^\iota$
and $D\hat U_j^\iota$ converge almost everywhere. The rest of the proof goes in four steps.

\emph{Step 1: Interior patches.} Let $O_\ib$ be an interior patch. By Lemma~\ref{lem:patch} the
assumptions of Proposition~\ref{localprop} are satisfied in $Q\equiv O_\ib$, with $\sigma\equiv \sigma_i$ if
the patch is of type $i$, and with any $\sigma$ if it is source-free. Therefore we have
\begin{equation}\label{eq:patch-ineq}
\int_\Omega\eta_\ib\,\one_{\{|w|<k\}}\,F_{12}\cdot Dw\dx+\int_\Omega T_k(w)\,F_{12}\cdot D\eta_\ib\dx
\le0 .
\end{equation}

\emph{Step 2: Boundary patches $($Neumann problem$)$.} Let $O_\ib\subset\cU_\ia$ be a boundary
patch, and abbreviate $\Psi\equiv \Psi_\ia$. By Lemma~\ref{lem:patch}, Proposition~\ref{localprop} applies in $Q\equiv (O_\ib)_\Psi$ to the field
$b_{\Psi}(\cdot)$ and to the folds $(\hat u^1)_\Psi,(\hat u^2)_\Psi$, whose difference is $w_\Psi$. As a
test function we take the fold $(\eta_\ib)_\Psi$ of $\eta_\ib|_{O_\ib}$, which is Lipschitz, nonnegative and
has compact support in $(O_\ib)_\Psi$. With $F_{12, \Psi}:=b_{\Psi}(y,D(\hat u^1)_\Psi)-b_{\Psi}(y,
D(\hat u^2)_\Psi)$ we obtain
\[
\int_{(O_\ib)_\Psi}(\eta_\ib)_\Psi\,\one_{\{|w_\Psi|<k\}}\,F_{12, \Psi}\cdot Dw_\Psi\dy+\int_{(O_\ib)_\Psi}
T_k(w_\Psi)\,F_{12, \Psi}\cdot D(\eta_\ib)_\Psi\dy\le0 .
\]
By the pointwise identity \eqref{eq:fold-pair}, applied to $\hat u^1$ and to $\hat u^2$ with $\phi\equiv w$ and
with $\phi\equiv \eta_\ib$, we have $F_{12, \Psi}\cdot Dw_\Psi=|\det J|\,(F_{12}\cdot Dw)\circ\Psi$ and
$F_{12, \Psi}\cdot D(\eta_\ib)_\Psi=|\det J|\,(F_{12}\cdot D\eta_\ib)\circ\Psi$ on the upper half of
$(O_\ib)_\Psi$, and both functions are invariant under $R$. Changing variables as in
\eqref{eq:fold-int}, the left-hand side of the last inequality equals twice the left-hand side of
\eqref{eq:patch-ineq}. Thus \eqref{eq:patch-ineq} holds for boundary patches as well.

\emph{Step 3: The collar $($Dirichlet problem$)$.} Let
$K_0:=\{x\, \colon \, \dist(x,\bigcup_iK^i)\le\delta_1/12\}$, which is a compact subset of $\Omega$, and let
$\Omega_1':=\{x\, \colon \, \dist(x,\bigcup_iK^i)<\delta_1/6\}$; note that $\overline{\Omega_1'}$ is contained in the interior of
$\Omega_2$. Choose $\chi\in C^\infty(\R^n)$ such that $0\le\chi\le1$, $\chi=0$ in a neighborhood of
$K_0$ and $\chi=1$ on $\R^n\setminus\Omega_1'$. By \ref{S2} the data $\hat f_j^\iota$ vanish
outside $K_0$ for large $j$, and Lemma~\ref{lem:collar} applies to both sequences, with
$\hat\alpha_j\equiv \hat f_j^\iota\dx$. We set
$\eta_\partial:=1-\sum_\ib\eta_\ib$, so that $0\le\eta_\partial\le1$ and $\eta_\partial=0$ on
$\Omega_2$; therefore $\chi=1$ on $\bO\cap\supp\eta_\partial$. By Lemma~\ref{lem:collar}\ref{co2}, we have
$\chi w=\chi(\hat u^1-G)-\chi(\hat u^2-G)\in \Wz$, and therefore the function
\[
\eta_\partial T_k(w)=\eta_\partial T_k(\chi w)\in \Wz\cap L^\infty(\Omega)
\]
vanishes outside $\{\chi=1\}$. By Lemma~\ref{lem:collar}\ref{co3}, applied to $\hat u^1$ and $\hat u^2$, we find
\begin{equation}\label{eq:collar-id}
\int_\Omega\eta_\partial\,\one_{\{|w|<k\}}\,F_{12}\cdot Dw\dx+\int_\Omega T_k(w)\,F_{12}\cdot
D\eta_\partial\dx=0 .
\end{equation}

\emph{Step 4: Conclusion.} We sum up inequalities \eqref{eq:patch-ineq} over all patches and, in the Dirichlet
problem, add \eqref{eq:collar-id}. Since $\sum_\ib\eta_\ib=1$ on $\bO$ in the Neumann problem and
$\sum_\ib\eta_\ib+\eta_\partial=1$ in the Dirichlet problem, the terms containing the gradients of the
partition functions cancel, and we conclude with
\begin{equation}\label{eq:global-comp}
\int_{\{|\hat u^1-\hat u^2|<k\}}\big(b(x,D\hat u^1)-b(x,D\hat u^2)\big)\cdot D(\hat u^1-\hat u^2)\dx\le0 .
\end{equation}
By $\eqref{bstruc}_2$, $Dw=0$ holds almost everywhere on $\{|w|<k\}$ for every $k>0$; therefore $Dw=0$ and
$w$ is constant, since $\Omega$ is connected. In the Neumann problem $\hat u^1$ and $\hat u^2$ have zero
mean, so that $w=0$. In the Dirichlet problem $\chi w\in \Wz$ with $\chi=1$ near $\partial\Omega$, which forces
the constant to vanish.
\end{proof}

\subsection{The selection principle for pure measure data}

\begin{proposition}[Pure strict selection]\label{pureprop}
Let $b=A+E$ be a centered field with recession rate in $\Omega$. Let $\lambda$ be a finite signed
measure on $\Mo$, with $\lambda(\bO)=0$ in the Neumann problem, and let $g\in \Tg$ in the Dirichlet
problem.
\begin{enumerate}[label=\textup{(\roman*)}]
\item\label{pu1} There exists a function $u$, depending only on $b(\cdot)$, $\lambda$ and $($in the Dirichlet
problem$)$ $g$, such that for every strict energy approximation $(\lambda_j,U_j)$ of $\lambda$ for
the field $b(\cdot)$ in the sense of Definition~\ref{strictdef}, with $\LL_j=\LL=0$, it holds that
\begin{equation}\label{eq:pure-conv}
U_j\longrightarrow u\ \ \text{in } W^{1,s}(\Omega),\qquad b(\cdot,DU_j)\longrightarrow b(\cdot,Du)
\ \ \text{in } L^q(\Omega;\R^n)
\end{equation}
for every $1\le s<\sstar$ and $1\le q<n/(n-1)$, along the whole sequence.
\item\label{pu2} Such approximations exist: for instance, the energy solutions with data
$J_h\lambda\dx$, $h\to0$, with trace $g$ in the Dirichlet problem and zero mean in the Neumann
problem, where $J_h\lambda\in C_c^\infty(\Omega)$ are the smooth densities in \eqref{eq:Jh}.
\item\label{pu3} $u$ has zero mean in the Neumann problem and trace $g$ in the Dirichlet problem.
For every $k>0$ and every compact set $K\subset\Omega$, it holds that $\int_K|DT_ku|^p\dx\le C_Kk$; in the
Neumann problem $T_ku\in \Wp$ and $\nu\int_\Omega|DT_ku|^p\dx\le k\,\TV\lambda$.
\end{enumerate}
\end{proposition}

\begin{proof}
\emph{Step 1: Existence of approximations.} By Lemma~\ref{lem:Jh}, $J_h\lambda\dx\to\lambda$
strictly on $\Mo$ and $\int_{\Omega} J_h\lambda\dx=\lambda(\bO)$, which vanishes in the Neumann problem.
Bounded functions are energy measures, and the corresponding energy solutions exist by
Lemma~\ref{energylem}. This gives \ref{pu2}, once \ref{pu1} is proved.

\emph{Step 2: Two cluster limits coincide.} Let $(\lambda_j,U_j)$ and $(\lambda_j',U_j')$ be two
strict energy approximations of $\lambda$, with traces $g_j,g_j'\to g$ in the Dirichlet problem,
and assume that along (not relabelled) subsequences $U_j\to u$ and $U_j'\to v$ hold in $W^{1,s}(\Omega)$
for all $s<\sstar$. We claim that $u=v$.

By Lemma~\ref{lem:reduction} we may replace the data by smooth densities $f_j,f_j'\in
C_c^\infty(\Omega)$ converging strictly to $\lambda$, without changing the boundary prescriptions
and the limits $u,v$. Fix $\eps>0$ and let $K^i$, $\dn$, $\hat\lambda=\dn\lambda$ be given
by Lemma~\ref{lem:separation}; they depend only on $\lambda$ and $\eps$. Let $\hat f_j,\hat f_j'$
be the retained densities associated to $f_j,f_j'$ by Lemma~\ref{lem:separation}\ref{sp2}, and
let $\hat U_j,\hat U_j'$ be the energy solutions with data $\hat f_j\dx,\hat f_j'\dx$ and with the same
boundary prescriptions as $U_j,U_j'$: trace $g_j$, respectively $g_j'$, or zero mean. By
Lemma~\ref{stablem}, for every $1\le s<\sstar$ we have
\begin{equation}\label{eq:UZ}
\|U_j-\hat U_j\|_{W^{1,s}(\Omega)}\le c\|f_j-\hat f_j\|_{L^1(\Omega)}^{1/(p-1)},\qquad
\|U_j'-\hat U_j'\|_{W^{1,s}(\Omega)}\le c\|f_j'-\hat f_j'\|_{L^1(\Omega)}^{1/(p-1)} .
\end{equation}
By Lemma~\ref{lem:compact} we may pass to further subsequences along which $\hat U_j\to \hat u$ and
$\hat U_j'\to \hat u'$ in $W^{1,s}(\Omega)$ for all $s<\sstar$. The sequences $\{\hat f_j\}$, $\{\hat f_j'\}$
are adapted to the separated measure $\hat\lambda$, and Proposition~\ref{prop:separated} gives
$\hat u=\hat u'$. Passing to the limit in \eqref{eq:UZ} and using
Lemma~\ref{lem:separation}\ref{sp-a}, we obtain
\[
\|u-v\|_{W^{1,s}(\Omega)}\le\|u-\hat u\|_{W^{1,s}(\Omega)}+\|\hat u'-v\|_{W^{1,s}(\Omega)}\le2c(2\eps)^{1/(p-1)}
\]
for every $1\le s<\sstar$. Since $\eps$ is arbitrary, it follows that $u=v$.

\emph{Step 3: Conclusion.} Let $(\lambda_j,U_j)$ be a strict energy approximation. By
Lemma~\ref{lem:compact}, every subsequence has a further subsequence converging in
$W^{1,s}(\Omega)$, for all $s<\sstar$, and by Step~2 all these limits coincide with a single
function $u$, which is the same for all strict approximations of $\lambda$ with traces converging
to $g$. Therefore the whole sequence converges to $u$. The convergence of the fluxes follows from
Lemma~\ref{fieldlem}\ref{f3} with $r\equiv (p-1)q<\sstar$. This proves \ref{pu1}. The properties in
\ref{pu3} follow by applying Lemma~\ref{lem:compact}\ref{cp3} to the approximation of Step~1; the
trace of $u$ is $g$ by the continuity of the trace operator on $W^{1,1}(\Omega)$.
\end{proof}

\section{Measures and loads in the energy dual}\label{loadsec}
In this section $b=A+E$ is a centered field with recession rate in $\Omega$. We extend the
selection principle of Proposition~\ref{pureprop} to data $(\lambda,\LL)$ with a load
$\LL\in V'$. The idea is to approximate $\LL$ in the norm of $V'$ by energy measures
which are singular with respect to $\lambda$, so that adding them to $\lambda$ does not destroy
strict convergence.

\subsection{Slice measures}

With $t\in\R$ and $\phi_0\in C_c^\infty(\Omega)$ we define the \emph{slice measure}
\[
\gamma_{t,\phi_0}:=\phi_0\,\mathcal H^{n-1}\mres\big(\Omega\cap\{x_1=t\}\big) ,
\]
which is a finite signed measure with compact support in $\Omega$.

\begin{lemma}[Slice measures]\label{lem:slices}
Let $\vartheta_0$ be a finite positive measure on $\Mo$, and let $\mathcal T\subset\R$ be a dense
set of numbers $t$ such that $\vartheta_0(\{x\in\Mo\, \colon \, x_1=t\})=0$ $($all but countably many $t$ have
this property$)$. Let $\mathcal S$ be the linear span of the measures $\gamma_{t,\phi_0}$ with
$t\in\mathcal T$ and $\phi_0\in C_c^\infty(\Omega)$. Then:
\begin{enumerate}[label=\textup{(\roman*)}]
\item\label{sl1} every $\gamma\in\mathcal S$ is an energy measure, both in the Dirichlet and in the
Neumann sense, and $|\gamma|$ and $\vartheta_0$ are mutually singular;
\item\label{sl2} $\mathcal S$ is dense in $\Wn$ and in $\Wd$;
\item\label{sl3} $\mathcal S$ contains a nonnegative measure $\gamma_0$ such that $\gamma_0(\Omega)=1$.
\end{enumerate}
\end{lemma}

\begin{proof}
As for \ref{sl1}, let $t\in\mathcal T$ and $\phi_0\in C_c^\infty(\Omega)$. We cover the compact set
$\{x_1=t\}\cap\supp\phi_0$ by finitely many open boxes $(t-r,t+r)\times Q_i'\Subset\Omega$. For
$\phi\in C^1(\bO)$ and $x'\in Q_i'$ we have
$|\phi(t,x')|\le|\phi(\tau,x')|+\int_{t-r}^{t+r}|\partial_1\phi(s,x')|\di s$ for
every $\tau\in(t-r,t+r)$; averaging with respect to $\tau$ and integrating with respect to $x'$ gives the trace inequality
\[
\int_{Q_i'}|\phi(t,x')|\di x'\le\frac1{2r}\int_{(t-r,t+r)\times Q_i'}|\phi|\dx+\int_{(t-r,t+r)
\times Q_i'}|\partial_1\phi|\dx .
\]
Therefore $|\int_{\Omega}\phi\di\gamma_{t,\phi_0}|\le c\|\phi\|_{W^{1,1}(\Omega)}\le c\|\phi\|_{\Wp}$, and
$\gamma_{t,\phi_0}$ is an energy measure. Every $\gamma\in\mathcal S$ is carried by finitely many
slices $\{x_1=t_i\}$ with $t_i\in\mathcal T$, which are $\vartheta_0$-negligible.

As for \ref{sl2}, let $V$ denote either $\Wp$ or $\Wz$. Since $V$ is reflexive, by the Hahn-Banach theorem it is sufficient
to show that if $\phi\in V$ satisfies $\langle\gamma,\phi\rangle=0$ for all $\gamma\in\mathcal S$,
then $\phi=0$. Let $I_0\times Q'\Subset\Omega$ be a box, with $I_0$ being an open interval. The function
$\phi$ belongs to $W^{1,1}(I_0\times Q')$, and therefore it has a representative such that
$\tau\mapsto\phi(\tau,\cdot)$ is a continuous map from $I_0$ to $L^1(Q')$; moreover, by
approximation with smooth functions and the trace inequality in the above display, we have
$\langle\gamma_{t,\phi_0},\phi\rangle=\int_{Q'}\phi_0(t,x')\phi(t,x')\di x'$ for $t\in I_0$ and
$\phi_0\in C_c^\infty(I_0\times Q')$. For $t\in\mathcal T\cap I_0$ this vanishes for all $\phi_0$, so
that $\phi(t,\cdot)=0$. By the density of $\mathcal T$ and continuity, $\phi(\tau,\cdot)=0$ for all
$\tau\in I_0$, that is, $\phi=0$ almost everywhere in the box. Since boxes cover $\Omega$, we conclude that $\phi=0$.

Finally, for \ref{sl3}, it is sufficient to take $t_0\in\mathcal T$ such that $\Omega\cap\{x_1=t_0\}\ne\emptyset$ and a nonnegative
$\phi_0\in C_c^\infty(\Omega)$ which does not vanish identically on this slice, and to normalize.
\end{proof}

\subsection{Selection with a load}

\begin{proposition}[Selection with a dual load]\label{prop:loads}
Let $b=A+E$ be a centered field with recession rate in $\Omega$. Let $\lambda$ be a finite signed
measure on $\Mo$ and $\LL\in V'$; in the Dirichlet problem let $g\in \Tg$, and in the Neumann problem
assume that $\lambda(\bO)+\LL(1)=0$.
\begin{enumerate}[label=\textup{(\roman*)}]
\item\label{lo1} There exists a function $u=u[b,\lambda,\LL,g]$ such that every strict energy
approximation $(\lambda_j,\LL_j,U_j)$ of $(\lambda,\LL)$ for the field $b(\cdot)$, in the sense of
Definition~\ref{strictdef}, satisfies
\begin{equation}\label{eq:loads-conv}
U_j\longrightarrow u\ \ \text{in } W^{1,s}(\Omega),\qquad b(\cdot,DU_j)\longrightarrow b(\cdot,Du)
\ \ \text{in } L^q(\Omega;\R^n)
\end{equation}
for all $1\le s<\sstar$ and $1\le q<n/(n-1)$, along the whole sequence. We call $u$ the
\emph{selection} for $(b,\lambda,\LL)$ $($and $g)$. It has trace $g$ in the Dirichlet problem and zero
mean in the Neumann problem.
\item\label{lo2} The energy solutions $U_h$ for the data $(J_h\lambda\dx,\LL)$, with trace $g$ or
zero mean, converge to $u$ in the sense of \eqref{eq:loads-conv} as $h\to0$.
\item\label{lo3} \textup{(Dependence on the load).} Let $\LL_1,\LL_2\in V'$, with
$\lambda(\bO)+\LL_1(1)=\lambda(\bO)+\LL_2(1)=0$ in the Neumann problem, and let
$u_\iota:=u[b,\lambda,\LL_\iota,g]$, $\iota\in\{1,2\}$, be the corresponding selections, for the
same measure $\lambda$ $($and the same $g)$. Then $u_1-u_2\in V$ and
\begin{equation}\label{eq:pair}
\|u_1-u_2\|_{\Wp}^{p-1}\le c\,\|\LL_1-\LL_2\|_{V'}
\end{equation}
holds with $c\equiv c(\Omega,p,\nu)$.
\end{enumerate}
\end{proposition}

\begin{proof} We start with the proof of \ref{lo1}, that we divide in three steps.

\emph{Step 1: Approximation of the load.} Let $\mathcal S$ and $\gamma_0$ be given by
Lemma~\ref{lem:slices} with the choice $\vartheta_0\equiv |\lambda|$. We choose $\gamma_l\in\mathcal S$ such that
$\gamma_l\to \LL$ in $V'$. In the Neumann problem we replace $\gamma_l$ by
$\gamma_l+(\LL(1)-\gamma_l(\Omega))\gamma_0$; since $\gamma_l(\Omega)=\langle\gamma_l,1\rangle\to
\LL(1)$, the corrected measures still converge to $\LL$ in $\Wn$, and now it is $\gamma_l(\Omega)=\LL(1)$. By
Lemma~\ref{lem:slices}\ref{sl1} we have
\begin{equation}\label{eq:sing-sum}
\TV{\lambda+\gamma_l}=\TV\lambda+\TV{\gamma_l} .
\end{equation}

\emph{Step 2: Auxiliary pure problems.} Let $(\lambda_j,\LL_j,U_j)$ be a strict energy
approximation, with traces $g_j\to g$ in the Dirichlet problem. In the Neumann problem it is
$\lambda_j(\bO)\to\lambda(\bO)$ and $\LL_j(1)\to \LL(1)$. We set
\[
\gamma_{l,j}:=\gamma_l+\big(\LL_j(1)-\LL(1)\big)\gamma_0\ \ \text{(Neumann)},\qquad
\gamma_{l,j}:=\gamma_l\ \ \text{(Dirichlet)} .
\]
The measures $\lambda_j+\gamma_{l,j}$ are energy measures; in the Neumann problem their mass is
$\lambda_j(\bO)+\LL_j(1)=0$, and the mass of $\lambda+\gamma_l$ is $\lambda(\bO)+\LL(1)=0$. For fixed $l$,
as $j\to\infty$, we have that $\lambda_j+\gamma_{l,j}\to\lambda+\gamma_l$ vaguely on $\Omega$ $($weakly on $\bO)$, and
by \eqref{eq:sing-sum}
\[
\limsup_{j\to\infty}\TV{\lambda_j+\gamma_{l,j}}\le\lim_{j\to\infty}\big(\TV{\lambda_j}+\TV{\gamma_l}+
|\LL_j(1)-\LL(1)|\big)=\TV{\lambda+\gamma_l} .
\]
By Lemma~\ref{lem:strict}\ref{s1} the convergence is strict. Let $W_{l,j}$ be the energy solution to
the pure problem \eqref{eq:pure-eq} with datum $\lambda_j+\gamma_{l,j}$, with trace $g_j$ or zero
mean. By Proposition~\ref{pureprop}, for every $l$ we have
\begin{equation}\label{eq:Vlj}
W_{l,j}\longrightarrow w_l\quad\text{in } W^{1,s}(\Omega)\ \text{ as } j\to\infty,\qquad 1\le
s<\sstar ,
\end{equation}
where $w_l$ depends only on $b(\cdot)$, $\lambda+\gamma_l$ and $g$.

\emph{Step 3: Comparison.} The functions $U_j$ and $W_{l,j}$ have the same trace, or both have zero
mean, and they solve equations whose right-hand sides differ by the functional
$\LL_j-\gamma_{l,j}\in V'$. By \eqref{eq:dual-stab} and $\sstar<p$, we have
\[
\|U_j-W_{l,j}\|_{W^{1,s}(\Omega)}\le c\|U_j-W_{l,j}\|_{\Wp}\le c\|\LL_j-\gamma_{l,j}\|_{V'}^{1/(p-1)} .
\]
Since $\|\LL_j-\gamma_{l,j}\|_{V'}\to\|\LL-\gamma_l\|_{V'}$ as $j\to\infty$, \eqref{eq:Vlj} gives
\begin{equation}\label{eq:Uj-vl}
\limsup_{j\to\infty}\|U_j-w_l\|_{W^{1,s}(\Omega)}\le c\|\LL-\gamma_l\|_{V'}^{1/(p-1)} .
\end{equation}
Comparing $w_l$ and $w_{l'}$ through the same $U_j$, we obtain
$$\|w_l-w_{l'}\|_{W^{1,s}(\Omega)}\le c\Big(\|\LL-\gamma_l\|_{V'}^{1/(p-1)}+\|\LL-\gamma_{l'}\|_{V'}^{1/(p-1)}\Big)\,,$$
so that $\{w_l\}$ is a Cauchy sequence in $W^{1,s}(\Omega)$ for every $s<\sstar$. Its limit $u$ does
not depend on the approximation $(\lambda_j,\LL_j,U_j)$, and letting $l\to\infty$ in
\eqref{eq:Uj-vl} we obtain that $U_j\to u$ in $W^{1,s}(\Omega)$. The convergence of the fluxes follows
from Lemma~\ref{fieldlem}\ref{f3} with $r\equiv (p-1)q<\sstar$, and the trace or the mean pass to the
limit. The proof of \ref{lo1} is complete.

As for \ref{lo2}, by Lemma~\ref{lem:Jh}, $J_h\lambda\dx\to\lambda$ strictly and $\int_{\Omega} J_h\lambda\dx=
\lambda(\bO)$, so that the data $(J_h\lambda\dx,\LL)$ are balanced in the Neumann problem. The
energy solutions exist by Lemma~\ref{energylem}, and along every sequence $h\to0$ they form a
strict energy approximation, so that the assertion follows from \ref{lo1}.

We finally come to the proof of \ref{lo3}. Let $U_{\iota,h}$ be the energy solution for the data
$(J_h\lambda\dx,\LL_\iota)$, with trace $g$ or zero mean. By \eqref{eq:dual-stab} we have
$\|U_{1,h}-U_{2,h}\|_{\Wp}^{p-1}\le c\,\|\LL_1-\LL_2\|_{V'}$ for every $h>0$, while
$U_{1,h}-U_{2,h}\to u_1-u_2$ in $L^1(\Omega)$ as $h\to0$, by \ref{lo2}. Since $U_{1,h}-U_{2,h}\in V$
and $V$ is weakly closed in $\Wp$, the assertion follows by weak lower semicontinuity.
\end{proof}

\section{No excess mass}\label{excesssec}
In this section we consider functions whose truncations are energy solutions with measure data
of uniformly bounded total variation, and we prove that these data converge strictly as the
truncation level tends to infinity; this is the content of Proposition~\ref{no-excessp} below.
As a consequence, such functions are absolute renormalized solutions. Limits of energy solutions
whose measure data have bounded total variations belong to this class, see
Lemma~\ref{lem:zero-limits}. Since no convergence of the data other than the weak one is assumed
there, positive and negative parts of the approximating data might cancel in the limit and, in
the Dirichlet problem, a part of the data might move to the boundary; neither phenomenon is seen
by the limit of the solutions.

Throughout this section $a\colon\Omega\times\R^n\to\R^n$ is a Carath\'eodory vector field which
satisfies \eqref{growth} and
\begin{equation}\label{eq:a0}
a(x,0)=0\qquad\text{for almost every } x\in\Omega \,.
\end{equation}
There are neither loads nor traces: all energy solutions belong to $V$, that is, they have zero
trace in the Dirichlet problem. The homogeneity of the principal field and the recession rate
in \eqref{hom}-\eqref{rate} play no role here. By \eqref{growth} and \eqref{eq:a0}, for almost
every $x\in \Omega$, all $z\in\R^n$, every $w\in W^{1,1}_{\loc}(\Omega)$ and every $k>0$, it holds
that
\begin{equation}\label{eq:a0-cons}
a(x,z)\cdot z\ge\nu|z|^p,\qquad a(x,DT_kw)=\one_{\{|w|<k\}}\,a(x,Dw)\quad\text{almost everywhere.}
\end{equation}
The conjugate field $a^-(x,z):=-a(x,-z)$ satisfies the same assumptions. A function $\phi$ is
called \emph{admissible} if $\phi\in C_c^\infty(\Omega)$, in the Dirichlet problem, and if
$\phi$ is the restriction to $\bO$ of a function in $C^\infty(\R^n)$, in the Neumann problem.
Finally, we shall denote by
\[
\delta_\Gamma(x):=\dist(x,\partial\Omega),\qquad
\Gamma_s:=\{x\in\Omega\, \colon \, \delta_\Gamma(x)<s\}\quad \mbox{for $s>0$}
\]
the distance from the boundary and the collars of $\partial\Omega$ in $\Omega$, respectively.

\subsection{Auxiliary results}

The first lemma collects an elementary inequality of Poincar\'e type and two properties of a
neighborhood of the Lipschitz boundary.

\begin{lemma}[Poincar\'e inequalities]\label{lem:collar-ineq}
There exists a constant $c\equiv c(n,p)$ with the following property.
\begin{enumerate}[label=\textup{(\roman*)}]
\item\label{ci0} If $B\subset\R^n$ is a ball of radius $s$, $w\in W^{1,p}(B)$, and $w=0$ holds almost
everywhere on a measurable set $Z\subset B$ such that $|Z|>0$, then
\[
\int_B|w|^p\dx\le c\,\frac{|B|}{|Z|}\,s^p\int_B|Dw|^p\dx .
\]
\end{enumerate}
Moreover, there exist constants $C_\Gamma\ge1$ and $s_\Gamma\in(0,1]$, depending only on $\Omega$
and $p$, such that for $0<s\le s_\Gamma$:
\begin{enumerate}[label=\textup{(\roman*)},resume]
\item\label{ci1} $|B_s(x)\setminus \bO|\ge C_\Gamma^{-1}s^n$ holds for every $x\in\partial\Omega$;
\item\label{ci3} $\displaystyle\int_{\Gamma_s}|v|^p\dx\le C_\Gamma\,s^p\int_{\Gamma_{3s}}|Dv|^p\dx$
holds for every $v\in \Wz$.
\end{enumerate}
\end{lemma}

\begin{proof}
As for \ref{ci0}, Poincar\'e's inequality on the ball $B$ gives
$\int_B|w-(w)_B|^p\dx\le c(n,p)\,s^p\int_B|Dw|^p\dx$, and
$|Z|\,|(w)_B|^p=\int_Z|w-(w)_B|^p\dx\le\int_B|w-(w)_B|^p\dx$. Therefore
\[
\int_B|w|^p\dx\le2^{p-1}\Big(\int_B|w-(w)_B|^p\dx+|B|\,|(w)_B|^p\Big)\le2^{p-1}\Big(1+\frac{|B|}
{|Z|}\Big)\,c(n,p)\,s^p\int_B|Dw|^p\dx ,
\]
and the assertion follows since $1+|B|/|Z|\le2|B|/|Z|$.

As for \ref{ci1}, let $(\cU_\ia,\Psi_\ia)$, $1\le \ia\le \mathsf{A}_0$, be the boundary charts in \eqref{eq:charts},
and let $\ell_\Omega\ge1$ be a common Lipschitz constant of the maps $\Psi_\ia$ and $\Psi_\ia^{-1}$. Since
$\partial\Omega$ is compact and covered by the open sets $\cU_\ia$, there exists $s_0\in(0,1]$ such that
every ball $B_{s_0}(x_0)$, $x_0\in\partial\Omega$, is contained in one of the sets $\cU_\ia$. Fix $x_0\in\partial\Omega$ and such an index $\ia$, and let $x_0=\Psi_\ia(y_0)$, $y_0\in\cQ^0$.
Then $B_{s_0/\ell_\Omega}(y_0)\subset\cQ$: otherwise there would be points $y_k\in\cQ$
converging to a point $\tilde y\in\partial\cQ$ such that $|\tilde y-y_0|<s_0/\ell_\Omega$; the points $\Psi_\ia(y_k)$
would converge to a point of $B_{s_0}(x_0)\subset\cU_\ia$, say to $\Psi_\ia(\hat y)$ with
$\hat y\in\cQ$, and the continuity of $\Psi_\ia^{-1}$ would give $y_k\to \hat y$, that is,
$\tilde y=\hat y\in\cQ$, which is impossible since $\cQ$ is open. For $0<s\le s_0$ the set
$\Psi_\ia\big(B_{s/\ell_\Omega}(y_0)\cap\cQ^-\big)$ is contained in $B_s(x_0)\setminus \bO$, by
\eqref{eq:charts}, and its measure is at least $\ell_\Omega^{-n}|B_{s/\ell_\Omega}\cap\{y_n<0\}|=c^{-1}s^n$.

Finally, for \ref{ci3}, let $0<s\le s_0$, and let $\bar v\in W^{1,p}(\R^n)$ be the extension of $v\in \Wz$
by zero. Let $x\in\Gamma_s$ and let
$x_0\in\partial\Omega$ be such that $|x-x_0|<s$. Then $B_s(x_0)\subset B_{2s}(x)$, so that by \ref{ci1} the set
$Z:=B_{2s}(x)\setminus \bO$, on which $\bar v=0$, satisfies $|Z|\ge c^{-1}s^n$, and \ref{ci0} gives
\[
\int_{B_{2s}(x)}|\bar v|^p\dy\le c\,s^p\int_{B_{2s}(x)\cap\Omega}|Dv|^p\dy .
\]
Let $\{x_i\}$ be a maximal subset of $\Gamma_s$ such that $|x_i-x_l|\ge s$ for $i\ne l$. The balls
$B_s(x_i)$ cover $\Gamma_s$, every point of $\R^n$ belongs to at most $5^n$ of the balls
$B_{2s}(x_i)$, and $B_{2s}(x_i)\cap\Omega\subset\Gamma_{3s}$. Summing up over $i$ we obtain
\ref{ci3}. The lemma holds with $s_\Gamma:=s_0$ and a suitable constant $C_\Gamma$.
\end{proof}

The second lemma is a convenient form of the fact that a measure which does not charge polar
sets belongs to $L^1+W^{-1,p'}$; compare with \cite[Section~2]{BGO}. We include the short proof.

\begin{lemma}[Energy pieces of a diffuse measure]\label{energylem-pieces}
Let $\varpi$ be a finite nonnegative Borel measure on $\R^n$ which does not charge polar Borel
sets. Then there exist Borel sets $E_1\subset E_2\subset\dots$ and constants $C_m$ such that
$\varpi\big(\R^n\setminus\bigcup_mE_m\big)=0$ and
\begin{equation}\label{eq:en-pieces}
\int_{E_m}|\phi|\di\varpi\le C_m\,\|\phi\|_{W^{1,p}(\R^n)}\qquad\text{holds for all }\phi\in
C_c^\infty(\R^n)\text{ and } m\in\N .
\end{equation}
\end{lemma}

\begin{proof}
We denote $W:=W^{1,p}(\R^n)$, $\|v\|_W^p:=\int_{\R^n}(|Dv|^p+|v|^p)\dx$, and let
$\mathcal K:=\{v\in W\, \colon \,  v\ge0\text{ almost everywhere}\}$, which is a closed convex subset of $W$. With
$s>0$, we consider the functional
\[
\mathcal I_s(v):=\frac1p\,\|v\|_W^p+s\int_{\R^n}(1-\qc v)_+\di\varpi,\qquad v\in\mathcal K .
\]
It is well defined, since $\qc v$ is determined up to a polar set by
Lemma~\ref{lem:qc}\ref{q1} and $\varpi$ does not charge polar sets, and it is finite, since
$\qc v\ge0$ holds quasi everywhere for $v\in\mathcal K$ by Lemma~\ref{lem:qc}\ref{q4}, so that
$0\le(1-\qc v)_+\le1$; here and below we use Borel representatives, defined outside polar Borel
sets. The functional $\mathcal I_s$ is convex. If $v_i\to v$ in $W$, then a subsequence satisfies
$\qc v_i\to\qc v$ quasi everywhere by Lemma~\ref{lem:qc}\ref{q3}, and therefore $\varpi$-almost
everywhere, and Fatou's lemma shows that $\mathcal I_s$ is lower semicontinuous on $\mathcal K$; being
convex, it is weakly lower semicontinuous. Since $\mathcal I_s(v)\ge\frac1p\|v\|_W^p$ and $W$ is
reflexive, $\mathcal I_s$ has a minimizer $v_s\in\mathcal K$, and
\begin{equation}\label{eq:en-pieces-a}
\|v_s\|_W^p\le p\,\mathcal I_s(v_s)\le p\,\mathcal I_s(0)=p\,s\,\varpi(\R^n) .
\end{equation}
Let $\phi\in C_c^\infty(\R^n)$ be such that $\phi\ge0$, and let $t>0$. For real numbers $\sigma$ and
$\tau\ge0$ we have $(1-\sigma)_+-(1-\sigma-\tau)_+\ge\tau\,\one_{\{\sigma+\tau<1\}}$. Since
$v_s+t\phi\in\mathcal K$, the minimality of $v_s$ gives
\[
\frac1p\big(\|v_s+t\phi\|_W^p-\|v_s\|_W^p\big)\ge s\int_{\R^n}\big[(1-\qc v_s)_+-(1-\qc v_s-t\phi)_+\big]
\di\varpi\ge s\,t\int_{\{\qc v_s+t\|\phi\|_{L^\infty}<1\}}\phi\di\varpi .
\]
We divide by $t$ and let $t\to0$. The left-hand side converges to
$\int_{\R^n}(|Dv_s|^{p-2}Dv_s\cdot D\phi+|v_s|^{p-2}v_s\phi)\dx$, which does not exceed
$\|v_s\|_W^{p-1}\|\phi\|_W$ by H\"older's inequality, and the integrals on the right-hand side converge to
$\int_{F_s}\phi\di\varpi$, where $F_s:=\{\qc v_s<1\}$, by monotone convergence. Thus
\begin{equation}\label{eq:en-pieces-b}
\int_{F_s}\phi\di\varpi\le s^{-1}\,\|v_s\|_W^{p-1}\,\|\phi\|_W
\end{equation}
holds for all nonnegative $\phi\in C_c^\infty(\R^n)$; by mollification this extends to nonnegative
Lipschitz functions with compact support, in particular to $|\phi|$ for $\phi\in
C_c^\infty(\R^n)$, and $\||\phi|\|_W=\|\phi\|_W$.

Let $s_i:=2^{-i}$, $i\in\N$. By \eqref{eq:en-pieces-a}, $\sum_i\|v_{s_i}\|_W<\infty$, so that the
partial sums $g_k:=\sum_{i\le k}|v_{s_i}|$ converge in $W$. Their quasi continuous
representatives $\sum_{i\le k}|\qc v_{s_i}|$ are nondecreasing with respect to $k$, and a subsequence
converges quasi everywhere to a finite limit by Lemma~\ref{lem:qc}\ref{q3}-\ref{q4}. Therefore
$\qc v_{s_i}\to0$ quasi everywhere. The Borel sets $E_m:=\bigcap_{i\ge m}F_{s_i}$ increase with
$m$, and the complement of their union is contained in the set where $\qc v_{s_i}\ge1$ for
infinitely many $i$, together with the exceptional sets of the representatives; this is a polar
set, and it is $\varpi$-null. Since $E_m\subset F_{s_m}$, \eqref{eq:en-pieces-b} gives
\eqref{eq:en-pieces} with $C_m:=s_m^{-1}\|v_{s_m}\|_W^{p-1}$.
\end{proof}

The third lemma is the core of this section. It is a quantitative form of the strong minimum
principle: a nonnegative function which is produced by a source $\varpi^+$ and a sink $\varpi^-$
cannot vanish on a set of positive density near the source, unless the sink is at least as
strong as the source. For a ball $B_r$ we use the terminology of
Subsection~\ref{ssol} with $B_r$ in place of $\Omega$: a finite signed measure
$\varkappa$ on $B_r$ is an energy measure on $B_r$ if
$|\int_{B_r}\phi\di\varkappa|\le c\|\phi\|_{W^{1,p}(B_r)}$ holds for all $\phi\in C_c^\infty(B_r)$.
Lemmas~\ref{energylem-measure} and~\ref{energylem} apply in the Lipschitz domain $B_r$.
The proof rests on the lower bound in \eqref{eq:wolff}, which goes back to \cite{KM92}.

\begin{lemma}[Source and sink]\label{sosilem}
Let $B_r\equiv B_r(x_0)\subset\R^n$ be a ball, let $b(\cdot)$ be a centered field in $B_r$ with constants
$\nu,\Lambda$, and let $c_*>0$. There exists a constant $c\equiv c(\data,c_*)$ with the following property.
Let $Y\in W^{1,p}(B_r)$ be such that $Y\ge0$ holds almost everywhere, $F\in L^{p'}(B_r;\R^n)$, and let
$\varpi^+,\varpi^-$ be finite nonnegative Radon measures on $B_r$ such that
\begin{equation}\label{eq:ss-eq}
\int_{B_r}b(x,DY)\cdot D\phi\dx=\int_{B_r}\phi\di\varpi^+-\int_{B_r}\phi\di\varpi^--\int_{B_r}F
\cdot D\phi\dx\qquad\text{holds for all }\phi\in C_c^\infty(B_r) .
\end{equation}
Assume that $\varpi^+$ and $\varpi^-$ do not charge polar sets, and that
\begin{equation}\label{eq:ss-zero}
\big|\{Y=0\}\cap B_{r/16}(x_0)\big|\ge c_*\,r^n .
\end{equation}
Then
\begin{equation}\label{eq:ss}
\varpi^+\big(B_{r/16}(x_0)\big)\le c\Big(\varpi^-(B_r)+r^{(n-p)/p}\,\|F\|_{L^{p'}(B_r)}\Big) .
\end{equation}
\end{lemma}

\begin{proof}
All the Sobolev functions considered in the following are defined on $B_r$, and $C_S\equiv C_S(n,p)$ denotes the constant in
Sobolev's inequality $\|v\|_{L^{p^*}(B_r)}\le C_S\|Dv\|_{L^p(B_r)}$, which is valid for every $v\in W^{1,p}_0(B_r)$. The proof goes in five steps.

\emph{Step 1: Comparison functions.} By \eqref{eq:ss-eq} the measure $\varpi^+-\varpi^-$ is an
energy measure on $B_r$. Let $E_m$ be the sets given by Lemma~\ref{energylem-pieces} for the
measure $\varpi^++\varpi^-$, extended by zero to $\R^n$. Then
$\one_{E_m}\to1$ almost everywhere with respect to $\varpi^++\varpi^-$, and $\one_{E_m}\varpi^+$ and
$\one_{E_m}\varpi^-$ are energy measures on $B_r$, since by \eqref{eq:en-pieces} we have
$\int_{E_m}|\phi|\di\varpi^\pm\le C_m\|\phi\|_{W^{1,p}(B_r)}$ for all $\phi\in C_c^\infty(B_r)$. We set
\[
\varkappa_m^\pm:=\one_{E_m}\varpi^\pm,\qquad
\mathfrak r_m:=(\varpi^+-\varpi^-)-(\varkappa_m^+-\varkappa_m^-)=(1-\one_{E_m})(\varpi^+-\varpi^-) .
\]
These are energy measures on $B_r$, and by dominated convergence we have
\begin{equation}\label{eq:ss-rho}
\TV{\mathfrak r_m}\le\int_{B_r}(1-\one_{E_m})\di (\varpi^++\varpi^-)\longrightarrow0,\qquad
\varkappa_m^+\big(B_{r/16}(x_0)\big)\longrightarrow\varpi^+\big(B_{r/16}(x_0)\big) .
\end{equation}
Let $w',w'',w_m,v_m\in W^{1,p}_0(B_r)$ be the energy solutions, for the field $b(\cdot)$, to
\begin{align*}
\int_{B_r} b(x,Dw')\cdot D\phi\dx&=\langle\varpi^+-\varpi^-,\phi\rangle-\int_{B_r} F\cdot D\phi\dx,&
\int_{B_r} b(x,Dw'')\cdot D\phi\dx&=\langle\varpi^+-\varpi^-,\phi\rangle,\\
\int_{B_r} b(x,Dw_m)\cdot D\phi\dx&=\langle\varkappa_m^+-\varkappa_m^-,\phi\rangle,&
\int_{B_r} b(x,Dv_m)\cdot D\phi\dx&=\langle\varkappa_m^+,\phi\rangle,
\end{align*}
for all $\phi\in W^{1,p}_0(B_r)$.

\emph{Step 2: $w'\le Y$.} By \eqref{eq:ss-eq} and density, $Y$ satisfies the equation of $w'$
for all $\phi\in W^{1,p}_0(B_r)$. Since $Y\ge0$, the trace of $(w'-Y)_+$ on $\partial B_r$
vanishes, so that $(w'-Y)_+\in W^{1,p}_0(B_r)$. Testing the difference of the two equations with
this function and using $\eqref{bstruc}_2$ we get $\nu\int_{B_r}|D(w'-Y)_+|^p\dx\le0$, and therefore
$w'\le Y$ holds almost everywhere. In particular, we have
\begin{equation}\label{eq:ss-N0}
w'\le0\qquad\text{almost everywhere on } Z_0:=\{Y=0\}\cap B_{r/16}(x_0) .
\end{equation}

\emph{Step 3: Stability.} Testing the difference of the equations of $w'$ and $w''$ with
$w'-w''$ we find $\nu\|D(w'-w'')\|_{L^p(B_r)}^p\le\|F\|_{L^{p'}(B_r)}\|D(w'-w'')\|_{L^p(B_r)}$, and therefore
\begin{equation}\label{eq:ss-1}
\|w'-w''\|_{L^{p^*}(B_r)}\le C_S\big(\|F\|_{L^{p'}(B_r)}/\nu\big)^{1/(p-1)} .
\end{equation}
Let $t>0$. Testing the difference of the equations of $w''$ and $w_m$ with $T_t(w''-w_m)$, and
using Lemma~\ref{energylem-measure} and Lemma~\ref{lem:qc}\ref{q4}, we get
$\nu\int_{B_r}|DT_t(w''-w_m)|^p\dx\le\int_{B_r} T_t(\qc{w''}-\qc w_m)\di\mathfrak r_m\le t\,\TV{\mathfrak r_m}$.
By Chebyshev's and Sobolev's inequalities, as in the proof of Lemma~\ref{lem:weak}, we obtain
\begin{equation}\label{eq:ss-2}
\big|\{|w''-w_m|\ge t\}\big|\le t^{-p^*}\|T_t(w''-w_m)\|_{L^{p^*}(B_r)}^{p^*}\le
C_S^{p^*}\Big(\frac{\TV{\mathfrak r_m}}{\nu\,t^{p-1}}\Big)^{n/(n-p)} .
\end{equation}
In the same way, since the data of $v_m$ and $w_m$ differ by $\varkappa_m^-$ and
$\varkappa_m^-(B_r)\le\varpi^-(B_r)$, we have
\begin{equation}\label{eq:ss-3}
\big|\{|v_m-w_m|\ge t\}\big|\le C_S^{p^*}\Big(\frac{\varpi^-(B_r)}{\nu\,t^{p-1}}\Big)^{n/(n-p)} .
\end{equation}

\emph{Step 4: A lower bound for $v_m$.} First, it is $v_m\ge0$. Indeed, with $k>0$ the function
$T_k((v_m)_-)\in W^{1,p}_0(B_r)$ is bounded and nonnegative, and testing with it gives
\[
-\nu\int_{B_r}|DT_k((v_m)_-)|^p\dx\ge\int_{B_r} b(x,Dv_m)\cdot DT_k((v_m)_-)\dx=
\int_{B_r}\qc{T_k((v_m)_-)}\di\varkappa_m^+\ge0 ,
\]
so that $(v_m)_-=0$. Next, the constant sequences $v_{1,j}:=v_m$, $m_{1,j}:=\varkappa_m^+$
satisfy the assumptions \textup{(L)} of Section~\ref{fluxsec} in $Q\equiv B_r$, with nonnegative
measures. By Lemma~\ref{lem:super}\ref{su3}, $v_m$ coincides almost everywhere with a
$b$-superharmonic function in $B_r$ whose Riesz measure is $\varkappa_m^+$, and this function is
nonnegative by Proposition~\ref{thm:potential}\ref{p-b}. Let $y\in B_{r/16}(x_0)$. Then
$B_{3r/4}(y)\subset B_r$ and $B_\varrho(y)\supset B_{r/16}(x_0)$ for $\varrho\ge r/8$, so that the lower bound
in \eqref{eq:wolff}, used with radius $r/4$, gives that for almost every $y\in B_{r/16}(x_0)$ it holds that
\begin{equation}\label{eq:ss-4}
v_m(y)\ge\frac1{c_W}\int_{r/8}^{r/4}\Big(\frac{\varkappa_m^+(B_\varrho(y))}{\varrho^{n-p}}\Big)^{1/(p-1)}
\frac{{\rm d}\varrho}{\varrho}\ge \mathsf h_m:=c_1\Big(\frac{\varkappa_m^+(B_{r/16}(x_0))}{r^{n-p}}\Big)^{1/(p-1)},
\end{equation}
with $c_1:=4^{(n-p)/(p-1)}\log2/c_W$.

\emph{Step 5: Conclusion.} Let $\mathsf h:=c_1\big(\varpi^+(B_{r/16}(x_0))/r^{n-p}\big)^{1/(p-1)}$; by
\eqref{eq:ss-rho}, $\mathsf h_m\to \mathsf h$. If $\mathsf h=0$ there is nothing to prove. Let $\mathsf h>0$ and let $m$ be so
large that $\mathsf h_m\ge \mathsf h/2$. By \eqref{eq:ss-N0} and \eqref{eq:ss-4}, almost everywhere on $Z_0$ we have
\[
\frac {\mathsf h}2\le \mathsf h_m\le v_m-w'=(v_m-w_m)+(w_m-w'')+(w''-w') ,
\]
so that at least one of the three differences is at least $\mathsf h/6$. By \eqref{eq:ss-zero},
\eqref{eq:ss-3}, \eqref{eq:ss-2} and \eqref{eq:ss-1}, we obtain
\[
c_*r^n\le|Z_0|\le C_S^{p^*}\Big(\frac{6^{p-1}\varpi^-(B_r)}{\nu\,\mathsf h^{p-1}}\Big)^{n/(n-p)}
+C_S^{p^*}\Big(\frac{6^{p-1}\TV{\mathfrak r_m}}{\nu\,\mathsf h^{p-1}}\Big)^{n/(n-p)}
+\Big(\frac{6\,C_S\,\|F\|_{L^{p'}(B_r)}^{1/(p-1)}}{\nu^{1/(p-1)}\,\mathsf h}\Big)^{p^*} .
\]
Letting $m\to\infty$, the middle term disappears by \eqref{eq:ss-rho}, and one of the two
remaining terms is at least $c_*r^n/2$. In the first case we have
$\mathsf h^{p-1}r^{n-p}\le c\varpi^-(B_r)$. In the second case it is
$\mathsf h\le c\|F\|_{L^{p'}(B_r)}^{1/(p-1)}r^{-n/p^*}$, that is,
$\mathsf h^{p-1}r^{n-p}\le c\|F\|_{L^{p'}(B_r)}\,r^{(n-p)-(p-1)(n-p)/p}=c\|F\|_{L^{p'}(B_r)}\,r^{(n-p)/p}$. Since
$\mathsf h^{p-1}r^{n-p}=c_1^{p-1}\varpi^+(B_{r/16}(x_0))$, this is \eqref{eq:ss}.
\end{proof}

The fourth lemma provides the radii at which measures will be compared. Recall that $n\ge3$,
since $2<p<n$.
The first two assertions are standard density properties; compare with \cite[Chapter~6]{Mat}.

\begin{lemma}[Densities and good radii]\label{lem:good-radii}
Let $\Xi$ be a finite nonnegative Borel measure on $\R^n$ with compact support.
\begin{enumerate}[label=\textup{(\roman*)}]
\item\label{gr1} $\displaystyle\limsup_{r\to0}\,r^{-n}\,\Xi\big(\overline{B_r(x)}\big)>0$ holds for
$\Xi$-almost every $x\in \R^n$.
\item\label{gr2} If $\mathsf N\subset\R^n$ is a polar Borel set, then
$\displaystyle\limsup_{r\to0}\,r^{1-n}\,\Xi\big(\overline{B_r(x)}\big)=\infty$ holds for
$\Xi$-almost every $x\in\mathsf N$.
\item\label{gr3} Let $x\in\R^n$ and $\gamma>0$ be such that
$\limsup_{r\to0}r^{-\gamma}\,\Xi(\overline{B_r(x)})=\infty$. Then for every $K\ge1$ and every
$r_0>0$ there exists $r\in(0,r_0)$ such that
\begin{equation}\label{eq:good-r}
\Xi\big(\overline{B_r(x)}\big)\ge K\,r^\gamma\qquad\text{and}\qquad
\Xi\big(\overline{B_r(x)}\big)\le2\cdot32^\gamma\;\Xi\big(\overline{B_{r/32}(x)}\big) .
\end{equation}
\end{enumerate}
\end{lemma}

\begin{proof}
We denote $\varphi_x(r):=\Xi(\overline{B_r(x)})$. This function is nondecreasing and right continuous
with respect to $r$ and upper semicontinuous with respect to $x$; as a consequence, the sets $A_{t,m}$ and
$A'_{K,m}$ considered below are Borel sets, as it is sufficient to consider rational radii in their definitions.

As for \ref{gr1}, with $t>0$ and $m\in\N$, let $A_{t,m}$ be the set of all points $x$ in the support of $\Xi$ such
that $\varphi_x(r)\le t\,r^n$ holds for all $0<r\le1/m$. Let $Q_0$ be a closed cube of side $L$
containing the support of $\Xi$. With $0<d\le1/m$, we cover $Q_0$ by at most $(1+L\sqrt n/d)^n$ closed
cubes of diameter not exceeding $d$. A cube of this family which contains a point $x\in A_{t,m}$ is
contained in $\overline{B_d(x)}$, so that its measure does not exceed $t\,d^n$. Therefore
$\Xi(A_{t,m})\le t\,(d+L\sqrt n)^n$, and letting $d\to0$ we get
$\Xi(A_{t,m})\le t\,(L\sqrt n)^n$. The sets $A_{t,m}$ increase with $m$, and for every $t>0$
their union contains the set $A_0$ of all points of the support at which the upper limit in
\ref{gr1} vanishes. Thus $\Xi(A_0)\le t\,(L\sqrt n)^n$ holds for every $t>0$, that is, $\Xi(A_0)=0$.

As for \ref{gr2}, since $\mathsf N$ is polar and $n-1>n-p$, the $(n-1)$-dimensional Hausdorff measure of
$\mathsf N$ vanishes; see \cite[Section~4.7.2]{EG}. With $K,m\in\N$, let $A'_{K,m}$ be the set of
all $x\in\mathsf N$ such that $\varphi_x(r)\le K\,r^{n-1}$ holds for all $0<r\le1/m$, and let $\eps>0$.
There exist countably many sets $G_i$ covering $A'_{K,m}$, with diameters smaller than
$d_i\in(0,1/m)$ and such that $\sum_id_i^{n-1}<\eps$; we may assume that every $G_i$ contains a point
$x_i\in A'_{K,m}$. Then $G_i\subset\overline{B_{d_i}(x_i)}$, and
\[
\Xi(A'_{K,m})\le\sum_i\varphi_{x_i}(d_i)\le K\sum_id_i^{n-1}<K\,\eps .
\]
Therefore $\Xi(A'_{K,m})=0$ for all $K$ and $m$, and the union of these sets is the set of all
$x\in\mathsf N$ at which the upper limit in \ref{gr2} is finite.

Finally, for \ref{gr3}, we let $\varphi:=\varphi_x$ and $\vartheta(r):=r^{-\gamma}\varphi(r)$. Assume, by
contradiction, that for some $K\ge1$ and $r_0>0$ no $r\in(0,r_0)$ satisfies \eqref{eq:good-r}. The
second inequality in \eqref{eq:good-r} fails at $r$ if and only if
$\vartheta(r/32)<\vartheta(r)/2$. Thus every $r\in(0,r_0)$ satisfies
\begin{equation}\label{eq:good-r-alt}
\varphi(r)<K\,r^\gamma\qquad\text{or}\qquad\vartheta(r/32)<\tfrac12\,\vartheta(r) .
\end{equation}
Let $\varrho\in(0,r_0/32)$ be such that $\vartheta(\varrho)\ge32^\gamma K$, and let $i\ge1$ be the
integer such that $32^i\varrho<r_0\le32^{i+1}\varrho$. We claim that $\vartheta(32^l\varrho)\ge2^l\vartheta(\varrho)$
holds for $0\le l\le i$. This is trivial for $l=0$. Assume it for some $l<i$ and apply
\eqref{eq:good-r-alt} with $r:=32^{l+1}\varrho<r_0$. The first alternative would give
$\varphi(32^l\varrho)\le\varphi(r)<K\,r^\gamma$, that is,
$\vartheta(32^l\varrho)<32^\gamma K\le\vartheta(\varrho)$, which contradicts the induction hypothesis.
Therefore the second alternative holds, and
$\vartheta(32^{l+1}\varrho)>2\,\vartheta(32^l\varrho)\ge2^{l+1}\vartheta(\varrho)$. This proves the claim.
Since $32^i\varrho\ge r_0/32$, we conclude that
\[
\vartheta(\varrho)\le2^{-i}\,\vartheta(32^i\varrho)\le2^{-i}\,\Xi(\R^n)\,(32/r_0)^\gamma .
\]
As $\varrho\to0$ we have $i\to\infty$. Therefore $\vartheta(\varrho)<32^\gamma K$ holds for all sufficiently
small $\varrho$, which contradicts the assumption that $\vartheta$ is unbounded near zero.
\end{proof}

The next lemma contains the part of the argument which concerns measures only. In the proof of
Proposition~\ref{no-excessp} it will be applied three times: in the Dirichlet problem, in a
neighborhood of $\bO$, to the extension by zero of a function whose truncations have zero trace;
and, in the Neumann problem, in $\Omega$ and in the boundary charts after folding. In these applications
$\beta^\pm$ are limits of level measures of a function $w$, the measures $\mathsf s_\ell^\pm$
dominate the sinks of the functions $(\min\{\pm w,k\}-\ell)_+$, and the inequalities we
assume are provided by Lemma~\ref{sosilem}. We set
\[
c_\circ:=\frac{|B_1|}{2\cdot16^n},\qquad\text{so that}\qquad c_\circ\,r^n=\tfrac12\,|B_{r/16}| .
\]

\begin{lemma}[Local form of the argument]\label{locexlem}
Let $Q\subset\R^n$ be a bounded open set, and let $w\in L^1(Q)$ be such that
$T_jw\in W^{1,p}(Q)$ and $\int_Q|DT_jw|^p\dx\le C_w\,j$ for every $j\in\N$; let $\qc w$ be the
function from Lemma~\ref{lem:finite}, which is defined and finite quasi everywhere in $Q$. Let
$\beta^+,\beta^-$ be finite nonnegative Borel measures on $Q$. For every integer $\ell\ge1$ let
$\mathsf s_\ell^+,\mathsf s_\ell^-$ be nonnegative Borel measures on $Q$, with masses bounded
independently of $\ell$, which do not charge polar sets and are carried by
$\{\qc w\ge\ell\}$ and by $\{\qc w\le-\ell\}$, respectively. Assume that there exist constants
$c_*\in(0,c_\circ]$ and $C_1$ such that for every integer $\ell\ge1$ and every ball
$B_r(x_0)\subset Q$ the following holds:
\begin{enumerate}[label=\textup{(\alph*)}]
\item\label{le-a} if $|B_{r/16}(x_0)\setminus\{w>\ell\}|\ge c_*\,r^n$, then
\[
\beta^+\big(B_{r/16}(x_0)\big)\le C_1\Big(\mathsf s_\ell^+\big(B_r(x_0)\big)+r^{(n-p)/p}\,
\big|\{w>\ell\}\cap B_r(x_0)\big|^{1/p'}\Big) ;
\]
\item\label{le-b} if $|B_{r/16}(x_0)\setminus\{w<-\ell\}|\ge c_*\,r^n$, then the same
inequality holds with $\beta^-$, $\mathsf s_\ell^-$ and $\{w<-\ell\}$ in place of $\beta^+$,
$\mathsf s_\ell^+$ and $\{w>\ell\}$.
\end{enumerate}
Then:
\begin{enumerate}[label=\textup{(\roman*)}]
\item\label{le-1} there exists a polar Borel set $\mathsf N\subset Q$ such that
$\beta^+(Q\setminus\mathsf N)=\beta^-(Q\setminus\mathsf N)=0$;
\item\label{le-2} $\beta^+$ and $\beta^-$ are mutually singular;
\item\label{le-3} if $E\subset Q$ is a Borel set and every $x\in E$ has a radius $r_x>0$ such
that $|\{w=0\}\cap B_s(x)|\ge16^n\,c_*\,s^n$ holds for all $0<s<r_x$, then $\beta^+(E)=\beta^-(E)=0$.
\end{enumerate}
\end{lemma}

Thus no part of $\beta^\pm$ sits at points where $w$ has a finite approximate limit, which are
quasi all points of $Q$, or at points near which $w$ vanishes on a fixed fraction of all small
balls; and at the remaining points $\beta^+$ and $\beta^-$ cannot both be present, since $w$
cannot be larger than one and at the same time smaller than minus one on most of the same ball.

\begin{proof} The proof goes in five steps.

\emph{Step 1: A reference measure and its typical points.} By Lemma~\ref{lem:qc}\ref{q1}-\ref{q2},
applied to the functions $\zeta\,T_jw$ with $\zeta\in C_c^\infty(Q)$, and by
Lemma~\ref{lem:finite}, there exists a polar Borel set $\mathsf N\subset Q$ such that for every
$x\in Q\setminus\mathsf N$ the value $\qc w(x)$ is defined and finite and
\begin{equation}\label{eq:le-leb}
\lim_{r\to0}\mint_{B_r(x)}\big|T_jw(y)-T_j\big(\qc w(x)\big)\big|\dy=0\qquad\text{holds for every }
j\in\N .
\end{equation}
We may assume that $\qc w$ is a Borel function on $Q\setminus\mathsf N$, and we regard
$\{\qc w\ge\ell\}$ and $\{\qc w\le-\ell\}$ as Borel subsets of $Q\setminus\mathsf N$; they
still carry $\mathsf s_\ell^+$ and $\mathsf s_\ell^-$, since these measures do not charge
$\mathsf N$. We let
\[
\Xi:=\beta^++\beta^-+\sum_{\ell=1}^\infty2^{-\ell}\big(\mathsf s_\ell^++\mathsf s_\ell^-\big)
+\sum_{j=1}^\infty\frac{2^{-j}}{j}\,|DT_jw|^p\dx ,
\]
extended by zero outside $Q$. This is a finite nonnegative Borel measure on $\R^n$ with compact
support, and each of the measures $\beta^\pm$, $\mathsf s_\ell^\pm$ and $|DT_jw|^p\dx$ is bounded
by a constant multiple of $\Xi$; let $f^\pm$ be Borel functions such that $\beta^\pm=f^\pm\,\Xi$. By
Lemma~\ref{lem:diff}\ref{d2} and Lemma~\ref{lem:good-radii}\ref{gr1}-\ref{gr2} there exists a
Borel set $\mathsf N_\Xi\subset Q$ such that $\Xi(\mathsf N_\Xi)=0$ and every
$x\in Q\setminus\mathsf N_\Xi$ has the following properties:
\begin{enumerate}[label=\textup{(P\arabic*)}]
\item\label{y1} $\Xi(\overline{B_r(x)})>0$ for all $r>0$, and
$\beta^\pm(\overline{B_r(x)})/\Xi(\overline{B_r(x)})\to f^\pm(x)$ as $r\to0$;
\item\label{y2} for every integer $\ell\ge1$,
$\mathsf s_\ell^+(\overline{B_r(x)})/\Xi(\overline{B_r(x)})\to0$ as $r\to0$ unless
$x\notin\mathsf N$ and $\qc w(x)\ge\ell$, and
$\mathsf s_\ell^-(\overline{B_r(x)})/\Xi(\overline{B_r(x)})\to0$ unless $x\notin\mathsf N$ and
$\qc w(x)\le-\ell$;
\item\label{y3} $\limsup_{r\to0}r^{-n}\,\Xi(\overline{B_r(x)})>0$;
\item\label{y4} if $x\in\mathsf N$, then $\limsup_{r\to0}r^{1-n}\,\Xi(\overline{B_r(x)})=\infty$.
\end{enumerate}
As for \ref{y2}, we have used that the density of $\mathsf s_\ell^\pm$ with respect to $\Xi$ vanishes
$\Xi$-almost everywhere outside a Borel set which carries $\mathsf s_\ell^\pm$.

We record the form in which \ref{le-a} and \ref{le-b} will be used. Let
$x_0\in Q\setminus\mathsf N_\Xi$, let $\ell\ge1$ be an integer and $B_r(x_0)\subset Q$. Assume that
the hypothesis of \ref{le-a} holds and that
$\Xi(\overline{B_r(x_0)})\le C_d\,\Xi(\overline{B_{r/32}(x_0)})$ holds for some constant $C_d$. Since
$\overline{B_{r/32}(x_0)}\subset B_{r/16}(x_0)$, \ref{le-a} gives
\begin{equation}\label{eq:le-ratio}
\frac{\beta^+\big(\overline{B_{r/32}(x_0)}\big)}{\Xi\big(\overline{B_{r/32}(x_0)}\big)}\le C_d\,C_1
\bigg(\frac{\mathsf s_\ell^+\big(\overline{B_r(x_0)}\big)}{\Xi\big(\overline{B_r(x_0)}\big)}
+\frac{r^{(n-p)/p}\,|\{w>\ell\}\cap B_r(x_0)|^{1/p'}}{\Xi\big(\overline{B_r(x_0)}\big)}\bigg) ,
\end{equation}
and similarly for $\beta^-$, with $\mathsf s_\ell^-$ and $\{w<-\ell\}$, under the hypothesis of
\ref{le-b}. In Steps~2 and~4 we shall use the exponent
\[
n':=n+\frac{p(p-2)}2\in\big(n,\,n+p(p-2)\big) ,
\]
and we note that, whenever $\Theta>0$ and $r>0$ are such that $\Xi(\overline{B_r(x_0)})\ge r^{n'}$, it holds that
\begin{equation}\label{eq:le-load}
\frac{r^{(n-p)/p}\,\big(\Theta\,r^p\,\Xi(\overline{B_r(x_0)})\big)^{1/p'}}{\Xi(\overline{B_r(x_0)})}
=\Theta^{1/p'}\bigg(\frac{r^{n+p(p-2)}}{\Xi(\overline{B_r(x_0)})}\bigg)^{1/p}\le\Theta^{1/p'}\,
r^{(p-2)/2} ,
\end{equation}
since $(n-p)+p(p-1)=n+p(p-2)$. Moreover, by \ref{y3}, we have
$\limsup_{r\to0}r^{-n'}\,\Xi(\overline{B_r(x_0)})=\infty$, and
Lemma~\ref{lem:good-radii}\ref{gr3}, with $\gamma=n'$ and $K=1$, provides for every $r_0>0$
radii $r_i\to0$, $r_i<r_0$, such that
\begin{equation}\label{eq:le-radii}
\Xi\big(\overline{B_{r_i}(x_0)}\big)\ge r_i^{n'},\qquad
\Xi\big(\overline{B_{r_i}(x_0)}\big)\le C_d\,\Xi\big(\overline{B_{r_i/32}(x_0)}\big),\qquad
C_d:=2\cdot32^{n'} .
\end{equation}

\emph{Step 2: Points with a finite approximate limit.} Let
$x_0\in Q\setminus(\mathsf N\cup\mathsf N_\Xi)$, and let $\ell\ge1$ be an integer such that
$\ell\ge\qc w(x_0)+1$. By \eqref{eq:le-leb} with $j=\ell+1$, and since
$T_{\ell+1}(\qc w(x_0))\le\ell-1$, there exists $r_0>0$ such that $B_{r_0}(x_0)\subset Q$ and
\begin{equation}\label{eq:le-thin}
\big|\{T_{\ell+1}w>\ell-\tfrac12\}\cap B_r(x_0)\big|\le2\int_{B_r(x_0)}\big|T_{\ell+1}w-T_{\ell+1}
\big(\qc w(x_0)\big)\big|\dx\le\frac{|B_r|}{2\cdot16^n}\qquad\text{for }0<r<r_0 .
\end{equation}
Let $0<r<r_0$. The set $\{w>\ell\}\cap B_{r/16}(x_0)$ is contained in the set on the left-hand side of
\eqref{eq:le-thin}, and $|B_r|/(2\cdot16^n)=c_\circ r^n=\frac12|B_{r/16}|$; therefore
$|B_{r/16}(x_0)\setminus\{w>\ell\}|\ge c_\circ r^n\ge c_*r^n$, that is, the hypothesis of
\ref{le-a} holds. The function $v:=(T_{\ell+1}w-\ell+\frac12)_+\in W^{1,p}(B_r(x_0))$ vanishes on
a subset of $B_r(x_0)$ of measure at least $|B_r|/2$, it satisfies $|Dv|\le|DT_{\ell+1}w|$, and
$v\ge\frac12$ on $\{w>\ell\}$. By Lemma~\ref{lem:collar-ineq}\ref{ci0}, we find
\[
\big|\{w>\ell\}\cap B_r(x_0)\big|\le2^p\int_{B_r(x_0)}v^p\dx\le c\,r^p\int_{B_r(x_0)}
|DT_{\ell+1}w|^p\dx\le\Theta_\ell\,r^p\;\Xi\big(\overline{B_r(x_0)}\big) ,
\]
with $\Theta_\ell:=c\,2^{\ell+1}(\ell+1)$. We apply \eqref{eq:le-ratio} along the radii
$r_i<r_0$ from \eqref{eq:le-radii}. The first term in the bracket tends to zero by \ref{y2},
since $\qc w(x_0)<\ell$, and the second one does not exceed $\Theta_\ell^{1/p'}r_i^{(p-2)/2}$, by
\eqref{eq:le-load}; it tends to zero since $p>2$. By \ref{y1} the left-hand side tends to
$f^+(x_0)$. Therefore $f^+(x_0)=0$. The same argument, with \ref{le-b} and an integer $\ell\ge1$
such that $\ell\ge-\qc w(x_0)+1$, gives that $f^-(x_0)=0$.

\emph{Step 3: The remaining points.} Let $x_0\in\mathsf N\setminus\mathsf N_\Xi$; we show that
$f^+(x_0)=0$ or $f^-(x_0)=0$. Fix $K\ge1$. By \ref{y4} and
Lemma~\ref{lem:good-radii}\ref{gr3}, with $\gamma=n-1$, there exist radii $r_i\to0$ such that
$B_{r_i}(x_0)\subset Q$ and
\[
\Xi\big(\overline{B_{r_i}(x_0)}\big)\ge K\,r_i^{n-1},\qquad
\Xi\big(\overline{B_{r_i}(x_0)}\big)\le C_d'\,\Xi\big(\overline{B_{r_i/32}(x_0)}\big),\qquad
C_d':=2\cdot32^{n-1} .
\]
We take $\ell=1$. The sets $\{w>1\}$ and $\{w<-1\}$ are disjoint, so that for every $i$ at
least one of them occupies at most one half of the ball $B_{r_i/16}(x_0)$; since
$c_*\le c_\circ$, this means that the hypothesis of \ref{le-a} or the one of \ref{le-b}
holds. Assume that the first case occurs for infinitely many indices $i$. For these $i$ we apply
\eqref{eq:le-ratio} with $r\equiv r_i$, with $C_d'$ in place of $C_d$, and with the trivial bound
$|\{w>1\}\cap B_r(x_0)|\le|B_1|r^n$: since $(n-p)/p+n/p'=n-1$, the second term in the bracket
does not exceed $|B_1|^{1/p'}r_i^{n-1}/\Xi(\overline{B_{r_i}(x_0)})\le|B_1|^{1/p'}/K$, and the first
one tends to zero by \ref{y2}, since $x_0\in\mathsf N$. Therefore
$f^+(x_0)\le C_d'\,C_1|B_1|^{1/p'}/K$. If the second case occurs for infinitely many $i$, the
same bound holds for $f^-(x_0)$. Thus
$\min\{f^+(x_0),f^-(x_0)\}\le C_d'\,C_1|B_1|^{1/p'}/K$ holds for every $K\ge1$, and the minimum
vanishes.

\emph{Step 4: Points near which $w$ vanishes on a fixed fraction of the balls.} Let $E$ be as
in \ref{le-3}, and let $x_0\in(E\cap\mathsf N)\setminus\mathsf N_\Xi$. Let $r_0>0$ be such that
$r_0\le r_{x_0}$ and $B_{r_0}(x_0)\subset Q$, and let $0<r<r_0$. The set
$Z:=\{w=0\}\cap B_r(x_0)$ satisfies $|Z|\ge16^nc_*r^n$. First, we have
$|B_{r/16}(x_0)\setminus\{w>1\}|\ge|\{w=0\}\cap B_{r/16}(x_0)|\ge c_*r^n$, and the same holds
for $\{w<-1\}$; thus the hypotheses of \ref{le-a} and of \ref{le-b} hold with $\ell=1$. Second,
$T_1w\in W^{1,p}(B_r(x_0))$ vanishes on $Z$ and $|T_1w|=1$ on $\{|w|>1\}$, so that
Lemma~\ref{lem:collar-ineq}\ref{ci0} gives
\[
\big|\{|w|>1\}\cap B_r(x_0)\big|\le\int_{B_r(x_0)}|T_1w|^p\dx\le c\,\frac{|B_1|}{16^nc_*}\,r^p
\int_{B_r(x_0)}|DT_1w|^p\dx\le\Theta\,r^p\;\Xi\big(\overline{B_r(x_0)}\big) ,
\]
with $\Theta:=2c|B_1|/(16^nc_*)$. We apply \eqref{eq:le-ratio} with $\ell=1$ along the radii
$r_i<r_0$ from \eqref{eq:le-radii}. The first term in the bracket tends to zero by \ref{y2},
since $x_0\in\mathsf N$, and the second one does not exceed $\Theta^{1/p'}r_i^{(p-2)/2}$, by
\eqref{eq:le-load}. Therefore $f^+(x_0)=0$, and in the same way $f^-(x_0)=0$.

\emph{Step 5: Conclusion.} By Step~2, $f^\pm=0$ holds $\Xi$-almost everywhere on $Q\setminus\mathsf N$,
that is, $\beta^\pm(Q\setminus\mathsf N)=0$; this is \ref{le-1}. By Steps~2 and~3, $f^+f^-=0$ holds
$\Xi$-almost everywhere, so that $\beta^+$ and $\beta^-$ are carried by the disjoint Borel sets
$\{f^+>0\}\setminus\{f^->0\}$ and $\{f^->0\}$; this is \ref{le-2}. If $E$ is as in \ref{le-3},
then $f^\pm=0$ holds $\Xi$-almost everywhere on $E$, by Steps~2 and~4, and therefore
$\beta^\pm(E)=0$. The proof is complete.
\end{proof}

\subsection{Truncations whose data have bounded total variation}\label{ssec:T}

We now describe the class of functions to which the main argument applies.
Equations satisfied by the truncations of solutions to measure data problems are considered in \cite{BM94,DMM}; see also \cite[Definition~2.29]{DMOP}.

\paragraph{Assumption (T).}
\emph{The function $\bar u$ belongs to $L^1(\Omega)$, $T_k\bar u\in V$ for every $k>0$, and
there exists $M_0<\infty$ such that}
\begin{equation}\label{eq:T-hyp}
\Big|\int_\Omega a(x,DT_k\bar u)\cdot D\phi\dx\Big|\le M_0\,\sup_{\Omega}|\phi|\qquad\text{\emph{holds for all
admissible }}\phi\text{ \emph{and all} }k>0 .
\end{equation}

Assume \textup{(T)}. Admissible functions are dense in $C_0(\Omega)$ in the Dirichlet problem, and
in $C(\bO)$ in the Neumann problem. By the Riesz representation theorem there exist finite signed
measures $m_k$ on $\Mo$, $k>0$, such that $|m_k|(\Mo)\le M_0$ and
$\int_\Omega a(x,DT_k\bar u)\cdot D\phi\dx=\int_{\Mo}\phi\di m_k$ for all admissible $\phi$. Since
$a(\cdot,DT_k\bar u)\in L^{p'}(\Omega;\R^n)$, each $m_k$ is an energy measure on $\Mo$ and
$T_k\bar u$ is an energy solution for $(a,m_k,0)$; in the Neumann problem the choice
$\phi\equiv1$ gives $m_k(\bO)=0$. By Lemma~\ref{energylem-measure}, $|m_k|$ does not charge polar
sets and
\begin{equation}\label{eq:T-eq}
\int_\Omega a(x,DT_k\bar u)\cdot Dw\dx=\int_{\Mo}\qc w\di m_k\qquad\text{holds for all }w\in V\cap
L^\infty(\Omega) .
\end{equation}
We denote by $\qc{\bar u}$ the function from Lemma~\ref{lem:finite}, so that
$\qc{T_k\bar u}=T_k(\qc{\bar u})$ holds quasi everywhere on $\Mo$. Sets such as
$\{\qc{\bar u}>\ell\}$ are defined up to polar sets; this is immaterial for measures which do not
charge polar sets.

\begin{lemma}[Structure of the truncations]\label{lem:trunc}
Assume \textup{(T)}.
\begin{enumerate}[label=\textup{(\roman*)}]
\item\label{ts1} $\nu\int_\Omega|DT_k\bar u|^p\dx\le k\,M_0$ holds for every $k>0$. The function
$\bar u$ belongs to $W^{1,s}(\Omega)$ for every $1\le s<\sstar$, and to $W^{1,s}_0(\Omega)$ in the
Dirichlet problem; moreover, $DT_k\bar u=\one_{\{|\bar u|<k\}}D\bar u$ for every $k>0$, the flux
$a(\cdot,D\bar u)$ belongs to $L^q(\Omega;\R^n)$ for every $1\le q<n/(n-1)$, and $\qc{\bar u}$ is
finite quasi everywhere on $\Mo$.
\item\label{ts2} There exists a finite signed measure $m_*$ on $\Mo$, with
$|m_*|(\Mo)\le M_0$, which does not charge polar sets and satisfies
\[
m_k\mres\{|\qc{\bar u}|<k\}=m_*\mres\{|\qc{\bar u}|<k\}\qquad\text{for every }k>0 .
\]
\item\label{ts3} For every $k>0$ the measures
\[
\beta_k^+:=m_k\mres\{\qc{\bar u}\ge k\},\qquad\beta_k^-:=-\,m_k\mres\{\qc{\bar u}\le-k\}
\]
are nonnegative, do not charge polar sets, and are carried by $\{\qc{\bar u}=k\}$ and by
$\{\qc{\bar u}=-k\}$, respectively. As a consequence, it holds that
\begin{equation}\label{eq:mk-dec}
m_k=m_*\mres\{|\qc{\bar u}|<k\}+\beta_k^+-\beta_k^-,\qquad
|m_k|(\Mo)=|m_*|\big(\{|\qc{\bar u}|<k\}\big)+\beta_k^+(\Mo)+\beta_k^-(\Mo) .
\end{equation}
\item\label{ts4} There exists a finite signed measure $\mu$ on $\Mo$, with $|\mu|(\Mo)\le M_0$,
such that
\begin{equation}\label{eq:T-mu}
\int_\Omega a(x,D\bar u)\cdot D\phi\dx=\int_{\Mo}\phi\di\mu\qquad\text{holds for all admissible }\phi ,
\end{equation}
and $m_k\to\mu$ vaguely on $\Omega$, respectively weakly on $\bO$, as $k\to\infty$. In the Neumann
problem it is $\mu(\bO)=0$.
\item\label{ts5} The pair $(a^-,-\bar u)$ satisfies \textup{(T)} with the same constant $M_0$.
For this pair the measures $m_k$, $m_*$, $\mu$ and $\beta_k^\pm$ are replaced by $-m_k$, $-m_*$,
$-\mu$ and $\beta_k^\mp$, respectively.
\end{enumerate}
\end{lemma}

\begin{proof}
As for \ref{ts1}, testing \eqref{eq:T-eq} with $w\equiv T_k\bar u$ and using \eqref{eq:a0-cons} we get
\[\nu\int_{\Omega}|DT_k\bar u|^p\dx\le\int_{\Mo} T_k(\qc{\bar u})\di m_k\le k\,M_0\,.\] If $0<k<k'$, then
$T_k\bar u=T_k(T_{k'}\bar u)$, and therefore $DT_k\bar u=\one_{\{|\bar u|<k\}}DT_{k'}\bar u$ by
Lemma~\ref{lem:chain}\ref{c2}; thus there exists a measurable vector field $\mathsf Z$ such that
$DT_k\bar u=\one_{\{|\bar u|<k\}}\mathsf Z$ holds for all $k>0$. Let $\bar c:=0$ in the Dirichlet
problem, and let $\bar c$ be a median of $\bar u$ in the Neumann problem. Fix $k$ and set
$\bar c_k:=T_k(\bar c)$; since $T_k$ is nondecreasing, in the Neumann problem $\bar c_k$ is a
median of $T_k\bar u$. With $t>0$, testing \eqref{eq:T-eq} with
$T_t(T_k\bar u-\bar c_k)\in V\cap L^\infty(\Omega)$ and using \eqref{eq:a0-cons}, we find
\[
\nu\int_\Omega|DT_t(T_k\bar u-\bar c_k)|^p\dx\le\int_{\{|T_k\bar u-\bar c_k|<t\}}a(x,DT_k\bar u)\cdot DT_k\bar
u\dx=\int_{\Mo}T_t\big(T_k(\qc{\bar u})-\bar c_k\big)\di m_k\le t\,M_0 .
\]
The function $T_t(T_k\bar u-\bar c_k)$ has zero trace, respectively zero median, so that
\eqref{eq:sobolev} applies to it. By Lemma~\ref{lem:weak}, with $D\equiv \Omega$,
$w\equiv T_k\bar u$, $c_w\equiv \bar c_k$ and $e\equiv M_0/\nu$, we obtain that
$\|DT_k\bar u\|_{L^s(\Omega)}\le c$ holds for every $1\le s<\sstar$, with $c$ being independent of $k$,
and therefore $\mathsf Z\in L^s(\Omega;\R^n)$ by monotone convergence. Since $T_k\bar u\to\bar u$ in
$L^1(\Omega)$ and $DT_k\bar u\to \mathsf Z$ in $L^s(\Omega;\R^n)$ as $k\to\infty$, the function $\bar u$
belongs to $W^{1,s}(\Omega)$ with $D\bar u=\mathsf Z$, and to $W^{1,s}_0(\Omega)$ in the Dirichlet
problem, where $T_k\bar u\in \Wz\subset W^{1,s}_0(\Omega)$. The integrability of the flux follows
from $\eqref{growth}_1$, since $(p-1)q<\sstar$. Finally, \eqref{eq:linear-growth} holds, and
Lemma~\ref{lem:finite} implies that $\qc{\bar u}$ is finite quasi everywhere on $\Mo$.

As for \ref{ts2}, let $0<k<k'$, let $f\in\Lipc$ have support in $(-k,k)$, and let
$\phi$ be admissible. The function $w:=f(T_k\bar u)\phi=f(T_{k'}\bar u)\phi$ belongs to
$V\cap L^\infty(\Omega)$, and $\qc w=f(\qc{\bar u})\phi$ holds quasi everywhere, by
Lemma~\ref{lem:qc}\ref{q4}. Moreover, $Dw=0$ holds almost everywhere on $\{|\bar u|\ge k\}$ and
$DT_k\bar u=DT_{k'}\bar u$ almost everywhere on $\{|\bar u|<k\}$, so that
$a(x,DT_k\bar u)\cdot Dw=a(x,DT_{k'}\bar u)\cdot Dw$ almost everywhere. Using \eqref{eq:T-eq} for
$k$ and for $k'$, we find
\[
\int_{\Mo} f(\qc{\bar u})\,\phi\di m_k=\int_{\Mo} f(\qc{\bar u})\,\phi\di m_{k'} .
\]
Letting $f$ increase to the indicator function of $(-k,k)$ we obtain that
$m_k\mres\{|\qc{\bar u}|<k\}=m_{k'}\mres\{|\qc{\bar u}|<k\}$. Therefore the measures
$m_k':=m_k\mres\{|\qc{\bar u}|<k\}$ satisfy $m_{k'}'\mres\{|\qc{\bar u}|<k\}=m_k'$ whenever
$k<k'$, and $|m_k'|(\Mo)\le M_0$. As a consequence, for every integer $I\geq 2$ we have
\[
\sum_{i=1}^{I-1}\TV{m_{i+1}'-m_i'}=\sum_{i=1}^{I-1}|m_I'|\big(\{i\le|\qc{\bar u}|<i+1\}\big)\le
|m_I'|(\Mo)\le M_0 ,
\]
so that $m_i'$ converges in total variation, as $i\to\infty$, to a measure $m_*$ such that
$|m_*|(\Mo)\le M_0$ and $m_*\mres\{|\qc{\bar u}|<k\}=m_k'$ for every $k>0$. Since the
measures $|m_k|$ do not charge polar sets, neither does $|m_*|$.

As for \ref{ts3}, let $\phi\ge0$ be admissible, and let $0<\eps<k$. Testing
\eqref{eq:T-eq} with $w\equiv \phi\,\cB_{k-\eps,\eps}(T_k\bar u)\in V\cap L^\infty(\Omega)$, and using \eqref{eq:a0-cons}, we get
\begin{align*}
\int_{\Mo}\phi\,\cB_{k-\eps,\eps}(\qc{\bar u})\di m_k
&=\int_\Omega \cB_{k-\eps,\eps}(T_k\bar u)\,a(x,DT_k\bar u)\cdot D\phi\dx+\frac1\eps\int_{\{k-\eps<\bar
u<k\}}\phi\,a(x,D\bar u)\cdot D\bar u\dx\\
&\ge\int_\Omega \cB_{k-\eps,\eps}(T_k\bar u)\,a(x,DT_k\bar u)\cdot D\phi\dx \,.
\end{align*}
As $\eps\to0$, the functions $\cB_{k-\eps,\eps}(\qc{\bar u})$ converge
quasi everywhere to the indicator function of $\{\qc{\bar u}\ge k\}$, so that the left-hand side
converges to $\int_{\Mo}\phi\di\beta_k^+$. On the right-hand side, we have $|\cB_{k-\eps,\eps}(T_k\bar u)\,a(x,DT_k\bar u)|\le
\one_{\{k-\eps<\bar u<k\}}|a(x,D\bar u)|$, which tends to zero almost everywhere and is bounded by
$|a(x,DT_k\bar u)|\in L^{p'}(\Omega)$; therefore the right-hand side tends to zero. Thus
$\int_{\Mo}\phi\di\beta_k^+\ge0$ for every admissible $\phi\ge0$, that is, $\beta_k^+\ge0$. Next, let $\delta>0$ and
$w:=\phi\,\cB_{k,\delta}(T_{k+\delta}\bar u)\in V\cap L^\infty(\Omega)$. Then $w=0$ and $Dw=0$ hold
almost everywhere on $\{|\bar u|<k\}$, while $a(x,DT_k\bar u)=0$ almost everywhere on
$\{|\bar u|\ge k\}$; therefore \eqref{eq:T-eq} gives $\int_{\Mo}\phi\,\cB_{k,\delta}(\qc{\bar u})\di m_k=0$.
Since $\cB_{k,\delta}(\qc{\bar u})$ vanishes on $\{\qc{\bar u}\le k\}$, this integral equals
$\int_{\Mo}\phi\,\cB_{k,\delta}(\qc{\bar u})\di\beta_k^+$, and we conclude that
$\beta_k^+(\{\qc{\bar u}\ge k+\delta\})=0$ for every $\delta>0$. Thus $\beta_k^+$ is carried by
$\{\qc{\bar u}=k\}$. The statements on $\beta_k^-$ follow from those on $\beta_k^+$, applied to
the pair $(a^-,-\bar u)$; see \ref{ts5}. Since $\qc{\bar u}$ is defined quasi everywhere and
$|m_k|$ does not charge polar sets, $m_k$ is the sum of its restrictions to the three sets
$\{|\qc{\bar u}|<k\}$, $\{\qc{\bar u}\ge k\}$ and $\{\qc{\bar u}\le-k\}$; this and \ref{ts2} give
\eqref{eq:mk-dec}.

As for \ref{ts4}, by \ref{ts1} and \eqref{eq:a0-cons} we have
$a(\cdot,DT_k\bar u)=\one_{\{|\bar u|<k\}}a(\cdot,D\bar u)\to a(\cdot,D\bar u)$ in
$L^1(\Omega;\R^n)$. Therefore $\int_{\Mo}\phi\di m_k\to\int_{\Omega} a(x,D\bar u)\cdot D\phi\dx$ for all
admissible $\phi$, and by \eqref{eq:T-hyp} the limit is bounded by
$M_0\sup_\Omega|\phi|$. This gives the measure $\mu$, and the convergence of $m_k$ follows by
density; in the Neumann problem the choice $\phi\equiv1$ gives $\mu(\bO)=0$.

Finally, for \ref{ts5}, we have $T_k(-\bar u)=-T_k\bar u\in V$ and $a^-(x,DT_k(-\bar u))=-a(x,DT_k\bar u)$,
so that \eqref{eq:T-hyp} holds for the pair $(a^-,-\bar u)$, with the measures $-m_k$. Moreover,
$\qc{(-\bar u)}=-\qc{\bar u}$, and the remaining assertions follow from the definitions.
\end{proof}

The measures $\beta_k^\pm$ account for the flux of $a(x,D\bar u)$ through the level sets
$\{\bar u=\pm k\}$, seen from below. We also need the flux through a level set seen from above.

\begin{lemma}[Upper level measures]\label{lem:level}
Assume \textup{(T)} and let $\ell\ge1$ be an integer. There exists a nonnegative measure
$\varsigma_\ell$ on $\Mo$, with $\varsigma_\ell(\Mo)\le M_0$, which does not charge polar
sets and satisfies $\varsigma_\ell(\{\qc{\bar u}<\ell\})=0$, with the following property. For
every real number $k>\ell$ the function
\[
Y_{\ell,k}:=\big(\min\{\bar u,k\}-\ell\big)_+\in V,\qquad
DY_{\ell,k}=\one_{\{\ell<\bar u<k\}}D\bar u ,
\]
satisfies
\begin{equation}\label{eq:Y-eq}
\int_\Omega a(x,DY_{\ell,k})\cdot D\phi\dx=\int_{\{\ell<\qc{\bar u}<k\}}\phi\di m_*+\int_{\Mo}\phi
\di\beta_k^+-\int_{\Mo}\phi\di\varsigma_\ell
\end{equation}
for all $\phi\in C_c^\infty(\R^n)$.
\end{lemma}

\noindent In the Dirichlet problem the test functions in \eqref{eq:Y-eq} are not required to
vanish on $\partial\Omega$; this is the content of Step 3 of the proof.

\begin{proof}
Since $s\mapsto(s-\ell)_+$ is Lipschitz and vanishes at zero, $Y_{\ell,k}=(T_k\bar u-\ell)_+$
belongs to $V$, and its gradient is given by Lemma~\ref{lem:chain}\ref{c2}. By
\eqref{eq:a0}, it is $a(x,DY_{\ell,k})=\one_{\{\ell<\bar u<k\}}a(x,D\bar u)$. The proof now goes in three steps.

\emph{Step 1: Definition of $\varsigma_\ell$.} With $\eps>0$, let
$e_\eps:=\eps^{-1}\one_{\{\ell<\bar u<\ell+\eps\}}\,a(x,D\bar u)\cdot D\bar u\ge0$. Let $k>\ell$,
$0<\eps<k-\ell$, and let $\phi\colon\R^n\to\R$ be bounded and Lipschitz. Since
$\cB_{\ell,\eps}(0)=0$, the function $w:=\phi\,\cB_{\ell,\eps}(T_k\bar u)$ belongs to
$V\cap L^\infty(\Omega)$, and \eqref{eq:T-eq} gives
\begin{equation}\label{eq:level-id}
\int_\Omega\phi\,e_\eps\dx=\int_{\Mo}\phi\,\cB_{\ell,\eps}(\qc{\bar u})\di m_k-\int_\Omega
\cB_{\ell,\eps}(T_k\bar u)\,a(x,DT_k\bar u)\cdot D\phi\dx .
\end{equation}
As $\eps\to0$, the functions $\cB_{\ell,\eps}(\qc{\bar u})$ increase quasi everywhere to the
indicator function of $\{\qc{\bar u}>\ell\}$, and the vector fields
$\cB_{\ell,\eps}(T_k\bar u)\,a(x,DT_k\bar u)$ converge almost everywhere to
$\one_{\{\ell<\bar u<k\}}a(x,D\bar u)$ and are bounded by $|a(x,DT_k\bar u)|$. By dominated
convergence, we obtain
\begin{equation}\label{eq:level-lim}
\lim_{\eps\to0}\int_\Omega\phi\,e_\eps\dx=\int_{\{\qc{\bar u}>\ell\}}\phi\di m_k-\int_\Omega
a(x,DY_{\ell,k})\cdot D\phi\dx .
\end{equation}
With the choice $\phi\equiv1$, \eqref{eq:level-id} gives $\int_{\Omega} e_\eps\dx\le|m_k|(\Mo)\le M_0$. Thus
the measures $e_\eps\dx$ have masses not exceeding $M_0$, and by \eqref{eq:level-lim} their
integrals against every admissible $\phi$ converge. By density, they converge, as $\eps\to0$,
vaguely on $\Omega$, respectively weakly on $\bO$, to a nonnegative measure $\varsigma_\ell$ on $\Mo$
such that $\varsigma_\ell(\Mo)\le M_0$, which does not depend on $k$, and the limit in
\eqref{eq:level-lim} is $\int_{\Mo}\phi\di\varsigma_\ell$ whenever $\phi$ is admissible. Since $\ell\ge0$, Lemma~\ref{lem:trunc}\ref{ts3} gives
$m_k\mres\{\qc{\bar u}>\ell\}=m_*\mres\{\ell<\qc{\bar u}<k\}+\beta_k^+$, and
\eqref{eq:level-lim} becomes \eqref{eq:Y-eq} for admissible $\phi$. In the Neumann problem this
is \eqref{eq:Y-eq} for all $\phi\in C_c^\infty(\R^n)$.

\emph{Step 2: Properties of $\varsigma_\ell$.} By \eqref{eq:Y-eq} for admissible $\phi$, the
functional $\mathcal T\colon\phi\mapsto\int_{\Omega} a(x,DY_{\ell,k})\cdot D\phi\dx$ is a finite signed measure on
$\Mo$, namely $\mathcal T=m_k\mres\{\qc{\bar u}>\ell\}-\varsigma_\ell$, and it is an energy
measure since $a(\cdot,DY_{\ell,k})\in L^{p'}(\Omega;\R^n)$. By Lemma~\ref{energylem-measure},
$|\mathcal T|$ does not charge polar sets; therefore neither does $\varsigma_\ell$, and
\[
\int_{\Mo}\qc w\di\varsigma_\ell=\int_{\{\qc{\bar u}>\ell\}}\qc w\di m_k-\int_\Omega
a(x,DY_{\ell,k})\cdot Dw\dx\qquad\text{holds for all }w\in V\cap L^\infty(\Omega) .
\]
Let $0<\delta\le k$, let $\phi\ge0$ be admissible, and take
$w\equiv \phi\,\mathsf g_\delta(T_k\bar u)$, where $\mathsf g_\delta(s):=\min\{1,(\ell-s)_+/\delta\}$. Then
$\qc w=\phi\,\mathsf g_\delta(T_k(\qc{\bar u}))$ vanishes on $\{\qc{\bar u}\ge\ell\}$ and equals $\phi$
on $\{\qc{\bar u}\le\ell-\delta\}$, and $Dw=0$ holds almost everywhere on $\{\bar u>\ell\}$, outside of
which $a(x,DY_{\ell,k})$ vanishes. Therefore $\int_{\Mo}\phi\,\mathsf g_\delta(T_k(\qc{\bar u}))\di\varsigma_\ell=0$,
and this implies that $\varsigma_\ell(\{\qc{\bar u}\le\ell-\delta\})=0$ for every $\delta\in(0,k]$.

\emph{Step 3: The Dirichlet problem; test functions which do not vanish on $\partial\Omega$.}
Let $k:=\ell+1$. With $0<s\le s_\Gamma$, let $\eta_s:=(1-\dist(\cdot,\partial\Omega)/s)_+$, which is a Lipschitz function on $\R^n$
such that $0\le\eta_s\le1$ and $|D\eta_s|\le1/s$, and vanishes in $\Omega\setminus\Gamma_s$. By
\eqref{eq:level-id} with $\phi\equiv \eta_s$, for $0<\eps<1$, we have
\begin{align*}
\int_\Omega\eta_s\,e_\eps\dx&\le|m_k|(\Gamma_s)+\frac1s\int_{\Gamma_s\cap\{\bar u>\ell\}}
|a(x,DT_k\bar u)|\dx\\
&\le|m_k|(\Gamma_s)+\frac{|\Gamma_s\cap\{\bar u>\ell\}|^{1/p}}{s}\,
\|a(\cdot,DT_k\bar u)\|_{L^{p'}(\Omega)} .
\end{align*}
On $\{\bar u>\ell\}$ we have $|T_\ell\bar u|=\ell\ge1$; by
Lemma~\ref{lem:collar-ineq}\ref{ci3}, we find
\[
\big|\Gamma_s\cap\{\bar u>\ell\}\big|\le\int_{\Gamma_s}|T_\ell\bar u|^p\dx\le C_\Gamma\,s^p
\int_{\Gamma_{3s}}|DT_\ell\bar u|^p\dx .
\]
Since $|m_k|$ is a finite measure on $\Omega$ and the sets $\Gamma_s$ decrease to the empty set,
merging the content of the last two displays we conclude that
\begin{equation}\label{eq:level-tight}
\tau_\ell(s):=\sup_{0<\eps<1}\int_\Omega\eta_s\,e_\eps\dx\longrightarrow0\qquad\text{as }s\to0 .
\end{equation}
Now let $\phi\in C_c^\infty(\R^n)$, $0<s\le s_\Gamma/2$ and $\zeta_s:=\min\{1,(2\delta_\Gamma/s-1)_+\}$, which
vanishes in $\Gamma_{s/2}$ and equals one in $\Omega\setminus\Gamma_s$. The function
$\phi\,\zeta_s$ is Lipschitz with compact support in $\Omega$, so that
$\int_{\Omega}\phi\,\zeta_s\,e_\eps\dx\to\int_{\Omega}\phi\,\zeta_s\di\varsigma_\ell$ as $\eps\to0$, by the vague
convergence. Moreover, it is $1-\zeta_s\le2\eta_{2s}$ in $\Omega$, and therefore
$|\int_{\Omega}\phi\,(1-\zeta_s)\,e_\eps\dx|\le2\|\phi\|_{L^\infty}\,\tau_\ell(2s)$, while
$\int_{\Omega}\phi\,\zeta_s\di\varsigma_\ell\to\int_\Omega\phi\di\varsigma_\ell$ as $s\to0$, by dominated
convergence. Therefore the limit in \eqref{eq:level-lim} equals
$\int_\Omega\phi\di\varsigma_\ell$ for every $\phi\in C_c^\infty(\R^n)$, and the argument of
Step~1 gives \eqref{eq:Y-eq} for such $\phi$ and every real number $k>\ell$ (the left-hand side of
\eqref{eq:level-lim} does not depend on $k$).
\end{proof}

With $\ell\ge1$ being an integer, we denote by $\varsigma_\ell^+:=\varsigma_\ell$ the measure from
Lemma~\ref{lem:level} and by $\varsigma_\ell^-$ the corresponding measure for the pair
$(a^-,-\bar u)$, and we set
\begin{equation}\label{eq:sinks}
\mathsf s_\ell^+:=m_*^-\mres\{\qc{\bar u}>\ell\}+\varsigma_\ell^+,\qquad
\mathsf s_\ell^-:=m_*^+\mres\{\qc{\bar u}<-\ell\}+\varsigma_\ell^- ,
\end{equation}
where $m_*^\pm$ are the positive and negative parts of $m_*$. These are nonnegative
measures on $\Mo$, with masses not exceeding $2M_0$, which do not charge polar sets;
$\mathsf s_\ell^+$ is carried by $\{\qc{\bar u}\ge\ell\}$ and $\mathsf s_\ell^-$ by
$\{\qc{\bar u}\le-\ell\}$. By Lemma~\ref{lem:trunc}\ref{ts5}, $\mathsf s_\ell^-$ is the measure
$\mathsf s_\ell^+$ of the pair $(a^-,-\bar u)$. In view of \eqref{eq:Y-eq}, $\mathsf s_\ell^+$
dominates all sinks of the functions $Y_{\ell,k}$, $k>\ell$, while $\beta_k^+$ is one of their
sources.

\subsection{Absence of excess mass}

The following proposition is the main result of this section. Recall the capacitary
decomposition in \eqref{decdec}.

\begin{proposition}[No excess mass]\label{no-excessp}
Assume \textup{(T)}, and let $\mu$ be the measure in \eqref{eq:T-mu}. Then $\mu_d=m_*$ and, as
$k\to\infty$, it holds that
\[
m_k\longrightarrow\mu\quad\text{strictly on }\Mo,\qquad
\beta_k^\pm\longrightarrow\mu_c^\pm\quad\text{narrowly on }\Mo .
\]
More in general, for every $f\in L^1(\Omega)$, we have
\begin{equation}\label{eq:ne-f}
m_k-f\dx\longrightarrow\mu-f\dx\qquad\text{strictly on }\Mo\text{ as } k\to\infty .
\end{equation}
In particular, the measures $m_k$, $k\in\N$, together with the functions $T_k\bar u$, in the
Dirichlet problem, respectively $T_k\bar u-(T_k\bar u)_\Omega$, in the Neumann problem, form a
strict energy approximation of $(\mu,0)$ for the field $a(\cdot)$, with zero loads and zero traces,
in the sense of Definition~\ref{strictdef}.
\end{proposition}

The proof shows that no part of the measures $\beta_k^\pm$ can remain, as $k\to\infty$, at
points where $\bar u$ is not large with the corresponding sign on most of the surrounding small
balls: at the boundary, in the Dirichlet problem, where $\bar u$ vanishes outside $\Omega$; at
quasi every point, where $\bar u$ has a finite approximate limit; and at the remaining points,
where $\bar u$ cannot be large and positive and at the same time large and negative on most of
the same ball. Strict convergence is in general not preserved when a fixed density is
subtracted; \eqref{eq:ne-f} holds thanks to the special structure \eqref{eq:mk-dec} of the
measures $m_k$, and it is what allows us to treat loads in Section~\ref{solasec}.

\begin{proof} The proof goes in three steps.

\emph{Step 1: Reduction.} Let $k_i\to\infty$. We regard $\beta_{k_i}^\pm$ as measures on $\bO$;
their masses are bounded by $M_0$. Passing to a not relabelled subsequence, we may assume that
they converge weakly on $\bO$ to nonnegative measures $\beta^\pm$; then
$\beta^\pm(\bO)=\lim_i\beta_{k_i}^\pm(\Mo)$. Since $\qc{\bar u}$ is finite quasi everywhere on
$\Mo$, $m_*\mres\{|\qc{\bar u}|<k\}\to m_*$ in total variation as $k\to\infty$. Therefore, by
\eqref{eq:mk-dec} and Lemma~\ref{lem:trunc}\ref{ts4}, we have
\begin{equation}\label{eq:ne-0}
\mu=m_*+\beta^+\mres\Mo-\beta^-\mres\Mo,\qquad
\lim_{i\to\infty}|m_{k_i}|(\Mo)=|m_*|(\Mo)+\beta^+(\bO)+\beta^-(\bO) .
\end{equation}
We shall prove that there exists a polar Borel set $\mathsf N\subset\Mo$ such that
\begin{equation}\label{eq:ne-claim}
\beta^+(\bO\setminus\mathsf N)=\beta^-(\bO\setminus\mathsf N)=0\qquad\text{and}\qquad
\beta^+\perp\beta^- ;
\end{equation}
in the Dirichlet problem this includes the fact that $\beta^\pm$ do not charge $\partial\Omega$.
Assume this for the moment. Then $\beta^\pm$ are carried by $\mathsf N$, which is not
charged by $|m_*|$, and they are mutually singular. By \eqref{eq:ne-0} and the uniqueness of the
capacitary decomposition, that is Lemma~\ref{cap-dec}, we have $\mu_d=m_*$ and $\mu_c^\pm=\beta^\pm$;
moreover, $|\mu|(\Mo)=|m_*|(\Mo)+\beta^+(\Mo)+\beta^-(\Mo)=\lim_i|m_{k_i}|(\Mo)$.
Since the sequence $\{k_i\}$ was arbitrary and the limits do not depend on it, we conclude that
$|m_k|(\Mo)\to|\mu|(\Mo)$ and that $\beta_k^\pm\to\mu_c^\pm$ weakly on $\bO$ as $k\to\infty$. In
the Dirichlet problem this means that $\beta_k^\pm\to\mu_c^\pm$ vaguely on $\Omega$ and that
$\beta_k^\pm(\Omega)\to\mu_c^\pm(\Omega)$, so that the convergence is narrow by
Lemma~\ref{lem:strict}\ref{s2}. Together with
Lemma~\ref{lem:trunc}\ref{ts4} this proves the first assertions, and the last one follows since
$T_k\bar u$ is an energy solution for $(a,m_k,0)$. Now let $f\in L^1(\Omega)$. Since
$\qc{\bar u}=\bar u$ holds almost everywhere, \eqref{eq:mk-dec} and $m_*=\mu_d$ give
\[
m_k-f\dx=(\mu_d-f\dx)\mres\{|\qc{\bar u}|<k\}-\one_{\{|\bar u|\ge k\}}f\dx+\beta_k^+-\beta_k^- ,
\]
and therefore
\[
|m_k-f\dx|(\Mo)\le|\mu_d-f\dx|(\Mo)+\int_{\{|\bar u|\ge k\}}|f|\dx+\beta_k^+(\Mo)
+\beta_k^-(\Mo) .
\]
As $k\to\infty$ the right-hand side converges to
$|\mu_d-f\dx|(\Mo)+\mu_c^+(\Mo)+\mu_c^-(\Mo)$, since $\bar u$ is finite almost
everywhere. Polar sets are Lebesgue null by Lemma~\ref{lem:cap-equiv}\ref{cap1}, so that
$\mu_d-f\dx$ does not charge them; by Lemma~\ref{cap-dec} it is the diffuse part of
$\mu-f\dx$, whose concentrated parts are $\mu_c^\pm$, and the limit just computed equals
$|\mu-f\dx|(\Mo)$. Since $m_k-f\dx\to\mu-f\dx$ vaguely on $\Omega$, respectively weakly on $\bO$,
Lemma~\ref{lem:strict}\ref{s1} gives the convergence of the total variations, that is,
\eqref{eq:ne-f}. It remains to prove \eqref{eq:ne-claim}. To this aim, let $a=b+P$ be the
decomposition from Lemma~\ref{centerlem}, with $b(\cdot)$ being centered with constants
$\nu_1,\Lambda_1$ and $|P|\le C_P$; since $a(x,0)=0=b(x,0)$, we have $P(x,0)=0$.

\emph{Step 2: Proof of \eqref{eq:ne-claim} in the Dirichlet problem.} Let
\[
Q:=\{x\in\R^n\, \colon \, \dist(x,\bO)<1\} ,
\]
and let $w\in L^1(Q)$ be the extension of $\bar u$ by zero. All measures on $\Omega$ are
extended by zero to $Q$. We extend $b(\cdot)$ to $\R^n$ by
\[
\bar b(x,z):=b(x,z)\quad \mbox{for $x\in\Omega$},\qquad \bar b(x,z):=|z|^{p-2}z\quad \mbox{for $x\in\R^n
\setminus\Omega$} .
\]
By the elementary inequality
$(|z_1|^{p-2}z_1-|z_2|^{p-2}z_2)\cdot(z_1-z_2)\ge2^{2-p}|z_1-z_2|^p$, which is valid for $p\ge2$,
$\bar b(\cdot)$ is a centered field in $\R^n$ with constants $\min\{\nu_1,2^{2-p}\}$ and $\Lambda_1$. We set
\[
c_*:=16^{-n}\min\big\{|B_1|/2,\,C_\Gamma^{-1}\big\}\le c_\circ .
\]
We claim that there exists a constant $C_1$, depending only on $n,p,\nu,\Lambda$ and $\Omega$, such
that for every integer $\ell\ge1$ and every ball $B_r(x_0)\subset Q$ the following holds: if
\begin{equation}\label{eq:ne-dens}
\big|B_{r/16}(x_0)\setminus\{w>\ell\}\big|\ge c_*\,r^n ,
\end{equation}
then
\begin{equation}\label{eq:ne-basic}
\beta^+\big(B_{r/16}(x_0)\big)\le C_1\Big(\mathsf s_\ell^+\big(B_r(x_0)\big)+r^{(n-p)/p}\,
\big|\{w>\ell\}\cap B_r(x_0)\big|^{1/p'}\Big) .
\end{equation}
To prove the claim, let $k>\ell$ and let $Y:=(\min\{w,k\}-\ell)_+$ be the extension by zero of
$Y_{\ell,k}$, which belongs to $W^{1,p}(\R^n)$ since $Y_{\ell,k}\in \Wz$. Let
$F:=\one_\Omega P(x,DY_{\ell,k})$; since $P(x,0)=0$ and $DY_{\ell,k}=0$ holds almost everywhere outside
$\{\bar u>\ell\}$, we have
\[
|F|\le C_P\,\one_{\{w>\ell\}} .
\]
Since $\bar b(x,DY)=\one_\Omega\,b(x,DY_{\ell,k})$ holds almost everywhere, the identity in
\eqref{eq:Y-eq}, for test functions $\phi\in C_c^\infty(B_r(x_0))$, reads as
\[
\int_{B_r(x_0)}\bar b(x,DY)\cdot D\phi\dx=\int_{B_r(x_0)}\phi\di\varpi^+-\int_{B_r(x_0)}\phi\di\varpi^--\int_{B_r(x_0)}
F\cdot D\phi\dx ,
\]
where $\varpi^\pm$ are the restrictions to $B_r(x_0)$ of the measures
\begin{equation}\label{eq:ne-varpi}
m_*^+\mres\{\ell<\qc{\bar u}<k\}+\beta_k^+\qquad\text{and}\qquad
m_*^-\mres\{\ell<\qc{\bar u}<k\}+\varsigma_\ell ,
\end{equation}
respectively. This is \eqref{eq:ss-eq}. The measures $\varpi^\pm$ are finite and do not charge polar sets, and
$\{Y=0\}\cap B_{r/16}(x_0)$ is the set in \eqref{eq:ne-dens}, so that \eqref{eq:ss-zero} holds.
Lemma~\ref{sosilem}, applied to the field $\bar b(\cdot)$, gives
\[
\beta_k^+\big(B_{r/16}(x_0)\big)\le\varpi^+\big(B_{r/16}(x_0)\big)\le c\Big(\varpi^-\big(B_r(x_0)\big)
+r^{(n-p)/p}\,\|F\|_{L^{p'}(B_r(x_0))}\Big) ,
\]
with $c$ being independent of $\ell$, $k$, $x_0$ and $r$. Here it is $\varpi^-\le\mathsf s_\ell^+$ and
$\|F\|_{L^{p'}(B_r(x_0))}\le C_P|\{w>\ell\}\cap B_r(x_0)|^{1/p'}$. Taking $k\equiv k_i$ and
letting $i\to\infty$ we obtain \eqref{eq:ne-basic}, since $B_{r/16}(x_0)$ is open and therefore
$\beta^+(B_{r/16}(x_0))\le\liminf_i\beta_{k_i}^+(B_{r/16}(x_0))$. By
Lemma~\ref{lem:trunc}\ref{ts5} the claim applies to the pair $(a^-,-\bar u)$ as well, with the
same constants: if \eqref{eq:ne-dens} holds with $\{w<-\ell\}$ in place of $\{w>\ell\}$, then
\eqref{eq:ne-basic} holds with $\beta^-$, $\mathsf s_\ell^-$ and $\{w<-\ell\}$ in place of
$\beta^+$, $\mathsf s_\ell^+$ and $\{w>\ell\}$.

We now verify the assumptions of Lemma~\ref{locexlem} for $Q$, $w$, the measures
$\beta^\pm$, which are carried by $\bO\subset Q$, and the measures $\mathsf s_\ell^\pm$,
$\ell\ge1$. The functions $T_jw$ are the extensions by zero of $T_j\bar u\in \Wz$; therefore
$T_jw\in W^{1,p}(Q)$ and $\int_Q|DT_jw|^p\dx\le jM_0/\nu$, by Lemma~\ref{lem:trunc}\ref{ts1}. By
Lemma~\ref{lem:qc}\ref{q2}, applied to the functions $T_j\bar u$, we have that
$\qc w=\qc{\bar u}$ holds quasi everywhere in $\Omega$. Thus $\mathsf s_\ell^+$ and
$\mathsf s_\ell^-$ are carried by $\{\qc w\ge\ell\}$ and by $\{\qc w\le-\ell\}$, respectively.
Assumptions \ref{le-a} and \ref{le-b} hold by the claim. Finally, let $E:=\partial\Omega$. If
$x\in\partial\Omega$ and $0<s<s_\Gamma$, then the ball $B_s(x)$ is contained in $Q$ and, by
Lemma~\ref{lem:collar-ineq}\ref{ci1}, we have
\[
\big|\{w=0\}\cap B_s(x)\big|\ge|B_s(x)\setminus \bO|\ge C_\Gamma^{-1}s^n\ge16^n\,c_*\,s^n .
\]
By Lemma~\ref{locexlem} there exists a polar Borel set $\mathsf N_Q\subset Q$ such that
$\beta^\pm(Q\setminus\mathsf N_Q)=0$, the measures $\beta^+$ and $\beta^-$ are mutually
singular, and $\beta^\pm(\partial\Omega)=0$. Therefore \eqref{eq:ne-claim} holds with
$\mathsf N:=\mathsf N_Q\cap\Omega$.

\emph{Step 3: Proof of \eqref{eq:ne-claim} in the Neumann problem.} We shall apply
Lemma~\ref{locexlem} with $c_*:=c_\circ$, first in $\Omega$ and then, after folding, in the
boundary charts.

\emph{$($a$)$ The interior.} We take $Q\equiv \Omega$, $w\equiv \bar u$, and the restrictions to
$\Omega$ of the measures $\beta^\pm$ and $\mathsf s_\ell^\pm$. The assumptions on $w$ and on
$\mathsf s_\ell^\pm$ hold by Lemma~\ref{lem:trunc}\ref{ts1} and by the properties of
$\mathsf s_\ell^\pm$ listed after \eqref{eq:sinks}. Let $\ell\ge1$ be an integer, let
$B_r(x_0)\subset\Omega$ be such that $|B_{r/16}(x_0)\setminus\{\bar u>\ell\}|\ge c_\circ r^n$, and let
$k>\ell$. By \eqref{eq:Y-eq}, for test functions $\phi\in C_c^\infty(B_r(x_0))$, the function
$Y\equiv Y_{\ell,k}$ satisfies \eqref{eq:ss-eq} in $B_r(x_0)$, for the field $b(\cdot)$, with
$F:=P(x,DY_{\ell,k})$, so that $|F|\le C_P\one_{\{\bar u>\ell\}}$, and with $\varpi^\pm$ being the
restrictions to $B_r(x_0)$ of the measures in \eqref{eq:ne-varpi}. Arguing as in Step~2, by
Lemma~\ref{sosilem} and letting $k\equiv k_i\to\infty$, we obtain the inequality in \ref{le-a} for
$\beta^+$; here we use that $B_{r/16}(x_0)$ is relatively open in $\bO$. The pair
$(a^-,-\bar u)$ gives \ref{le-b}. By Lemma~\ref{locexlem} there exists a polar Borel set
$\mathsf N_0\subset\Omega$ such that $\beta^\pm(\Omega\setminus\mathsf N_0)=0$, and the restrictions
of $\beta^+$ and $\beta^-$ to $\Omega$ are mutually singular.

\emph{$($b$)$ The boundary charts.} Let $(\cU,\Psi)\equiv (\cU_\ia,\Psi_\ia)$ be one of the boundary charts in
\eqref{eq:charts}, and let $O\equiv O_\ia:=\cU_\ia\cap \bO$, which is relatively open in $\bO$. Its folded
patch is $O_\Psi=\cQ$. We use the folds from Subsection~\ref{ssec:fold}, which are denoted by
the subscript $\Psi$: $u_\Psi$ is the fold of $\bar u$, and $\beta^\pm_\Psi$, $\beta^\pm_{k,\Psi}$,
$\mathsf s^\pm_{\ell,\Psi}$ are the folds of $\beta^\pm$, $\beta_k^\pm$, $\mathsf s_\ell^\pm$, respectively. We
verify the assumptions of Lemma~\ref{locexlem} for $Q\equiv \cQ$, $w\equiv u_\Psi$ and the
measures $\beta^\pm_\Psi$, $\mathsf s^\pm_{\ell,\Psi}$. By Lemma~\ref{foldlem}\ref{fo1},
$T_ju_\Psi$ is the fold of $T_j\bar u$ and belongs to $W^{1,p}(\cQ)$, with
$\int_{\cQ}|DT_ju_\Psi|^p\dy\le c\int_\Omega|DT_j\bar u|^p\dx\le c\,j$; moreover,
$u_\Psi\in L^1(\cQ)$. By Lemma~\ref{foldlem}\ref{fo5}, applied to the functions $T_j\bar u$, the
function $\qc{u_\Psi}$ is the fold of $\qc{\bar u}$ quasi everywhere in $\cQ$, and the measures
$\mathsf s^\pm_{\ell,\Psi}$ do not charge polar sets; their masses do not exceed $4M_0$, and they
are carried by the folds of the sets $\{\qc{\bar u}\ge\ell\}\cap O$ and
$\{\qc{\bar u}\le-\ell\}\cap O$, that is, by $\{\qc{u_\Psi}\ge\ell\}$ and
$\{\qc{u_\Psi}\le-\ell\}$, respectively.

Let $\ell\ge1$ be an integer, let $B_r(y_0)\subset\cQ$ be such that
$|B_{r/16}(y_0)\setminus\{u_\Psi>\ell\}|\ge c_\circ r^n$, and let $k>\ell$. By
\eqref{eq:Y-eq} and by density, the function $Y_{\ell,k}\in \Wp$ satisfies
$\int_\Omega a(x,DY_{\ell,k})\cdot D\phi\dx=\langle\varpi^+-\varpi^-,\phi\rangle$ for all
$\phi\in \Wp$, where $\varpi^\pm$ now denote the measures in \eqref{eq:ne-varpi}, whose difference
is an energy measure on $\bO$. Let $Y_\Psi=(\min\{u_\Psi,k\}-\ell)_+\in W^{1,p}(\cQ)$ be the fold of
$Y_{\ell,k}$. By Lemma~\ref{foldlem}\ref{fo4}, applied to the field $a(\cdot)$, we have
\[
\int_{\cQ}a_\Psi(y,DY_\Psi)\cdot D\Phi\dy=\int_{\cQ}\Phi\di\varpi^+_\Psi-\int_{
\cQ}\Phi\di\varpi^-_\Psi\qquad\text{for all }\Phi\in C_c^\infty(\cQ) ,
\]
where $\varpi^\pm_\Psi$ are the folds of $\varpi^\pm$. The map $B\mapsto B_\Psi$ defined in
\eqref{eq:BPsi} is linear, so that $a_\Psi=b_\Psi+P_\Psi$. By Lemma~\ref{foldlem}\ref{fo2},
$b_\Psi(\cdot)$ is a centered field in $\cQ$, with constants depending only on
$p,\nu,\Lambda$ and on the bi-Lipschitz constant of $\Psi$; and by \eqref{eq:BPsi}, it is
$|P_\Psi|\le c\,C_P$ and $P_\Psi(y,0)=0$. Therefore $F:=P_\Psi(y,DY_\Psi)$ satisfies
$|F|\le c\,C_P\one_{\{u_\Psi>\ell\}}$, and \eqref{eq:ss-eq} holds in the ball $B_r(y_0)$ for the
centered field $b_\Psi(\cdot)$, the function $Y_\Psi$, the vector field $F$ and the restrictions of
$\varpi^\pm_\Psi$, which are finite, nonnegative, and do not charge polar sets by
Lemma~\ref{foldlem}\ref{fo5}. Since $\beta^+_{k,\Psi}\le\varpi^+_\Psi$ and
$\varpi^-_\Psi\le\mathsf s^+_{\ell,\Psi}$, Lemma~\ref{sosilem} gives
\[
\beta^+_{k,\Psi}\big(B_{r/16}(y_0)\big)\le c\Big(\mathsf s^+_{\ell,\Psi}\big(B_r(y_0)\big)+r^{(n-p)/p}\,
\big|\{u_\Psi>\ell\}\cap B_r(y_0)\big|^{1/p'}\Big) ,
\]
with $c$ being independent of $\ell$, $k$, $y_0$ and $r$. By Lemma~\ref{foldlem}\ref{fo6}, it is
$\beta^+_{k_i,\Psi}\to\beta^+_\Psi$ vaguely on $\cQ$; taking $k\equiv k_i$ and letting
$i\to\infty$ we obtain the inequality in \ref{le-a} for $\beta^+_\Psi$. The pair
$(a^-,-\bar u)$ gives \ref{le-b} in the same way. By Lemma~\ref{locexlem} there exist a polar
Borel set $\mathsf N_{\cQ}\subset\cQ$ such that
$\beta^\pm_\Psi(\cQ\setminus\mathsf N_{\cQ})=0$, and disjoint Borel sets
$E^+_{\cQ},E^-_{\cQ}\subset\cQ$ such that $\beta^\pm_\Psi(\cQ\setminus E^\pm_{\cQ})=0$. Let
$\cQ^{\ge}:=\cQ^+\cup\cQ^0=\Psi^{-1}(O)$. The sets
\[
\mathsf N_\ia:=\Psi\big(\mathsf N_{\cQ}\cap\cQ^{\ge}\big),\qquad
E_\ia^\pm:=\Psi\big(E^\pm_{\cQ}\cap\cQ^{\ge}\big)
\]
are Borel subsets of $O_\ia$, $\mathsf N_\ia$ is polar by Lemma~\ref{lem:cap-equiv}\ref{cap1}, and
$E_\ia^+\cap E_\ia^-=\emptyset$. Since $(\Psi^{-1})_\#(\beta^\pm\mres O_\ia)\le\beta^\pm_\Psi$, by
the definition of the fold of a measure, we have
\[
\beta^\pm(O_\ia\setminus\mathsf N_\ia)\le\beta^\pm_\Psi\big(\cQ\setminus\mathsf N_{\cQ}\big)=0,
\qquad\beta^\pm(O_\ia\setminus E_\ia^\pm)\le\beta^\pm_\Psi\big(\cQ\setminus E^\pm_{\cQ}\big)=0 .
\]
Thus the restrictions of $\beta^\pm$ to $O_\ia$ are carried by the polar set $\mathsf N_\ia$ and
are mutually singular.

\emph{$($c$)$ Conclusion.} The set $\bO$ is the union of $O_0:=\Omega$ and of the finitely many sets
$O_\ia=\cU_\ia\cap \bO$, $1\le \ia\le \mathsf{A}_0$. Let $\mathsf N$ be the union of $\mathsf N_0$ and of
the sets $\mathsf N_{\ia}$; it is a polar Borel subset of $\bO$, and
$\beta^\pm(\bO\setminus\mathsf N)=0$. Moreover, for every $0\le \ia\le \mathsf{A}_0$ there exists a
Borel set $E_\ia\subset O_\ia$ such that $\beta^+(O_\ia\setminus E_\ia)=0$ and $\beta^-(E_\ia)=0$. The
union $E$ of the sets $E_\ia$ satisfies $\beta^+(\bO\setminus E)=0$ and $\beta^-(E)=0$; therefore
$\beta^+\perp\beta^-$. This proves \eqref{eq:ne-claim}, and the proof is complete.
\end{proof}

\begin{corollary}[Renormalized formulation]\label{Tcor}
Assume \textup{(T)}, and let $\mu$ be the measure in \eqref{eq:T-mu}. Then $\bar u$ is an absolute
renormalized solution for $(a,\mu,0)$, with zero trace in the Dirichlet problem, in the sense of
Definition~\ref{defsol}.
\end{corollary}

\begin{proof}
Conditions \ref{R1}-\ref{R3} hold by Lemma~\ref{lem:trunc}\ref{ts1} and since $T_k\bar u\in V$.
As for \ref{R4}, let $f\in\Lipc$, let $k>0$ be such that $\supp f\subset(-k,k)$, and let
$\eta\in \Wp\cap L^\infty(\Omega)$ be such that $w:=f(\bar u)\eta=f(T_k\bar u)\eta\in V$. Since $w$
vanishes on $\{|\bar u|\ge k\}$, we have $a(x,DT_k\bar u)\cdot Dw=a(x,D\bar u)\cdot Dw$ almost
everywhere, and $\qc w=f(\qc{\bar u})\qc\eta$ vanishes quasi everywhere on
$\{|\qc{\bar u}|\ge k\}$, which carries $\beta_k^\pm$. By \eqref{eq:T-eq}, \eqref{eq:mk-dec} and
$m_*=\mu_d$ we conclude with
\[
\int_\Omega a(x,D\bar u)\cdot D\big[f(\bar u)\eta\big]\dx=\int_{\Mo}f(\qc{\bar u})\,\qc\eta\di m_k
=\int_{\Mo}f(\qc{\bar u})\,\qc\eta\di\mu_d ,
\]
that is, \eqref{cvcv} with $\LL=0$. As for \ref{R5}, let $\sigma\in\{-1,1\}$, $N>0$, and let
$\phi\colon\R^n\to\R$ be bounded and Lipschitz. The function
$h(s):=\sigma\cB_{N,N}(\sigma s)$ vanishes at zero, has derivative
$\frac1N\one_{\{N<\sigma s<2N\}}$, and satisfies $h(2N\sigma)=\sigma$, $h(-2N\sigma)=0$. Testing
\eqref{eq:T-eq}, with $k\equiv2N$, with $w\equiv\phi\,h(T_{2N}\bar u)\in V\cap L^\infty(\Omega)$, and
using \eqref{eq:mk-dec} and \eqref{eq:a0-cons}, we obtain
\begin{align*}
\frac1N\int_{\{N<\sigma\bar u<2N\}}\phi\,a(x,D\bar u)\cdot D\bar u\dx&=\int_{\Mo}\phi
\di\beta_{2N}^\sigma+\sigma\int_{\{|\qc{\bar u}|<2N\}}\phi\,\cB_{N,N}(\sigma\qc{\bar u})\di\mu_d\\
&\quad-\sigma\int_{\{|\bar u|<2N\}}\cB_{N,N}(\sigma\bar u)\,a(x,D\bar u)\cdot D\phi\dx ,
\end{align*}
where $\beta_k^{1}:=\beta_k^+$ and $\beta_k^{-1}:=\beta_k^-$. We let $N\to\infty$. The first term
on the right-hand side converges to $\int_{\Mo}\phi\di\mu_c^\sigma$, by
Proposition~\ref{no-excessp}. The second one tends to zero, since $\qc{\bar u}$ is finite quasi
everywhere and $\mu_d$ does not charge polar sets, and so does the third one, since
$a(\cdot,D\bar u)\in L^1(\Omega;\R^n)$. Thus the band measures, which are nonnegative by
\eqref{eq:a0-cons}, converge to $\mu_c^\sigma$ against all bounded Lipschitz functions; in
particular, their masses converge, and \eqref{bands} follows by density and, in the Dirichlet
problem, by Lemma~\ref{lem:strict}\ref{s2}.
\end{proof}

\subsection{Limits of energy solutions}

We conclude this section by showing how assumption \textup{(T)} arises: it holds for all limits
of energy solutions whose measure data have bounded total variations. The vector fields are
allowed to change along the sequence, as needed in Section~\ref{solasec}.
For a fixed vector field, the fact that the truncations of such limits solve equations with measure data, converging weakly to the datum, is due to \cite{BM94}; see also \cite{DMM}. The convergence of the gradients in Step~3 below follows the classical scheme of \cite{BG92,BM92,BBGGPV}.

\begin{lemma}[Limits of energy solutions]\label{lem:zero-limits}
Let $a_j(\cdot)$, $j\in\N$, and $a(\cdot)$ be Carath\'eodory vector fields on $\Omega$ which satisfy
\eqref{growth} and \eqref{eq:a0} with the same constants $\nu,\Lambda$, and assume that,
for almost every $x\in\Omega$,
\begin{equation}\label{eq:zl-hyp}
a_j(x,z_j)\longrightarrow a(x,z)\qquad\text{holds whenever } z_j\to z\text{ in }\R^n .
\end{equation}
Let $\sigma$ be a finite signed measure on $\Mo$, and let $\sigma_j$ be energy measures on $\Mo$
such that $M_0:=\sup_j|\sigma_j|(\Mo)<\infty$ and $\sigma_j\to\sigma$ vaguely on $\Omega$,
respectively weakly on $\bO$, with $\sigma_j(\bO)=0$ in the Neumann problem. Let $W_j\in V$ be the
energy solution for $(a_j,\sigma_j,0)$, with zero trace, respectively with zero mean. Then there
exist a not relabelled subsequence and a function $W$ with the following properties.
\begin{enumerate}[label=\textup{(\roman*)}]
\item\label{zl1} $W_j\to W$ in $W^{1,s}(\Omega)$ for every $1\le s<\sstar$, $DW_j\to DW$ almost
everywhere in $\Omega$, and $a_j(\cdot,DW_j)\to a(\cdot,DW)$ in $L^q(\Omega;\R^n)$ for every
$1\le q<n/(n-1)$.
\item\label{zl2} $W$ satisfies assumption \textup{(T)} for the field $a(\cdot)$, with the constant
$M_0$, and the measure in \eqref{eq:T-mu} is $\sigma$.
\item\label{zl3} For every $k>0$ the function $T_kW\in V$ is an energy solution for
$(a,m_k,0)$, where $m_k$ is the measure of assumption \textup{(T)}, and $m_k-f\dx\to\sigma-f\dx$
strictly on $\Mo$ as $k\to\infty$, for every $f\in L^1(\Omega)$. Moreover, $W$ is an absolute
renormalized solution for $(a,\sigma,0)$.
\end{enumerate}
\end{lemma}

If $a_j\equiv a$ for all $j$, then \eqref{eq:zl-hyp} holds since $a(\cdot)$ is a Carath\'eodory vector field.

\begin{proof}
The fields $a_j(\cdot)$ and $a(\cdot)$ satisfy \eqref{eq:a0-cons}. The proof goes in four steps.

\emph{Step 1: Truncations of energy solutions.} We claim that, for every $j\in\N$, every $k>0$ and every admissible $\phi$, it holds that
\begin{equation}\label{eq:Tl-1}
\nu\int_\Omega|DT_kW_j|^p\dx\le k\,M_0,\qquad
\Big|\int_\Omega a_j(x,DT_kW_j)\cdot D\phi\dx\Big|\le M_0\,\sup_\Omega|\phi| .
\end{equation}
We fix $j$ and denote $U\equiv W_j$, $\lambda\equiv \sigma_j$ and $a\equiv a_j$. Testing the
equation of $U$ with $T_kU\in V\cap L^\infty(\Omega)$, and using Lemma~\ref{energylem-measure}
and \eqref{eq:a0-cons}, we get $\nu\int_\Omega|DT_kU|^p\dx\le\int_{\Mo} T_k(\qc U)\di\lambda\le
k\,\TV\lambda$. Fix $k>0$, an admissible $\phi$ and $\eps\in(0,k)$, and let
\[
e^\pm:=\frac1\eps\,\one_{\{k-\eps<\pm U<k\}}\,a(x,DU)\cdot DU\ \ge0 .
\]
We test the equation of $U$ with three bounded functions belonging to $V$. First, with
$\phi\,\chi_{k-\eps,\eps}(U)$, where $\chi_{k-\eps,\eps}$ is the cut-off in \eqref{eq:ramps}, which equals
one on $[-k+\eps,k-\eps]$ and vanishes outside $(-k,k)$:
\[
\int_\Omega\chi_{k-\eps,\eps}(U)\,a(x,DU)\cdot D\phi\dx=\int_{\Mo}\phi\,\chi_{k-\eps,\eps}(\qc U)\di\lambda
+\int_\Omega\phi\,e^+\dx-\int_\Omega\phi\,e^-\dx .
\]
Second and third, with $\cB_{k-\eps,\eps}(U)$ and with $\cB_{k-\eps,\eps}(-U)$, which vanish where
$U$ vanishes:
\[
\int_\Omega e^+\dx=\int_{\Mo} \cB_{k-\eps,\eps}(\qc U)\di\lambda\le\lambda^+\big(\{\qc U>k-\eps\}\big),
\qquad\int_\Omega e^-\dx\le\lambda^-\big(\{\qc U<-k+\eps\}\big) .
\]
Since $0\le\chi_{k-\eps,\eps}\le1$ and $\chi_{k-\eps,\eps}$ vanishes outside $(-k,k)$, we obtain
\[
\Big|\int_\Omega\chi_{k-\eps,\eps}(U)\,a(x,DU)\cdot D\phi\dx\Big|\le\sup_\Omega|\phi|\,\Big(\TV\lambda
+|\lambda|\big(\{k-\eps<|\qc U|<k\}\big)\Big) .
\]
We let $\eps\to0$. The last term tends to zero, and
$\chi_{k-\eps,\eps}(U)\,a(x,DU)\to\one_{\{|U|<k\}}a(x,DU)=a(x,DT_kU)$ in $L^{p'}(\Omega;\R^n)$, by
\eqref{eq:a0-cons} and dominated convergence. This gives \eqref{eq:Tl-1}.

\emph{Step 2: Compactness.} Let $c_j:=0$ in the Dirichlet problem, and let $c_j$ be a median of
$W_j$ in the Neumann problem. With $t>0$, testing the equation of $W_j$ with
$T_t(W_j-c_j)\in V\cap L^\infty(\Omega)$ we get, as above,
$\nu\int_\Omega|DT_t(W_j-c_j)|^p\dx\le t\,M_0$, and this function has zero trace, respectively
zero median. By Lemma~\ref{lem:weak}, with $D\equiv \Omega$, $c_w\equiv c_j$ and
$e\equiv M_0/\nu$, and by \eqref{eq:sobolev} and \eqref{eq:poincare}, the sequence $\{W_j\}$ is
bounded in $W^{1,s}(\Omega)$ for every $1\le s<\sstar$. By Rellich's theorem we may assume, after
extraction, that $W_j\to W$ in $L^1(\Omega)$ and almost everywhere. Then
$W\in W^{1,s}(\Omega)$ for every $1\le s<\sstar$, and by \eqref{eq:Tl-1}, for every $k>0$, it is
$T_kW_j\wto T_kW$ weakly in $\Wp$; in particular, $T_kW\in V$, since $V$ is weakly closed.

\emph{Step 3: Convergence of the gradients.} Fix $t,H>0$ and let
$\psi_j:=T_t(W_j-T_HW)\in V\cap L^\infty(\Omega)$. By Lemma~\ref{lem:chain}\ref{c2}, it is
$D\psi_j=\one_{\{|W_j-T_HW|<t\}}(DW_j-DT_HW)$. Testing the equation of $W_j$ with $\psi_j$ and using the
monotonicity of $a_j(\cdot)$ and Lemma~\ref{energylem-measure}, we get
\begin{align*}
\nu\int_\Omega|D\psi_j|^p\dx&\le\int_\Omega\big(a_j(x,DW_j)-a_j(x,DT_HW)\big)\cdot D\psi_j\dx\\
&=\int_{\Mo}\qc \psi_j\di\sigma_j-\int_\Omega a_j(x,DT_HW)\cdot D\psi_j\dx\le t\,M_0-\int_\Omega
a_j(x,DT_HW)\cdot D\psi_j\dx .
\end{align*}
Since $|a_j(x,DT_HW)|\le\Lambda(1+|DT_HW|^{p-1})\in L^{p'}(\Omega)$, Young's inequality implies
that $\{\psi_j\}$ is bounded in $\Wp$; as $\psi_j\to \psi:=T_t(W-T_HW)$ almost everywhere, we have that $\psi_j\wto \psi$
weakly in $\Wp$. By \eqref{eq:zl-hyp} and dominated convergence, it is
$a_j(\cdot,DT_HW)\to a(\cdot,DT_HW)$ in $L^{p'}(\Omega;\R^n)$. Therefore the last integral converges to
$\int_\Omega a(x,DT_HW)\cdot D\psi\dx$, and this integral vanishes: indeed, $\psi=T_{H+t}W-T_HW$, so
that $D\psi=0$ holds almost everywhere on $\{|W|\le H\}$, while $DT_HW=0$ almost everywhere on
$\{|W|>H\}$ and $a(x,0)=0$. We conclude with
\begin{equation}\label{eq:zl-2}
\limsup_{j\to\infty}\int_\Omega|D\psi_j|^p\dx\le\frac{t\,M_0}{\nu} .
\end{equation}
Let $\delta>0$. On the set $\{|W|<H\}\cap\{|W_j-W|<t\}$ we have $T_HW=W$ and $D\psi_j=DW_j-DW$
almost everywhere. Therefore
\[
\big|\{|W|<H,\ |DW_j-DW|>\delta\}\big|\le\big|\{|W|<H,\ |W_j-W|\ge t\}\big|+\delta^{-p}\int_\Omega
|D\psi_j|^p\dx .
\]
The first term on the right-hand side tends to zero as $j\to\infty$, since $W_j\to W$ almost everywhere,
and by \eqref{eq:zl-2} the upper limit of the left-hand side does not exceed $tM_0/(\nu\delta^p)$,
for every $t>0$; thus it vanishes. Since $W$ is finite almost everywhere, it is
$|\{|W|\ge H\}|\to0$ as $H\to\infty$, and we conclude that $DW_j\to DW$ in measure. Passing to a
further subsequence, $DW_j\to DW$ almost everywhere. For $s<s'<\sstar$ the sequence $\{DW_j\}$ is
bounded in $L^{s'}(\Omega;\R^n)$, so that Vitali's theorem gives $DW_j\to DW$ in $L^s(\Omega;\R^n)$. By
\eqref{eq:zl-hyp}, $a_j(\cdot,DW_j)\to a(\cdot,DW)$ almost everywhere; since
$|a_j(x,DW_j)|\le\Lambda(1+|DW_j|^{p-1})$ and $(p-1)q<\sstar$ for $q<n/(n-1)$, Vitali's theorem
gives the convergence of the fluxes in $L^q(\Omega;\R^n)$. This proves \ref{zl1}.

\emph{Step 4: Conclusion.} Fix $k>0$. We have that
$DT_kW_j=\one_{\{|W_j|<k\}}DW_j\to DT_kW$ almost everywhere: on $\{|W|\ne k\}$ this
follows from the convergence of $W_j$ and of $DW_j$, and on $\{|W|=k\}$ we have
$DW=0$ almost everywhere, by Lemma~\ref{lem:chain}\ref{c1}, and $|DT_kW_j|\le|DW_j|\to0$. By
\eqref{eq:zl-hyp}, $a_j(\cdot,DT_kW_j)\to a(\cdot,DT_kW)$ almost everywhere, and by
$\eqref{growth}_1$ and \eqref{eq:Tl-1} these vector fields are bounded in $L^{p'}(\Omega;\R^n)$; therefore
they converge weakly in $L^{p'}(\Omega;\R^n)$. Passing to the limit in the second inequality of
\eqref{eq:Tl-1} we obtain \eqref{eq:T-hyp} for $W$, with the constant $M_0$. By the convergence of
the fluxes, we have
$\int_\Omega a(x,DW)\cdot D\phi\dx=\lim_j\int_{\Mo}\phi\di\sigma_j=\int_{\Mo}\phi\di\sigma$ for
all admissible $\phi$; this proves \ref{zl2}. Finally, \ref{zl3} follows from the remarks after
assumption \textup{(T)}, from Proposition~\ref{no-excessp} and from Corollary~\ref{Tcor},
applied to the pair $(a,W)$.
\end{proof}

\section{Existence of renormalized solutions}\label{existsec}
In this section we prove that absolute renormalized solutions exist. In the Neumann problem, for
a centered field with recession rate, the selection of Proposition~\ref{prop:loads} is such a
solution, see Proposition~\ref{prop:neumann}; in the Dirichlet problem, for every vector field
satisfying \eqref{growth}, every lifted solution is such a solution, see
Proposition~\ref{prop:lift}. With $B\colon \Omega\times \R^n\to \R^n$ being a Carath\'eodory
vector field satisfying \eqref{growth}, we shall speak of \emph{absolute renormalized solutions
for $(B,\lambda,\LL)$}, meaning Definition~\ref{defsol} with $a(\cdot)$ replaced by $B(\cdot)$.

\subsection{Consequences of the definition} We start with a few properties of absolute
renormalized solutions that follow directly from Definition~\ref{defsol}.

\begin{lemma}[Tail tests and Neumann translations]\label{lem:tail}
Let $B(\cdot)$ satisfy \eqref{growth} and let $u$ be an absolute renormalized solution for
$(B,\lambda,\LL)$. Set $e:=B(x,Du)\cdot Du$.
\begin{enumerate}[label=\textup{(\roman*)}]
\item\label{t1} There exists a constant $C_u$ such that
\begin{equation}\label{eq:tail-energy}
\int_{\{N<|u|<2N\}}|Du|^p\dx\le C_uN\ \ \mbox{for $N\ge1$},\qquad\int_{\{|u|<t\}}|Du|^p\dx\le C_u(1+t)\ \
\mbox{for $t>0$},
\end{equation}
and $\frac1N\int_{\{N<|u|<2N\}}e_-\dx\le C_0|\Omega|/N$, where $C_0$ is the constant appearing in \eqref{eq:coercive}.
\item\label{t2} Let $\phi\in C_c^\infty(\Omega)$ in the Dirichlet problem and $\phi\in C^1(\bO)$ in
the Neumann problem. For every bounded Lipschitz function $h\colon\R\to\R$ whose derivative has
compact support, it holds that
\begin{equation}\label{eq:tail-id}
\int_\Omega B(x,Du)\cdot D\big[h(u)\phi\big]\dx=\int_{\Mo}h(\qc u)\phi\di\lambda_d+\LL\big(h(u)\phi
\big)+\sum_{\sigma\in \{-1,1\}}\sigma\,h(\sigma\infty)\int_{\Mo}\phi\di\lambda_c^\sigma .
\end{equation}
In particular, the distributional equation \eqref{distr} holds, with $a(\cdot)$ replaced by
$B(\cdot)$, and for $\kappa\ge0$, $\ell>0$ and $\sigma\in\{-1,1\}$, with $\cB:=\cB_{\kappa,\ell}(\sigma u)$,
it holds that
\begin{equation}\label{eq:strip-id}
\frac1\ell\int_{\{\kappa<\sigma u<\kappa+\ell\}}\phi\,e\dx=\int_{\Mo}\phi\di\lambda_c^\sigma+\sigma
\int_{\Mo}\qc \cB\,\phi\di\lambda_d+\sigma \LL(\cB\phi)-\sigma\int_\Omega \cB\,B(x,Du)\cdot D\phi\dx .
\end{equation}
\item\label{t3} In the Neumann problem, it is $\lambda(\bO)+\LL(1)=0$, and for every constant $\tilde c \in \R$ the
function $u+\tilde c$ is an absolute renormalized solution for $(B,\lambda,\LL)$.
\end{enumerate}
\end{lemma}

\begin{proof}
As for \ref{t1}, by \eqref{eq:coercive} we have $e\ge c_0|Du|^p-C_0$; in particular, it is $e_-\le C_0$. Testing
\ref{R5} with $\phi\equiv 1$ shows that $\frac1N\int_{\{N<\sigma u<2N\}}e\dx$ converges, and it is therefore
bounded for $N\ge N_0$, so that $c_0\int_{\{N<|u|<2N\}}|Du|^p\dx\le cN+C_0|\Omega|$. For
$1\le N\le N_0$ the integral is bounded by $\int_{\Omega}|DT_{2N_0}u|^p\dx$. The second inequality in
\eqref{eq:tail-energy} follows by summing up over the dyadic bands $\{2^j\le|u|<2^{j+1}\}$ below
$t$, and using that $T_1u\in \Wp$.

As for \ref{t2}, by \ref{t1} we have
\begin{equation}\label{eq:chi-u}
\|D\chi_N(u)\|_{L^p(\Omega)}^p=N^{-p}\int_{\{N<|u|<2N\}}|Du|^p\dx\le C_uN^{1-p}\longrightarrow0 .
\end{equation}
Let $\supp h'\subset[-k_0,k_0]$, so that $h(u)=h(T_{k_0}u)\in \Wp\cap L^\infty(\Omega)$, and let $N>k_0$.
The function $h(u)\chi_N(u)\phi$ belongs to $V$, and we may use \ref{R4} with the choices
$f\equiv h\chi_N\in\Lipc$ and $\eta\equiv \phi$. Since $\chi_N(u)=1$ where $h'(u)\ne0$, while
$h(u)=h(\pm\infty)$ and $\chi_N'(u)=\mp\frac1N$ on $\{N<\pm u<2N\}$, the left-hand side of
\eqref{cvcv} becomes
\[
\int_{\Omega} h'(u)\phi\,e\dx+\int_{\Omega} h(u)\chi_N(u)\,B(x,Du)\cdot D\phi\dx-\sum_{\sigma\in \{-1,1\}}\sigma\,h(\sigma
\infty)\,\frac1N\int_{\{N<\sigma u<2N\}}\phi\,e\dx .
\]
As $N\to\infty$, the second term converges to $\int_\Omega h(u)\,B(x,Du)\cdot D\phi\dx$ by dominated
convergence, since $B(\cdot,Du)\in L^1(\Omega;\R^n)$, and the third one to
$-\sum_\sigma\sigma h(\sigma\infty)\int_{\Mo}\phi\di\lambda_c^\sigma$ by \ref{R5}, since
$\phi\in C_b(\Mo)$. As for the right-hand side of \rif{cvcv}, the diffuse integral converges to
$\int_{\Mo}h(\qc u)\phi\di\lambda_d$, since $\qc u$ is finite quasi everywhere, and the load term
to $\LL(h(u)\phi)$, since $h(u)\chi_N(u)\phi\to h(u)\phi$ in $\Wp$ by \eqref{eq:chi-u} and
dominated convergence. This gives \eqref{eq:tail-id}. The choice $h\equiv1$ gives \eqref{distr},
and the choice $h(s):=\sigma \cB_{\kappa,\ell}(\sigma s)$, for which
$h'=\frac1\ell\one_{\{\kappa<\sigma s<\kappa+\ell\}}$, $h(\sigma\infty)=\sigma$ and
$h(-\sigma\infty)=0$, gives \eqref{eq:strip-id}.

Finally, for \ref{t3}, taking $\phi\equiv1$ in \eqref{distr} gives $\lambda(\bO)+\LL(1)=0$. Let $\tilde c\in\R$ and
$u_{\tilde c}:=u+\tilde c$. Conditions \ref{R1}, \ref{R2} hold for $u_{\tilde c}$, with $\qc u_{\tilde c}=\qc u+\tilde c$, since
$T_k(u_{\tilde c})=T_k(T_{k+|\tilde c|}(u)+\tilde c)$. If $f\in\Lipc$, then $f(u_{\tilde c})=f_{\tilde c}(u)$ with $f_{\tilde c}:=f(\cdot+\tilde c)\in\Lipc$,
and \ref{R4} for $u_{\tilde c}$ is \ref{R4} for $u$ with $f_{\tilde c}$. In order to prove \ref{R5}, let $\phi\in C^1(\bO)$ and
apply \eqref{eq:tail-id} with $h(s):=\sigma \cB_{N,N}(\sigma(s+\tilde c))$; this yields
\[
\frac1N\int_{\{N<\sigma u_{\tilde c}<2N\}}\phi\,e\dx=\int_{\bO}\phi\di\lambda_c^\sigma+\int_{\bO}h(\qc u)\phi
\di\lambda_d+\LL\big(h(u)\phi\big)-\int_\Omega h(u)\,B(x,Du)\cdot D\phi\dx .
\]
As $N\to\infty$, $h(u)\to0$ almost everywhere and $h(\qc u)\to0$ quasi everywhere, with
$|h|\le1$, and by \eqref{eq:tail-energy} we have
\[\|D[h(u)]\|_{L^p(\Omega)}^p\le N^{-p}\int_{\{|u|<2N+|\tilde c|\}}|Du|^p\dx\le C_u(1+2N+|\tilde c|)N^{-p}\to0\,.\] Therefore the last
three terms tend to zero. The band measures of $u_{\tilde c}$ have negative parts of total mass not exceeding
$C_0|\Omega|/N$ and, by the case $\phi\equiv 1$, bounded total variations; since $C^1(\bO)$ is dense in
$C(\bO)$, they converge to $\lambda_c^\sigma$ weakly on $C(\bO)$.
\end{proof}

\subsection{The Neumann problem}\label{neumannsec}
Throughout this subsection we consider the Neumann problem, that is, $\Mo=\bO$ and $V=\Wp$. Given
a centered field $b(\cdot)$ in $\Omega$ and a function $v$, we shall denote
\[
F_v:=b(x,Dv),\qquad e_v:=F_v\cdot Dv\ \ge\ \nu|Dv|^p .
\]
For pure measure data the existence of an absolute renormalized solution is a consequence of the
results of Section~\ref{excesssec}. Loads are then recovered by means of the following lemma:
absolute renormalized solutions are stable with respect to the convergence of the loads, provided
the solutions converge in the energy space. The proof is in the spirit of the one of the
stability theorem in \cite[Sections~5-8]{DMOP}, and works up to the boundary;
see also \cite{Mal}.

\begin{lemma}[Stability with respect to the load]\label{lem:trunc-stab}
Let $b(\cdot)$ be a centered field in $\Omega$, let $\lambda$ be a finite signed measure on $\bO$, and
let $\LL_i\to \LL$ in $\Wn$. Let $u_i$, $i\in\N$, be absolute renormalized solutions for
$(b,\lambda,\LL_i)$, and let $u$ be a function such that
\[
u_i-u\in \Wp\quad\text{for every } i,\qquad u_i-u\longrightarrow0\quad\text{in } \Wp .
\]
Then $T_ku_i\to T_ku$ strongly in $\Wp$ for every $k>0$, and $u$ is an absolute renormalized
solution for $(b,\lambda,\LL)$.
\end{lemma}

\begin{proof}
We set
\[
\theta_i:=\min\{1,|u_i-u|\},\qquad\text{so that}\qquad 0\le\theta_i\le1,\qquad
\theta_i\longrightarrow0\ \ \text{in } \Wp .
\]
By \ref{R1} we have $u\in W^{1,s}(\Omega)$ and $u_i\to u$ in $W^{1,s}(\Omega)$ for every
$1\le s<\sstar$, and therefore $F_{u_i}\to F_u$ in $L^1(\Omega;\R^n)$ by
Lemma~\ref{fieldlem}\ref{f3}. It is sufficient to prove the assertions along a subsequence of
an arbitrary subsequence; therefore we may assume that $u_i\to u$ and $Du_i\to Du$ almost
everywhere. The
set $\mathcal K:=\{\LL_i\}_i\cup\{\LL\}$ is compact in $\Wn$, and
$C_*:=\TV\lambda+\sup_i(\|\LL_i\|_{\Wn}+\|u_i\|_{L^1(\Omega)})<\infty$. We shall repeatedly use the
following elementary fact:
\begin{equation}\label{eq:compact-fact}
\text{If } \{w_m\}\subset \Wp \text{ is bounded, } w_m\to0 \text{ in } L^p(\Omega), \text{ and }
G_m\in\mathcal K, \text{ then } G_m(w_m)\to0 .
\end{equation}
Indeed, we have that $w_m\wto0$ weakly in $\Wp$; given $\eps'>0$ we cover $\mathcal K$ by finitely many balls of
radius $\eps'$ centered at $G^1,\dots,G^q$, and
$|G_m(w_m)|\le\eps'\sup_m\|w_m\|_{\Wp}+\max_r|G^r(w_m)|$, where the last term tends to zero. The rest of the proof goes in five steps.

\emph{Step 1: Uniform estimates on strips.} For $\kappa\ge0$, $\ell>0$, $\sigma\in \{-1,1\}$, we let
\[
\mathsf y_i(\kappa,\ell,\sigma):=\int_{\{\kappa<\sigma u_i<\kappa+\ell\}}|Du_i|^p\dx,\qquad
\cB_i:=\cB_{\kappa,\ell}(\sigma u_i) .
\]
We claim that there exists a constant $c$, depending only on $p,\nu,|\Omega|$ and $C_*$, such that
\begin{align}
&\sup_{i,\kappa,\sigma}\mathsf y_i(\kappa,\ell,\sigma)\le c(1+\ell)\qquad\text{holds for all }\ell>0,\label{eq:st1}\\
&\lim_{\ell\to\infty}\ \sup_{i,\kappa,\sigma}\|\cB_{\kappa,\ell}(\sigma u_i)\|_{\Wp}=0,\qquad
\lim_{\ell\to\infty}\ \sup_{i,\kappa,\sigma}\int_{\bO}\cB_{\kappa,\ell}(\sigma\qc u_i)\di |\lambda_d|=0 .
\label{eq:st2}
\end{align}
Indeed, we have $\|\cB_i\|_{L^p(\Omega)}\le|\Omega|^{1/p}$ and
$\|D\cB_i\|_{L^p(\Omega)}^p=\mathsf y_i(\kappa,\ell,\sigma)/\ell^p$, and \eqref{eq:strip-id} for
$u_i$, with $\phi\equiv1$, gives
\[
\frac{\nu\, \mathsf y_i(\kappa,\ell,\sigma)}{\ell}\le\TV\lambda+\|\LL_i\|_{\Wn}\Big(|\Omega|^{1/p}+\frac{\mathsf y_i(\kappa,\ell,\sigma)^{1/p}}{\ell}\Big) ,
\]
so that \eqref{eq:st1} follows by Young's inequality. Next, it is
$\|D\cB_i\|_{L^p(\Omega)}^p\le c(1+\ell)\ell^{-p}$, and since
$0\le \cB_i\le\min\{1,|u_i|/\ell\}$ we have $\|\cB_i\|_{L^p(\Omega)}^p\le\|u_i\|_{L^1(\Omega)}/\ell$; this gives the
first limit in \eqref{eq:st2}. If the second limit in \eqref{eq:st2} failed, there would be $\eps'>0$ and a sequence
of parameters with $\ell\to\infty$ along which $\int_{\bO}\qc \cB_i\di |\lambda_d|\ge\eps'$. But along this
sequence $\cB_i\to0$ in $\Wp$, so that a subsequence of $\qc \cB_i=\cB_{\kappa,\ell}(\sigma\qc u_i)$
converges to zero quasi everywhere, and therefore $|\lambda_d|$-almost everywhere, and by dominated
convergence the integrals tend to zero, which is a contradiction.

\emph{Step 2: The energy of the truncations near the concentrated part.} We fix $k>0$ and
$\eps>0$. Let $\mathsf C^3,\mathsf C^4$ be the disjoint polar carriers of $\lambda_c^+$ and
$\lambda_c^-$, respectively, given by Lemma~\ref{cap-dec}, and choose compact sets $K^+\subset\mathsf C^3$,
$K^-\subset\mathsf C^4$ such that $\lambda_c^\pm(\bO\setminus K^\pm)\le\eps$. Since
$(|\lambda_d|+\lambda_c^\mp)(K^\pm)=0$, by outer regularity there exist open sets
$G^\pm\supset K^\pm$ with disjoint closures such that $(|\lambda_d|+\lambda_c^\mp)(G^\pm\cap \bO)\le
\eps$. We fix \emph{outer cut-offs} $\psi_0^\pm\in C_c^\infty(G^\pm)$ such that $0\le\psi_0^\pm\le1$
and $\psi_0^\pm=1$ in a neighborhood of $K^\pm$. We claim that there exist \emph{inner cut-offs}
$\psi^\pm\in C_c^\infty(\R^n)$, such that $0\le\psi^\pm\le1$, $\psi^\pm=1$ in a neighborhood of
$K^\pm$ and $\supp\psi^\pm\subset\{\psi_0^\pm=1\}$, and such that
\begin{equation}\label{eq:near-polar}
\limsup_{i\to\infty}\int_\Omega\psi^\pm\,|DT_ku_i|^p\dx\le\frac{7k}{\nu}\,\eps .
\end{equation}
We prove this for $K^+$. Let $H\ge\max\{1,k\}$ and let $f_H\in\Lipc$ be the function which equals
$k-T_k$ on $[-H,\infty)$, is affine on $[-2H,-H]$ with $f_H(-2H)=0$, and vanishes on
$(-\infty,-2H]$. Thus, $0\le f_H\le2k$, $f_H'=-1$ on $(-k,k)$, $f_H'=2k/H$ on $(-2H,-H)$, and
$f_H'=0$ elsewhere. Let $\psi$ be any function with the properties required to $\psi^+$, write
$v\equiv u_i$, and use \ref{R4} with $f\equiv f_H$ and $\eta\equiv \psi$; this gives
\begin{align}
\notag \int_{\{|v|<k\}}\psi\,e_v\dx&=\frac{2k}{H}\int_{\{-2H<v<-H\}}\psi\,e_v\dx+\int_\Omega f_H(v)\,F_v
\cdot D\psi\dx\\ & \quad -\int_{\bO}f_H(\qc v)\,\psi\di\lambda_{d}-\LL_i\big(f_H(v)\psi\big) =:\mathrm{I}+\mathrm{II}+\mathrm{III}+\mathrm{IV}.\label{eq:near-1}
\end{align}
We proceed estimating the four terms appearing on the right-hand side of \rif{eq:near-1}.

\emph{Term $\mathrm I$.} Since $e_v\ge0$ and $\psi\le\psi_0^+$, we may replace $\psi$ by
$\psi_0^+$. By \eqref{eq:strip-id} with $\sigma=-1$, $\kappa=\ell=H$ and $\phi\equiv \psi_0^+$, and by
the choice of $G^+$, we have
\begin{align*}
\mathrm I&\le2k\Big[\int_{\bO}\psi_0^+\di\lambda_{c}^--\int_{\bO}\qc \cB\,\psi_0^+\di\lambda_{d}-\LL_i(\cB\psi_0^+)
+\int_{\Omega} \cB\,F_v\cdot D\psi_0^+\dx\Big]\\
&\le2k\eps+2k\,|\LL_i(\cB\psi_0^+)|+2k\Big|\int_{\Omega} \cB\,F_v\cdot D\psi_0^+\dx\Big| ,
\end{align*}
where $\cB\equiv \cB_{H,H}(-u_i)$. By \eqref{eq:st2}, $\sup_i|\LL_i(\cB_{H,H}(-u_i)\psi_0^+)|\to0$ as
$H\to\infty$. For fixed $H$, $\cB_{H,H}(-u_i)\to \cB_{H,H}(-u)$ almost everywhere and boundedly, and
$F_{u_i}\to F_u$ in $L^1(\Omega;\R^n)$; therefore $\int_{\Omega} \cB_{H,H}(-u_i)F_{u_i}\cdot D\psi_0^+\dx\to\int_{\Omega} \cB_{H,H}(-u)F_u
\cdot D\psi_0^+\dx$ as $i\to\infty$, and the limit tends to zero as $H\to\infty$ by dominated
convergence. We now \emph{fix} $H\equiv H(k,\eps)$ so large that
$\limsup_{i\to\infty}\mathrm I\le3k\eps$ holds for every such $\psi$.

\emph{Term $\mathrm{III}$.} Since $0\le f_H\le2k$ and $\supp\psi\subset G^+$, we have
$|\mathrm{III}|\le2k\,|\lambda_d|(G^+\cap \bO)\le2k\eps$.

\emph{Terms $\mathrm{II}$ and $\mathrm{IV}$.} The function $f_H(v)$ vanishes outside
$\{-2H<v<k\}$, and by \eqref{eq:st1} it is $\int_{\{|u_i|<2H\}}|Du_i|^p\dx\le c(1+H)$ uniformly with respect to $i$.
Therefore $\|f_H(u_i)F_{u_i}\|_{L^{p'}(\Omega)}\le c_{k,H}$ and
\[
|\mathrm{II}|\le c_{k,H}\|D\psi\|_{L^p(\Omega)},\quad
\|f_H(u_i)\psi\|_{L^p(\Omega)}\le2k\|\psi\|_{L^p(\Omega)},\quad\|D(f_H(u_i)\psi)\|_{L^p(\Omega)}\le c_{k,H}\big(1+\|D\psi
\|_{L^p(\Omega)}\big) .
\]
By Lemma~\ref{lem:cap-equiv}\ref{cap3}, applied to the compact polar set $K^+$ and to the interior of the set
$\{\psi_0^+=1\}$, there exist cut-offs $\psi_m$ with the properties required to $\psi^+$ such that
$\|\psi_m\|_{W^{1,p}(\R^n)}\le1/m$. Along this sequence $\mathrm{II}\to0$ uniformly with respect to $i$, and by
\eqref{eq:compact-fact} also $\sup_i|\LL_i(f_H(u_i)\psi_m)|\to0$ as $m\to\infty$. We fix
$\psi^+:=\psi_m$ with $m$ so large that $|\mathrm{II}|+|\mathrm{IV}|\le2k\eps$ holds for all $i$.

Collecting the estimates found for the terms $\mathrm{I}$-$\mathrm{IV}$, and using them in \rif{eq:near-1}, we obtain \[\limsup_{i\to \infty}\int_{\{|u_i|<k\}}\psi^+e_{u_i}\dx\le7k\eps\,,\] and
\eqref{eq:near-polar} follows from $e_{u_i}\ge\nu|Du_i|^p$. As for $K^-$, we apply the same argument to
the functions $-u_i$, which are absolute renormalized solutions for $(b^-,-\lambda,-\LL_i)$, by
Lemma~\ref{fieldlem}\ref{f2}; this exchanges the roles of $\lambda_c^+$ and $\lambda_c^-$ and
leaves $e_{u_i}$ unchanged.

\emph{Step 3: Comparison away from the concentrated part.} We set
\[
\varphi:=(1-\psi^+-\psi^-)^p .
\]
Since $\psi^+$ and $\psi^-$ have disjoint supports, it is $0\le\varphi\le1$, $\varphi$ is of class $C^1$ $($recall that $p>2)$,
$\varphi=0$ in a neighborhood of $K^+\cup K^-$, and $1-\varphi\le p(\psi^++\psi^-)$. With $R>0$, let
$f_R\in\Lipc$ be the odd function which is the identity on $[-k,k]$, is affine on $[k,k+R]$ with
$f_R(k+R)=0$, and vanishes on $[k+R,\infty)$; thus $|f_R|\le k$ and $f_R'=-k/R$ on
$\{k<|s|<k+R\}$. We use \ref{R4} for $u_i$ with $f\equiv f_R$ and $\eta\equiv \theta_{i}\varphi\in
\Wp\cap L^\infty(\Omega)$ to get
\begin{align*}
\int_{\{|u_i|<k\}}\theta_{i}\varphi\,e_{u_i}\dx&=\frac kR\sum_{\sigma\in \{-1,1\}}\int_{\{k<\sigma u_i<k+R
\}}\theta_{i}\varphi\,e_{u_i}\dx+\int_{\bO}f_R(\qc u_i)\,\qc\theta_{i}\varphi\di\lambda_{d}\\
& \quad
+\LL_i\big(f_R(u_i)\theta_{i}\varphi\big)
-\int_\Omega f_R(u_i)\varphi\,F_{u_i}\cdot D\theta_{i}\dx-\int_\Omega f_R(u_i)\theta_{i}\,
F_{u_i}\cdot D\varphi\dx .
\end{align*}
The last four terms tend to zero as $i\to\infty$, for fixed $R$. Indeed:
\begin{itemize}
\item $|\int_{\bO} f_R(\qc u_i)\qc\theta_{i}\varphi\di\lambda_{d}|\le k\int_{\bO}\qc\theta_{i}\di |\lambda_d|
\to0$, since every subsequence has a further subsequence along which
$\qc\theta_{i}\to0$ quasi everywhere, and therefore $|\lambda_d|$-almost everywhere;
\item the functions $f_R(u_i)\theta_{i}\varphi$ are bounded in $\Wp$, by \eqref{eq:st1}, and tend to
zero in $L^p(\Omega)$; therefore the load term tends to zero by \eqref{eq:compact-fact};
\item $|\int_{\Omega} f_R(u_i)\varphi F_{u_i}\cdot D\theta_{i}\dx|\le k\|F_{u_i}\one_{\{|u_i|<k+R\}}\|_{L^{p'}(\Omega)}
\|D\theta_{i}\|_{L^p(\Omega)}\to0$ by \eqref{eq:st1};
\item $|\int_{\Omega} f_R(u_i)\theta_{i}F_{u_i}\cdot D\varphi\dx|\le k\|D\varphi\|_{L^\infty}\int_{\Omega}\theta_{i}
|F_{u_i}|\dx\to0$, since $\{F_{u_i}\}$ converges in $L^1(\Omega;\R^n)$, and is therefore uniformly integrable, and
$\theta_{i}\to0$ in measure with $0\le\theta_{i}\le1$.
\end{itemize}
Since $\theta_{i}\le1$, we conclude that for every $R>0$ it holds that
\begin{equation}\label{eq:complement-1}
\limsup_{i\to\infty}\int_{\{|u_i|<k\}}\theta_{i}\varphi\,e_{u_i}\dx\le k\,\limsup_{i\to\infty}
\sum_{\sigma\in \{-1,1\}}\frac1R\int_{\{k<\sigma u_i<k+R\}}\varphi\,e_{u_i}\dx .
\end{equation}
In order to estimate the right-hand side we use \eqref{eq:strip-id} with $\kappa=k$, $\ell=R$ and
$\phi\equiv \varphi$, that gives
\begin{align*}
\frac1R\int_{\{k<\sigma u_i<k+R\}}\varphi\,e_{u_i}\dx&\le\int_{\bO}\varphi\di\lambda_{c}^\sigma+\int_{\bO}
\cB_{k,R}(\sigma\qc u_i)\di |\lambda_d|+\big|\LL_i\big(\cB_{k,R}(\sigma u_i)\varphi\big)\big|\\
&\quad+\Big|\int_{\Omega} \cB_{k,R}(\sigma u_i)\,F_{u_i}\cdot D\varphi\dx\Big| .
\end{align*}
The first term on the right-hand side does not exceed $\lambda_c^\sigma(\bO\setminus K^\sigma)\le\eps$, since $\varphi$
vanishes near $K^\sigma$ $($here $K^{\pm1}:=K^\pm)$. By \eqref{eq:st2} the second and the third term
tend to zero as $R\to\infty$, uniformly with respect to $i$. For fixed $R$ the last term converges, as
$i\to\infty$, to $|\int_{\Omega} \cB_{k,R}(\sigma u)F_u\cdot D\varphi\dx|$, which tends to zero as
$R\to\infty$ by dominated convergence. Since the left-hand side of \eqref{eq:complement-1} does
not depend on $R$, letting $R\to\infty$ we obtain
\begin{equation}\label{eq:complement-2}
\limsup_{i\to\infty}\int_{\{|u_i|<k\}}\theta_{i}\varphi\,e_{u_i}\dx\le2k\eps .
\end{equation}

\emph{Step 4: Strong convergence of the truncations.} By \eqref{eq:st1} the functions $T_ku_i$ are
bounded in $\Wp$, and they converge to $T_ku$ almost everywhere; therefore $T_ku\in \Wp$ for every
$k>0$. In particular, $Du\in L^p(\{|u|<k+1\};\R^n)$, so that, on this set,
$Du_i=Du+D(u_i-u)$ converges to $Du$ strongly in $L^p$. We split
\[
\int_\Omega|DT_ku_i-DT_ku|^p\dx=\int_{\{|u|<k+1\}}\big|\one_{\{|u_i|<k\}}Du_i-\one_{\{|u|<k\}}Du\big|^p\dx
+\int_{\{|u|\ge k+1\}\cap\{|u_i|<k\}}|Du_i|^p\dx .
\]
On $\{|u|<k+1\}$ we write
$\one_{\{|u_i|<k\}}Du_i-\one_{\{|u|<k\}}Du=\one_{\{|u_i|<k\}}(Du_i-Du)+(\one_{\{|u_i|<k\}}-\one_{\{|u|<k\}})Du$.
The first term tends to zero in $L^p$, as just observed. The second one tends to zero almost
everywhere, since the indicator functions converge on $\{|u|\ne k\}$ and $Du=0$ holds almost
everywhere on $\{|u|=k\}$, and it is dominated by $|Du|\one_{\{|u|<k+1\}}\in L^p(\Omega)$. Thus the
first integral on the right-hand side of the above display tends to zero. As for the second one,
on $\{|u|\ge k+1\}\cap\{|u_i|<k\}$ we have $|u_i-u|>1$ and therefore $\theta_i=1$; using also that
$1-\varphi\le p(\psi^++\psi^-)$, we find
\[
\int_{\{|u|\ge k+1\}\cap\{|u_i|<k\}}|Du_i|^p\dx\le\frac1\nu\int_{\{|u_i|<k\}}\theta_i\varphi\,e_{u_i}\dx
+p\int_\Omega(\psi^++\psi^-)\,|DT_ku_i|^p\dx .
\]
By \eqref{eq:complement-2} and \eqref{eq:near-polar}, the upper limit of the right-hand side
does not exceed $(2+14p)k\eps/\nu$. Since $\eps$ is arbitrary, we conclude that $T_ku_i\to T_ku$ in
$\Wp$, for every $k>0$; in particular, $\int_\Omega|DT_ku|^p\dx\le c(1+k)$ holds by \eqref{eq:st1}.

\emph{Step 5: Passage to the limit.} By Step~4, \ref{R1} holds for $u$, and \ref{R2}
follows from Lemma~\ref{lem:finite}. By a diagonal argument and
Lemma~\ref{lem:qc}\ref{q3} we may assume that $T_m(\qc u_i)\to T_m(\qc u)$ holds quasi everywhere
on $\bO$, for all integers $m$. At quasi every point $x\in \bO$ the value $\qc u(x)$ is finite;
choosing an integer $m>|\qc u(x)|$, the convergence $T_m(\qc u_i(x))\to\qc u(x)\in(-m,m)$ shows
that $\qc u_i(x)=T_m(\qc u_i(x))$ for large $i$. Therefore
\begin{equation}\label{eq:qe-conv}
\qc u_i\longrightarrow\qc u\qquad\text{quasi everywhere on } \bO .
\end{equation}
\emph{The compact-value identity.} We fix $f\in\Lipc$, $\eta\in \Wp\cap L^\infty(\Omega)$ and $k>0$ such that
$\supp f\subset[-k,k]$. The functions $f(T_ku_i)\eta$ are bounded in $\Wp$ and converge to
$f(T_ku)\eta$ in $L^p(\Omega)$, and therefore weakly in $\Wp$. Their gradients vanish almost everywhere outside
$\{|u_i|<k\}$, so that
\[
\int_\Omega F_{u_i}\cdot D\big[f(u_i)\eta\big]\dx=\int_\Omega b(x,DT_ku_i)\cdot D\big[f(T_ku_i)\eta
\big]\dx ,
\]
and $b(\cdot,DT_ku_i)\to b(\cdot,DT_ku)$ strongly in $L^{p'}(\Omega;\R^n)$ by Lemma~\ref{fieldlem}\ref{f3}.
Thus the left-hand side of \eqref{cvcv} passes to the limit, and so does the load term, since
$\LL_i\to \LL$ in norm. The diffuse term converges by \eqref{eq:qe-conv} and dominated convergence.
This proves \ref{R4} for $(b,\lambda,\LL)$.

\emph{The strip identity.} We fix $\kappa\ge0$, $\ell>0$, $\sigma\in \{-1,1\}$ and $\phi\in C^1(\bO)$, and write
\eqref{eq:strip-id} for $u_i$. Let $k>\kappa+\ell$. The densities
$b(x,DT_ku_i)\cdot DT_ku_i$ converge in $L^1(\Omega)$ to $b(x,DT_ku)\cdot DT_ku$, and they coincide
with $e_{u_i}$ on the strip $\{\kappa<\sigma u_i<\kappa+\ell\}$. The indicator functions of these
strips converge almost everywhere to the indicator function of $\{\kappa<\sigma u<\kappa+\ell\}$, except
possibly on $\{\sigma u=\kappa\}\cup\{\sigma u=\kappa+\ell\}$, where $Du=0$ holds almost everywhere and
the limit density vanishes. Therefore the left-hand side of \eqref{eq:strip-id} converges. As for the
right-hand side, the functions $\cB_{\kappa,\ell}(\sigma u_i)\phi$ are bounded in $\Wp$ by
\eqref{eq:st1} and converge in $L^p(\Omega)$, and therefore weakly in $\Wp$, so that the load terms
converge; the diffuse terms converge by \eqref{eq:qe-conv}; and the last term converges since
$F_{u_i}\to F_u$ in $L^1(\Omega;\R^n)$. Thus \eqref{eq:strip-id} holds for $u$ and
$(b,\lambda,\LL)$, for all $\kappa\ge0$, $\ell>0$, $\sigma\in \{-1,1\}$ and $\phi\in C^1(\bO)$.

\emph{The band limits.} We take $\kappa=\ell=N$ in the strip identity for $u$ and let
$N\to\infty$ through real values. By Step~4, we have
$\|D[\cB_{N,N}(\sigma u)]\|_{L^p(\Omega)}^p\le c(1+2N)N^{-p}\to0$, and $\cB_{N,N}(\sigma u)\to0$ in $L^p(\Omega)$; therefore
$\cB_{N,N}(\sigma u)\phi\to0$ in $\Wp$ and the load term vanishes in the limit. The diffuse term
vanishes since $\cB_{N,N}(\sigma\qc u)\to0$ quasi everywhere, and the last term by dominated
convergence. Therefore $\frac1N\int_{\{N<\sigma u<2N\}}\phi\,e_u\dx\to\int_{\bO}\phi\di\lambda_c^\sigma$
for all $\phi\in C^1(\bO)$, and \ref{R5} follows by density, since the band measures are
nonnegative and, by the case $\phi\equiv1$, have bounded masses. The proof is complete.
\end{proof}

\begin{proposition}[Neumann existence]\label{prop:neumann}
Let $b=A+E$ be a centered field with recession rate in $\Omega$, let $\lambda$ be a finite signed
measure on $\bO$ and $\LL\in \Wn$ be such that $\lambda(\bO)+\LL(1)=0$. Then the zero-mean selection $u$ for
$(b,\lambda,\LL)$ of Proposition~\ref{prop:loads} is an absolute renormalized solution for
$(b,\lambda,\LL)$ in the Neumann problem.
\end{proposition}

\begin{proof} The proof goes in two steps.

\emph{Step 1: Pure measures.} Let $\LL=0$, so that $\lambda(\bO)=0$. By Lemma~\ref{lem:Jh} and
Proposition~\ref{pureprop}, as $h\to0$ the zero-mean energy solutions for
$(b,J_h\lambda\dx,0)$ converge to $u$ in $W^{1,s}(\Omega)$, $s<\sstar$, while
$J_h\lambda\dx\to\lambda$ weakly on $\bO$ and $\|J_h\lambda\|_{L^1(\Omega)}\le\TV\lambda$. Since a
centered field vanishes at the origin, Lemma~\ref{lem:zero-limits}, with $a_j\equiv a\equiv b$ and
$\sigma\equiv\lambda$, applies along any sequence $h_j\to0$: a subsequence of these solutions
converges to an absolute renormalized solution for $(b,\lambda,0)$. This limit is $u$.

\emph{Step 2: General data.} Let $(\lambda,\LL)$ be balanced. Let $\gamma_i\in\mathcal S$ be the
slice measures of Step~1 in the proof of Proposition~\ref{prop:loads}, that is, $\gamma_i\to \LL$ in $\Wn$,
$\gamma_i(\Omega)=\LL(1)$, and $|\gamma_i|$ is singular with respect to $|\lambda|$. The measure
$\lambda+\gamma_i$ is balanced, and by Step~1 the selection $u_i$ for the pure datum
$(b,\lambda+\gamma_i,0)$ is an absolute renormalized solution for $(b,\lambda+\gamma_i,0)$. Since
$\gamma_i$ is an energy measure, it does not charge polar sets by Lemma~\ref{energylem-measure}; therefore
\[
(\lambda+\gamma_i)_d=\lambda_d+\gamma_i,\qquad(\lambda+\gamma_i)_c^\pm=\lambda_c^\pm ,
\]
and $\int_{\bO}f(\qc u_i)\qc\eta\di\gamma_i=\langle\gamma_i,f(u_i)\eta\rangle$ holds by
\eqref{eq:em-action}, for all $f\in\Lipc$ and $\eta\in\Wp\cap L^\infty(\Omega)$. It follows that
$u_i$ is an absolute renormalized solution also for $(b,\lambda,\gamma_i)$, where $\gamma_i$ is now
regarded as a load. Moreover, $u_i$ is the selection for $(b,\lambda,\gamma_i)$. Indeed, by
Proposition~\ref{prop:loads}\ref{lo2} the latter is the limit, as $h\to0$, of the energy solutions
with data $(J_h\lambda\dx,\gamma_i)$, which are the energy solutions of the pure problem with
measure $J_h\lambda\dx+\gamma_i$; these measures are balanced and converge strictly to
$\lambda+\gamma_i$, since
$\TV{J_h\lambda\dx+\gamma_i}\le\TV\lambda+\TV{\gamma_i}=\TV{\lambda+\gamma_i}$, so that their
solutions converge to $u_i$ by Proposition~\ref{pureprop}. By
Proposition~\ref{prop:loads}\ref{lo3} we have $u_i-u\in\Wp$ and
$\|u_i-u\|_{\Wp}^{p-1}\le c\,\|\gamma_i-\LL\|_{\Wn}\to0$. Lemma~\ref{lem:trunc-stab} then gives that
$u$ is an absolute renormalized solution for $(b,\lambda,\LL)$.
\end{proof}

\subsection{The Dirichlet problem: the energy lift}\label{dirichletsec}
We now consider the Dirichlet problem, that is, $\Mo=\Omega$ and $V=\Wz$, and we only use the
growth and the strong monotonicity of the vector field: $a\colon \Omega\times \R^n\to \R^n$ is a Carath\'eodory vector field
satisfying \eqref{growth}. We fix
\[
g\in \Tg,\qquad \LL\in \Wd,\qquad\mu=\mu_d+\mu_c^+-\mu_c^-\ \ \text{a finite signed measure on }\Omega,
\]
the last formula being the capacitary decomposition of $\mu$. Let $u_0\in \Wp$ be the \emph{energy lift} of
Definition~\ref{liftdef}, i.e., the solution to
\begin{equation}\label{lift2}
\int_\Omega a(x,Du_0)\cdot D\phi\dx=\LL(\phi)\quad\text{for all }\phi\in \Wz,\qquad\Tr u_0=g ,
\end{equation}
which exists and is unique by Lemma~\ref{energylem}, and let
\[
a_0(x,z):=a\big(x,Du_0(x)+z\big)-a\big(x,Du_0(x)\big)
\]
be the shifted vector field. We prove that every lifted solution $u=u_0+v$ is an absolute renormalized
solution; see Proposition~\ref{prop:lift} below. The main difficulty is that the renormalized
formulation for $v$ is expressed through the level sets of $v$, whereas Definition~\ref{defsol}
uses the level sets of $u=u_0+v$, and $u_0$ is in general unbounded.

\subsubsection*{The shifted problem}

\begin{lemma}\label{lem:shifted}
The vector field $a_0(\cdot)$ satisfies \eqref{eq:DMOP-structure}, with $\nu_0\equiv \nu$, $\kappa_0:=1+|Du_0|^{p-1}\in L^{p'}(\Omega)$
and $\Lambda_0$ depending only on $p$ and $\Lambda$; moreover, $a_0(x,0)=0$. Consequently, the
problem
\begin{equation}\label{eq:shifted}
-\dv a_0(x,Dv)=\mu\ \ \text{in }\Omega,\qquad v=0\ \ \text{on }\partial\Omega,
\end{equation}
has a renormalized solution in the sense of Definition~\ref{def:DMOP}. Let $v$ be any such
solution, let $\beta_m^\pm$, $m\in\N$, be the measures of Proposition~\ref{thm:DMOP}\ref{D-c}, and set
\begin{equation}\label{eq:alpha-m}
\alpha_m:=\one_{\{|\qc v|<m\}}\,\mu_d+\beta_m^+-\beta_m^-,\qquad U_m:=u_0+T_mv,\qquad u:=u_0+v .
\end{equation}
Then:
\begin{enumerate}[label=\textup{(\roman*)}]
\item\label{sh1} $\alpha_m$ is an energy measure on $\Omega$, and $U_m$ is the energy solution for
$(a,\alpha_m,\LL)$ with trace $g$;
\item\label{sh2} $\alpha_m\to\mu$ strictly on $\Omega$, and the sequence $\{|\alpha_m|\}$ is tight:
for every $\eps>0$ there exists a compact set $K_\eps\subset\Omega$ such that
$\sup_m|\alpha_m|(\Omega\setminus K_\eps)\le\eps$;
\item\label{sh3} $U_m\to u$ in $W^{1,s}(\Omega)$ for every $1\le s<\sstar$, $DU_m\to Du$ almost
everywhere, and $a(\cdot,DU_m)\to a(\cdot,Du)$ in $L^q(\Omega;\R^n)$ for every $1\le q<n/(n-1)$.
\end{enumerate}
\end{lemma}

\begin{proof}
By $\eqref{growth}_2$, we have $a_0(x,z)\cdot z=(a(x,Du_0+z)-a(x,Du_0))\cdot z\ge\nu|z|^p$, the field
$a_0(\cdot)$ is strictly monotone, and, by $\eqref{growth}_1$, it is
$|a_0(x,z)|\le\Lambda(2+|Du_0+z|^{p-1}+|Du_0|^{p-1})\le\Lambda_0(\kappa_0(x)+|z|^{p-1})$. Existence
follows from Proposition~\ref{thm:DMOP}\ref{D-a}. We recall that $T_mv\in \Wz$,
$\nu\int_\Omega|DT_mv|^p\dx\le m\,\TV\mu$, $\qc v$ is finite quasi everywhere and
$v\in W^{1,s}_0(\Omega)$ for $s<\sstar$; see Subsection \ref{ssec:DMOP}.

As for \ref{sh1}, since $a_0(x,0)=0$, we have $\one_{\{|v|<m\}}a_0(x,Dv)=a_0(x,DT_mv)$, and
\eqref{eq:DMOP-levels} reads as
\begin{equation}\label{eq:Tm-eq}
\int_\Omega a_0(x,DT_mv)\cdot Dw\dx=\int_\Omega\qc w\di\alpha_m\qquad\text{for all } w\in \Wz\cap
L^\infty(\Omega) .
\end{equation}
The left-hand side is bounded by $\|a_0(\cdot,DT_mv)\|_{L^{p'}(\Omega)}\|w\|_{\Wp}$; therefore $\alpha_m$ is an
energy measure and \eqref{eq:Tm-eq} extends to all $w\in \Wz$ with $\langle\alpha_m,w\rangle$ on
the right-hand side. Since $a_0(x,DT_mv)=a(x,DU_m)-a(x,Du_0)$, adding \eqref{lift2} we get
$\int_{\Omega} a(x,DU_m)\cdot Dw\dx=\langle\alpha_m,w\rangle+\LL(w)$, and $\Tr U_m=\Tr u_0=g$.

As for \ref{sh2}, since $\qc v$ is finite quasi everywhere and $|\mu_d|$ does not charge polar sets,
$\one_{\{|\qc v|<m\}}\mu_d\to\mu_d$ in total variation. Together with the narrow convergence
$\beta_m^\pm\to\mu_c^\pm$ this gives that $\alpha_m\to\mu$ narrowly, and
\[
\limsup_{m\to\infty}\TV{\alpha_m}\le|\mu_d|(\Omega)+\lim_{m\to\infty}\big[\beta_m^+(\Omega)+
\beta_m^-(\Omega)\big]=\TV\mu .
\]
By Lemma~\ref{lem:strict}\ref{s1} the convergence is strict. Finally, it is
$|\alpha_m|\le|\mu_d|+\beta_m^++\beta_m^-$, and the sequences $\{\beta_m^\pm\}$ are tight by
Lemma~\ref{lem:strict}\ref{s2}.

For \ref{sh3}, we have that $DT_mv\to Dv$ almost everywhere and in $L^s(\Omega;\R^n)$, by dominated convergence,
and $T_mv\to v$ in $W^{1,s}_0(\Omega)$ by Poincar\'e's inequality. The convergence of the fluxes
follows from Lemma~\ref{lem:coercive}\ref{coe2} with $r\equiv (p-1)q<\sstar$.
\end{proof}

\subsubsection*{The boundary action}

By Poincar\'e's inequality the map $\phi\mapsto D\phi$ is an isomorphism of $\Wz$ onto a closed
subspace of $L^p(\Omega;\R^n)$; by the Hahn-Banach theorem there exists
$G_{\LL}\in L^{p'}(\Omega;\R^n)$ such that
\begin{equation}\label{eq:GL}
\LL(\phi)=\int_\Omega G_{\LL}\cdot D\phi\dx\qquad\text{holds for all }\phi\in \Wz .
\end{equation}
We fix such a $G_{\LL}$. Let $U$ be an energy solution for $(a,\alpha,\LL)$, where $\alpha$ is an energy
measure on $\Omega$. Its \emph{boundary action} is the functional defined by
\begin{equation}\label{eq:DU}
\cD_U(\phi):=\int_\Omega\big(a(x,DU)-G_{\LL}\big)\cdot D\phi\dx-\int_\Omega\qc\phi\di\alpha,\qquad
\phi\in \Wp\cap L^\infty(\Omega) .
\end{equation}
The last integral is well defined since $\qc\phi$ is bounded and $\alpha$ is a finite measure
which does not charge polar sets, see Lemma~\ref{energylem-measure}. The functional $\cD_U$ depends
on the choice of $G_{\LL}$, which is fixed.

\begin{lemma}[Boundary action]\label{lem:bdry} The following hold.
\begin{enumerate}[label=\textup{(\roman*)}]
\item\label{bd1} $\cD_U(\phi)=0$ for every $\phi\in \Wz\cap L^\infty(\Omega)$. Therefore
$\cD_U(\phi_1)=\cD_U(\phi_2)$ whenever $\phi_1,\phi_2\in \Wp\cap L^\infty(\Omega)$ have the same
trace.
\item\label{bd2} Let $W$ be an energy solution for $(a,\beta,\LL)$, where $\beta$ is an energy
measure on $\Omega$, and assume that $\Tr W=\Tr U$. Then
\begin{equation}\label{eq:bdry}
\big|\cD_U(\phi)-\cD_W(\phi)\big|\le\|\phi\|_{L^\infty(\Omega)}\,\TV{\alpha-\beta}
\end{equation}
holds for every $\phi\in \Wp\cap L^\infty(\Omega)$.
\end{enumerate}
\end{lemma}

\begin{proof}
The assertion in \ref{bd1} is nothing but the equation of $U$, together with \eqref{eq:GL} and \eqref{eq:em-action}.

As for \ref{bd2}, let $w:=U-W\in \Wz$, $k:=\|\phi\|_{L^\infty(\Omega)}$ and, for $\delta>0$,
$P_\delta(s):=\cB_{0,\delta}(s)=\min\{1,s_+/\delta\}$. The function
\[
\psi_\delta:=(\phi+k)\,P_\delta(w)+(\phi-k)\,P_\delta(-w)
\]
belongs to $\Wz\cap L^\infty(\Omega)$, since $P_\delta(\pm w)\in \Wz\cap L^\infty(\Omega)$. We test the
difference of the equations of $U$ and $W$ with $\psi_\delta$. Denoting
$\mathcal F:=a(x,DU)-a(x,DW)$, we have
\begin{multline*}
\int_{\Omega}\mathcal F\cdot D\phi\,\big[P_\delta(w)+P_\delta(-w)\big]\dx+\frac1\delta\int_{\{0<w<\delta\}}
(\phi+k)\,\mathcal F\cdot Dw\dx\\
+\frac1\delta\int_{\{-\delta<w<0\}}(k-\phi)\,\mathcal F\cdot Dw\dx
=\int_{\Omega}\qc\psi_\delta\di (\alpha-\beta) .
\end{multline*}
Since $\phi+k\ge0$, $k-\phi\ge0$ and $\mathcal F\cdot Dw\ge0$ by $\eqref{growth}_2$, the second and the third integral
are nonnegative. As $\delta\to0$, $P_\delta(w)+P_\delta(-w)\to\one_{\{w\ne0\}}$, and
$\mathcal F=0$ almost everywhere on $\{w=0\}$, since $DU=DW$ holds almost everywhere there. Therefore, by
dominated convergence, it follows that
\[
\int_\Omega\mathcal F\cdot D\phi\dx\le\liminf_{\delta\to0}\int_\Omega\qc\psi_\delta\di (\alpha-
\beta) .
\]
We claim that $|\qc\psi_\delta-\qc\phi|\le k$ holds quasi everywhere. Indeed, it is
$\qc\psi_\delta=(\qc\phi+k)P_\delta(\qc w)+(\qc\phi-k)P_\delta(-\qc w)$ and $|\qc\phi|\le k$ quasi
everywhere. Where $\qc w>0$ we have $\qc\psi_\delta-\qc\phi=\qc\phi(P-1)+kP$ with
$P:=P_\delta(\qc w)\in[0,1]$, which lies between $k(2P-1)$ and $k$; where $\qc w<0$ the argument is
symmetric, and where $\qc w=0$ we have $\qc\psi_\delta=0$. Consequently
$\int_{\Omega}\qc\psi_\delta\di (\alpha-\beta)\le\int_{\Omega}\qc\phi\di (\alpha-\beta)+k\TV{\alpha-\beta}$, and
\[
\cD_U(\phi)-\cD_W(\phi)=\int_\Omega\mathcal F\cdot D\phi\dx-\int_\Omega\qc\phi\di (\alpha-\beta)\le
k\,\TV{\alpha-\beta} .
\]
Replacing $\phi$ by $-\phi$ gives the opposite inequality, and \rif{eq:bdry} is proved.
\end{proof}

\subsubsection*{Lifted solutions are absolute renormalized solutions}

\begin{proposition}[Lifted solutions]\label{prop:lift}
Let $a(\cdot)$ satisfy \eqref{growth}, and let $g$, $\LL$, $\mu$, $u_0$, $a_0(\cdot)$ be as above. Let $v$
be a renormalized solution of \eqref{eq:shifted} in the sense of Definition~\ref{def:DMOP}, and
$u:=u_0+v$. Then $u$ is an absolute renormalized solution for $(a,\mu,\LL)$ with trace $g$, in the
sense of Definition~\ref{defsol}, and $\qc u=\qc u_0+\qc v$ holds quasi everywhere in $\Omega$. In
particular, by Lemma~\ref{lem:shifted}, for all data $(\mu,g,\LL)$ there exists an absolute
renormalized solution for $(a,\mu,\LL)$ with trace $g$.
\end{proposition}

\begin{proof}
We use the notation of Lemma~\ref{lem:shifted}; in particular $U_m=u_0+T_mv$ is the energy
solution for $(a,\alpha_m,\LL)$ with trace $g$. Note that $U_m=u$ on $\{|v|<m\}$ and
$DU_m=Du_0$ almost everywhere on $\{|v|\ge m\}$. The proof goes in eight steps.

\emph{Step 1: Absolute truncations.} We claim that for every $k>0$ it holds that
\begin{equation}\label{eq:abs-trunc}
\sup_m\int_\Omega|DT_kU_m|^p\dx\le c(1+k),\qquad T_kU_m\longrightarrow T_ku\ \ \text{strongly in }
\Wp,\qquad\Tr T_ku=T_kg ,
\end{equation}
with $c$ being independent of $k$ and $m$. The function $\phi:=T_kU_m$ belongs to
$\Wp\cap L^\infty(\Omega)$ but, in general, not to $\Wz$. We apply \eqref{eq:bdry} with the choices $U\equiv U_m$ and
$W\equiv u_0$, which is the energy solution for $(a,0,\LL)$ with the same trace. The terms containing
$G_{\LL}$ cancel, and we obtain
\[
\Big|\int_\Omega\big(a(x,DU_m)-a(x,Du_0)\big)\cdot DT_kU_m\dx-\int_\Omega T_k(\qc U_m)\di\alpha_m
\Big|\le k\,\TV{\alpha_m} .
\]
By \eqref{eq:coercive}, we have
\[\int_{\Omega} a(x,DU_m)\cdot DT_kU_m\dx=\int_{\{|U_m|<k\}}a(x,DU_m)\cdot DU_m\dx\ge c_0\|DT_kU_m\|_{L^p(\Omega)}^p-
C_0|\Omega|\,,\] and therefore
\[
c_0\|DT_kU_m\|_{L^p(\Omega)}^p\le C_0|\Omega|+2k\,\TV{\alpha_m}+\|a(\cdot,Du_0)\|_{L^{p'}(\Omega)}\|DT_kU_m\|_{L^p(\Omega)} .
\]
Since $\sup_m\TV{\alpha_m}<\infty$, Young's inequality gives the first assertion in
\eqref{eq:abs-trunc}. As $U_m\to u$ almost everywhere, $T_kU_m\to T_ku$ weakly in $\Wp$; in
particular, $T_ku\in \Wp$ and, by the weak continuity of the trace operator and
$\Tr T_kU_m=T_k(\Tr U_m)=T_kg$, also $\Tr T_ku=T_kg$. Finally, $DT_kU_m=DT_ku$ holds almost everywhere on
$\{|v|<m\}$ and $|DT_kU_m|\le|Du_0|$ almost everywhere on $\{|v|\ge m\}$; therefore
\[
|DT_kU_m-DT_ku|\le\one_{\{|v|\ge m\}}\big(|Du_0|+|DT_ku|\big)\longrightarrow0\quad\text{in }
L^p(\Omega)
\]
by dominated convergence, which gives the strong convergence in \eqref{eq:abs-trunc}.

By \eqref{eq:abs-trunc}, $u$ satisfies \ref{R1} and \ref{R3}, and
$\int_\Omega|DT_ku|^p\dx\le c(1+k)$. By Lemma~\ref{lem:finite}, $\qc u$ is defined and finite quasi
everywhere in $\Omega$, so that \ref{R2} holds.

\emph{Step 2: Identification of $\qc u$.} We show that $\qc u=\qc u_0+\qc v$ and
$\qc U_m=\qc u_0+T_m(\qc v)$ hold quasi everywhere in $\Omega$. The second identity holds since
$U_m,u_0,T_mv\in \Wp$. As for the first one, let $j,k\in\N$. The function
$\chi_j(v)=\chi_j(T_{2j}v)$ belongs to $\Wp\cap L^\infty(\Omega)$, and
\[
\chi_j(v)\,\big[T_ku-T_k(u_0+T_{2j}v)\big]=0\qquad\text{holds almost everywhere in }\Omega ,
\]
since $\chi_j(v)\ne0$ implies $|v|<2j$. By Lemma~\ref{lem:qc}\ref{q4} the quasi continuous
representative $\chi_j(\qc v)[T_k(\qc u)-T_k(\qc u_0+T_{2j}\qc v)]$ vanishes quasi everywhere. At
quasi every point $x\in \Omega$ the values $\qc v(x)$, $\qc u_0(x)$ are finite; choosing an integer
$j>|\qc v(x)|$ we get $T_k(\qc u(x))=T_k(\qc u_0(x)+\qc v(x))$ for all $k\in\N$, that is,
$\qc u(x)=\qc u_0(x)+\qc v(x)$.

\emph{Step 3: The level measures on the set where $u_0$ is large.} Let
\[
\zeta_m:=\min\Big\{1,\frac{2|u_0|}{m}\Big\}\in \Wp\cap L^\infty(\Omega),\qquad
\|\zeta_m\|_{\Wp}\le\frac2m\|u_0\|_{\Wp} .
\]
We claim that
\begin{equation}\label{eq:bad-part}
\lim_{m\to\infty}\int_\Omega\qc\zeta_m\di\beta_m^\pm=0,\qquad\text{and therefore}\qquad
\lim_{m\to\infty}\beta_m^\pm\big(\{|\qc u_0|\ge m/2\}\big)=0 ,
\end{equation}
the second statement following from the first, since $\qc\zeta_m=1$ holds quasi everywhere on
$\{|\qc u_0|\ge m/2\}$. Let $\eta\in C_c^\infty(\Omega)$. Testing \eqref{eq:Tm-eq} with
$w\equiv \eta\zeta_m$ yields
\[
\Big|\int_\Omega\eta\,\qc\zeta_m\di\alpha_m\Big|\le\|a_0(\cdot,DT_mv)\|_{L^{p'}(\Omega)}\|D(\eta\zeta_m)
\|_{L^p(\Omega)}\le c_\eta\,\frac{(1+m)^{1/p'}}{m}\longrightarrow0 ,
\]
where we have used that
\[
\|a_0(\cdot,DT_mv)\|_{L^{p'}(\Omega)}^{p'}\le c\int_\Omega\big(1+|Du_0|^p+|DT_mv|^p\big)\dx\le c(1+m) .
\]
Moreover, $\int_{\Omega}\eta\,\qc\zeta_m\one_{\{|\qc v|<m\}}\di\mu_d\to0$ by dominated convergence, since
$\qc\zeta_m\to0$ quasi everywhere. By \eqref{eq:alpha-m}, we conclude that
\begin{equation}\label{eq:cancel}
\int_\Omega\eta\,\qc\zeta_m\di\beta_m^+-\int_\Omega\eta\,\qc\zeta_m\di\beta_m^-\longrightarrow0
\qquad\text{for all }\eta\in C_c^\infty(\Omega) .
\end{equation}
The nonnegative measures $\qc\zeta_m\beta_m^\pm\le\beta_m^\pm$ are tight. From every subsequence we
can extract a further subsequence along which they converge narrowly to measures $\vartheta^\pm$. Since
$\beta_m^\pm\to\mu_c^\pm$, we have $\vartheta^\pm\le\mu_c^\pm$, and $\vartheta^+=\vartheta^-$ by
\eqref{eq:cancel}. As $\mu_c^+$ and $\mu_c^-$ are mutually singular, it follows that $\vartheta^+=\vartheta^-=0$. Narrow
convergence to zero means that the total masses tend to zero, which is \eqref{eq:bad-part}.

We denote by
\[
\mathsf G_m^\sigma:=\{\qc v=\sigma m\}\cap\{|\qc u_0|<m/2\},\qquad\sigma\in\{-1,1\},
\]
the ``good'' part of the level set carrying $\beta_m^\sigma$. By Step~2, quasi everywhere on
$\mathsf G_m^\sigma$ it holds that
\begin{equation}\label{eq:good}
\qc U_m=\qc u=\qc u_0+\sigma m,\qquad\sigma\,\qc u>\frac m2 ,
\end{equation}
and by \eqref{eq:bad-part} we have that $\beta_m^\sigma(\Omega\setminus\mathsf G_m^\sigma)\to0$ as
$m\to\infty$.

\emph{Step 4: A tail identity.} Let $\psi\in \Wz\cap L^\infty(\Omega)$ be such that there exist
$k_0>0$ and $\psi^+,\psi^-\in W^{1,r}(\Omega)\cap L^\infty(\Omega)$, with $r>n$, such that
$\psi=\psi^\pm$ holds almost everywhere on $\{\pm u>k_0\}$. We claim that
\begin{equation}\label{eq:tails-u}
\int_\Omega a(x,Du)\cdot D\psi\dx=\int_\Omega\qc\psi\di\mu_d+\LL(\psi)+\int_\Omega\psi^+\di\mu_c^+
-\int_\Omega\psi^-\di\mu_c^- ,
\end{equation}
where $\psi^\pm$ denote the continuous representatives. By Lemma~\ref{lem:shifted}\ref{sh1} and
\eqref{eq:em-action}, we have
\begin{equation}\label{eq:Um-psi}
\int_\Omega a(x,DU_m)\cdot D\psi\dx=\int_{\{|\qc v|<m\}}\qc\psi\di\mu_d+\int_\Omega\qc\psi
\di\beta_m^+-\int_\Omega\qc\psi\di\beta_m^-+\LL(\psi) .
\end{equation}
We pass to the limit as $m\to\infty$ in the above identity, starting from the left-hand side. On $\{|u|\le k_0\}$ we have that
$a(x,DU_m)\to a(x,Du)$ almost everywhere and, since $|DU_m|\le|DT_{k_0+1}u|+|Du_0|$ there, that
$|a(x,DU_m)|\le c(1+|DT_{k_0+1}u|^{p-1}+|Du_0|^{p-1})\in L^{p'}(\Omega)$; as $D\psi\in L^p(\Omega;\R^n)$,
dominated convergence applies. On $\{\pm u>k_0\}$ we have $D\psi=D\psi^\pm\in L^r$ almost
everywhere, and $a(\cdot,DU_m)\to a(\cdot,Du)$ in $L^{r'}(\Omega;\R^n)$ by Lemma~\ref{lem:shifted}\ref{sh3},
since $r'<n/(n-1)$. Therefore the left-hand side of \rif{eq:Um-psi} converges to $\int_{\Omega} a(x,Du)\cdot D\psi\dx$.
We now come to the right-hand side. The first term converges to $\int_{\Omega}\qc\psi\di\mu_d$. Next, $\psi-\psi^+=0$ holds
almost everywhere on $\{u>k_0\}=\{\cB_{k_0,1}(u)>0\}$, and $\cB_{k_0,1}(u)=\cB_{k_0,1}(T_{k_0+1}u)\in
\Wp\cap L^\infty(\Omega)$; by Lemma~\ref{lem:qc}\ref{q4}, $\qc\psi=\psi^+$ holds quasi everywhere on
$\{\qc u>k_0\}$, where $\psi^+$ is the continuous representative. For $m>2k_0$, \eqref{eq:good}
shows that $\qc\psi=\psi^+$ holds quasi everywhere on $\mathsf G_m^+$, and therefore $\beta_m^+$-almost
everywhere there, and
\[
\Big|\int_\Omega\qc\psi\di\beta_m^+-\int_\Omega\psi^+\di\beta_m^+\Big|\le\big(\|\psi\|_{L^\infty(\Omega)}+
\|\psi^+\|_{L^\infty(\Omega)}\big)\,\beta_m^+(\Omega\setminus\mathsf G_m^+)\longrightarrow0 .
\]
Since $\psi^+\in C_b(\Omega)$ and $\beta_m^+\to\mu_c^+$ narrowly, we conclude that
$\int_{\Omega}\qc\psi\di\beta_m^+\to\int_{\Omega}\psi^+\di\mu_c^+$. The term with $\beta_m^-$ is treated in the same
way. This proves \eqref{eq:tails-u}.

\emph{Step 5: The compact-value identity and the band limits against compact tests.} Let
$f\in\Lipc$ and $\eta\in \Wp\cap L^\infty(\Omega)$ be such that $f(u)\eta\in \Wz$. Then $\psi:=f(u)\eta$ satisfies
the assumptions of Step~4 with $\psi^\pm\equiv 0$, and \eqref{eq:tails-u} is \eqref{cvcv}, since
$\qc\psi=f(\qc u)\qc\eta$. Thus \ref{R4} holds.

With $\sigma\in\{-1,1\}$ and $N>0$, let $h_N^\sigma(s):=\sigma \cB_{N,N}(\sigma s)$; thus
$(h_N^\sigma)'=\frac1N\one_{\{N<\sigma s<2N\}}$, $h_N^\sigma(+\infty)=\one_{\{\sigma=1\}}$ and
$h_N^\sigma(-\infty)=-\one_{\{\sigma=-1\}}$. Let $\eta\in C_c^\infty(\Omega)$. The function
$\psi:=h_N^\sigma(u)\eta$ satisfies the assumptions of Step~4 with $k_0\equiv 2N$ and
$\psi^\pm\equiv h_N^\sigma(\pm\infty)\eta$, and \eqref{eq:tails-u} gives
\begin{equation}\label{eq:band-compact}
\begin{aligned}
\frac1N\int_{\{N<\sigma u<2N\}}\eta\,a(x,Du)\cdot Du\dx&=\int_\Omega\eta\di\mu_c^\sigma+\int_\Omega
h_N^\sigma(\qc u)\,\eta\di\mu_d+\LL\big(h_N^\sigma(u)\eta\big)\\
&\quad-\int_\Omega h_N^\sigma(u)\,a(x,Du)\cdot D\eta\dx .
\end{aligned}
\end{equation}
By Step~1, we have
\begin{equation}\label{eq:ramp-small}
\|D[h_N^\sigma(u)]\|_{L^p(\Omega)}=\frac1N\Big(\int_{\{N<\sigma u<2N\}}|Du|^p\dx\Big)^{1/p}\le\frac{c(1+2N
)^{1/p}}{N}\longrightarrow0\qquad \mbox{as $N\to\infty$} ,
\end{equation}
and $h_N^\sigma(u)\to0$ in $L^p(\Omega)$; therefore $h_N^\sigma(u)\eta\to0$ in $\Wz$ and the load term in
\eqref{eq:band-compact} tends to zero. The diffuse term tends to zero since $\qc u$ is finite
quasi everywhere, and the last term by dominated convergence. Therefore
\begin{equation}\label{eq:band-cc}
\lim_{N\to\infty}\frac1N\int_{\{N<\sigma u<2N\}}\eta\,a(x,Du)\cdot Du\dx=\int_\Omega\eta
\di\mu_c^\sigma\qquad\text{holds for all }\eta\in C_c^\infty(\Omega) .
\end{equation}
In order to obtain \ref{R5} we still have to prove the convergence of the total masses. The choice
$\eta\equiv1$ is not allowed in \eqref{eq:tails-u}, since $h_N^\sigma(u)$ has trace
$h_N^\sigma(g)$, which does not vanish if $g$ is unbounded; the next two steps take care of this
trace.

\emph{Step 6: The boundary action on the ramp of the lift.} We claim that
\begin{equation}\label{eq:ramp-action}
\lim_{N\to\infty}\ \sup_{m}\ \big|\cD_{U_m}\big(h_N^\sigma(u_0)\big)\big|=0,\qquad\sigma\in\{-1,1\}.
\end{equation}
Fix $\eps>0$. By Lemma~\ref{lem:shifted}\ref{sh2} there exists a compact set $K_\eps\subset\Omega$
such that $\sup_m|\alpha_m|(\Omega\setminus K_\eps)\le\eps$. Let $\theta\in C_c^\infty(\Omega)$ be such that
$0\le\theta\le1$ and $\theta=1$ on $K_\eps$; then $\theta\alpha_m$ is an energy measure,
$\TV{\theta\alpha_m}\le\TV{\alpha_m}$ and
\begin{equation}\label{eq:cut}
\TV{\alpha_m-\theta\alpha_m}\le\eps\qquad\text{holds for all } m \in \N.
\end{equation}
Let $Y_m$ be the energy solution for $(a,\theta\alpha_m,\LL)$ with trace $g$. We first bound $DY_m$
in $L^p$ near $\partial\Omega$, uniformly with respect to $m$. Let $a=b+P$ be the decomposition of
Lemma~\ref{centerlem}, and let $W_m$ be the energy solution for $(b,\theta\alpha_m,0)$ with
trace $g$. Choose $\chi\in C^\infty(\R^n)$ such that $0\le\chi\le1$, $\chi=0$ in a neighborhood of
$\supp\theta$ and $\chi=1$ in an open neighborhood $\mathcal N_\Gamma$ of $\partial\Omega$. By
Lemma~\ref{lem:collar}\ref{co1}, applied to the centered field $b(\cdot)$ with $K_0\equiv \supp\theta$, we have
\[
\sup_m\int_\Omega\chi^p|DW_m|^p\dx<\infty .
\]
The function $Y_m$ solves the equation for the field $b(\cdot)$ with the same measure $\theta\alpha_m$
and with the load $\phi\mapsto \LL(\phi)-\int_{\Omega} P(x,DY_m)\cdot D\phi\dx$, whose norm in $\Wd$ is
bounded by $\|\LL\|_{\Wd}+\|P\|_{L^\infty}|\Omega|^{1/p'}$. By \eqref{eq:dual-stab}, we have
$\|Y_m-W_m\|_{\Wp}\le c$. Therefore $\sup_m\|DY_m\|_{L^p(\mathcal N_\Gamma\cap\Omega)}<\infty$ and, by
$\eqref{growth}_1$,
\begin{equation}\label{eq:collar-flux}
\sup_m\big\|a(\cdot,DY_m)-G_{\LL}\big\|_{L^{p'}(\mathcal N_\Gamma\cap\Omega)}=:c_\eps<\infty .
\end{equation}
Now let $\chi_1\in C^\infty(\R^n)$ be such that $0\le\chi_1\le1$, $\chi_1=1$ in a neighborhood of
$\partial\Omega$ and $\supp\chi_1\subset\mathcal N_\Gamma$. The functions $h_N^\sigma(u_0)$ and
$\chi_1h_N^\sigma(u_0)$ have the same trace, and $\chi_1h_N^\sigma(u_0)$ vanishes in a
neighborhood of $\supp\theta$. By Lemma~\ref{lem:bdry}\ref{bd1} and \eqref{eq:collar-flux}, we find
\begin{align*}
\big|\cD_{Y_m}\big(h_N^\sigma(u_0)\big)\big|&=\Big|\int_\Omega\big(a(x,DY_m)-G_{\LL}\big)\cdot D\big[
\chi_1h_N^\sigma(u_0)\big]\dx\Big|\\
&\le c_\eps\Big(\|D\chi_1\|_{L^\infty}\|h_N^\sigma(u_0)\|_{L^p(\Omega)}+\frac{\|Du_0\|_{L^p(\Omega)}}{N}\Big) ,
\end{align*}
and the right-hand side tends to zero as $N\to\infty$, uniformly with respect to $m$, since $|h_N^\sigma(u_0)|\le1$ and
$h_N^\sigma(u_0)\to0$ almost everywhere. Finally, by \eqref{eq:bdry} and \eqref{eq:cut}, it is
$|\cD_{U_m}(h_N^\sigma(u_0))-\cD_{Y_m}(h_N^\sigma(u_0))|\le\eps$. Therefore
$\limsup_{N\to\infty}\sup_m|\cD_{U_m}(h_N^\sigma(u_0))|\le\eps$, and \eqref{eq:ramp-action}
follows since $\eps$ is arbitrary.

\emph{Step 7: Convergence of the total masses.} The functions $h_N^\sigma(U_m)$ and
$h_N^\sigma(u_0)$ belong to $\Wp\cap L^\infty(\Omega)$ and have the same trace $h_N^\sigma(g)$. By
Lemma~\ref{lem:bdry}\ref{bd1} and the definition in \eqref{eq:DU}, it holds that
\begin{equation}\label{eq:mass-id}
\frac1N\int_{\{N<\sigma U_m<2N\}}a(x,DU_m)\cdot DU_m\dx=\int_\Omega h_N^\sigma(\qc U_m)\di\alpha_m+
\int_\Omega G_{\LL}\cdot D\big[h_N^\sigma(U_m)\big]\dx+\cD_{U_m}\big(h_N^\sigma(u_0)\big) .
\end{equation}
We first let $m\to\infty$ with $N$ fixed.
\begin{itemize}
\item By \eqref{eq:abs-trunc}, $T_{2N}U_m\to T_{2N}u$ in $\Wp$, so that
$a(\cdot,DT_{2N}U_m)\to a(\cdot,DT_{2N}u)$ in $L^{p'}(\Omega;\R^n)$ by Lemma~\ref{lem:coercive}\ref{coe2}, and
$h_N^\sigma(U_m)=h_N^\sigma(T_{2N}U_m)\to h_N^\sigma(u)$ weakly in $\Wp$. Since the left-hand side
of \eqref{eq:mass-id} equals $\int_{\Omega} a(x,DT_{2N}U_m)\cdot D[h_N^\sigma(U_m)]\dx$, it converges to
$\frac1N\int_{\{N<\sigma u<2N\}}a(x,Du)\cdot Du\dx$, and the second term on the right-hand side converges
to $\int_{\Omega} G_{\LL}\cdot D[h_N^\sigma(u)]\dx$.
\item By Step~2, $\qc U_m=\qc u$ holds quasi everywhere on $\{|\qc v|<m\}$, so that
$\int_{\{|\qc v|<m\}}h_N^\sigma(\qc U_m)\di\mu_d\to\int_{\Omega} h_N^\sigma(\qc u)\di\mu_d$. For $m>4N$,
\eqref{eq:good} gives $\sigma'\qc U_m>2N$ on $\mathsf G_m^{\sigma'}$, $\sigma' \in \{-1,1\}$, and therefore
$h_N^\sigma(\qc U_m)=h_N^\sigma(\sigma'\infty)$ there. Since
$\beta_m^{\pm}(\Omega\setminus\mathsf G_m^{\pm})\to0$ and $\beta_m^\pm(\Omega)\to\mu_c^\pm(\Omega)$, we get
\[
\int_\Omega h_N^\sigma(\qc U_m)\di\beta_m^+-\int_\Omega h_N^\sigma(\qc U_m)\di\beta_m^-
\longrightarrow h_N^\sigma(+\infty)\,\mu_c^+(\Omega)-h_N^\sigma(-\infty)\,\mu_c^-(\Omega)=
\mu_c^\sigma(\Omega) .
\]
\end{itemize}
Consequently the limit $\Delta_N^\sigma:=\lim_{m\to\infty}\cD_{U_m}(h_N^\sigma(u_0))$ exists, and
\[
\frac1N\int_{\{N<\sigma u<2N\}}a(x,Du)\cdot Du\dx=\mu_c^\sigma(\Omega)+\int_\Omega h_N^\sigma(\qc
u)\di\mu_d+\int_\Omega G_{\LL}\cdot D\big[h_N^\sigma(u)\big]\dx+\Delta_N^\sigma .
\]
We now let $N\to\infty$. The diffuse term tends to zero since $\qc u$ is finite quasi everywhere,
the term with $G_{\LL}$ by \eqref{eq:ramp-small}, and $\Delta_N^\sigma\to0$ by
\eqref{eq:ramp-action}. We conclude with
\begin{equation}\label{eq:total-mass}
\lim_{N\to\infty}\frac1N\int_{\{N<\sigma u<2N\}}a(x,Du)\cdot Du\dx=\mu_c^\sigma(\Omega) .
\end{equation}

\emph{Step 8: Narrow convergence of the band measures.} Let
$\mathfrak m_N^\sigma:=\frac1N\one_{\{N<\sigma u<2N\}}a(x,Du)\cdot Du\dx$. By \eqref{eq:coercive} its
negative part satisfies $(\mathfrak m_N^\sigma)^-\le\frac{C_0}{N}\dx$, so that
$\TV{(\mathfrak m_N^\sigma)^-}\le C_0|\Omega|/N\to0$. By \eqref{eq:band-cc} and \eqref{eq:total-mass} the
positive parts $(\mathfrak m_N^\sigma)^+$ converge to $\mu_c^\sigma$ against $C_c^\infty(\Omega)$, and therefore
vaguely (their masses are bounded), and their total masses converge to $\mu_c^\sigma(\Omega)$. By
Lemma~\ref{lem:strict}\ref{s2}, $(\mathfrak m_N^\sigma)^+\to\mu_c^\sigma$ narrowly on $\Omega$, and
therefore $\mathfrak m_N^\sigma\to\mu_c^\sigma$ narrowly. This is \ref{R5}, and the proof is
complete.
\end{proof}

\section{Uniqueness}\label{finalsec}
In this section we show that every absolute renormalized solution is the limit of a strict energy
approximation, we pass from the centered field to the original one, and we finally prove
Theorems~\ref{thm1} and~\ref{thm2}. As in Section~\ref{existsec}, with $B(\cdot)$ being a
Carath\'eodory vector field satisfying \eqref{growth}, absolute renormalized solutions for
$(B,\lambda,\LL)$ are understood in the sense of Definition~\ref{defsol}, with $a(\cdot)$ replaced
by $B(\cdot)$.

\subsection{Recovery by sharp truncations}

The following lemma produces, for almost every height, the limit of the normalized measures
carried by thin strips above that height.

\begin{lemma}[Slicing]\label{lem:slicing}
Let $u\in W^{1,1}(\Omega)$, $\sigma\in\{-1,1\}$, and let $\rho\colon\Omega\to\R$ be a
measurable function such that $\rho\in L^1(\{|u|<k\})$ for every $k>0$ and $\rho=0$ almost
everywhere on $\{Du=0\}$. Then there exist a Lebesgue null set $Z\subset(0,\infty)$, a function
$\Theta\in L^1_{\loc}((0,\infty))$, $\Theta\ge0$, and for every $k\in(0,\infty)\setminus Z$ a
finite signed measure $q_k$ on $\Omega$, such that
\begin{gather}
\lim_{h\to0^+}\frac1h\int_{\{k<\sigma u<k+h\}}\phi\,\rho\dx=\int_\Omega\phi\di q_k\qquad\text{for
all }\phi\in C_b(\Omega),\label{eq:slice-lim}\\
\TV{q_k}\le\Theta(k),\qquad\int_{k_1}^{k_2}\Theta(k)\di k=\int_{\{k_1<\sigma u<k_2\}}|\rho|
\dx\quad \mbox{whenever $0<k_1<k_2$} .\label{eq:slice-mass}
\end{gather}
\end{lemma}

\begin{proof}
Treating $\rho_+$ and $\rho_-$ separately, we may assume that $\rho\ge0$; in the general case we take
$q_k:=q_k^+-q_k^-$ and $\Theta:=\Theta^++\Theta^-$. With $\phi$ being a bounded Borel function on
$\Omega$, we consider the signed measure $E\mapsto\int_{\{\sigma u\in E\}}\phi\rho\dx$ on
$(0,\infty)$, which is finite on compact subsets. If $|E|=0$, then $Du=0$ holds almost everywhere on
$u^{-1}(\sigma E)$ by Lemma~\ref{lem:chain}\ref{c1}, and therefore $\rho=0$ almost everywhere there, so that
the measure of $E$ vanishes. Thus this measure is absolutely continuous with respect to the
Lebesgue measure; let $\theta_\phi\in L^1_{\loc}((0,\infty))$ be its density, so that
\[
\frac1h\int_{\{k<\sigma u<k+h\}}\phi\,\rho\dx=\frac1h\int_k^{k+h}\theta_\phi(s)
\di s\longrightarrow\theta_\phi(k)\qquad \mbox{as $h\to0^+$}
\]
at every Lebesgue point $k$ of $\theta_\phi$. We set $\Theta:=\theta_1$, so that the second part of
\eqref{eq:slice-mass} holds. Let $\{\phi_l\}\subset C_c(\Omega)$ be a countable dense subset of
$C_0(\Omega)$ and let $\zeta_i\in C_c(\Omega)$ be such that $0\le\zeta_i\uparrow1$ pointwise. Since
\[\int_{k_1}^{k_2}\theta_{\zeta_i}(k)\di k=\int_{\{k_1<\sigma u<k_2\}}\zeta_i\rho\dx\uparrow
\int_{k_1}^{k_2}\Theta(k)\di k\,,\] we have that $\theta_{\zeta_i}\uparrow\Theta$ almost everywhere. Let $Z$ be
the null set of all $k$ which fail to be a Lebesgue point of one of the countably many functions
$\Theta$, $\theta_{\phi_l}$, $\theta_{\zeta_i}$, or at which
$\sup_i\theta_{\zeta_i}(k)\ne\Theta(k)$.

Fix $k\not\in Z$. The nonnegative measures $q_{k,h}:=\frac1h\rho\one_{\{k<\sigma u<k+h\}}\dx$ have
masses converging to $\Theta(k)<\infty$, and $\int_{\Omega}\phi_l\di q_{k,h}$ converges for every $l$. Therefore
$q_{k,h}$ converges vaguely, as $h\to0^+$, to a nonnegative measure $q_k$ such that
$q_k(\Omega)\le\Theta(k)$. On the other hand, it is
$q_k(\Omega)\ge\int_{\Omega}\zeta_i\di q_k=\theta_{\zeta_i}(k)\uparrow\Theta(k)$. Thus
$q_{k,h}(\Omega)\to q_k(\Omega)=\Theta(k)$, and by Lemma~\ref{lem:strict}\ref{s2} the convergence is
narrow, which is \eqref{eq:slice-lim}.
\end{proof}

The next lemma is the counterpart, in the present setting, of the characterization of renormalized solutions via the equations satisfied by their truncations, see \cite[Definition~2.29 and Theorem~2.33]{DMOP}.

\begin{lemma}[Recovery by sharp truncations]\label{lem:sharp}
Let $B(\cdot)$ satisfy \eqref{growth} and let $u$ be an absolute renormalized solution for
$(B,\lambda,\LL)$, with trace $g$ in the Dirichlet problem and with zero mean in the Neumann
problem. There exist heights $k_N\in(N,2N)$, $N\in\N$, energy measures $\alpha_N$ on $\Mo$ and loads
$\LL_N\in V'$ such that:
\begin{enumerate}[label=\textup{(\roman*)}]
\item\label{sh-i} $T_{k_N}u\in \Wp$ satisfies
$\int_\Omega B(x,DT_{k_N}u)\cdot D\phi\dx=\langle\alpha_N,\phi\rangle+\LL_N(\phi)$ for all
$\phi\in V$. In the Dirichlet problem $\Tr T_{k_N}u=T_{k_N}g$; in the Neumann problem
$\alpha_N(\bO)+\LL_N(1)=0$, so that $T_{k_N}u-(T_{k_N}u)_\Omega$ is the zero-mean energy solution for
$(B,\alpha_N,\LL_N)$.
\item\label{sh-ii} $\alpha_N\to\lambda$ strictly on $\Mo$, $\LL_N\to \LL$ in $V'$, and $T_{k_N}g\to g$
in $\Tg$.
\item\label{sh-iii} $T_{k_N}u\to u$ in $W^{1,s}(\Omega)$ and
$B(\cdot,DT_{k_N}u)\to B(\cdot,Du)$ in $L^q(\Omega;\R^n)$ for all $1\le s<\sstar$ and
$1\le q<n/(n-1)$; in the Neumann problem $(T_{k_N}u)_\Omega\to0$.
\end{enumerate}
In particular, $u$ is the limit, in the sense of \eqref{select}, of a strict energy
approximation of $(\lambda,\LL)$ for the field $B(\cdot)$, with traces converging to $g$.
\end{lemma}

\begin{proof} The proof goes in five steps.

\emph{Step 1: Representation of the load.} The map $\phi\mapsto(\phi,D\phi)$ is an isometry of
$\Wp$ into $L^p(\Omega)\times L^p(\Omega;\R^n)$. By the Hahn-Banach theorem there exist
$f_{\LL}\in L^{p'}(\Omega)$ and $G_{\LL}\in L^{p'}(\Omega;\R^n)$ such that
\begin{equation}\label{eq:L-rep}
\LL(\phi)=\int_\Omega\big(f_{\LL}\,\phi+G_{\LL}\cdot D\phi\big)\dx\qquad\text{holds for all }\phi\in V ;
\end{equation}
in the Dirichlet problem we take $f_{\LL}\equiv 0$, as in \eqref{eq:GL}.

\emph{Step 2: Slices.} Let $e:=B(x,Du)\cdot Du$. The functions $e$ and $G_{\LL}\cdot Du$ vanish where
$Du=0$ and are integrable on $\{|u|<k\}$ for every $k>0$, by \eqref{eq:tail-energy}. With
$\sigma\in\{-1,1\}$, let $q_k^\sigma$, $\Theta_e^\sigma$ and $\gamma_k^\sigma$, $\Theta_G^\sigma$ be
the slice measures and the functions given by Lemma~\ref{lem:slicing} with $\rho\equiv e$ and
$\rho\equiv G_{\LL}\cdot Du$, respectively, and let $Z$ be the union of the four exceptional null sets.
Let $Z'$ be the (countable) set of all $k>0$ such that $|\lambda_d|(\{|\qc u|=k\})>0$ or
$|\{|u|=k\}|>0$.

\emph{Step 3: The equation of $T_ku$.} Fix $k\in(0,\infty)\setminus(Z\cup Z')$, and let $\phi\in
C_c^\infty(\Omega)$ in the Dirichlet problem, $\phi\in C^1(\bO)$ in the Neumann problem. With $h>0$,
recall that the function $\chi_{k,h}$ defined in \rif{eq:ramps} is even, equals one on $[-k,k]$, vanishes outside
$(-k-h,k+h)$ and has slope $\mp1/h$ on $\{k<\pm s<k+h\}$. We use \ref{R4} with $f\equiv \chi_{k,h}$ and
$\eta\equiv \phi$, and \eqref{eq:L-rep}, to get
\begin{align*}
&\int_\Omega \chi_{k,h}(u)\,B(x,Du)\cdot D\phi\dx-\sum_{\sigma\in \{-1,1\}}\frac\sigma h\int_{\{k<\sigma u<k+h
\}}\phi\,e\dx\\
&\qquad=\int_{\Mo}\chi_{k,h}(\qc u)\phi\di\lambda_d+\int_\Omega \chi_{k,h}(u)\big(f_{\LL}\phi+G_{\LL}\cdot D\phi
\big)\dx-\sum_{\sigma\in \{-1,1\}}\frac\sigma h\int_{\{k<\sigma u<k+h\}}\phi\,G_{\LL}\cdot Du\dx .
\end{align*}
We let $h\to0^+$. Since $\chi_{k,h}\to\one_{[-k,k]}$ pointwise and $k\not\in Z'$, the terms containing
$\chi_{k,h}$ converge, by dominated convergence, to the corresponding integrals over $\{|u|<k\}$,
respectively $\{|\qc u|<k\}$. The strip integrals converge by \eqref{eq:slice-lim}. Using also that
$B(x,DT_ku)=\one_{\{|u|<k\}}B(x,Du)+\one_{\{|u|\ge k\}}B(x,0)$ and \eqref{eq:L-rep} once more, we
obtain
\begin{equation}\label{eq:Tk-eq}
\int_\Omega B(x,DT_ku)\cdot D\phi\dx=\int_{\Mo}\phi\di\alpha^{(k)}+\LL^{(k)}(\phi) ,
\end{equation}
where
\begin{equation}\label{eq:alpha-k}
\begin{aligned}
\alpha^{(k)}&:=\one_{\{|\qc u|<k\}}\lambda_d+\sum_{\sigma\in \{-1,1\}}\sigma\big(q_k^\sigma-\gamma_k^\sigma
\big)-\one_{\{|u|\ge k\}}f_{\LL}\dx,\\
\LL^{(k)}(\phi)&:=\LL(\phi)+\int_{\{|u|\ge k\}}\big(B(x,0)-G_{\LL}\big)\cdot D\phi\dx .
\end{aligned}
\end{equation}
Indeed, the right-hand side of \eqref{eq:Tk-eq} equals
\[\int_{\{|\qc u|<k\}}\phi\di\lambda_d+\sum_{\sigma\in \{-1,1\}}\sigma\int_{\Omega}\phi\di (q_k^\sigma-\gamma_k^\sigma)+
\int_{\{|u|<k\}}\big(f_{\LL}\phi+G_{\LL}\cdot D\phi\big)\dx+\int_{\{|u|\ge k\}}B(x,0)\cdot D\phi\dx\,.\] The measure
$\alpha^{(k)}$ is a finite signed measure on $\Mo$ and $\LL^{(k)}\in V'$. By \eqref{eq:Tk-eq},
$|\int_{\Mo}\phi\di\alpha^{(k)}|\le c_k\|\phi\|_{\Wp}$ holds for all admissible $\phi$, so that $\alpha^{(k)}$ is
an energy measure, and by density \eqref{eq:Tk-eq} holds for all $\phi\in V$, with
$\langle\alpha^{(k)},\phi\rangle$ on the right-hand side. In the Neumann problem the choice $\phi\equiv 1$ gives
$\alpha^{(k)}(\bO)+\LL^{(k)}(1)=0$. Finally, we have
\begin{equation}\label{eq:Lk-conv}
\|\LL^{(k)}-\LL\|_{V'}\le\big\|(B(\cdot,0)-G_{\LL})\one_{\{|u|\ge k\}}\big\|_{L^{p'}(\Omega)}\longrightarrow0\qquad
\text{as } k\to\infty .
\end{equation}

\emph{Step 4: Choice of the heights.} By \eqref{eq:alpha-k} and \eqref{eq:slice-mass}, we have
\[
\TV{\alpha^{(k)}}\le|\lambda_d|(\Mo)+\Theta(k)+\|f_{\LL}\one_{\{|u|\ge k\}}\|_{L^1(\Omega)},\qquad
\Theta:=\sum_{\sigma\in \{-1,1\}}\big(\Theta_e^\sigma+\Theta_G^\sigma\big) .
\]
By \eqref{eq:slice-mass}, $|e|=e+2e_-$, Lemma~\ref{lem:tail}\ref{t1} and
H\"older's inequality, we find
\begin{align*}
\frac1N\int_N^{2N}\Theta(k)\di k&=\frac1N\sum_{\sigma\in \{-1,1\}}\int_{\{N<\sigma u<2N\}}\big(|e|+|G_{\LL}\cdot
Du|\big)\dx\\
&\le\sum_{\sigma\in \{-1,1\}}\frac1N\int_{\{N<\sigma u<2N\}}e\dx+\frac{2C_0|\Omega|}{N}+
\frac{\|G_{\LL}\|_{L^{p'}(\Omega)}(C_uN)^{1/p}}{N} ,
\end{align*}
and, by \ref{R5} with $\phi\equiv 1$, the right-hand side converges to $\lambda_c^+(\Mo)+\lambda_c^-(\Mo)$ as $N\to\infty$. For
every $N\in\N$ the set of those $k\in(N,2N)$ for which $\Theta(k)$ does not exceed its mean value over
$(N,2N)$ plus $1/N$ has positive measure; we choose $k_N$ in this set, outside $Z\cup Z'$, and set
$\alpha_N:=\alpha^{(k_N)}$, $\LL_N:=\LL^{(k_N)}$. Then
\begin{equation}\label{eq:alphaN-TV}
\limsup_{N\to\infty}\TV{\alpha_N}\le|\lambda_d|(\Mo)+\lambda_c^+(\Mo)+\lambda_c^-(\Mo)=\TV\lambda .
\end{equation}

\emph{Step 5: Convergence.} Since $DT_{k_N}u=\one_{\{|u|<k_N\}}Du$, dominated convergence gives that
$T_{k_N}u\to u$ in $W^{1,s}(\Omega)$ for $s<\sstar$, and the fluxes converge by
Lemma~\ref{lem:coercive}\ref{coe2}; this is \ref{sh-iii}, the statement on the means being obvious. By
\eqref{eq:Tk-eq}, \eqref{eq:Lk-conv} and Lemma~\ref{lem:tail}\ref{t2}, for every smooth test
function $\phi$ as in Step~3, we have
\[
\int_{\Mo}\phi\di\alpha_N=\int_\Omega B(x,DT_{k_N}u)\cdot D\phi\dx-\LL_N(\phi)\longrightarrow
\int_\Omega B(x,Du)\cdot D\phi\dx-\LL(\phi)=\int_{\Mo}\phi\di\lambda .
\]
By \eqref{eq:alphaN-TV} and density this holds for all $\phi\in C_c(\Omega)$, respectively
$\phi\in C(\bO)$, and Lemma~\ref{lem:strict}\ref{s1} with \eqref{eq:alphaN-TV} gives the strict
convergence. Finally, let $G\in \Wp$ be such that $\Tr G=g$. Then $T_kG\to G$ in $\Wp$ as $k\to\infty$ and
$\Tr T_kG=T_kg$, so that $\|T_kg-g\|_{\Tg}\le\|T_kG-G\|_{\Wp}\to0$. This proves \ref{sh-ii}, while \ref{sh-i}
has been proved in Step~3, using \ref{R3}.
\end{proof}

\subsection{Selection and uniqueness for the original field}

Let $a(\cdot)$ and $A(\cdot)$ satisfy \eqref{growth}-\eqref{rate}, and let $a=b+P$ be the decomposition provided by
Lemma~\ref{centerlem}, so that $b=A+E$ is a centered field with recession rate and $P(\cdot)$ is a
bounded Carath\'eodory vector field. With $u\in W^{1,1}(\Omega)$, we define the functional
\begin{equation}\label{eq:Pu}
\cP_u(\phi):=-\int_\Omega P(x,Du)\cdot D\phi\dx,\qquad\phi\in \Wp .
\end{equation}
Then $\cP_u\in \Wn$ $($and therefore $\cP_u\in V')$, $\|\cP_u\|_{\Wn}\le\|P\|_{L^\infty}|\Omega|^{1/p'}$, and
$\cP_u(1)=0$. A function $U\in\Wp$ is an energy solution for $(a,\lambda,\LL)$ if and only if it is an
energy solution for $(b,\lambda,\LL+\cP_U)$.

\begin{proposition}[Selection and uniqueness]\label{mainprop}
Let $a(\cdot)$ and $A(\cdot)$ satisfy \eqref{growth}-\eqref{rate}, and let $(\lambda,\LL)$ be data as in
Definition~\ref{defdata}, with $g\in \Tg$ in the Dirichlet problem and such that $\lambda(\bO)+\LL(1)=0$ in the
Neumann problem.
\begin{enumerate}[label=\textup{(\roman*)}]
\item\label{m1} There exists a function $u^*$ such that every strict energy approximation
$(\lambda_j,\LL_j,U_j)$ of $(\lambda,\LL)$ for the field $a(\cdot)$, in the sense of
Definition~\ref{strictdef}, selects $u^*$. Such approximations exist: for instance, the energy
solutions for $(a,J_h\lambda\dx,\LL)$, $h\to0$, with trace $g$, respectively with zero mean.
\item\label{m2} The function $u^*$ is the selection for the centered data
$(b,\lambda,\LL+\cP_{u^*})$ given by Proposition~\ref{prop:loads}.
\item\label{m3} Every absolute renormalized solution for $(a,\lambda,\LL)$, with
trace $g$ in the Dirichlet problem and with zero mean in the Neumann problem, coincides with $u^*$.
\end{enumerate}
\end{proposition}

\begin{proof} The proof goes in three steps.

\emph{Step 1: Cluster points.} Let $(\lambda_j,\LL_j,U_j)$ be a strict energy approximation of
$(\lambda,\LL)$ for the field $a(\cdot)$. By Lemma~\ref{lem:compact}, every subsequence has a further
subsequence along which $U_j\to u$ in $W^{1,s}(\Omega)$ for all $s<\sstar$, $DU_j\to Du$ almost
everywhere, and $a(\cdot,DU_j)\to a(\cdot,Du)$ in $L^q(\Omega;\R^n)$ for all $q<n/(n-1)$; we call
such a function $u$ a \emph{cluster point} of the approximation. Since $P(\cdot)$ is a bounded
Carath\'eodory field, along this subsequence $P(\cdot,DU_j)\to P(\cdot,Du)$ almost everywhere and
boundedly, and therefore
\[
\|\cP_{U_j}-\cP_u\|_{V'}\le\|P(\cdot,DU_j)-P(\cdot,Du)\|_{L^{p'}(\Omega)}\longrightarrow0 .
\]
The functions $U_j$ are energy solutions for the field $b(\cdot)$, with measures $\lambda_j$ and loads
$\LL_j+\cP_{U_j}\to \LL+\cP_u$ in $V'$; the traces are unchanged, and in the Neumann problem the
balance is preserved since $\cP_{U_j}(1)=0$. Thus, along the subsequence,
$(\lambda_j,\LL_j+\cP_{U_j},U_j)$ is a strict energy approximation of $(\lambda,\LL+\cP_u)$ for the
centered field $b(\cdot)$, and Proposition~\ref{prop:loads}\ref{lo1} gives that
\begin{equation}\label{eq:cluster}
u\ \text{ is the selection for }\ (b,\lambda,\LL+\cP_u) ,
\end{equation}
with trace $g$ in the Dirichlet problem and with zero mean in the Neumann problem.

\emph{Step 2: Two cluster points coincide.} Let $u_1,u_2$ be cluster points of two strict energy
approximations of $(\lambda,\LL)$ for the field $a(\cdot)$. By \eqref{eq:cluster}, $u_\iota$ is the
selection for $(b,\lambda,\LL+\cP_{u_\iota})$, $\iota\in \{1,2\}$. We approximate both with the
\emph{same} smoothing of the measure: with $h>0$, let $W_{\iota,h}$ be the energy solution for the
field $b(\cdot)$ with data $(J_h\lambda\dx,\LL+\cP_{u_\iota})$, with trace $g$ or zero mean. By
Proposition~\ref{prop:loads}\ref{lo2}, $W_{\iota,h}\to u_\iota$ in $W^{1,s}(\Omega)$, $s<\sstar$,
as $h\to0$. The difference $w_h:=W_{1,h}-W_{2,h}$ belongs to $\Wz$ in the Dirichlet problem and
has zero mean in the Neumann problem. Testing the difference of the two equations with $w_h$, the
measure $J_h\lambda$ and the load $\LL$ cancel; with $\nu_1$ being the monotonicity constant of
$b(\cdot)$ from Lemma~\ref{centerlem}, we find
\begin{equation}\label{eq:wh}
\begin{aligned}
\nu_1\|Dw_h\|_{L^p(\Omega)}^p&\le\int_\Omega\big(b(x,DW_{1,h})-b(x,DW_{2,h})\big)\cdot Dw_h\dx\\
&=\big(\cP_{u_1}-\cP_{u_2}\big)(w_h)\le2\|P\|_{L^\infty}|\Omega|^{1/p'}\|Dw_h\|_{L^p(\Omega)} .
\end{aligned}
\end{equation}
Therefore $\{w_h\}$ is bounded in $\Wp$, by Poincar\'e's inequality. Along a sequence $h\to0$ it converges
weakly in $\Wp$; its limit is $w:=u_1-u_2$, by the convergence in $W^{1,s}(\Omega)$. In particular,
$u_1-u_2\in \Wp$, with zero trace or zero mean, and
$(\cP_{u_1}-\cP_{u_2})(w_h)\to(\cP_{u_1}-\cP_{u_2})(w)$. Passing to a further subsequence along
which $DW_{\iota,h}\to Du_\iota$ almost everywhere, Fatou's lemma, applied to the nonnegative
integrands in \eqref{eq:wh}, gives
\[
0\le\int_\Omega\big(b(x,Du_1)-b(x,Du_2)\big)\cdot Dw\dx\le\big(\cP_{u_1}-\cP_{u_2}\big)(w)=
-\int_\Omega\big(P(x,Du_1)-P(x,Du_2)\big)\cdot Dw\dx .
\]
Both integrands are integrable, the second one since $P(\cdot)$ is bounded and $Dw\in L^p(\Omega;\R^n)$. Adding,
and recalling that $a=b+P$, we conclude with
\[
\nu\int_\Omega|Dw|^p\dx\le\int_\Omega\big(a(x,Du_1)-a(x,Du_2)\big)\cdot D(u_1-u_2)\dx\le0 .
\]
Thus $Dw=0$, $w$ is constant on the connected set $\Omega$, and the zero trace or the zero mean
gives that $u_1=u_2$.

\emph{Step 3: Conclusion.} By Lemma~\ref{lem:Jh} the densities $J_h\lambda\in C_c^\infty(\Omega)$
converge strictly to $\lambda$ on $\Mo$ and $\int_\Omega J_h\lambda\dx=\lambda(\bO)$; therefore the
data $(J_h\lambda\dx,\LL)$ are balanced in the Neumann problem, the energy solutions for
$(a,J_h\lambda\dx,\LL)$, with trace $g$ or zero mean, exist by Lemma~\ref{energylem}, and along
any sequence $h\to0$ they form a strict energy approximation, with $g$ and $\LL$ fixed. Let $u^*$
be one of its cluster points. By Step~2, $u^*$ is the only cluster point of every strict energy
approximation of $(\lambda,\LL)$ for the field $a(\cdot)$; by Step~1, such an approximation converges to
$u^*$, in the sense of \eqref{select}, along the whole sequence. This proves \ref{m1}, and
\ref{m2} is \eqref{eq:cluster}. Finally, let $u$ be an absolute renormalized solution for
$(a,\lambda,\LL)$, with trace $g$, respectively with zero mean. By Lemma~\ref{lem:sharp}, applied
with $B\equiv a$, the function $u$ is the limit, in the sense of \eqref{select}, of a strict
energy approximation of $(\lambda,\LL)$ for the field $a(\cdot)$, with traces converging to $g$;
by \ref{m1} we conclude that $u=u^*$.
\end{proof}

\begin{lemma}[Transfer of the absolute identities]\label{transferlem}
A function $u$ is an absolute renormalized solution for $(a,\lambda,\LL)$ if and only if it is an
absolute renormalized solution for $(b,\lambda,\LL+\cP_u)$, with the same trace in the Dirichlet
problem.
\end{lemma}

\begin{proof}
Conditions \ref{R1}-\ref{R3} do not involve the vector field. With $f\in\Lipc$ and $\eta\in \Wp\cap
L^\infty(\Omega)$ being such that $f(u)\eta\in V$, by \eqref{eq:Pu} we have
\[
\int_\Omega a(x,Du)\cdot D\big[f(u)\eta\big]\dx=\int_\Omega b(x,Du)\cdot D\big[f(u)\eta\big]\dx-
\cP_u\big(f(u)\eta\big) ,
\]
so that \ref{R4} for $(a,\lambda,\LL)$ is equivalent to \ref{R4} for $(b,\lambda,\LL+\cP_u)$. Assume
now that \ref{R1}-\ref{R5} hold for one of the two fields. By Lemma~\ref{lem:tail}\ref{t1},
applied to that field, it is $\int_{\{N<|u|<2N\}}|Du|^p\dx\le C_uN$. The band measures of the two fields
differ by $\frac1N\one_{\{N<\sigma u<2N\}}P(x,Du)\cdot Du\dx$, whose total variation does not exceed
\[
\frac1N\,\|P\|_{L^\infty}|\Omega|^{1/p'}\Big(\int_{\{N<\sigma u<2N\}}|Du|^p\dx\Big)^{1/p}\le
c_u\,N^{1/p-1}\longrightarrow0 .
\]
Therefore the limits in \ref{R5} for the two fields coincide.
\end{proof}

\subsection{Proofs of Theorems \ref{thm1} and \ref{thm2}} We are now in position to conclude the proofs of the two main uniqueness results.

\begin{proof}[Proof of Theorem~\ref{thm1}] Let $u^*$ be the function given by
Proposition~\ref{mainprop} for the data $(\mu,\LL)$ and the trace $g$. By Lemma~\ref{lem:shifted}
there exists a lifted solution for the data $(\mu,g,\LL)$, and by Proposition~\ref{prop:lift}
every lifted solution is an absolute renormalized solution for $(a,\mu,\LL)$ with trace $g$; by
Proposition~\ref{mainprop}\ref{m3} every such solution coincides with $u^*$. Therefore $u^*$ is
the unique absolute renormalized solution, it is the unique lifted solution, and the two
classes coincide. The assertions on strict energy approximations are
Proposition~\ref{mainprop}\ref{m1}.
\end{proof}

\begin{proof}[Proof of Theorem~\ref{thm2}]
If an absolute renormalized solution exists, then $\lambda(\bO)+\LL(1)=0$ by
Lemma~\ref{lem:tail}\ref{t3}. Conversely, let $\lambda(\bO)+\LL(1)=0$, and let $u^*$ be the
function given by Proposition~\ref{mainprop}; it has zero mean. By
Proposition~\ref{mainprop}\ref{m2}, $u^*$ is the zero-mean selection for the data
$(b,\lambda,\LL+\cP_{u^*})$, which are balanced since $\cP_{u^*}(1)=0$. By
Proposition~\ref{prop:neumann} it is an absolute renormalized solution for
$(b,\lambda,\LL+\cP_{u^*})$, and therefore for $(a,\lambda,\LL)$, by Lemma~\ref{transferlem}. This
proves existence. By Proposition~\ref{mainprop}\ref{m3}, $u^*$ is the only normalized solution. If
$\bar u$ is any absolute renormalized solution, then $\bar u-(\bar u)_\Omega$ is a normalized one
by Lemma~\ref{lem:tail}\ref{t3}, and therefore it equals $u^*$; conversely, all translates of
$u^*$ are solutions. Finally, the assertions on strict energy approximations are
Proposition~\ref{mainprop}\ref{m1}.
\end{proof}

\section{Arbitrary approximations}\label{solasec}
The selection statements of Theorems~\ref{thm1} and~\ref{thm2} concern approximations whose
measure data converge strictly in the sense of Definition~\ref{defconv}. In this section we prove
Theorems~\ref{thm3}, \ref{thm3.d} and~\ref{thm3.n}: besides a bound on the total variations,
nothing is needed except the weak convergence of the measure data. Strict convergence excludes
two phenomena which are now allowed. Positive and negative parts of the approximating data might
cancel in the limit and, in the Dirichlet problem, a part of the data might move to the boundary.
By the results of Section~\ref{excesssec}, neither of them is seen by the limit of the solutions.

\subsection{Approximate solutions} We start by recalling the notion of solution considered in
Theorem~\ref{thm3}. In this subsection $a(\cdot)$ satisfies \eqref{growth}-\eqref{rate} and
\eqref{eq:a0}; for a finite signed measure $\mu$ on $\Omega$ we denote by $u_\mu$ the unique
absolute renormalized solution for $(a,\mu,0)$ with zero trace given by Theorem~\ref{thm1}. As
observed after Theorem~\ref{thm2}, it is the renormalized solution of \cite{DMOP}.

\begin{definition}[Approximations, SOLA]\label{def:lsa}
Let $\mu$ be a finite signed Radon measure on $\Omega$. A sequence
$\{\mu_j\}\subset L^{(p^*)'}(\Omega)$ is an \emph{approximation} of $\mu$ if
\begin{enumerate}[label=\textup{(H\arabic*)}]
\item\label{A1s} $\sup_j\|\mu_j\|_{L^1(\Omega)}<\infty$;
\item\label{A2s} $\int_\Omega\phi\,\mu_j\dx\to\int_\Omega\phi\di\mu$ for every $\phi\in
C_c^\infty(\Omega)$.
\end{enumerate}
The corresponding \emph{approximate solutions} are the energy solutions $U_j\in \Wz$ for
$(a,\mu_j\dx,0)$, i.e.,
\[
\int_\Omega a(x,DU_j)\cdot D\phi\dx=\int_\Omega\phi\,\mu_j\dx\qquad\text{holds for all }\phi\in \Wz .
\]
A function $u\in L^1(\Omega)$ is a \emph{Solution Obtained as Limit of Approximations} $($SOLA$)$ of
\begin{equation}\label{eq:sola-pb}
-\dv a(x,Du)=\mu\quad\text{in }\Omega,\qquad u=0\quad\text{on }\partial\Omega,
\end{equation}
if there exists an approximation of $\mu$ such that a subsequence of the approximate solutions
converges to $u$ in $L^1(\Omega)$.
\end{definition}

\noindent By H\"older's inequality and \eqref{eq:sobolev}, we have
$|\int_\Omega f\phi\dx|\le\|f\|_{L^{(p^*)'}(\Omega)}\|\phi\|_{L^{p^*}(\Omega)}\le c\|f\|_{L^{(p^*)'}(\Omega)}\|\phi\|_{\Wp}$
whenever $\phi\in \Wz$. Therefore $f\dx$ is an energy measure on $\Omega$ for every
$f\in L^{(p^*)'}(\Omega)$, in particular for every bounded $f$, and the approximate solutions
exist and are unique by Lemma~\ref{energylem}. Under \ref{A1s}, condition \ref{A2s} holds for all
$\phi\in C_c(\Omega)$, by density: it is the vague convergence $\mu_j\dx\to\mu$ on $\Omega$.

\begin{remark}\label{rem:lsa}
Sequences which converge strictly are approximations of $\mu$, but not conversely. If $\rho_j$
is the normalized indicator function of $B_{1/j}(0)$ and $x_j,y_j$ converge to the same point of
$\Omega$, with $|x_j-y_j|\ge2/j$, the dipoles $\rho_j(\cdot-x_j)-\rho_j(\cdot-y_j)$ converge
vaguely to zero, while their $L^1$-norms are equal to two; the same happens for normalized bumps
on balls which approach $\partial\Omega$. Adding such terms to an approximation of $\mu$ gives another
approximation of $\mu$. Limits of approximations were introduced in \cite{BG89,BG92}; following
\cite{Dal} they are called SOLA, see also \cite[Definition~8]{KMguide}. Additional conditions on
the data are customary: for instance, $\limsup_j|\mu_j|(B)\le|\mu|(\overline B)$ for balls $B$ is
required in \cite{KMS}, which excludes cancellations in the interior, and the stability theorem
of \cite[Section~3]{DMOP} assumes that the parts of the data which approximate $\mu_c^\pm$ are
nonnegative and converge narrowly. Limits of approximate solutions whose data converge only
weakly$^*$ were studied in \cite{DMM}, where they are called \emph{reachable solutions}; see
Remark~\ref{rem:cancel}.
\end{remark}

\subsection{Proof of Theorems~\ref{thm3.d} and~\ref{thm3.n}}\label{ssec:gen-trace}
The two proofs follow the same pattern, and we give them at once. The loads are approximated in
the dual norm by smooth densities, which are added to the measure data; this leaves problems
with pure measure data, to which Lemma~\ref{lem:zero-limits} applies. By \eqref{eq:ne-f} the data
of the truncations of the limits converge strictly also after the densities have been
subtracted again. Returning the densities to the loads we obtain a strict energy approximation
of the original data, for the original field, and Theorems~\ref{thm1} and~\ref{thm2} identify
the limit. In the Dirichlet problem there is an additional difficulty: if the trace $g$ is
unbounded, the truncations $T_k\bar u$ of a limit $\bar u$ have the traces $T_kg$, which depend
on $k$, and the results of Section~\ref{excesssec} cannot be applied to them. We truncate instead
the difference between $\bar u$ and a lift $G\in \Wp$ of the trace. This difference has zero
trace, and it solves an equation for the shifted field $z\mapsto a(x,DG(x)+z)$. By
Lemma~\ref{centerlem} the latter is the sum of a centered field, with constants which do not
depend on $x$, and of a remainder which is bounded, uniformly with respect to $z$, by a multiple
of $(1+|DG|)^{p-1}\in L^{p'}(\Omega)$; the remainder acts as a load which converges in the dual
norm. In the Neumann problem no lift is needed, and the remainder is bounded.

\begin{proof}[Proof of Theorems~\ref{thm3.d} and~\ref{thm3.n}]
In the Dirichlet problem we denote $\lambda\equiv\mu$. In the Neumann problem the balance
condition $\lambda(\bO)+\LL(1)=0$ holds, since $\lambda_j\to\lambda$ weakly on $\bO$ and
$\LL_j(1)\to \LL(1)$. Let $u$ be the absolute renormalized solution for $(a,\lambda,\LL)$, with trace
$g$, respectively with zero mean, given by Theorem~\ref{thm1}, respectively by
Theorem~\ref{thm2}. By Lemma~\ref{lem:compact} it is sufficient to prove the following: if, along
a subsequence, $U_j\to\bar u$ and $DU_j\to D\bar u$ almost everywhere and \eqref{eq:compact} holds
with $u\equiv \bar u$ and $B\equiv a$, then $\bar u=u$. We fix such a subsequence and do not
relabel it; all further subsequences are extracted from it. The rest of the proof goes in four steps.

\emph{Step 1: Removing the traces.} In the Dirichlet problem we fix $G\in \Wp$ such that
$\Tr G=g$. By the definition of the norm of $\Tg$ there exist $G_j\in \Wp$ such that
$\Tr G_j=g_j$ and $\|G_j-G\|_{\Wp}\le2\|g_j-g\|_{\Tg}$; then $G_j\to G$ in $\Wp$. Passing to a
subsequence we may assume that $\sum_j\|DG_j-DG\|_{L^p(\Omega)}<\infty$, so that the function
\[
H:=1+|DG|+\sum_j|DG_j-DG|
\]
belongs to $L^p(\Omega)$. In the Neumann problem we set $G_j\equiv G\equiv0$ and $H\equiv1$. In
both cases
\[
H\ge1,\qquad|DG_j|\le H,\qquad|DG|\le H,\qquad DG_j\longrightarrow DG\quad\text{almost
everywhere in }\Omega .
\]
Let $b_j(\cdot),P_j(\cdot)$ and $b(\cdot),P(\cdot)$ be the vector fields given by
Lemma~\ref{centerlem} for $\xi\equiv DG_j$ and for $\xi\equiv DG$, respectively. By
\eqref{eq:sc-P}, for every measurable vector field $\mathsf Z\colon\Omega\to\R^n$, the
functionals defined by
\begin{equation}\label{eq:sc-R}
\mathcal R_j[\mathsf Z](\phi):=\int_\Omega P_j(x,\mathsf Z)\cdot D\phi\dx,\qquad
\mathcal R[\mathsf Z](\phi):=\int_\Omega P(x,\mathsf Z)\cdot D\phi\dx\qquad \mbox{for $\phi\in \Wp$}
\end{equation}
belong to $\Wn$, and therefore to $V'$, with norms not exceeding
$C_P\|H\|_{L^p(\Omega)}^{p-1}$; moreover, they vanish at $\phi\equiv1$. The functions
\[
v_j:=U_j-G_j\in V,\qquad\bar v:=\bar u-G
\]
satisfy $v_j\to\bar v$ in $W^{1,s}(\Omega)$ for every $1\le s<\sstar$ and $Dv_j\to D\bar v$
almost everywhere.

\emph{Step 2: The equation of $v_j$.} By Lemma~\ref{centerlem}\ref{sc3}, it is
$P_j(x,Dv_j)\to P(x,D\bar v)$ almost everywhere, and by \eqref{eq:sc-P} these vector fields are bounded
by $C_PH^{p-1}\in L^{p'}(\Omega)$. By dominated convergence $P_j(\cdot,Dv_j)\to P(\cdot,D\bar v)$
in $L^{p'}(\Omega;\R^n)$, and therefore
\begin{equation}\label{eq:gt-load}
\mathfrak L_j:=\LL_j-\mathcal R_j[Dv_j]\longrightarrow\mathfrak L:=\LL-\mathcal R[D\bar v]\qquad
\text{in } V' .
\end{equation}
By Lemma~\ref{centerlem}\ref{sc1}, $a(x,DU_j)=b_j(x,Dv_j)+P_j(x,Dv_j)$, so that the
equation of $U_j$ reads as
\begin{equation}\label{eq:gt-vj}
\int_\Omega b_j(x,Dv_j)\cdot D\phi\dx=\langle\lambda_j,\phi\rangle+\mathfrak L_j(\phi)\qquad
\text{for all }\phi\in V .
\end{equation}
That is, $v_j$ is the energy solution for $(b_j,\lambda_j,\mathfrak L_j)$, with zero trace,
respectively with zero mean; in the Neumann problem $\mathfrak L_j(1)=\LL_j(1)=-\lambda_j(\bO)$.
The trace has been removed, at the price of a load which depends on the solution but converges in
$V'$.

\emph{Step 3: Approximation of the load.} The functionals $\phi\mapsto\int_\Omega f\phi\dx$,
$f\in C_c^\infty(\Omega)$, are dense in $V'$: the space $V$ is reflexive, and a function
$\phi\in V$ such that $\int_\Omega f\phi\dx=0$ for all such $f$ vanishes. We choose
$f_l\in C_c^\infty(\Omega)$ such that
\[
\eps_l:=\|f_l\dx-\mathfrak L\|_{V'}\longrightarrow0\qquad\text{as } l\to\infty ;
\]
in the Neumann problem, replacing $f_l$ by $f_l+(\mathfrak L(1)-\int_\Omega f_l\dx)\eta_0$, we may
also assume that $\int_\Omega f_l\dx=\mathfrak L(1)$. We then set
\[
f_{l,j}:=f_l\ \ \text{(Dirichlet)},\qquad
f_{l,j}:=f_l+\big(\mathfrak L_j(1)-\mathfrak L(1)\big)\eta_0\ \ \text{(Neumann)} ,
\]
so that, in the Neumann problem, $\int_\Omega f_{l,j}\dx=\mathfrak L_j(1)=-\lambda_j(\bO)$. In both
cases $f_{l,j}\to f_l$ uniformly as $j\to\infty$, and by \eqref{eq:gt-load}
\begin{equation}\label{eq:gt-eps}
\limsup_{j\to\infty}\|f_{l,j}\dx-\mathfrak L_j\|_{V'}\le\eps_l .
\end{equation}
Fix $l$, and let $W_{l,j}\in V$ be the energy solution for $(b_j,\lambda_j+f_{l,j}\dx,0)$, with
zero trace, respectively with zero mean; in the Neumann problem these data are balanced. By
\eqref{eq:gt-vj} the data of $W_{l,j}$ and of $v_j$, for the same field $b_j(\cdot)$,
differ by the functional $f_{l,j}\dx-\mathfrak L_j\in V'$, and \eqref{eq:dual-stab} gives
\begin{equation}\label{eq:gt-stab}
\|W_{l,j}-v_j\|_{\Wp}^{p-1}\le c\,\|f_{l,j}\dx-\mathfrak L_j\|_{V'},\qquad c\equiv c(\Omega,p,\nu_1) .
\end{equation}
The measures $\lambda_j+f_{l,j}\dx$ are energy measures on $\Mo$, their total variations are
bounded, and they converge vaguely on $\Omega$, respectively weakly on $\bO$, to
$\lambda+f_l\dx$ as $j\to\infty$. By Lemma~\ref{centerlem}\ref{sc2}-\ref{sc3} the vector fields
$b_j(\cdot)$ and $b(\cdot)$ satisfy the assumptions of Lemma~\ref{lem:zero-limits}, since a
centered field satisfies \eqref{growth} and \eqref{eq:a0}. This lemma provides
a subsequence of $\{W_{l,j}\}_j$, which may depend on $l$, and a function $w_l$ such that
$W_{l,j}\to w_l$ in $W^{1,s}(\Omega)$ for every $1\le s<\sstar$ along this subsequence,
$T_kw_l\in V$ is an energy solution for $(b,m_{l,k},0)$ for every $k>0$, where
$m_{l,k}$ is an energy measure on $\Mo$, and
\begin{equation}\label{eq:gt-strict}
m_{l,k}-f_l\dx\longrightarrow\lambda\qquad\text{strictly on }\Mo\text{ as } k\to\infty ;
\end{equation}
this is Lemma~\ref{lem:zero-limits}\ref{zl3} with $\sigma\equiv \lambda+f_l\dx$ and $f\equiv f_l$. Along the
same subsequence the functions $W_{l,j}-v_j\in V$ converge to $w_l-\bar v$ in $L^1(\Omega)$, and by
\eqref{eq:gt-stab} and \eqref{eq:gt-eps} they are bounded in $\Wp$, with
$\limsup_j\|W_{l,j}-v_j\|_{\Wp}^{p-1}\le c\eps_l$. By the weak lower semicontinuity of the norm, we get
\begin{equation}\label{eq:gt-close}
w_l-\bar v\in V,\qquad\|w_l-\bar v\|_{\Wp}^{p-1}\le c\,\eps_l .
\end{equation}
The function $w_l$ may depend on the subsequence; no uniqueness for the fields $b_j(\cdot)$, $b(\cdot)$ is
available, and none is needed, since \eqref{eq:gt-close} holds for every such limit, with a
constant which does not depend on $l$.

\emph{Step 4: A strict energy approximation for the field $a(\cdot)$.} With $l,k\in\N$, let
\[
Z_{l,k}:=G+T_kw_l\ \ \text{(Dirichlet)},\qquad Z_{l,k}:=T_kw_l-(T_kw_l)_\Omega\ \ \text{(Neumann)} .
\]
In the Dirichlet problem $\Tr Z_{l,k}=g$, since $T_kw_l\in \Wz$. By Lemma~\ref{centerlem}\ref{sc1} with
$z\equiv DT_kw_l$, it is $a(x,DZ_{l,k})=b(x,DT_kw_l)+P(x,DT_kw_l)$ almost everywhere, and therefore
\begin{equation}\label{eq:gt-Z}
\int_\Omega a(x,DZ_{l,k})\cdot D\phi\dx=\big\langle m_{l,k}-f_l\dx,\phi\big\rangle+\Big(f_l\dx
+\mathcal R[DT_kw_l]\Big)(\phi)\qquad\text{holds for all }\phi\in V .
\end{equation}
Thus $Z_{l,k}$ is the energy solution for the original field $a(\cdot)$, for the
measure $m_{l,k}-f_l\dx$ and the load $f_l\dx+\mathcal R[DT_kw_l]$, with trace $g$, respectively
with zero mean; in the Neumann problem these data are balanced, since $m_{l,k}(\bO)=0$. Note that on the set
$\{|w_l|\ge k\}$, where the truncation is constant, the flux of $Z_{l,k}$ is $a(x,DG)=P(x,0)$;
it is accounted for by the load. Fix $l$. As $k\to\infty$ we have $T_kw_l\to w_l$ in
$L^1(\Omega)$ and $DT_kw_l\to Dw_l$ almost everywhere, and therefore
$P(\cdot,DT_kw_l)\to P(\cdot,Dw_l)$ almost everywhere; by \eqref{eq:sc-P} and dominated
convergence it follows that $\mathcal R[DT_kw_l]\to\mathcal R[Dw_l]$ in $V'$. Let $\{\phi_i\}_{i\in\N}$ be a
sequence which is dense in $C_c(\Omega)$ with respect to the uniform norm, respectively in
$C(\bO)$. By \eqref{eq:gt-strict} and by the convergences just mentioned we can choose $k_l\in\N$ such that
the measure, the load and the function
\[
\lambda^{(l)}:=m_{l,k_l}-f_l\dx,\qquad \LL^{(l)}:=f_l\dx+\mathcal R[DT_{k_l}w_l],\qquad Z^{(l)}:=Z_{l,k_l}
\]
satisfy
\begin{gather*}
\big|\,|\lambda^{(l)}|(\Mo)-|\lambda|(\Mo)\big|\le\frac1l,\qquad\Big|\int_{\Mo}\phi_i\di\lambda^{(l)}-\int_{\Mo}
\phi_i\di\lambda\Big|\le\frac1l\quad\text{for } i\le l,\\
\big\|\mathcal R[DT_{k_l}w_l]-\mathcal R[Dw_l]\big\|_{V'}\le\frac1l,\qquad
\|T_{k_l}w_l-w_l\|_{L^1(\Omega)}\le\frac1l .
\end{gather*}
We claim that $(\lambda^{(l)},\LL^{(l)},Z^{(l)})_{l\in\N}$ is a strict energy approximation of $(\lambda,\LL)$,
with the constant traces $g$ in the Dirichlet problem, for the field $a(\cdot)$, in the sense of
Definition~\ref{strictdef}. The measures $\lambda^{(l)}$ are energy measures with bounded total
variations, and $\int_{\Mo}\phi_i\di\lambda^{(l)}\to\int_{\Mo}\phi_i\di\lambda$ for every $i$; by density,
$\lambda^{(l)}\to\lambda$ vaguely on $\Omega$, respectively weakly on $\bO$, and since
$|\lambda^{(l)}|(\Mo)\to|\lambda|(\Mo)$ the convergence is strict. By
\eqref{eq:gt-close}, $Dw_l\to D\bar v$ in $L^p(\Omega;\R^n)$ as $l\to\infty$. Along every subsequence
along which $Dw_l\to D\bar v$ almost everywhere we have $P(\cdot,Dw_l)\to P(\cdot,D\bar v)$ in
$L^{p'}(\Omega;\R^n)$, by the continuity of $P(x,\cdot)$, \eqref{eq:sc-P} and dominated convergence;
therefore this convergence holds along the whole sequence, that is,
$\mathcal R[Dw_l]\to\mathcal R[D\bar v]$ in $V'$. Since $\LL=\mathfrak L+\mathcal R[D\bar v]$ by
the definition of $\mathfrak L$ in \eqref{eq:gt-load}, we have
\[
\LL^{(l)}-\LL=\big(f_l\dx-\mathfrak L\big)+\big(\mathcal R[DT_{k_l}w_l]-\mathcal R[Dw_l]\big)+\big(
\mathcal R[Dw_l]-\mathcal R[D\bar v]\big)\longrightarrow0\qquad\text{in } V' .
\]
This proves the claim. By Theorem~\ref{thm1}, respectively by Theorem~\ref{thm2}, the
approximation selects $u$; in particular, $Z^{(l)}\to u$ in $L^1(\Omega)$. On the other hand, by the
choice of $k_l$ and by \eqref{eq:gt-close}, we have
\[
T_{k_l}w_l-\bar v=\big(T_{k_l}w_l-w_l\big)+\big(w_l-\bar v\big)\longrightarrow0\qquad
\text{in } L^1(\Omega) ,
\]
so that $Z^{(l)}\to G+\bar v=\bar u$ in the Dirichlet problem, and
$Z^{(l)}\to\bar v-(\bar v)_\Omega=\bar u$ in the Neumann problem, where $\bar v=\bar u$ has zero
mean. Thus $\bar u=u$ and the proof is complete.
\end{proof}

\begin{remark}[Relative and absolute truncations]\label{rem:general}
In the previous proof each of the two identification results is used for the vector field for
which it is available. The centered part $b(\cdot)$ of the shifted field has constants which do
not depend on $x$, so that Proposition~\ref{no-excessp} applies to it; but $b(\cdot)$ has in
general no recession rate uniformly with respect to $x$, unless $DG$ is bounded, so that
Theorem~\ref{thm1} does not. The proof returns to the original field $a(\cdot)$, for which
Theorem~\ref{thm1} holds, through the exact identity in \eqref{eq:gt-Z}. The band limits in
\eqref{bands} on the absolute level sets of $\bar u$ are then a consequence of
Theorem~\ref{thm1}.
\end{remark}

\subsection{Solutions obtained as limits of approximations}

\begin{proof}[Proof of Theorem~\ref{thm3}]
This is the special case of Theorem~\ref{thm3.d} in which $\lambda_j\equiv\mu_j\dx$,
$\LL_j=\LL=0$ and $g_j=g=0$: bounded functions are energy measures on $\Omega$, with
$|\lambda_j|(\Omega)=\|\mu_j\|_{L^1(\Omega)}$, and they converge to $\mu$ vaguely on $\Omega$. The
limit is the absolute renormalized solution $u_\mu$ for $(a,\mu,0)$ with zero trace; since
$a(x,0)=0$, it is the renormalized solution of \cite{DMOP}, as observed after
Theorem~\ref{thm2}. More in general, one can take $\mu_j\in L^{(p^*)'}(\Omega)$, as in
Definition~\ref{def:lsa}.
\end{proof}

\begin{corollary}[Uniqueness of SOLA; a characterization]\label{cor:sola}
Let $a(\cdot)$ satisfy \eqref{growth}-\eqref{rate} and \eqref{eq:a0}.
\begin{enumerate}[label=\textup{(\roman*)}]
\item\label{cs1} For every finite signed measure $\mu$ on $\Omega$ the problem
\eqref{eq:sola-pb} has exactly one SOLA in the sense of Definition~\ref{def:lsa}, namely the
renormalized solution $u_\mu$. For every approximation of $\mu$ the whole sequence of
approximate solutions converges to $u_\mu$, strongly in $W^{1,s}(\Omega)$ for every
$1\le s<\sstar$ and with strong convergence of the fluxes in $L^q(\Omega;\R^n)$ for every
$1\le q<n/(n-1)$.
\item\label{cs2} In the Dirichlet problem, a function $\bar u\in L^1(\Omega)$ satisfies
assumption \textup{(T)} of Section~\ref{excesssec} if and only if it is the renormalized solution
$u_\mu$ for some finite signed measure $\mu$ on $\Omega$. In this case $\mu$ is the measure in
\eqref{eq:T-mu}, and \eqref{eq:T-hyp} holds with $M_0=|\mu|(\Omega)$.
\end{enumerate}
\end{corollary}

\begin{proof}
As for \ref{cs1}, approximations exist: by Lemma~\ref{lem:Jh} one can take
$\mu_j:=J_{h_j}\mu$ with $h_j\to0$. The rest is Theorem~\ref{thm3}, in the form proved above.

As for \ref{cs2}, let $\bar u$ satisfy \textup{(T)} and let $\mu$ be the measure in
\eqref{eq:T-mu}. By Corollary~\ref{Tcor}, $\bar u$ is an absolute renormalized solution for
$(a,\mu,0)$ with zero trace, and therefore $\bar u=u_\mu$ by Theorem~\ref{thm1}. Conversely, let
$\mu$ be a finite signed measure on $\Omega$. By \ref{cs1}, $u_\mu$ is the limit of the approximate
solutions for $\mu_j:=J_{h_j}\mu$, and $\|\mu_j\|_{L^1(\Omega)}\le|\mu|(\Omega)$ by
Lemma~\ref{lem:Jh}\ref{J1}. By Lemma~\ref{lem:zero-limits}, applied to this sequence with
$a_j\equiv a$, a subsequence converges to a function which satisfies \textup{(T)} with
$M_0=|\mu|(\Omega)$; this function is $u_\mu$.
\end{proof}

By a diagonal argument, Theorems~\ref{thm3.d} and~\ref{thm3.n}, in which the approximating
measures are energy measures, give the stability of the absolute renormalized solutions with
respect to the weak convergence of arbitrary measure data.

\begin{corollary}[Stability under weak convergence of the data]\label{genstab.c}
Let $a(\cdot)$ satisfy \eqref{growth}-\eqref{rate}.
\begin{enumerate}[label=\textup{(\roman*)}]
\item\label{gs1} \textup{(Dirichlet problem).} Let $\mu_j$, $\mu$ be finite signed measures on
$\Omega$ such that $\sup_j|\mu_j|(\Omega)<\infty$ and $\mu_j\to\mu$ vaguely on $\Omega$, let $\LL_j\to \LL$
in $\Wd$, and let $g_j\to g$ in $\Tg$. Let $u_j$ be the
absolute renormalized solution for $(a,\mu_j,\LL_j)$ with trace $g_j$, and $u$ the one for
$(a,\mu,\LL)$ with trace $g$. Then $u_j\to u$ in the sense of \eqref{select}.
\item\label{gs2} \textup{(Neumann problem).} Let $\lambda_j$, $\lambda$ be finite signed measures
on $\bO$ such that $\sup_j|\lambda_j|(\bO)<\infty$ and $\lambda_j\to\lambda$ weakly on $\bO$, and let
$\LL_j\to \LL$ in $\Wn$ with $\lambda_j(\bO)+\LL_j(1)=0$. Let $u_j$ be the normalized absolute renormalized
solution for $(a,\lambda_j,\LL_j)$, and $u$ the one for $(a,\lambda,\LL)$. Then $u_j\to u$ in the
sense of \eqref{select}.
\end{enumerate}
\end{corollary}

\begin{proof}
We prove \ref{gs1}; the proof of \ref{gs2} is the same, with $\bO$, $C(\bO)$ and
Theorems~\ref{thm2} and~\ref{thm3.n} in place of $\Omega$, $C_c(\Omega)$ and
Theorems~\ref{thm1} and~\ref{thm3.d}, respectively. Let $\{\phi_i\}_{i\in\N}$ be a sequence which is
dense in $C_c(\Omega)$ with respect to the uniform norm, and let $s_j\uparrow\sstar$ and
$q_j\uparrow n/(n-1)$. Fix $j$. By Theorem~\ref{thm1} there exists a strict energy approximation
of $(\mu_j,\LL_j)$ with the fixed trace $g_j$ and the fixed load $\LL_j$, and it selects $u_j$.
Choosing one of its terms we obtain an energy measure $\lambda_j$ on $\Omega$ and the energy
solution $U_j$ for $(a,\lambda_j,\LL_j)$ with $\Tr U_j=g_j$ such that
\begin{gather*}
|\lambda_j|(\Omega)\le|\mu_j|(\Omega)+1,\qquad\Big|\int_\Omega\phi_i\di\lambda_j-\int_\Omega\phi_i
\di\mu_j\Big|\le\frac1j\quad\text{for } i\le j,\\
\|U_j-u_j\|_{W^{1,s_j}(\Omega)}+\|a(\cdot,DU_j)-a(\cdot,Du_j)\|_{L^{q_j}(\Omega)}\le\frac1j .
\end{gather*}
The measures $\lambda_j$ have bounded total variations, and
$\int_\Omega\phi_i\di\lambda_j\to\int_\Omega\phi_i\di\mu$ for every $i$; by density,
$\lambda_j\to\mu$ vaguely on $\Omega$. By Theorem~\ref{thm3.d}, $U_j\to u$ in the sense of
\eqref{select}, and the claim follows from the last inequality in the above display.
\end{proof}

\begin{remark}[Comments on Proposition~\ref{no-excessp}]\label{rem:cancel}
\textup{(a)} \emph{Reachable solutions.} Proposition~\ref{no-excessp} and
Corollary~\ref{Tcor} do not use \eqref{hom}-\eqref{rate}: they hold for every Carath\'eodory
vector field which satisfies \eqref{growth} and \eqref{eq:a0}, with $2<p<n$. In the Dirichlet
problem, by \eqref{eq:T-eq} and \eqref{eq:mk-dec}, every function $\bar u$ satisfying
\textup{(T)} fulfils the identity in \eqref{eq:DMOP-levels}, with level measures $\beta_k^\pm$
which converge narrowly to $\mu_c^\pm$; by \cite[Definition~2.29 and Theorem~2.33]{DMOP} this is
one of the equivalent definitions of a renormalized solution. By Lemma~\ref{lem:zero-limits},
which uses only \eqref{growth} and \eqref{eq:a0}, limits of approximate solutions satisfy
\textup{(T)}. In the terminology of \cite{DMM}, and for the vector fields and data considered here,
every reachable solution is therefore a renormalized solution. It was shown in \cite{DMM} that for such limits the datum can be
written as $\mu=\mu_0+\alpha-\beta$, where $\mu_0$ does not charge polar sets and $\alpha,\beta$
are nonnegative measures, possibly depending on the solution, in such a way that a renormalized
formulation holds; compare with Lemma~\ref{lem:trunc}. Proposition~\ref{no-excessp} identifies
$\mu_0=\mu_d$, $\alpha=\mu_c^+$ and $\beta=\mu_c^-$. The homogeneity of the principal field and the recession rate enter only
through the uniqueness of the renormalized solution.

\textup{(b)} \emph{The role of the exponent.} The assumption $p>2$ is used in the proof of
Proposition~\ref{no-excessp} in two places: in the stability estimates of
Lemma~\ref{sosilem}, which rest on the strong monotonicity with exponent $p$, and in
Steps~2 and~4 of the proof of Lemma~\ref{locexlem}, where the term coming from the
bounded correction $P(\cdot)$ in $a=b+P$ produces the factor $r^{(p-2)/2}$. For centered fields, in particular for the $p$-Laplacean operator, it is $P\equiv 0$ and the
second point is void.

\textup{(c)} \emph{Coexistence of singularities.} Step~3 of the proof of
Lemma~\ref{locexlem} is the place where cancellations are excluded: the limits
$\beta^+$ and $\beta^-$ of the positive and of the negative level measures cannot have a common
part. For a single point this is related to the classical description of isolated
singularities of $p$-harmonic functions; cf.\ \cite{KV}.
\end{remark}

\appendix
\section{Capacities, quasi continuity and measures}\label{app:cap}
In this appendix we prove the statements of Subsection~\ref{capacity}. We shall use the following
classical facts about the Sobolev capacity $\capp$ in $\R^n$; see \cite[Chapters~2 and~4]{HKM},
\cite[Chapter~2]{MZ}, \cite[Sections~4.7--4.8]{EG} and \cite{Kil}.
\begin{enumerate}[label=\textup{(A\arabic*)}]
\item\label{A1} $\capp$ is monotone and countably subadditive, and
$\capp(E)=\inf\{\capp(G)\, \colon \, G\supset E\text{ open}\}$.
\item\label{A2} Every $w\in W^{1,p}(\R^n)$ has a quasi continuous representative $\qc w$, and
\eqref{eq:lebesgue} holds for quasi every $x\in \R^n$. If $w_k\to w$ in $W^{1,p}(\R^n)$, then a
subsequence of $\{\qc w_k\}$ converges to $\qc w$ quasi everywhere.
\item\label{A3} If $w_1,w_2$ are quasi continuous in an open set $G$ and $w_1=w_2$ holds almost
everywhere in $G$, then $w_1=w_2$ holds quasi everywhere in $G$. In particular, a continuous function in
$W^{1,p}(\R^n)$ coincides quasi everywhere with its quasi continuous representative.
\end{enumerate}

\subsection{Capacities}

\begin{proof}[Proof of Lemma~\ref{lem:cap-equiv}]
As for \ref{cap1}, the first assertion is \ref{A1}. If $w\ge1$ holds almost everywhere in an open set
$G\supset E$, then $|E|\le|G|\le\|w\|_{L^p(\R^n)}^p$; therefore $|E|\le\capp(E)$. Let now
$\Psi\colon G_1\to G_2$ be a bi-Lipschitz homeomorphism between open sets and let $E\subset G_2$
be polar. By countable subadditivity we may assume that $E$ is contained in a compact set
$K\subset G_2$. Fix $\zeta\in C_c^\infty(G_2)$ such that $\zeta=1$ in a neighborhood $G'$ of $K$. Given
$\eps>0$ there exist an open set $G\supset E$ and $w\in W^{1,p}(\R^n)$ such that $w\ge1$ almost
everywhere in $G$ and $\|w\|_{W^{1,p}(\R^n)}\le\eps$. The function $(\zeta w)\circ\Psi$, extended by
zero, belongs to $W^{1,p}(\R^n)$, has norm not exceeding $c(\Psi,\zeta)\,\eps$, and is at least one
almost everywhere in the open set $\Psi^{-1}(G\cap G')\supset\Psi^{-1}(E)$. Therefore
$\capp(\Psi^{-1}(E))=0$.

As for \ref{cap2}, if $w\in W^{1,p}(\R^n)$ and $w\ge1$ holds almost everywhere in an open set $G\supset E$, then
$w|_\Omega\in \Wp$, $\|w|_\Omega\|_{\Wp}\le\|w\|_{W^{1,p}(\R^n)}$ and $w\ge1$ almost everywhere in
$O\cap\Omega$, where $O:=G\cap \bO$ is relatively open. Therefore $\capM(E)\le\capp(E)$.

For the converse inequality we use an extension operator by reflection. Let
$(\cU_\ia,\Psi_\ia)$, $\ia \in \{1,\dots,\mathsf{A}_0\}$, be the boundary charts from Subsection~\ref{ssec:notation},
let $\mathsf R_\ia:=\Psi_\ia\circ R\circ\Psi_\ia^{-1}$ be the associated bi-Lipschitz reflections of
$\cU_\ia$, which fix $\cU_\ia\cap\partial\Omega$ and exchange $\cU_\ia\cap\Omega$ and
$\cU_\ia\setminus \bO$, and let $\cU_0\Subset\Omega$ be an open set such that
$\cU_0,\dots,\cU_{\mathsf{A}_0}$ cover $\bO$. We choose $\zeta_\ia\in C_c^\infty(\cU_\ia)$,
$\zeta_\ia\ge0$, $\ia \in \{0,\dots,\mathsf{A}_0\}$, such that $\sum_\ia\zeta_\ia\le1$ in $\R^n$ and $\sum_\ia\zeta_\ia=1$ in a neighborhood
$\mathcal N$ of $\bO$. With $w\in \Wp$ and $\ia\geq 1$, let $w_\ia:=w$ in $\cU_\ia\cap\Omega$ and
$w_\ia:=w\circ\mathsf R_\ia$ in $\cU_\ia\setminus \bO$; by the reflection principle
$w_\ia\in W^{1,p}(\cU_\ia)$ with $\|w_\ia\|_{W^{1,p}(\cU_\ia)}\le c\|w\|_{\Wp}$. We define
\begin{equation}\label{eq:extension}
\mathcal Ew:=\zeta_0w+\sum_{\ia=1}^{\mathsf{A}_0}\zeta_\ia w_\ia .
\end{equation}
Then $\mathcal E\colon \Wp\to W^{1,p}(\R^n)$ is linear and bounded, $\mathcal Ew=w$ holds almost
everywhere in $\Omega$, $\mathcal E$ preserves pointwise bounds, and $\mathcal Ew$ is continuous
in a neighborhood of $\bO$ if $w\in C(\bO)$.

Let now $E\subset \bO$, let $O\subset \bO$ be a relatively open set such that $E\subset O$, and let $w\in \Wp$ be such that
$w\ge1$ holds almost everywhere in $O\cap\Omega$. We claim that $\mathcal Ew\ge1$ holds almost everywhere in an
open set $O'\subset\R^n$ containing $O$. We write $O=G\cap \bO$ with $G$ being open. If
$x_0\in O\cap\Omega$, a small ball centered at $x_0$ is contained in $O\cap\Omega$. If
$x_0\in O\cap\partial\Omega$, there exists a ball $B\subset G\cap\mathcal N$ centered at $x_0$ such that, for
every $\ia\ge1$, either $B\cap\supp\zeta_\ia=\emptyset$, or $B\subset\cU_\ia$ and
$\mathsf R_\ia(B)\subset G$ (recall that $\mathsf R_\ia$ is continuous and $\mathsf R_\ia(x_0)=x_0$); we may
also assume that $B\cap\supp\zeta_0=\emptyset$. For almost every $x\in B\setminus \bO$ we then have
$w_\ia(x)=w(\mathsf R_\ia(x))\ge1$ whenever $\zeta_\ia(x)\ne0$, since $\mathsf R_\ia(x)\in G\cap\Omega=O\cap
\Omega$ and $\mathsf R_\ia$ preserves null sets; therefore $\mathcal Ew(x)\ge\sum_\ia\zeta_\ia(x)=1$. In
$B\cap\Omega$ we have $\mathcal Ew=w\ge1$ almost everywhere. Taking as $O'$ the union of all
these balls proves the claim. As a consequence, $\capp(E)\le\|\mathcal Ew\|_{W^{1,p}(\R^n)}^p\le
c\|w\|_{\Wp}^p$, and taking the infimum over $w$ and $O$ gives $\capp(E)\le c\,\capM(E)$.

Finally, for \ref{cap3}, fix $\zeta\in C_c^\infty(O)$ such that $0\le\zeta\le1$ and $\zeta=1$ in an open
neighborhood $G'$ of $K$, and let $C_\zeta:=1+\|D\zeta\|_{L^\infty}$. Since $\capp(K)=0$, there exist
an open set $G\supset K$ and $w\in W^{1,p}(\R^n)$ such that $w\ge1$ almost everywhere in $G$ and
$\|w\|_{W^{1,p}(\R^n)}\le\eps/C_\zeta$; replacing $w$ by $\min\{1,w_+\}$ we may assume that $0\le w\le1$ and
$w=1$ almost everywhere in $G$. Then $\zeta w$ has norm not exceeding $\eps$, is supported in
$\supp\zeta$, and equals one almost everywhere in $G\cap G'$. Let $0<\delta<\frac12\dist(K,
\R^n\setminus(G\cap G'))$ be such that $\delta<\dist(\supp\zeta,\R^n\setminus O)$, and let
$\psi:=\rho_\delta*(\zeta w)$, where $\{\rho_\delta\}$ is a family of standard mollifiers. Then $\psi\in C_c^\infty(O)$, $0\le\psi\le1$, $\psi=1$ on
$\{\dist(\cdot,K)<\delta\}$ and $\|\psi\|_{W^{1,p}(\R^n)}\le\eps$.
\end{proof}

\subsection{Quasi continuous representatives}

\begin{lemma}\label{lem:zero-ext}
Let $\hat w\in W^{1,p}(\R^n)$ be such that $\hat w=0$ holds almost everywhere in $\Omega$. Then $\qc{\hat w}=0$
holds quasi everywhere on $\bO$.
\end{lemma}

\begin{proof}
Let $x\in \bO$ be a point at which \eqref{eq:lebesgue} holds for $\hat w$. By the measure density
property in \eqref{eq:density}, for $0<r\le r_\Omega$, we have
\[
|\qc{\hat w}(x)|\,c_\Omega r^n\le\int_{B_r(x)\cap\Omega}|\hat w(y)-\qc{\hat w}(x)|\dy\le
\int_{B_r(x)}|\hat w(y)-\qc{\hat w}(x)|\dy=\texttt{o}(r^n) ,
\]
and therefore $\qc{\hat w}(x)=0$. By \ref{A2} this holds for quasi every $x\in \bO$.
\end{proof}

\begin{proof}[Proof of Lemma~\ref{lem:qc}]
Assertion \ref{q1} is contained in \ref{A2} and \ref{A3}.

As for \ref{q2}, with $w\in \Wp$ we define $\qc w$ as the restriction to $\bO$ of $\qc{\mathcal Ew}$, where
$\mathcal E$ is the extension operator in \eqref{eq:extension}. If $\hat w\in W^{1,p}(\R^n)$ and
$\hat w=w$ holds almost everywhere in $\Omega$, then $\qc{\hat w}=\qc{\mathcal Ew}$ quasi everywhere on
$\bO$ by Lemma~\ref{lem:zero-ext}. The restriction of a quasi continuous function to $\bO$ is quasi
continuous on $\bO$. If $w\in \Wp\cap C(\bO)$, then $\mathcal Ew$ is continuous in a neighborhood of
$\bO$ and \ref{A3} gives that $\qc w=w$ holds quasi everywhere on $\bO$. With $w\in W^{1,p}_{\rm loc}(Q)$ we define
$\qc w:=\qc{\zeta w}$ on the interior of $\{\zeta=1\}$, for $\zeta\in C_c^\infty(Q)$; by \ref{A3} this is
consistent, up to polar sets.

As for \ref{q3}, if $w_k\to w$ in $\Wp$, then $\mathcal Ew_k\to\mathcal Ew$ in $W^{1,p}(\R^n)$, and the claim
follows from \ref{A2}. The local statement is proved in the same way, with a countable family of
cut-off functions and a diagonal argument.

Finally, for \ref{q4}, linearity follows from the linearity of $\mathcal E$ and \ref{A3}. Let
$\zeta\in C_c^\infty(\R^n)$ be such that $\zeta=1$ in a neighborhood of $\bO$ and let $F$ be a Lipschitz function. The
function $\zeta F(\mathcal Ew)$ belongs to $W^{1,p}(\R^n)$ and coincides with $F(w)$ almost
everywhere in $\Omega$; on the other hand, $\zeta F(\qc{\mathcal Ew})$ is quasi continuous and
coincides with it almost everywhere. By \ref{q2} and \ref{A3}, we have that
$\qc{F(w)}=\zeta F(\qc{\mathcal Ew})=F(\qc w)$ holds quasi everywhere on $\bO$. If $w,v$ are bounded, so are
$\mathcal Ew,\mathcal Ev$; the product $\mathcal Ew\,\mathcal Ev\in W^{1,p}(\R^n)$ coincides with
$wv$ in $\Omega$, and $\qc{\mathcal Ew}\,\qc{\mathcal Ev}$ is quasi continuous, which gives
$\qc{wv}=\qc w\,\qc v$. If $|w|\le k$ holds almost everywhere, then $w=T_kw$ and therefore $\qc w=T_k(\qc w)$
quasi everywhere. Finally, if $w=0$ holds almost everywhere on $\{v>0\}$, then $w\,v_+=0$ almost
everywhere, so that $\qc w\,(\qc v)_+=0$ quasi everywhere, that is, $\qc w=0$ quasi everywhere on
$\{\qc v>0\}$.
\end{proof}

\subsection{Measures}

\begin{proof}[Proof of Lemma~\ref{cap-dec}]
Let $\mathsf t:=\sup\{|\lambda|(E)\, \colon \, E\subset\Mo\text{ Borel and polar}\}$. Choosing polar Borel sets
$E_k$ such that $|\lambda|(E_k)\to\mathsf t$ and letting $E_0:=\bigcup_kE_k$, we obtain a polar Borel set such that
$|\lambda|(E_0)=\mathsf t$. We set $\lambda_c:=\lambda\mres E_0$ and $\lambda_d:=\lambda\mres(\Mo
\setminus E_0)$. If $E$ is a polar Borel set, then $E_0\cup E$ is polar and
$\mathsf t\ge|\lambda|(E_0)+|\lambda|(E\setminus E_0)$; therefore $|\lambda_d|(E)=|\lambda|(E\setminus
E_0)=0$. If $\lambda=\lambda_d'+\lambda_c'$ is another decomposition with the same properties, then
$\lambda_d-\lambda_d'=\lambda_c'-\lambda_c$ is carried by a polar Borel set and does not charge
polar sets, and therefore it vanishes. Let $\mathsf H^+,\mathsf H^-$ be a Hahn decomposition of $\Mo$ for
$\lambda$. The sets $\mathsf C^1:=\mathsf H^+\setminus E_0$, $\mathsf C^2:=\mathsf H^-\setminus E_0$,
$\mathsf C^3:=\mathsf H^+\cap E_0$, $\mathsf C^4:=\mathsf H^-\cap E_0$ satisfy \eqref{eq:carriers}, and
$\lambda^\pm=\lambda_d^\pm+\lambda_c^\pm$. Finally, if $\dn\colon \Mo\to [0,1]$ is a Borel function, then
$\dn\lambda=\dn\lambda_d+\dn\lambda_c$ is a decomposition of the required type, and
$(\dn\lambda_c)^\pm=\dn\lambda_c^\pm$.
\end{proof}

\begin{proof}[Proof of Lemma~\ref{lem:strict}]
As for \ref{s1}, we have $|\lambda|(\Omega)=\sup\{\int_{\Omega}\phi\di\lambda\, \colon \, \phi\in C_c(\Omega),\ |\phi|\le1\}$,
and similarly on $\bO$ with $C(\bO)$; a supremum of continuous functionals is lower semicontinuous.

As for \ref{s2}, let $\eps>0$. We choose a compact set $K\subset\Omega$ such that $\lambda(\Omega\setminus K)<\eps$
and $\psi\in C_c(\Omega)$ such that $0\le\psi\le1$, $\psi=1$ on $K$. Then
\[
\lambda_j(\Omega\setminus\supp\psi)\le\lambda_j(\Omega)-\int_{\Omega}\psi\di\lambda_j\longrightarrow
\lambda(\Omega)-\int_{\Omega}\psi\di\lambda\le\lambda(\Omega\setminus K)<\eps .
\]
Therefore $\lambda_j(\Omega\setminus\supp\psi)<\eps$ holds for $j\ge j_0$, and enlarging the compact set to
take care of the finitely many remaining indices we obtain tightness. If $\phi\in C_b(\Omega)$,
then $|\int_{\Omega}\phi\di (\lambda_j-\lambda)|\le|\int_{\Omega}\phi\psi\di (\lambda_j-\lambda)|+2\eps\|\phi\|_{L^\infty}$
holds for $j\ge j_0$, and narrow convergence follows.

As for \ref{s3}, consider first the Dirichlet problem. The measures $|\lambda_j|$ have bounded masses. Let
$\vartheta$ be the vague limit of a subsequence. If $\phi,\psi\in C_c(\Omega)$ and
$|\phi|\le\psi$, then $|\int_{\Omega}\phi\di\lambda|=\lim_j|\int_{\Omega}\phi\di\lambda_j|\le\lim_j\int_{\Omega}\psi\di |\lambda_j|
=\int_{\Omega}\psi\di\vartheta$; therefore $|\lambda|\le\vartheta$. On the other hand, it is
$\vartheta(\Omega)\le\liminf_j|\lambda_j|(\Omega)=|\lambda|(\Omega)$ by \ref{s1}. Therefore
$\vartheta=|\lambda|$, the whole sequence $|\lambda_j|$ converges vaguely to $|\lambda|$, and by
\ref{s2} it converges narrowly and is tight. By tightness, $\lambda_j\to\lambda$ narrowly as well,
and so do $\lambda_j^\pm=\frac12(|\lambda_j|\pm\lambda_j)$. In the Neumann problem the same
argument applies on the compact space $\bO$, where vague, weak and narrow convergence coincide.

Finally, for \ref{s4}, if $\psi\in C_c(Q)$ and $\psi\ge\one_K$, then $\limsup_j\lambda_j(K)\le\lim_j\int_{Q}\psi
\di\lambda_j=\int_{Q}\psi\di\lambda$, and the infimum over $\psi$ of the right-hand side is $\lambda(K)$.
\end{proof}

\begin{proof}[Proof of Lemma~\ref{energylem-measure}] The proof goes in three steps.

\emph{Step 1: $|\lambda|$ does not charge polar sets.} Let $\mathsf H^+,\mathsf H^-$ be a Hahn
decomposition for $\lambda$, and let $K\subset\mathsf H^+$ be a compact polar set. By
Lemma~\ref{lem:cap-equiv}\ref{cap3} there exist $\psi_k\in C_c^\infty(\R^n)$ such that $0\le\psi_k\le1$,
$\psi_k=1$ in a neighborhood of $K$, $\supp\psi_k\subset\{\dist(\cdot,K)<1/k\}$ and
$\|\psi_k\|_{W^{1,p}(\R^n)}\le1/k$; in the Dirichlet problem $\supp\psi_k\subset\Omega$ for large
$k$, so that $\psi_k$ is an admissible test function in the definition of energy measure in both
problems. Then $|\int_{\Mo}\psi_k\di\lambda|\le c\|\psi_k\|_{\Wp}\to0$, while
$\int_{\Mo}\psi_k\di\lambda\to\lambda(K)=\lambda^+(K)$ by dominated convergence, since
$\psi_k\to\one_K$ pointwise. Therefore $\lambda^+(K)=0$. By inner regularity $\lambda^+(E)=0$ holds for
every polar Borel set $E\subset\mathsf H^+$, and therefore for every polar Borel set $E\subset\Mo$, and the
same holds for $\lambda^-$.

\emph{Step 2: The action on bounded functions.} Let $w\in V\cap L^\infty(\Omega)$ and
$k:=\|w\|_{L^\infty(\Omega)}$. There exist admissible smooth test functions $\phi_i$ such that $\phi_i\to w$ in $\Wp$
and $|\phi_i|\le k$: in the Neumann problem the mollifications of $\mathcal Ew$; in the Dirichlet
problem the mollifications of $T_k(\phi_i')$, where $\phi_i'\in C_c^\infty(\Omega)$ converge to $w$
in $\Wz$. In both cases $\phi_i$ converge in $W^{1,p}(\R^n)$ (after extension), so that along a
subsequence $\phi_i\to\qc w$ quasi everywhere on $\Mo$, and therefore $|\lambda|$-almost everywhere by
Step~1. By dominated convergence, we conclude with
$\langle\lambda,w\rangle=\lim_i\int_{\Mo}\phi_i\di\lambda=\int_{\Mo}\qc w\di\lambda$.

\emph{Step 3: The local statement.} Let $B\Subset Q$ be a ball. The restriction of $m$ to $B$ is an
energy measure on the domain $B$ in the Dirichlet sense; by Steps~1 and~2, $|m|$ does not charge
polar subsets of $B$ and $\langle m,w\rangle=\int_B\qc w\di m$ holds for every bounded $w\in W^{1,p}_0(B)$. A
bounded function $w\in W^{1,p}(Q)$ with compact support in $Q$ is a finite sum of such functions,
by a partition of unity, and its pairing with $m$ is defined accordingly.
\end{proof}

\end{document}